\documentclass[11pt]{article}
\usepackage[T1]{fontenc}
\usepackage[utf8]{inputenc}
\usepackage{lmodern,microtype}
\usepackage[a4paper,margin=28mm]{geometry}
\usepackage{amsmath,amssymb,amsthm,mathrsfs,mathtools,enumitem,needspace,booktabs}
\usepackage[dvipsnames]{xcolor}
\usepackage[colorlinks=true,linkcolor=MidnightBlue,citecolor=MidnightBlue,urlcolor=MidnightBlue]{hyperref}
\hypersetup{
  pdftitle={Mixed Hodge Theory and Analytic Scissors},
  pdfauthor={Ludmil Katzarkov, Kyoung-Seog Lee, Ernesto Lupercio, Laurent Meersseman},
  pdfsubject={Compactifications, proper modifications, mixed Hodge complexes, and analytic scissors rings}}
\usepackage{fancyhdr}
\setlist[enumerate]{itemsep=3pt,topsep=5pt}
\numberwithin{equation}{section}
\mathtoolsset{showonlyrefs}
\newtheorem{theorem}{Theorem}[section]
\newtheorem{proposition}[theorem]{Proposition}
\newtheorem{lemma}[theorem]{Lemma}
\newtheorem{corollary}[theorem]{Corollary}
\newtheorem{modtheorem}{Theorem}
\newtheorem{introcor}{Corollary}

\newcommand{\OO}{\mathcal O}\newcommand{\II}{\mathcal I}
\newcommand{\m}{\mathfrak m}\newcommand{\red}{\mathrm{red}}
\DeclareMathOperator{\Supp}{Supp}\DeclareMathOperator{\rk}{rk}
\newtheorem{auxlemma}{Lemma}

\theoremstyle{definition}
\newtheorem{definition}[theorem]{Definition}
\newcommand{\C}{\mathbb C}\newcommand{\PP}{\mathbb P}
\newcommand{\Q}{\mathbb Q}\newcommand{\Z}{\mathbb Z}
\newcommand{\LL}{\mathbb L}\newcommand{\Gr}{\operatorname{Gr}}
\newcommand{\Res}{\operatorname{Res}}
\newcommand{\im}{\operatorname{im}}\newcommand{\HH}{\mathbb H}
\newcommand{\R}{\mathcal R}\newcommand{\cC}{\mathcal C}
\newcommand{\A}{\mathscr A}\newcommand{\Fcat}{\mathscr F}\newcommand{\Ecat}{\mathscr E}
\newcommand{\Pairs}{\mathsf P}\newcommand{\Roofs}{\mathsf{Roof}}
\newcommand{\Hom}{\operatorname{Hom}}\newcommand{\id}{\operatorname{id}}
\DeclareRobustCommand{\BC}{\texorpdfstring{\hyperlink{cite.BC}{\textup{BC}}}{BC}}
\newcommand{\Dec}{\operatorname{Dec}}
\newcommand{\MHC}{\mathsf{MHC}_{\Q}}\newcommand{\DHdg}{\mathsf D_{\mathrm H}}
\title{Mixed Hodge Theory and Analytic Scissors}
\author{Ludmil Katzarkov, Kyoung-Seog Lee,\\[2pt]
        Ernesto Lupercio and Laurent Meersseman}
\date{13 December 2026 \enspace (revised 19 December 2026)}
\makeatletter
\renewcommand{\maketitle}{%
  \begin{center}
  {\LARGE\bfseries\@title\par}\vspace{14pt}
  {\large\@author\par}\vspace{9pt}
  {\small\@date\par}
  \end{center}
  \thispagestyle{plain}}
\makeatother

\begin{document}
\maketitle
\begin{abstract}
How much of complex geometry survives cutting and pasting?
A single complex manifold, $(\C^*)^2$, admits a continuum of
structures at infinity whose classes in the analytic scissors
ring of Fujiki class $\cC$ are linearly independent over
$\Z[\LL]$, where $\LL=[\C]$.
Conversely, a continuum of mutually nonisomorphic curves obtained
by removing two points from a fixed elliptic curve have the same
scissors class.

We construct bounded rational mixed Hodge complexes for definable
complex analytic spaces admitting compatible compactifications in
Fujiki class $\cC$, with comparisons on finite inverse diagrams
respecting localization, descent and exterior products.
The Hodge Euler class extends to spaces admitting a finite
filtration by closed definable analytic subspaces whose successive
differences admit such compactifications. For irreducible spaces
of this kind we prove a modification theorem. When there are two
strata and the dense open stratum is smooth, descent gives a
bounded realization of cohomology with compact supports.

Passage to the scissors ring forgets how the pieces are attached.
Some of this information survives in extensions of mixed Hodge
structures. Let $E$ be an elliptic curve with origin $O$ and let
$P\ne O$. Write $U_P$ for the curve obtained by removing $O$ and
$P$, and $X_P$ for the curve obtained by identifying them.
The same extension occurs in two guises,
\[
 H^1(X_P,\Q)\simeq H^1(E,\{O,P\};\Q)\simeq H_c^1(U_P,\Q).
\]
These two interpretations lead to two rigidity theorems.
On a fixed complex torus of positive dimension, identify a point
with its first translate. The rational mixed Hodge structure on
$H^1$ of the resulting space and the group of Koopman eigenvalues
in $S^1$ together determine an ergodic translation up to
holomorphic conjugacy.

Now let $Z$ be a smooth connected closed definable analytic curve
of positive genus in a connected smooth definable Stein surface
$X$. Suppose that $Z$ admits a compatible compactification and
that $X\setminus Z$ is definably biholomorphic to $U_P\times\C^*$.
The integral boundary map and the mixed Hodge structures over
$\Q$ determine $Z$ up to isomorphism. A second proof recovers the
whole pair,
\[
              (X,Z)\simeq(U_P\times\C,U_P\times\{0\}).
\]
Of the continuum of isomorphism classes of curves $U_Q$ allowed
by the scissors identity, precisely one occurs. We thus distinguish
structures at infinity on analytically indistinguishable spaces,
and geometric decompositions that are indistinguishable in the
scissors ring.
\end{abstract}
\clearpage
\section{Introduction}\label{sec:introduction}

Let $Z$ be a closed definable analytic subspace of $X$ and
$U$ its complement. In the analytic scissors ring we have
\[
                         [X]=[U]+[Z].
\]
Does the complex space underlying $U$ determine its class?
If we prescribe $U$ up to definable isomorphism, which
representatives of $[Z]$ can occur in a cut of $X$?

We shall find a continuum of scissors classes on a single complex
manifold and a continuum of nonisomorphic curves representing a
single class. In the second example, prescribing the complement
in a connected smooth definable Stein surface singles out one
curve and even determines the surface. The period calculation
which locates the punctures of the curve also decides when two
ergodic translations with the same eigenvalues on a fixed complex
torus are holomorphically conjugate.

\subsection{The structure at infinity}

Consider Serre's example. Let $E$ be a complex elliptic curve
and $E^\dagger$ its universal vectorial extension. The latter
is an affine line bundle over $E$ and is biholomorphic to
$(\C^*)^2$. Yet
\[
 H^1(E^\dagger,\Q)\simeq H^1(E,\Q),
 \qquad H^1((\C^*)^2,\Q)\simeq\Q(-1)^{\oplus2}.
\]
As Cirici and Guill\'en point out \cite[Example~6.5]{CGW},
the first group is pure of weight one and the second of weight two.

Compactify $E^\dagger$ by adding a point at infinity to each
fiber, and $(\C^*)^2$ by $\PP^1\times\PP^1$. A nonzero holomorphic
differential $\omega$ on $E$ pulls back to a nonzero form on
the ruled surface. Since $\PP^1\times\PP^1$ has no holomorphic
one-forms, the two surfaces cannot be bimeromorphic.

Each compactification induces a definable atlas on its open
part. No biholomorphism between the two open surfaces is
definable for these atlases. Otherwise the closure of its graph
would be analytic and would give a bimeromorphism of the
compactifications.

As $E$ varies, the ruled surfaces give a continuum of structures
at infinity on $(\C^*)^2$. We shall distinguish their scissors
classes by the pure Hodge structures $H^1(E,\Q)$. First we
explain which maps preserve a structure at infinity.

Fix an o-minimal expansion $\R\supseteq\mathbb R_{\mathrm{an}}$. A
\emph{compact witness} for a definable analytic space $U$ is a definable
biholomorphism $U\simeq X\setminus D$, where $X$ is compact, $D$ is
closed analytic and its complement is dense in every irreducible
component of $X$. We call such a $U$ \emph{basic}. Write $\A_{\R}$
for the category of basic spaces and definable holomorphic maps.

The argument with the graph applies to any morphism
$f:U\to V$ in $\A_{\R}$. Choose witnesses
$U\subset X$ and $V\subset Y$. Though $f$ need not extend to $X$,
the closure of its graph in $X\times Y$ is analytic. The two
projections give
\[
 (X,U)\longleftarrow (\overline{\Gamma}_f,\Gamma_f)
       \longrightarrow (Y,V).
\]
The left projection is an isomorphism over $U$. Thus $f$ extends to
the new compactification of $U$. For $f=\mathrm{id}_U$ we obtain a
common refinement of the two witnesses. The boundary of the graph also characterizes
properness. Indeed, $f$
is proper if and only if every point of
$\overline{\Gamma}_f\setminus\Gamma_f$ projects into $Y\setminus V$
(Proposition~\ref{prop:proper}).

In the category $\Pairs$ of compact analytic pairs $(X,U)$ let
$\Sigma$ consist of the arrows which induce isomorphisms on the
open parts. Theorem~\ref{thm:comparison} gives the equivalence
\[
 \Pairs[\Sigma^{-1}]\simeq\A_{\R}.
\]
Guill\'en and Navarro Aznar use this localization to describe
structures at infinity \cite[\S\S4.5--4.7]{GNA}. In particular, two
compactifications of the same analytic space determine the same
structure at infinity precisely when the identity is definable
between the induced atlases (Proposition~\ref{prop:infinity}).
As neither the compact pairs nor their maps depend on $\R$,
enlarging $\R$ gives an equivalent category. The equivalence
restricts to proper maps, and also to spaces with a compact
witness in Fujiki class $\cC$.

\subsection{Cohomology and its maps}

Now fix $E$ and remove the origin $O$ and a variable point
$P\ne O$. All the resulting curves have the same scissors class,
\[
       U_P=E\setminus\{O,P\},\qquad [U_P]=[E]-2[\mathrm{pt}].
\]
The restriction $H^*(E,\Q)\to H^*(\{O,P\},\Q)$ is independent of
$P$ as well. It is diagonal in degree zero and zero in higher
degrees. The relative cohomology does depend on $P$.
The sequence of the pair gives an extension
of rational mixed Hodge structures
\[
 0\longrightarrow\Q(0)\longrightarrow H_c^1(U_P,\Q)
       \longrightarrow H^1(E,\Q)\longrightarrow0 .
\]
It splits precisely when $\int_O^P\omega$ is a rational period
of $\omega$, or equivalently when $P$ is torsion
(Proposition~\ref{prop:two-punctures}).

The fiber of the restriction map on filtered cochains gives
this extension in degree one. To compare two models for the
pair we must compare the maps themselves.

Write $\A_{\R}^{\cC}$ for the full subcategory of basic spaces
admitting a compact witness in class $\cC$. Fujiki extended
Deligne's theory \cite{DII,DIII} to these spaces and their pairs
\cite[Proposition~1.4.1 and the following paragraph, p.~638]{F80}.
We work, as he did, without a polarizability hypothesis.

A smooth basic space admits a smooth compact witness. For a
singular space we shall use diagrams of smooth spaces.

A finite category $I$ is
\emph{inverse} if one can assign degrees to its objects so that
each nonidentity arrow lowers degree. A diagram of spaces on $I$
gives rise to a diagram of cochains on $I^{\mathrm{op}}$.

Write $\DHdg^b$ for the category of bounded rational mixed Hodge
complexes with the rational quasi-isomorphisms inverted. To form
$\DHdg^b(I^{\mathrm{op}})$ we first take commuting diagrams of
complexes. We then invert the morphisms of diagrams which are
rational quasi-isomorphisms at each object.

\Needspace{14\baselineskip}
\begin{theorem}[Bounded realizations]\label{thm:intro-realization}
On $\A_{\R}^{\cC}$ there are functors
\[
 K_{\log}^b:(\A_{\R}^{\cC})^{\mathrm{op}}\longrightarrow\DHdg^b,
 \qquad
 K_c^b:((\A_{\R}^{\cC})_{\mathrm{prop}})^{\mathrm{op}}
       \longrightarrow\DHdg^b
\]
with rational realizations $R\Gamma(X,\Q)$ and $R\Gamma_c(X,\Q)$.
For a definable analytic-Zariski locally closed $Z\subseteq X$
whose induced structure belongs to $\A_{\R}^{\cC}$, the pair
$(X,Z)$ has a relative realization computing $R\Gamma(X,Z;\Q)$.
All three induce Fujiki's mixed Hodge structures.

For every diagram in the respective domain indexed by a finite
inverse category $I$,
the bounded representatives constructed from finite cubical
diagrams of good pairs admit canonical comparisons in
$\DHdg^b(I^{\mathrm{op}})$.
These comparisons respect localization and modification triangles,
Mayer--Vietoris comparisons and the exterior products inducing the
K\"unneth isomorphisms.
\end{theorem}

The comparison in Theorem~\ref{thm:intro-realization} takes place
in the localization of the category of commuting diagrams.
We use descent for filtered complexes and simultaneous resolutions of
diagrams of pairs. For analytic spaces
with a structure at infinity, Guill\'en and
Navarro Aznar construct a $\Phi$-rectified filtered de Rham
functor \cite[\S1.6 and Theorem~4.8]{GNA}, and
Cirici and Guill\'en a filtered complex for the weights
\cite[Theorem~6.1]{CGW}. The latter authors' descent formalism
also applies to mixed Hodge complexes
\cite[Examples~1.4(3) and Theorem~3.9]{CGW}.
For diagrams of analytic pairs Murayama constructs cubical
hyperresolutions and gives an extension criterion for functors
on regular pairs \cite[Theorems~4.5.4 and~6.5.5]{Mur}.

Even in the smooth case we must distinguish the pole filtration from
the weights on cohomology. For example, compactify the affine plane
by $\PP^2$ and blow up a point on the line at infinity. The first page of
the pole spectral sequence changes. The Gysin differential cancels the extra terms
(Section~\ref{sec:boundary-blowup}), so the two sequences agree
from $E_2$ on. After d\'ecalage on global cochains they agree
from $E_1$.

For singular spaces we use simplicial resolutions to construct
pullbacks and the homotopies comparing them. Even a curve with one node
can give terms in every simplicial degree. For bounded models
we use finite cubes. To compare cubes of different shapes we add
cubical directions and truncate the whole diagram. The
same bound must serve for the rational complexes, the bifiltered
complexes over $\C$ and the maps comparing them.
Theorem~\ref{thm:bounded-singular-realization} shows that the
comparisons are independent of the intervening refinements and
respect maps of pairs and exterior products.
In Section~\ref{sec:bc-finite-descent} we use these comparisons
to verify on $\A_{\R}^{\cC}$ the finite descent hypothesis of
\emph{Analytic Scissors and the Non-K\"ahler Barcode}
\cite[\S6.3, Theorem~6.4]{BC}.

\subsection{The scissors relation}\label{sec:intro-scissors}

Let $Z$ be a closed definable analytic subspace of
$X\in\A_{\R}^{\cC}$ and put $U=X\setminus Z$. In the localization
triangle
\[
 K_c^b(U)\longrightarrow K_c^b(X)\longrightarrow K_c^b(Z)
      \xrightarrow{\ \delta\ } K_c^b(U)[1]
\]
the two complexes $K_c^b(U)$ and $K_c^b(Z)$ together with
$\delta$ determine $K_c^b(X)$ up to isomorphism.

To see what $\delta$ contributes, take $U=\C^*$ and let $Z$
consist of two points. In $\PP^1$ the connecting map in degree
zero sends $(a,b)$ to $b-a$ in the convention of
\eqref{eq:p1-attachment-difference}. In the disjoint union
$U\sqcup Z$ it is zero. The two spaces have the same scissors
class, but only the disjoint union has nonzero $H_c^1$.

On taking alternating classes the contribution of $\delta$
cancels, and we need only add the classes for $U$ and $Z$.
Additivity for these two decompositions alone forces the alternating
signs. If we record degree $n$ by $t^n$ in the
Hodge polynomial, the two answers differ by $1+t$
(Corollary~\ref{cor:forced-euler}).

Let $\Fcat_{\R}^{\cC}$ consist of spaces admitting a finite
closed definable analytic filtration with
differences $S_i=X_i\setminus X_{i-1}$ in $\A_{\R}^{\cC}$. Write
$R_{\cC}=K_0^{\mathrm{sc}}(\Fcat_{\R}^{\cC})$ for the ring defined
by closed definable analytic cuts.

\begin{theorem}[The Hodge Euler class]\label{thm:intro-virtual}
The rule
\[
 \chi^{\mathrm{vir}}_{\mathrm{Hdg},c}:R_{\cC}
       \longrightarrow K_0(\mathsf{MHS}_{\Q}),\qquad
 [X]\longmapsto\sum_{i,k}(-1)^k[H_c^k(S_i,\Q)]
\]
is independent of the filtration and defines a unital ring
homomorphism. For $X\in\A_{\R}^{\cC}$ its value is the
alternating class of $K_c^b(X)$. Its values on smooth compact class-$\cC$
manifolds determine it uniquely.
\end{theorem}

For two filtrations with strata $S_i$ and $T_j$, cut each $S_i$
by the second filtration and each $T_j$ by the first. We sum the
same array of intersections $S_i\cap T_j$, once by rows and once
by columns. The argument already works in the scissors ring.
The inclusion $\A_{\R}^{\cC}\hookrightarrow\Fcat_{\R}^{\cC}$
induces an isomorphism of scissors rings. We get the same ring
if we admit only spaces which embed definably as locally closed
analytic subspaces of compact class-$\cC$ manifolds (Proposition~\ref{prop:euler-stratum-extension}).

In \cite[Theorem~6.5]{BC} we constructed the Hodge Euler class
from the compact presentation of the scissors ring. The map of
Theorem~\ref{thm:intro-virtual} agrees with it on smooth compact
class-$\cC$ manifolds, hence everywhere.

\smallskip
\noindent\emph{Two families of scissors classes.}
Let $\LL$ be the class of the affine line. In Serre's example
$[E^\dagger]=\LL[E]$. The Hodge--Deligne polynomial is always
$uv(1-u)(1-v)$, but the term of weight three in the Hodge Euler
class is $-[H^1(E,\Q)(-1)]$. Choose one elliptic curve in each
isogeny class. The $H^1(E,\Q)$ are then pairwise nonisomorphic
simple Hodge structures. Taking their multiplicities, and those
of their Tate twists, proves that the continuum of classes
$[E^\dagger]$ is linearly independent over $\Z[\LL]$ in
$R_{\cC}$ (Corollary~\ref{cor:elliptic-independence}).

For a compact example take a complex three-torus $T$ and divide
by inversion. Varying the linear complex structure on the real
torus $\mathbb R^6/\Z^6$ leaves the involution and its sixty-four
fixed points unchanged. The quotient has no odd rational
cohomology. In degree two, pullback identifies its cohomology
with $H^2(T,\Q)$. This time the variation of a pure Hodge
structure of weight two distinguishes the classes.

\Needspace{9\baselineskip}
\begin{introcor}\label{cor:inversion}
Among the quotients of complex three-tori by inversion there are
$2^{\aleph_0}$ mutually homeomorphic normal compact K\"ahler
threefolds with the same Hodge--Deligne polynomial and linearly
independent classes over $\Z[\LL]$ in $R_{\cC}$. On each of them
every holomorphic vector bundle is trivial and every holomorphic
map to a complex manifold is constant.
\end{introcor}

The last two assertions are due to Becerra and Lupercio
\cite{BL}. We prove the independence on
page~\pageref{proof:inversion}.

\Needspace{10\baselineskip}
\subsection{Identifying a point with its translate}

In the two families above the Hodge Euler class distinguishes
the spaces. For the punctured curves $U_P$ it is constant.
Passing to the Grothendieck group replaces an extension by
the sum of its two ends. What can we recover from the extension
itself?

Identify $O$ with $P$ on $E$ and call the resulting curve $X_P$.
Removing the double point from $X_P$ leaves $U_P$. Since $X_P$ is
compact and connected, the sequence of the pair gives
\[
 H^1(X_P,\Q)\simeq H_c^1(U_P,\Q)\simeq H^1(E,\{O,P\};\Q).
\]
Thus the extension for the punctured curve occurs also in the
ordinary cohomology of a compact curve.

The two points are successive terms of an orbit of translation
by $P$. On any complex torus $T$ of positive dimension, put
$R_P(x)=x+P$ with $P\ne0$ and identify $x$ with $R_P(x)$. Translation by $-x$ carries the pair
to $(0,P)$, so the quotient is independent of the choice of
$x$ up to isomorphism. Again denote it by $X_P$.

The normalization $T\to X_P$ replaces the double point by
$\{0,P\}$. Hence
\[
 [X_P]=[T]-[\mathrm{pt}],\qquad
 H^1(X_P,\Q)\simeq H^1(T,\{0,P\};\Q).
\]
All the $X_P$ are homeomorphic. The graded pieces for the weight
filtration in every degree are independent of $P$. What varies
is the extension
\[
 0\longrightarrow\Q(0)\longrightarrow H^1(X_P,\Q)
   \longrightarrow H^1(T,\Q)\longrightarrow0.
\]
With the two ends fixed, its class determines $P$ modulo torsion.
Even if we forget the identifications at the ends, the middle
terms fall into a continuum of isomorphism classes
(Theorem~\ref{thm:pinched-tori}). Those for $P$ and $Q$ are
isomorphic as rational mixed Hodge structures precisely when
$\alpha(P)=\beta(Q)$ for some isogenies $\alpha,\beta:T\to T$
(Corollary~\ref{cor:pinched-isogenies}).

Multiplication by two already gives an example. If $P$ has
infinite order, the extensions for $P$ and $2P$ with fixed ends
are inequivalent, yet their middle terms are isomorphic. Can we
distinguish the translations by their eigenvalues?

Give $T$ its Haar probability measure and suppose that $R_P$
is ergodic, or equivalently that $\Z P$ is dense in $T$.
The characters of the underlying real torus form an orthonormal
basis of eigenfunctions of $f\mapsto f\circ R_P$ on $L^2(T)$.
The eigenvalues form the subgroup
\[
         \Sigma_P=\{\chi(P):\chi\in\widehat T\}\subset S^1 .
\]
Since evaluation at $P$ is injective on the character lattice
$\widehat T$, the group $\Sigma_{2P}$ of squares in $\Sigma_P$
is a proper subgroup. By the theorem of Halmos and von Neumann
\cite{HvN}, $\Sigma_P$ determines $R_P$ up to measure-theoretic
conjugacy. When can the conjugacy be chosen holomorphic?

\Needspace{10\baselineskip}
\begin{theorem}[Holomorphic conjugacy]\label{thm:intro-ergodic}
Two ergodic translations $R_P$ and $R_Q$ on a fixed complex torus
$T$ of positive dimension are holomorphically conjugate if and
only if
\[
 \Sigma_P=\Sigma_Q
 \qquad\text{and}\qquad
 H^1(X_P,\Q)\simeq H^1(X_Q,\Q)
\]
as subgroups of $S^1$ and as rational mixed Hodge structures,
respectively.
\end{theorem}

Equality of the eigenvalue groups gives an automorphism $A$ of
the underlying real torus carrying $P$ to $Q$. The isogenies
above satisfy $\alpha=\beta A$ on the dense subgroup $\Z P$,
hence everywhere. Since $\beta$ is locally biholomorphic, $A$ is
holomorphic.

The spectrum alone would not suffice. On the square elliptic
curve take $P=(x,y)$ with $1,x,y$ linearly independent over
$\Q$. Replacing $P$ by $(x+y,y)$ preserves the eigenvalue group
and changes the mixed Hodge structure. We give the details
after the proof of Theorem~\ref{thm:ergodic-torus}.

\subsection{The missing curve}

On the elliptic curve $E$ the isomorphism
$H^1(X_P,\Q)\simeq H_c^1(U_P,\Q)$ gives a second interpretation
of the extension in the conjugacy criterion. Can the complement
of the punctured curve in a surface determine the curve?

Fix $P\ne O$. Removing the zero section from $U_P\times\C$
leaves the surface $V_P=U_P\times\C^*$. In the scissors ring
any $U_Q$ can take the place of the zero section,
\[
       [U_P\times\C]=[V_P]+[U_Q]\qquad(Q\ne O).
\]
Which of these equalities can we realize by a single cut?
We allow the ambient surface to vary.

\Needspace{14\baselineskip}
\begin{theorem}[The missing curve]\label{thm:intro-missing}
Let $P\ne O$ on $E$ and let $Z$ be a smooth connected closed
definable analytic curve of positive genus in a connected smooth
definable Stein surface $X$. Suppose that $Z$ admits a compact
witness and that we are given a definable biholomorphism
\[
       (f,g):X\setminus Z\xrightarrow{\ \sim\ }U_P\times\C^* .
\]
Then $Z$ is definably biholomorphic to $U_P$. In fact, for
some $\varepsilon\in\{1,-1\}$ the map $(f,g^\varepsilon)$ extends
to a definable biholomorphism of pairs
\[
       (X,Z)\xrightarrow{\ \sim\ }(U_P\times\C,U_P\times\{0\}).
\]
\end{theorem}

There are two proofs for the curve. The first begins with
the boundary map of the cut,
\[
 H_c^1(Z,\Z)\xrightarrow{\ \partial\ } H_c^2(V_P,\Z)
                   \simeq H_c^1(U_P,\Z).
\]
Steinness makes $\partial$ injective with torsion-free cokernel.
Over $\Q$ it respects both filtrations, so its image projects
onto $H^1(E,\Q)$ by strictness and the genus hypothesis.
If the image missed the weight-zero line it would split the
extension. In particular $P$ would be torsion. But then a
multiple of $[P]-[O]$ is principal, and the corresponding
elliptic function lets us rule out this last possibility by
localizing the boundary map near $Z$.

It follows that $\partial$ is an isomorphism of lattices.
The periods on the lattice tell us where the punctures lie.
For $Z=U_Q$ we obtain $Q=u(P)$ for some automorphism $u$ of
$E$ fixing $O$. Conversely, $u^{-1}$ identifies $U_Q$ with
the zero section. Of the continuum of isomorphism classes allowed
by the scissors relation, precisely one occurs in such a cut
(Corollary~\ref{cor:geometric-cuts}).

Take $P$ of infinite order and compare it once more with $2P$.
If $\Z P$ is dense, the eigenvalues distinguish the two
translations. For the curves, the rational mixed Hodge structures
are isomorphic, and so are the integral lattices. A cut would
require a single isomorphism with both properties. It would give
$u(P)=2P$, impossible since $u$ has finite order.

The second proof follows the two coordinates across the missing
curve. The first extends to a map to $E$. After inversion if
necessary, the second vanishes along $Z$. The two together
identify $X$ with an open subset of $U_P\times\C$, and
holomorphic convexity forces the whole zero section to be present.
In these coordinates the boundary map of the first proof is,
up to sign, the inverse of pullback by $f|_Z$.

\Needspace{10\baselineskip}
\subsection{Proper modifications}

We return to the first proof. Why should $\partial$ respect
the mixed Hodge structures? If we knew at the outset that $X$
had a compact witness in class $\cC$, we could appeal to
Theorem~\ref{thm:intro-realization}. The hypotheses supply such
witnesses only for $Z$ and its complement.

Suppose more generally that a proper definable holomorphic map
$\pi:\widetilde X\to X$ is an isomorphism off a closed definable
analytic subspace $Z$. Write $\widetilde Z$ for the reduced
inverse image of $Z$. The square
\[
\begin{matrix}
 \widetilde Z &\longrightarrow&\widetilde X\\
 \downarrow &&\downarrow{\scriptstyle\pi}\\
 Z &\longrightarrow& X
\end{matrix}
\qquad\text{gives}\qquad
 [X]=[\widetilde X]-[\widetilde Z]+[Z].
\]
For $X=X_P$ and $Z$ the double point this is the normalization
square, with $\widetilde X=T$ and $\widetilde Z=\{0,P\}$.

If $\widetilde X$ and $Z$ belong to $\A_{\R}^{\cC}$, so does
$\widetilde Z$. On cochains with compact supports take the
difference of the two pullbacks to $\widetilde Z$. Its fiber
gives a bounded mixed Hodge model for $R\Gamma_c(X,\Q)$.
The same square serves for every filtration of $X$ by strata
in $\A_{\R}^{\cC}$ (Theorem~\ref{thm:one-square}). In particular
the boundary for the cut along $Z$ is pullback to $\widetilde Z$
followed by the boundary in $\widetilde X$.

It remains to find the modification. We can do this for any
irreducible $X$ in $\Fcat_{\R}^{\cC}$.

\Needspace{10\baselineskip}
\begin{theorem}[The modification theorem]\label{thm:filtered-modification}
Let $X\in\Fcat_{\R}^{\cC}$ be irreducible. There is a proper
definable modification
\[
                     \pi:\widetilde X\longrightarrow X
\]
with $\widetilde X$ smooth and in $\A_{\R}^{\cC}$. Given a
dense smooth open $U\subset X$ in $\A_{\R}^{\cC}$ whose
complement is closed definable analytic, we may take $\pi$
to be an isomorphism over $U$.
\end{theorem}

Choose a smooth compact witness $Y$ for $U$. The closure of
the graph of $U\hookrightarrow Y$ in $X\times Y$ is proper
over $X$. Its projection to $Y$ need not be proper. We show
that after finitely many blow-ups of $Y$ away from $U$, the
new graph projects isomorphically onto the complement of a
closed analytic subset of the new witness.

The centers must be chosen globally. A component of a fiber of
largest dimension gives us only a local ideal on $Y$. It suffices
to find a global ideal having this germ as a factor
(Proposition~\ref{prop:global-factor}). Principalizing the global
ideal then principalizes the germ. A fiber curve may survive a
blow-up with smaller multiplicity. For this reason we follow the
full analytic fibers.

When $X\setminus U$ also has a compact witness in class $\cC$,
the modification supplies the three spaces required for descent
(Corollary~\ref{cor:two-strata}). For the missing curve a single
such square suffices. On a surface the centers can be chosen
directly (Section~\ref{sec:fiber-examples}).

\subsection{Outline}

Section~\ref{sec:pairs} proves the assertion about graphs.
In Section~\ref{sec:elliptic} we return to the differential
$\omega$ on $E$. Under Serre's biholomorphism its pullback
becomes a form with logarithmic poles. This leads to the two
filtrations of Section~\ref{sec:log}. In Section~\ref{sec:descent}
we pass to singular spaces, beginning with a rational curve
with one node.

Section~\ref{sec:virtual-hodge} constructs the Hodge Euler class.
We compare the two families of scissors classes in
Section~\ref{sec:euler-calibrations} and prove descent for a
modification square in Section~\ref{sec:attachment-filtration}.
The period $\int_O^P\omega$ appears first for the punctured
curve (Section~\ref{sec:elliptic-attachment}) and again for the
pinched curve (Section~\ref{sec:pinching}). Theorem~\ref{thm:ergodic-torus}
gives the conjugacy criterion of Theorem~\ref{thm:intro-ergodic}.

In Section~\ref{sec:filtered-modifications} we construct the
modification of Theorem~\ref{thm:filtered-modification}.
Section~\ref{sec:geometric-closed-part} proves descent for two
strata and states the remaining question for longer filtrations.
We give the two proofs for the missing curve in
Theorem~\ref{thm:missing-curve} and determine which scissors
identities for $V_P$ come from a single cut
(Corollary~\ref{cor:geometric-cuts}).

\Needspace{21\baselineskip}
\begin{samepage}
\medskip
\phantomsection
\pdfbookmark[1]{Contents}{shortcontents}
\noindent\textbf{Contents}\par
\begingroup
\small
\setlength{\parskip}{1pt}
\hypersetup{linkcolor=black}
\newcommand{\contentsentry}[2]{%
  \noindent\hyperref[#1]{\makebox[1.7em][l]{\ref*{#1}.}#2}%
  \leaders\hbox to .65em{\hss.\hss}\hfill\pageref{#1}\par}
\newcommand{\contentspart}[3]{%
  \noindent\hspace*{1.7em}\hyperref[#1]{\makebox[5em][l]{#2}\emph{#3}}%
  \leaders\hbox to .65em{\hss.\hss}\hfill\pageref{#1}\par}
\contentsentry{sec:introduction}{Introduction}
\contentsentry{sec:pairs}{The category of compact analytic pairs}
\contentsentry{sec:elliptic}{The elliptic extension}
\contentsentry{sec:log}{Logarithmic complexes and changes of compactification}
\contentsentry{sec:descent}{Singular descent and finite comparisons}
\contentspart{sec:diagram-compactifications}{5.1--5.7}{Simultaneous compactifications and hypercovers}
\contentspart{sec:log-simple}{5.8--5.13}{The logarithmic simple and its functoriality}
\contentspart{sec:relative-complexes}{5.14--5.20}{Relative cohomology, compact supports and products}
\contentspart{sec:finite-cubes}{5.21--5.27}{Finite comparisons and bounded realizations}
\contentsentry{sec:virtual-hodge}{The Hodge Euler class and the localization sequence}
\contentspart{sec:euler-calibrations}{6.7}{Elliptic extensions and quotients by inversion}
\contentspart{sec:attachment-filtration}{6.10--6.13}{Descent and the filtration spectral sequence}
\contentspart{sec:pinching}{6.15--6.16}{Pinched tori and holomorphic conjugacy}
\contentsentry{sec:filtered-modifications}{Proper modifications of filtered spaces}
\contentspart{sec:transverse-ideal}{7.2--7.5}{Transverse ideals, global factors and termination}
\contentspart{sec:fiber-examples}{7.6}{Examples}
\contentspart{sec:geometric-closed-part}{7.7}{Descent for two strata and the missing curve}
\noindent\hspace*{1.7em}\hyperref[sec:biblio]{References}%
\leaders\hbox to .65em{\hss.\hss}\hfill\pageref{sec:biblio}\par
\endgroup
\end{samepage}
\Needspace{10\baselineskip}
\section{The category of compact analytic pairs}\label{sec:pairs}

Let $U\subset X$ and $V\subset Y$ be dense analytic-Zariski opens in
compact analytic spaces. A holomorphic map $f:U\to V$ need not
extend to $X$. If the closure of its graph in $X\times Y$ is analytic, it gives a
compactification of $U$ on which the first projection is an
isomorphism over $U$ and the second extends $f$.

Guill\'en and Navarro Aznar \cite[\S\S4.5--4.7]{GNA} invert the
maps of compact analytic pairs inducing isomorphisms on the open
parts. We show that the morphisms in this localization are precisely
the holomorphic maps of open parts definable in the induced atlases.
The criterion is that the graph have analytic closure in $X\times Y$.
For two compactifications of $U$, apply the criterion to $\id_U$
between their induced atlases. This gives Fujiki's equivalence
relation \cite[\S1.2]{F80}.

\subsection{Compact witnesses and their open parts}

Fix an o-minimal expansion $\R\supseteq\mathbb R_{\mathrm{an}}$ and
allow parameters. Our complex analytic spaces are separated,
finite dimensional and countable at infinity. A definable analytic space
comes with a finite definable analytic atlas. We work with reduced
spaces and give products, fiber products, inverse images and analytic
closures their reduced structures, except where we explicitly keep
nilpotents in Section~\ref{sec:filtered-modifications}. An analytic-Zariski open is the complement of
a closed analytic subspace.

The analytic structure of a compact space determines an
$\mathbb R_{\mathrm{an}}$-definable atlas up to definable refinement.
Represent the space locally as a closed analytic subspace of a
polydisk. Choose finitely many smaller polydisks which still cover
the space and whose closures lie in the original charts. Cover
each such closure by finitely many real boxes in the corresponding
original polydisk. After rescaling each box, the real and imaginary
parts of the defining functions are restricted analytic. For the
changes of coordinates we need only cover the intersections of the
smaller chart closures by finitely many neighborhoods on which local
representatives have the same property.

We can do this for two atlases at once, obtaining a common finite
refinement, and likewise for any finite collection of compact
analytic subspaces and holomorphic maps. If we start with an
$\R$-definable atlas, its own changes of coordinates identify it
$\R$-definably with the atlas obtained by shrinking. In particular
every holomorphic map of compact analytic spaces is definable, and
so is its restriction to a definable open.

\begin{definition}\label{def:basic}
A \emph{compact witness} for a definable analytic space $U$ is a definable
biholomorphism
\[
 j:U\xrightarrow{\sim}X\setminus D,
\]
where $X$ is compact, $D\subset X$ is closed analytic, and $X\setminus D$
is dense in every irreducible component of $X$.
Let $\A_{\R}$ be the category of spaces admitting a compact witness, with
definable holomorphic maps. The empty space is included.
\end{definition}

We call such a $U$ \emph{basic}.\footnote{We follow \BC,
Definitions~2.1 and~5.1. Our $\A_{\R}$, $\A_{\R}^{\cC}$ and
$\Fcat_{\R}^{\cC}$ are denoted there by $\mathsf{AZ}_{\R}$,
$\mathsf{AZ}_{\R}^{\cC}$ and $\mathsf{AC}_{\R}^{\cC}$, respectively.
For compact atlases see Proposition~A.1, for closure and cuts see
Theorem~2.2 and Proposition~2.3, and for graphs of biholomorphisms and
common witnesses see Theorem~3.1 and Corollary~3.2. Good compactifications
and the class-$\cC$ assertions appear in Propositions~3.3 and~5.2
and Theorems~3.5 and~5.3. We give the arguments here and treat graphs
of arbitrary definable holomorphic maps.}
All witnesses for $U$ must induce the given definable structure on
$U$.

The open unit disk is semialgebraic, yet it has no compact witness.
In any such compactification the ambient space would be an
irreducible curve, since the disk is smooth, connected and dense. Normalizing the curve would
exhibit the disk as a compact connected Riemann surface with
finitely many points removed. The coordinate on the disk is bounded.
It would extend across the missing points to a nonconstant
holomorphic function on the compact surface.

The existence of a compact witness can depend on the atlas. Give
$\C/(2\pi i\Z)$ the atlas of two horizontal strips of width less
than $2\pi$ whose images cover the cylinder. The changes of
coordinates are piecewise translations. The atlas is therefore
semialgebraic, and the exponential identifies the complex
manifold with $\C^*$.

Take $\R=\mathbb R_{\mathrm{an}}$. A compact witness, after
normalization, would exhibit the cylinder as a punctured compact
Riemann surface. Its two ends and its fundamental group force
two punctures and genus zero. We would thus have a definable
biholomorphism to the usual $\C^*$. In strip coordinates any such
biholomorphism is $z\mapsto c\exp(\pm z)$, since the automorphisms
of $\C^*$ are $w\mapsto cw^{\pm1}$. On a horizontal line this
would define the real exponential, contrary to polynomial
boundedness \cite{vdD}.

Let $\Pairs$ be the category whose objects are compact pairs $(X,U)$, with
$U\subset X$ a componentwise dense analytic-Zariski open. Its arrows
\[
 a:(X,U)\longrightarrow(Y,V)
\]
are holomorphic maps $a:X\to Y$ satisfying $a(U)\subseteq V$. Writing
$D=X\setminus U$ and $E=Y\setminus V$, this is the condition
\begin{equation}\label{eq:boundary}
 a^{-1}(E)\subseteq D.
\end{equation}
Let $\Sigma$ consist of the arrows for which $a|_U:U\to V$ is an
isomorphism. Restriction gives a functor
\[
 r_{\R}:\Pairs\longrightarrow\A_{\R},\qquad (X,U)\longmapsto U,
\]
which sends every arrow in $\Sigma$ to an isomorphism.

\begin{theorem}[Compact-pair comparison]\label{thm:comparison}
Restriction induces an equivalence
\begin{equation}\label{eq:equivalence}
 \Pairs[\Sigma^{-1}]\xrightarrow{\ \sim\ }\A_{\R}.
\end{equation}
Every morphism in the localization has a representative
\begin{equation}\label{eq:roof}
 (X,U)\xleftarrow{p}(Z,U)\xrightarrow{q}(Y,V),\qquad p\in\Sigma,
\end{equation}
where the open part of $Z$ has been identified with $U$ by $p$.
Two roofs represent the same morphism if and only if their maps to $X$ and
$Y$ agree after a common refinement by arrows in $\Sigma$.
\end{theorem}

For a definable holomorphic map $f:U\to V$ we take for $Z$ in
\eqref{eq:roof} the closure of its graph. Besides proving that
this is analytic we must see how to compose roofs and how to
compare different choices of $Z$ for the same $f$.

\subsection{Analytic closure and graphs}

The closure theorem of Peterzil and Starchenko \cite[Theorem~4.4]{PS}
applies even when the boundary $(X\setminus U)\times Y$ has larger
dimension than the graph. Even for singular $X$, we can
apply it in a smooth ambient chart.

\begin{lemma}[Closure across an analytic boundary]\label{lem:closure}
Let $X$ be a reduced definable analytic space, $D\subset X$ a closed
definable analytic subspace, and $A\subset X\setminus D$ a closed definable
analytic subspace. The topological closure $\overline A^{\,X}$ has a unique
reduced closed definable analytic structure, and
\[
 \overline A^{\,X}\cap(X\setminus D)=A.
\]
\end{lemma}

\begin{proof}
Analyticity is local. Near a point of $D$ take a definable chart
and shrink the ambient open set to a polydisk $M$. In this chart
$X$ and $D$ are closed analytic in $M$, and $A$ is closed analytic
in $M\setminus D$. Since $A$ is definable in $M$ even at the
boundary, it belongs to the analytic-geometric category associated
with $\R$ \cite[\S2.2]{PS}. Its closure in $M$ is analytic by
\cite[Theorem~4.4]{PS} and lies in $X$. Away from $D$ the closure
adds no points.

In the original finite atlas of $X$ the closure is definable,
since in each open chart it is the relative closure of a
definable set. We may therefore apply \cite[Proposition~2.45]{BBT}
on $X$ to obtain the unique reduced closed definable analytic
structure on $\overline A^{\,X}$.
\end{proof}

For reduced definable analytic spaces a holomorphic map $f:U\to V$
with definable graph is a morphism of definable analytic spaces.
Indeed, give the graph its reduced structure and let
$p:\Gamma_f\to U$ be the first projection. This finite map is
analytically an isomorphism. Finite pushforward preserves coherence
and commutes with analytification, so
$\OO_U\to p_*\OO_{\Gamma_f}$ is an isomorphism by exactness and
faithfulness of analytification
\cite[Theorem~2.39 and Propositions~2.45, 2.52]{BBT}.
Since $p$ is a definable homeomorphism, its inverse is a morphism.
Composing with the other projection gives $f$.

\begin{proposition}[The graph of a map]\label{prop:graph}
Let $f:U\to V$ be a definable holomorphic map, and choose witnesses
$(X,U)$ and $(Y,V)$. The reduced closure
\[
 G_f=\overline{\Gamma_f}^{\,X\times Y}
\]
is a compact analytic space. Its projections give a roof
\begin{equation}\label{eq:graph-roof}
 (X,U)\xleftarrow{p}(G_f,\Gamma_f)\xrightarrow{q}(Y,V),
 \qquad p^{-1}(U)=\Gamma_f.
\end{equation}
The map $p$ is a proper modification and $p|_{\Gamma_f}$ is an isomorphism
onto $U$. If $f$ is a biholomorphism, then $q$ is also a proper modification
and $q^{-1}(V)=\Gamma_f$.
\end{proposition}

\begin{proof}
The graph of $f$ is closed analytic even in $U\times Y$, since
$Y$ is separated. As it is definable in $X\times Y$ we can apply
Lemma~\ref{lem:closure} across $(X\setminus U)\times Y$, obtaining
a compact analytic space $G_f$ with
\begin{equation}\label{eq:source-preimage}
 G_f\cap(U\times Y)=\Gamma_f.
\end{equation}
Thus $p$ is an isomorphism over $U$ and, on identifying $\Gamma_f$
with $U$ by $p$, the second projection $q$ becomes $f$ there. The
closed image of $p$ contains $U$ and so is all of $X$.

It remains to check density in each irreducible component of $G_f$.
Each has a nonempty open subset disjoint from the other components.
By density this open set meets $\Gamma_f$. The complement of
$\Gamma_f$ thus cuts out a proper analytic subset of each component.
Thus $(G_f,\Gamma_f)$ is a compact pair and $p$ a proper
modification. If $f$ is a biholomorphism, the transposed graph
represents its definable inverse and \eqref{eq:source-preimage}
applies equally to $q$.
\end{proof}

A point over $X\setminus U$ may still map into $V$, for
\eqref{eq:source-preimage} concerns only the first projection. For
the constant map $\C^*\to\C^*$ with value $1$, the closure of the
graph in $\PP^1\times\PP^1$ is $\PP^1\times\{1\}$. Both added points
map to $1$.

\begin{corollary}[Common compact witnesses]\label{cor:refinement}
Any finite nonempty family of witnesses $(X_i,j_i(U))$ of a fixed
definable space $U$ admits a common compact witness. The reduced closure $T$ of
\[
 U\longrightarrow\prod_{i=1}^mX_i,\qquad
 u\longmapsto(j_1(u),\ldots,j_m(u))
\]
has projections $s_i:T\to X_i$ in $\Sigma$, and
$s_i^{-1}(j_i(U))$ is exactly the displayed copy of $U$.
\end{corollary}

\begin{proof}
Fix $i$. The displayed copy of $U$ is the graph of the definable
holomorphic map on $j_i(U)$ with components $j_kj_i^{-1}$ for $k\ne
i$. Proposition~\ref{prop:graph}
then gives the assertion about $s_i$. Whichever factor we choose,
the closure is the same closed set with its unique reduced analytic
structure.
\end{proof}

This will allow us to compare several roofs on the same open.

\subsection{Denominators and composition}

Call the arrows in $\Sigma$ \emph{denominators}. For a denominator
$s:(Z,W)\to(X,U)$, the inverse of $s|_W$ lifts any map into $U$ to
a map into $W$. To prove uniqueness of the lift into $Z$, we must
exclude points of $Z\setminus W$ over $U$.

\begin{lemma}\label{lem:denominator}
If $s:(Z,W)\to(X,U)$ belongs to $\Sigma$, then
\begin{equation}\label{eq:denominator}
 s^{-1}(U)=W.
\end{equation}
In particular, $s$ is a proper modification, unchanged over $U$.
\end{lemma}

\begin{proof}
The open $W$ is dense in $Z$ and hence in $s^{-1}(U)$. But it
is also closed in $s^{-1}(U)$, being the image of the section of
the separated map $s^{-1}(U)\to U$ given by the inverse of $s|_W$.
This proves \eqref{eq:denominator}. By compactness $s$ is proper,
and its closed image contains $U$, hence all of $X$.
\end{proof}

Consider two consecutive roofs
\begin{equation}\label{eq:two-roofs}
 (X,U)\xleftarrow{p}(Z,U)\xrightarrow{q}(Y,V),\qquad
 (Y,V)\xleftarrow{s}(T,V)\xrightarrow{h}(H,W).
\end{equation}
Using $p$ and $s$ we identify the open parts of $Z$ and $T$ with
$U$ and $V$ respectively. To lift $q$ through $s$ after a change
of compactification, we form the reduced fiber product
\[
 B=(Z\times_YT)_{\mathrm{red}}
\]
and consider the open $U_B$ over $U\subset Z$. As $q(U)\subset V$
and $s$ identifies the whole inverse image of $V$ with $V$
(Lemma~\ref{lem:denominator}), $U_B$ is the graph of the lift
of $q|_U$ and projects isomorphically to $U$.

Some irreducible components of $B$ may lie entirely over the
boundary. Following \cite[Lemma~4.6]{GNA}
we take for $Z'$ the reduced union of the components meeting $U_B$.
This is just the closure of $U_B$ in $B$, for $B\setminus U_B$
is analytic and so $U_B$ is dense in each such component. The
projections
\[
 a:Z'\longrightarrow Z,\qquad b:Z'\longrightarrow T
\]
satisfy $qa=sb$, with $a$ a denominator and $b(U_B)\subset V$.
The composite is represented by
\begin{equation}\label{eq:composition}
 (X,U)\xleftarrow{pa}(Z',U_B)\xrightarrow{hb}(H,W).
\end{equation}
For on $U_B\simeq U$ the map $b$ is the unique lift of $q|_U$ to
$V\subset T$, and following it by $h$ gives the desired composite.

\subsection{Equality of roofs and the localization}

Once the maps in two roofs are defined on the same compactification
we need only compare them on the open part. If two holomorphic
maps from a reduced analytic space to a separated one agree on a
dense open, the inverse image of the diagonal is closed and contains
this open. Its support is the whole source, so its ideal vanishes
by reducedness and the maps agree everywhere.

\begin{lemma}[Equality after refinement]\label{lem:equality}
Suppose that two roofs
\[
 (X,U)\xleftarrow{p_i}(Z_i,U)\xrightarrow{q_i}(Y,V),\qquad i=1,2,
\]
induce the same map $U\to V$. There is a compact pair $(T,U)$ and arrows
$t_i:(T,U)\to(Z_i,U)$ in $\Sigma$ such that
\[
 p_1t_1=p_2t_2,\qquad q_1t_1=q_2t_2.
\]
Conversely, these equalities imply equality of the maps on $U$.
\end{lemma}

\begin{proof}
The $p_i$ make the $Z_i$ witnesses for the same definable open
$U$. In $Z_1\times Z_2$ let $T$ be the closure of the diagonal
copy of $U$. Its projections $t_i$ are denominators by
Corollary~\ref{cor:refinement}. On the diagonal the two maps to $X$
agree by construction and the two maps to $Y$ by hypothesis. They
therefore agree in pairs on $T$. The converse follows by restriction.
\end{proof}

\begin{proof}[Proof of Theorem~\ref{thm:comparison}]
Let $\Roofs$ have the compact pairs for objects and the roofs
modulo common refinement for arrows. By Lemma~\ref{lem:equality}
common refinement is an equivalence relation, since it amounts
to equality of the induced maps of open parts. Thus
\eqref{eq:composition}, which gives ordinary composition on the
opens, is independent of representatives and associative. Two
identity arrows give the identity roof.

To see that $\Roofs$ is the localization, consider the functor
$J:\Pairs\to\Roofs$ taking $q$ to $(\id,q)$. For $s\in\Sigma$ the
inverse of $J(s)$ is $(s,\id)$, and every roof $(p,q)$ is
$J(q)J(p)^{-1}$. Thus for a functor $F:\Pairs\to\mathcal D$
inverting $\Sigma$ there is only one possible extension along $J$,
given by
\begin{equation}\label{eq:universal}
 \overline F(p,q)=F(q)F(p)^{-1}.
\end{equation}
Refining by $t\in\Sigma$ leaves this value unchanged, since
\[
 F(qt)F(pt)^{-1}
 =F(q)F(t)F(t)^{-1}F(p)^{-1}=F(q)F(p)^{-1}.
\]
For the roofs in \eqref{eq:two-roofs}, the identity $qa=sb$ gives
$F(b)F(a)^{-1}=F(s)^{-1}F(q)$. Hence
\[
 F(hb)F(pa)^{-1}=F(h)F(s)^{-1}F(q)F(p)^{-1}.
\]
Thus the extension is functorial and $J$ has the required universal
property.

Which maps between the open parts are induced by roofs? A roof $(p,q)$ induces
$q|_U\circ(p|_U)^{-1}$, with the identifications of \eqref{eq:roof}.
It is definable, since $p$ and $q$ are holomorphic maps of compact
spaces and the inverse of $p|_U$ has the transposed graph.
Conversely each definable holomorphic map of the opens is induced
by its graph roof (Proposition~\ref{prop:graph}), unique up to
common refinement by Lemma~\ref{lem:equality}.
This proves full faithfulness. A compact witness identifies each
object of $\A_{\R}$ with one of our opens, proving
\eqref{eq:equivalence}.
\end{proof}

For any finite family of roofs inducing the same map, a single
refinement suffices. Apply Corollary~\ref{cor:refinement} to all
their middle spaces and extend the equalities by density as before.

\subsection{Proper maps and the boundary}

Consider again a point of $G_f\setminus\Gamma_f$ which maps into
$V$, as in the example of the constant map. If $(u_n,f(u_n))$
tends to this point, $u_n$ leaves every compact subset of $U$
while $f(u_n)$ converges in $V$. Such a point occurs whenever $f$
fails to be proper.

\begin{proposition}\label{prop:proper}
For the graph roof of a definable holomorphic map $f:U\to V$,
\[
 (X,U)\xleftarrow{p}(G_f,\Gamma_f)\xrightarrow{q}(Y,V),
\]
the following conditions are equivalent.
\begin{enumerate}[label=(\roman*)]
\item The map $f$ is proper.
\item $q^{-1}(V)=\Gamma_f$.
\item $q^{-1}(Y\setminus V)=G_f\setminus\Gamma_f$.
\end{enumerate}
\end{proposition}

\begin{proof}
If $f$ is proper, take $g\in q^{-1}(V)$ and a compact neighborhood
$K$ of $q(g)$ in $V$. All the points of $\Gamma_f$ sufficiently
near $g$ lie on the graph over $f^{-1}(K)$. This graph is compact
and hence closed in $G_f$, so by density of $\Gamma_f$ it contains
$g$. This gives (ii), which is (iii) on taking complements.

Conversely, (ii) identifies $f$ with the base change of the proper
map $q$ by $V\hookrightarrow Y$.
\end{proof}

If $f$ already extends to a map $a:X\to Y$ of compact witnesses,
$G_f$ is simply the graph of $a$, by density of $U$ in $X$. Thus
$f$ is proper precisely when $a^{-1}(V)=U$. For example, the closure of the graph of $\C^*\hookrightarrow\C$ in
$\PP^1\times\PP^1$ is the diagonal. Of the two points $0,\infty$ of the source
boundary only $\infty$ goes to the target boundary. It is the
point $(0,0)$ of the diagonal that prevents properness.

Let $\Pairs_{\mathrm{prop}}$ have the same objects as $\Pairs$ and only
the arrows $a:(X,U)\to(Y,V)$ satisfying $a^{-1}(V)=U$. Every denominator
belongs to this subcategory by Lemma~\ref{lem:denominator}.

\begin{corollary}\label{cor:proper-category}
Restriction induces an equivalence
\[
 \Pairs_{\mathrm{prop}}[\Sigma^{-1}]
 \xrightarrow{\ \sim\ }(\A_{\R})_{\mathrm{prop}},
\]
where the category on the right has the same objects as $\A_{\R}$ and
proper definable holomorphic maps.
\end{corollary}

\begin{proof}
By base change the arrows of $\Pairs_{\mathrm{prop}}$ induce
proper maps, and by Proposition~\ref{prop:proper} every proper map
has a graph roof in this subcategory. We already have all the
denominators needed for common refinements. It remains to check the
right arrow of \eqref{eq:composition}. If $q^{-1}(V)=U$ and
$h^{-1}(W)=V$, we have
\[
 (hb)^{-1}(W)=b^{-1}(V)=(sb)^{-1}(V)
            =(qa)^{-1}(V)=a^{-1}(U)=U_B.
\]
Thus composition stays in the subcategory, and the localization
argument of Theorem~\ref{thm:comparison} applies.
\end{proof}

For proper $f$ we have
\[
 p^{-1}(X\setminus U)=G_f\setminus\Gamma_f=q^{-1}(Y\setminus V).
\]
Both projections thus induce pullbacks relative to the boundaries.
In Section~\ref{sec:compact-supports} we use them to define pullback
on compactly supported cohomology.

\subsection{Structures at infinity and expansion independence}

Fix the analytic space $U$. Two analytic compactifications
$j_i:U\hookrightarrow X_i$, $i=1,2$, with componentwise dense
analytic-Zariski open images induce two definable atlases on $U$. In
Fujiki's terminology \cite[\S1.2]{F80} the compactifications are
equivalent if $j_2j_1^{-1}$ extends to a bimeromorphic map
$X_1\dashrightarrow X_2$. A \emph{structure at infinity} on $U$
is an equivalence class of such compactifications.

\begin{proposition}\label{prop:infinity}
The following conditions are equivalent.
\begin{enumerate}[label=(\roman*)]
\item The identity of $U$ between the two induced definable structures is
$\R$-definable.
\item The compactifications are equivalent in Fujiki's sense.
\item They have a common compact refinement whose two maps restrict to the
prescribed identity of $U$.
\end{enumerate}
If these conditions hold, the identity is already
$\mathbb R_{\mathrm{an}}$-definable in the induced compact atlases.
\end{proposition}

\begin{proof}
If the identity is definable, the closure of its graph is the
common refinement of (iii) by Proposition~\ref{prop:graph}. Both
maps from such a refinement are modifications by
Lemma~\ref{lem:denominator}, so composing the meromorphic inverse
of the first with the second gives (ii).

Conversely, in (ii) we can recover the graph of the identity by
intersecting the compact analytic graph in $X_1\times X_2$ with
$j_1(U)\times j_2(U)$. The compact graph and the two open parts
are already $\mathbb R_{\mathrm{an}}$-definable in the compact
atlases. This proves (i) and the last assertion.
\end{proof}

Even two embeddings with the same image in the same compact space
can give inequivalent compactifications. Embed $\C^2$ in $\PP^2$
as the usual affine chart and again by first making the change
$(z,w)\mapsto(z,w+e^z)$. On the line $w=0$ the new second
coordinate takes the value $1$ precisely at the points with
$z\in 2\pi i\Z$. This infinite discrete subset of $\C$ cannot be
definable. Thus the identity between the two copies of $\C^2$ is not definable
in the induced atlases. By Proposition~\ref{prop:infinity} it has no
meromorphic extension between the compactifications.

The graph also describes Fujiki's morphisms \cite[\S1.2]{F80}.
Give $U$ and $V$ structures at infinity. If a holomorphic map
$f:U\to V$ extends meromorphically for one pair of representatives,
its graph, being the restriction of the compact graph, is definable
in the corresponding atlases. It is then definable for every pair
of representatives by Proposition~\ref{prop:infinity}. Conversely,
for any such pair we obtain a meromorphic extension of a definable
$f$ by closing its graph as in Proposition~\ref{prop:graph}. The
projection of the graph is an isomorphism over all of $U$. As
composition takes place on the open parts, where both maps are
holomorphic, this identifies $\A_{\R}$ with Fujiki's category of
meromorphic spaces in our reduced setting.

The compact graph is already $\mathbb R_{\mathrm{an}}$-definable
in the compact atlases. Enlarging the o-minimal structure therefore
makes no difference to the category up to equivalence.

\begin{corollary}[Independence of the expansion]\label{cor:expansion}
For o-minimal expansions
$\mathbb R_{\mathrm{an}}\subseteq\R\subseteq\mathcal S$, extension of
the definable structure induces an equivalence
\[
 \A_{\R}\longrightarrow\A_{\mathcal S}.
\]
It also induces an equivalence on the subcategories of proper maps.
\end{corollary}

\begin{proof}
Choose witnesses for $U,V\in\A_{\R}$ and suppose $f:U\to V$ is
holomorphic and $\mathcal S$-definable. We use $\mathcal S$ to
apply Proposition~\ref{prop:graph}. The resulting compact analytic
graph closure is $\mathbb R_{\mathrm{an}}$-definable in the compact
atlases. Restricting it to the opens and using the $\R$-definable
identifications given by our witnesses, we recover the graph of $f$
as an $\R$-definable set. This proves fullness, and faithfulness
follows since the functor leaves the underlying maps unchanged.

Every $\mathcal S$-object has a witness identifying it
$\mathcal S$-definably with the complement of a closed analytic
subspace of a compact space with its $\mathbb R_{\mathrm{an}}$
structure. This proves essential surjectivity. Properness depends
only on the underlying analytic map.
\end{proof}

\subsection{Fujiki class \texorpdfstring{$\mathcal C$}{C} and good compactifications}

For the Hodge constructions we restrict the compact spaces to
Fujiki class $\cC$. A reduced compact space belongs to $\cC$ if
each irreducible component is a surjective meromorphic image of a
compact K\"ahler manifold. Resolving the indeterminacies by blow-ups
with smooth centers gives a surjective holomorphic map from a
compact K\"ahler manifold.

As Fujiki recalls \cite[\S1.1]{F80}, the class is closed under
passage to compact analytic subspaces and to surjective meromorphic
images, and a space projective over a class-$\cC$ space belongs
to $\cC$. Taking products of the K\"ahler manifolds shows that $\cC$ is closed
under finite products. Invariance under compact modifications follows
by considering the modification and its meromorphic inverse.

Let $\A_{\R}^{\cC}$ be the full subcategory of $\A_{\R}$ of spaces
with a class-$\cC$ witness. Let $\Pairs_{\cC}$ consist of the pairs
$(X,U)$ with $X$ in class $\cC$, and write
$\Sigma_{\cC}=\Sigma\cap\operatorname{Mor}(\Pairs_{\cC})$.

\begin{proposition}\label{prop:classC}
If one witness of a fixed object $U$ belongs to class $\cC$, every witness
does. Restriction induces equivalences
\[
 \Pairs_{\cC}[\Sigma_{\cC}^{-1}]\simeq\A_{\R}^{\cC},\qquad
 (\Pairs_{\cC})_{\mathrm{prop}}[\Sigma_{\cC}^{-1}]
 \simeq(\A_{\R}^{\cC})_{\mathrm{prop}}.
\]
These equivalences commute with extension of the o-minimal structure.
\end{proposition}

\begin{proof}
The closure of the graph of the identity is a modification of
each witness. We can thus pass from one to the other without
leaving $\cC$.

For arbitrary maps and for common refinements it suffices that
the graph closure be a modification of the source. In composing
roofs we use the reduced fiber product and the union of its
irreducible components meeting the open part. Both are closed
analytic subspaces of a compact product in $\cC$. Thus every
construction needed in
Theorem~\ref{thm:comparison} and Corollary~\ref{cor:proper-category}
can be made in $\cC$. The equivalences commute with extension of
the o-minimal structure since in Corollary~\ref{cor:expansion} we
kept the same compact witnesses.
\end{proof}

We can also cut $U=X\setminus D$ along a closed definable analytic
subspace $Z$. In fact by Lemma~\ref{lem:closure}
\[
 Z=\overline Z\setminus(\overline Z\cap D),\qquad
 U\setminus Z=X\setminus(D\cup\overline Z).
\]
A witness for $Z$ is $\overline Z$. For $U\setminus Z$ take the
reduced union of the irreducible components of $X$ meeting
$U\setminus Z$. If $X$ belongs to $\cC$ so do both witnesses,
and products of class-$\cC$ witnesses again belong to $\cC$.

For smooth $U$ any singularities of a witness lie in its boundary.
We can therefore resolve them without changing $U$.

\begin{proposition}[Smooth open spaces]\label{prop:good}
Let $U\in\A_{\R}$ be smooth. For each compact witness $X$ there is
a proper modification $M\to X$ inducing the identity over $U$ with
\[
 U=M\setminus D,
\]
where $M$ is a finite disjoint union of smooth compact manifolds and
$D$ is a reduced simple normal crossings divisor, possibly empty.
We call this a \emph{good compactification}. Any finite family of
witnesses admits a common refinement of this form. If
$U\in\A_{\R}^{\cC}$, all these compact spaces belong to class $\cC$.
\end{proposition}

\begin{proof}
Put $B=X\setminus U$. We use the resolution of Bierstone and
Milman for analytic spaces without a global embedding
\cite[Theorem~6.1(1) and Example~1.19(2), Step~1]{BM2}. This
leaves $U$ unchanged, since the singular locus lies in $B$. The
components of the resulting smooth space are disjoint, though they
may have different dimensions.

To make the boundary a divisor we principalize the pullback of
the ideal of $B$ \cite[Theorem~1.10]{BM}, using the simple normal
crossings form of principalization \cite[\S\S1.2.3 and~5.4]{AKMW}.
Thus the irreducible components of the reduced inverse image $D$
are smooth, and those through any one point are distinct
coordinate hyperplanes in a single chart. Both operations use
finitely many blow-ups with smooth centers over $B$. All the maps
are definable by compactness.

For several witnesses we start with the closure of the diagonal
copy of $U$ in their product (Corollary~\ref{cor:refinement}).
This is smooth over $U$, so again the construction fixes all
of $U$. Proposition~\ref{prop:classC} applies at every stage.
\end{proof}

\subsection{The embedding category and finite filtrations}

In Theorem~\ref{thm:intro-realization} we use a class-$\cC$
witness for the whole space $X$ to construct its mixed Hodge
complex. In Theorem~\ref{thm:intro-virtual}, where we ask only
for the Hodge Euler class, we can choose such a witness separately
for each stratum.

Let $\Fcat_{\R}^{\cC}$ be the full subcategory of definable analytic
spaces $X$ admitting a finite filtration by closed definable analytic
subspaces
\[
 \varnothing=X_{-1}\subseteq X_0\subseteq\cdots\subseteq X_m=X,
 \qquad X_i\setminus X_{i-1}\in\A_{\R}^{\cC}.
\]

A locally closed definable analytic embedding in a compact manifold
gives a witness by taking the closure of the image. Let $\Ecat_{\R}^{\cC}$ be the full subcategory of
definable analytic spaces admitting a definable locally closed
analytic embedding in a compact class-$\cC$ manifold. By locally
closed we mean closed analytic in an analytic-Zariski open of
the manifold.

\begin{proposition}\label{prop:embedding}
There is a fully faithful inclusion
\[
 \Ecat_{\R}^{\cC}\hookrightarrow\A_{\R}^{\cC}.
\]
The two categories have the same smooth objects, up to definable
biholomorphism.
\end{proposition}

\begin{proof}
Suppose $U$ is definable and closed analytic in $M\setminus B$,
where $M$ is a compact class-$\cC$ manifold and $B$ closed analytic.
By Lemma~\ref{lem:closure} its closure $X$ in $M$ is compact
analytic and $U=X\setminus(X\cap B)$. As $U$ is dense in each
component of $X$ and compact analytic subspaces of $M$ belong to
$\cC$, we have our witness. The inclusion is fully faithful since
both categories admit all definable holomorphic maps.

Conversely, if $U\in\A_{\R}^{\cC}$ is smooth we can use the good
compactification of Proposition~\ref{prop:good}. Its components
$M_i$ may have different dimensions, but we can put them all in
the class-$\cC$ manifold $(\prod_i M_i)\times\PP^1$. Embed $M_i$
as a slice by fixing points in the other factors, using a distinct
point of $\PP^1$ for each $i$. Then $U$ is open in this closed
union of slices and its boundary is closed analytic, as required.
\end{proof}

For singular $U$ the difficulty is that resolving the
compactification changes $U$ itself.
Take for instance the affine curve
\[
 N=\{(x,y)\in\C^2:xy=0\}.
\]
The projective closure consists of two lines meeting at the origin.
The locally closed embedding $N\hookrightarrow\PP^2$ puts $N$ in
both categories. Yet every compact witness has the same singular
local ring at the origin as $N$. No such witness is smooth.

\Needspace{10\baselineskip}
There are also compact spaces which admit no such embedding.

\begin{corollary}[of Becerra and Lupercio \cite{BL}]\label{cor:torus-quotient}
The inclusion $\Ecat_{\R}^{\cC}\hookrightarrow\A_{\R}^{\cC}$
is strict even on normal compact K\"ahler threefolds.
\end{corollary}

\begin{proof}
Take a complex three-torus $T$ with no nonzero integral Hodge
classes in degrees two and four. We construct such tori in the
proof of Corollary~\ref{cor:inversion}. By \cite{BL}, $X=T/\{\pm1\}$ is normal,
compact and K\"ahler, and every holomorphic map from $X$
to a complex manifold is constant.
Thus $X$ is its own compact witness in class $\cC$, but it
admits no embedding in a manifold.
\end{proof}

We have
\[
 \Ecat_{\R}^{\cC}\subsetneq\A_{\R}^{\cC}\subseteq\Fcat_{\R}^{\cC},
\]
the second inclusion being given by the one-step filtration.

For irreducible $X\in\Fcat_{\R}^{\cC}$ choose a filtration as above
and let $U$ be the smooth locus of its last nonempty stratum. Then
$U$ is dense and open in $X$, its complement is closed definable
analytic and $U\in\A_{\R}^{\cC}$. Choose a smooth compact witness
$j:U\hookrightarrow Y$. In
Section~\ref{sec:filtered-modifications} we close the graph of $j$
in $X\times Y$. Blowing up $Y$ away from $U$ gives a witness for
a modification of $X$ (Theorem~\ref{thm:filtered-modification}).

\section{The elliptic extension}\label{sec:elliptic}

In Serre's example \cite[\S\S4.5--4.7]{GNA} the complex manifold
$(\C^*)^2$ has two compactifications, a ruled surface over an
elliptic curve and a rational surface. As Cirici and Guill\'en
observed \cite[Example~6.5]{CGW}, its first cohomology has weight
one for the former and weight two for the latter.

The change of weight can be seen in a nonzero holomorphic
differential on the elliptic curve $E$. Its pullback is holomorphic
on the ruled surface. Under Serre's identification
of the complements it acquires logarithmic poles along all four
boundary curves of $\PP^1\times\PP^1$.

\subsection{Periods and uniformization}

Let
\[
 E=\C/\Lambda,\qquad
 \Lambda=\Z\omega_1+\Z\omega_2,\qquad
 \operatorname{Im}(\omega_2/\omega_1)>0.
\]
Identify $E$ with $\operatorname{Pic}^0(E)$. Its universal vectorial
extension $E^\dagger$ parametrizes degree-zero line bundles with an
integrable connection \cite[\S4.1]{FM}. Forgetting the connection gives
the projection in the exact sequence of algebraic groups
\begin{equation}\label{eq:universal-extension}
 0\longrightarrow\mathbb G_a\longrightarrow E^\dagger
 \xrightarrow{\pi}E\longrightarrow0.
\end{equation}
Two connections on the same line bundle differ by a global
one-form. Using $dz$ to identify $H^0(E,\Omega_E^1)$ with the
additive group $\mathbb G_a$, we see that $\pi$ is an additive
torsor.

The periods of $E$ act by translations on the universal cover $\C^2$
of $E^\dagger$. If the translation vectors for $\omega_1,\omega_2$ form a complex
basis, writing a point in that basis identifies the quotient with
$(\C/\Z)^2$, hence with $(\C^*)^2$. In the original coordinates $(z,s)$ the vector for $\omega_i$ has
first coordinate $\omega_i$. To compute the second, let $\zeta$ be the Weierstrass
zeta function for $\Lambda$ and put
\[
 c_i=\zeta(z+\omega_i)-\zeta(z),\qquad i=1,2.
\]
Since $\zeta'=-\wp$ is periodic, each $c_i$ is constant.
Fonseca and Matthes \cite[\S4.1, equation~(4.1)]{FM}
uniformize $(E^\dagger)^{\mathrm{an}}$ using the vectors
$(\lambda,-\eta(\lambda))$ with
$\eta(\lambda)=\zeta(z)-\zeta(z+\lambda)$. The sign can be seen
from their formula over $E\setminus\{0\}$,
\[
 (z,s)\longmapsto
 \bigl(\wp(z),\wp'(z),\zeta(z)-s\bigr).
\]
Replacing $z$ by $z+\omega_i$ leaves the first two coordinates
unchanged. To keep the last one fixed we must replace $s$ by
$s+c_i$.

Linear independence follows from Legendre's relation, which with
our orientation of the period basis is
\begin{equation}\label{eq:legendre}
 c_1\omega_2-c_2\omega_1=2\pi i.
\end{equation}
To verify this, integrate $\zeta(z)\,dz$ around a positively oriented
period parallelogram translated so that its boundary misses
$\Lambda$. The sides parallel to $\omega_1$ contribute
$-c_2\omega_1$ between them, and those parallel to $\omega_2$
contribute $c_1\omega_2$. There is just one pole inside, of
residue $1$, so the residue theorem gives \eqref{eq:legendre}.
For the matrix of translation vectors
\[
 A=\begin{pmatrix}\omega_1&\omega_2\\c_1&c_2\end{pmatrix}
\]
we thus have $\det A=-2\pi i$. Its columns form a complex basis of
$\C^2$ and generate over $\Z$ the period group $L$ in the uniformization
\begin{equation}\label{eq:extension-uniformization}
 (E^\dagger)^{\mathrm{an}}\simeq
 \C^2/L,\qquad
 L=\Z(\omega_1,c_1)+\Z(\omega_2,c_2).
\end{equation}

\begin{proposition}\label{prop:elliptic-uniformization}
There is a biholomorphism
\begin{equation}\label{eq:extension-biholomorphism}
 \begin{aligned}
 \Phi:(E^\dagger)^{\mathrm{an}}&\longrightarrow T_*:=(\C^*)^2,\\
 [(z,s)]&\longmapsto
 \bigl(\exp(\omega_2s-c_2z),\,
       \exp(c_1z-\omega_1s)\bigr).
 \end{aligned}
\end{equation}
\end{proposition}

\begin{proof}
Writing $(w_1,w_2)^t=A^{-1}(z,s)^t$ for the coordinates in the
basis of periods, we have
\[
 2\pi i w_1=\omega_2s-c_2z,\qquad
 2\pi i w_2=c_1z-\omega_1s.
\]
The two periods now add $1$ to $w_1$ and $w_2$ respectively.
Exponentiating each coordinate by $w\mapsto e^{2\pi i w}$ therefore
identifies $\C^2/\Z^2$ biholomorphically with $(\C^*)^2$.
\end{proof}

\subsection{The two compactifications}

Add a point at infinity to each affine fiber of $\pi$. Since
translations fix infinity, the added points form a section over $E$.
To describe the resulting bundle, start with the algebraic
trivialization over $E\setminus\{0\}$ \cite[\S4.1]{FM}. Translate this
trivialization by a point of $E^\dagger$ lying over a nonzero point
of $E$ to cover the missing fiber. On the overlap the fiber
coordinates satisfy
\[
 t_i=t_j+a_{ij},\qquad a_{ij}\in\mathcal O_E(U_i\cap U_j),
\]
where the $U_i$ are the two opens of $E$. In homogeneous
coordinates the translations give the transition matrices of a
rank-two vector bundle $\mathcal V$,
\[
 \begin{pmatrix}1&a_{ij}\\0&1\end{pmatrix},
 \qquad
 0\longrightarrow\mathcal O_E\longrightarrow\mathcal V
 \longrightarrow\mathcal O_E\longrightarrow0.
\]
Taking the projective bundle of lines, we obtain
\begin{equation}\label{eq:ruled-pair}
 S=\PP_E(\mathcal V),\qquad
 D_\infty=\{y=0\}\simeq E.
\end{equation}
The changes of coordinates $[x_i:y_i]=[x_j+a_{ij}y_j:y_j]$
fix $[1:0]$ and act by the original translations on $t_i=x_i/y_i$.
Thus $S$ is a smooth projective ruled surface, the points $[1:0]$
give the elliptic section $D_\infty$ of the ruling $p:S\to E$,
and $S\setminus D_\infty\simeq E^\dagger$.

To compactify $T_*$, add $0$ and $\infty$ to each factor. This gives
\begin{equation}\label{eq:toric-pair}
 \begin{aligned}
 S_0&=\PP^1\times\PP^1,\\
 D_0&=(\{0,\infty\}\times\PP^1)
       \cup(\PP^1\times\{0,\infty\}).
 \end{aligned}
\end{equation}
Here the boundary is a cycle of four rational curves with four
transverse double points and no triple point. Both surfaces are
smooth projective with simple normal crossings boundary, and with
their standard algebraic definable structures both complements
belong to $\A_{\R}^{\cC}$ for every
$\R\supseteq\mathbb R_{\mathrm{an}}$.

On $E^\dagger$ the two independent classes in degree one come from
the base of the ruling. On $T_*$ they come from the punctures.

\subsection{Ordinary cohomology and compact supports}

In this section we use rational cohomology, with or without compact
supports, endowed with Deligne's mixed Hodge structures
\cite{DII,DIII}. We take $\Q(-1)$ to have weight two and type
$(1,1)$.

\Needspace{9\baselineskip}
\begin{proposition}\label{prop:elliptic-hodge}
The nonzero ordinary cohomology groups of the two complements are
\begin{center}
\renewcommand{\arraystretch}{1.15}
\begin{tabular}{@{}c c c@{}}
\toprule
$k$ & $H^k(E^\dagger,\Q)$ & $H^k(T_*,\Q)$\\
\midrule
$0$ & $\Q$ & $\Q$\\
$1$ & $H^1(E,\Q)$ & $\Q(-1)^{\oplus2}$\\
$2$ & $\Q(-1)$ & $\Q(-2)$\\
\bottomrule
\end{tabular}
\end{center}
The nonzero compact-support groups are
\begin{center}
\renewcommand{\arraystretch}{1.15}
\begin{tabular}{@{}c c c@{}}
\toprule
$k$ & $H_c^k(E^\dagger,\Q)$ & $H_c^k(T_*,\Q)$\\
\midrule
$2$ & $\Q(-1)$ & $\Q$\\
$3$ & $H^1(E,\Q)(-1)$ & $\Q(-1)^{\oplus2}$\\
$4$ & $\Q(-2)$ & $\Q(-2)$\\
\bottomrule
\end{tabular}
\end{center}
Every group displayed is pure. In degrees $0,1,2$, the ordinary weights
are $0,1,2$ for $E^\dagger$ and $0,2,4$ for $T_*$. In degrees $2,3,4$,
the compact-support weights are $2,3,4$ and $0,2,4$, respectively.
\end{proposition}

\begin{proof}
Over a sufficiently small disk in $E$ the map $\pi$ is the
projection of a product with $\C$. The fibers are contractible,
so $\pi_*\Q=\Q$ and $R^q\pi_*\Q=0$ for $q>0$. Thus the Leray
spectral sequence reduces to the isomorphisms
\[
 \pi^*:H^k(E,\Q)\xrightarrow{\sim}H^k(E^\dagger,\Q).
\]
These are morphisms of mixed Hodge structures since $\pi$ is
algebraic, and therefore isomorphisms by strictness. In particular
$H^1(E^\dagger,\Q)$ has one-dimensional summands of types $(1,0)$
and $(0,1)$ after complexification, and
$H^2(E^\dagger,\Q)=\Q(-1)$.

For $T_*$ we need only consider one punctured line
$\C^*=\PP^1\setminus\{0,\infty\}$. Its Gysin sequence contains
\[
 0\longrightarrow H^1(\C^*,\Q)
 \longrightarrow\Q(-1)^{\oplus2}
 \xrightarrow{\ (a,b)\mapsto a+b\ }\Q(-1)
 \longrightarrow H^2(\C^*,\Q)\longrightarrow0.
\]
Each point class maps to the same generator of $H^2(\PP^1,\Q)$.
Thus the cokernel is zero and the kernel is the copy of $\Q(-1)$
generated by the difference of the two classes. Taking the two
factors together, we get by the K\"unneth formula
$H^1(T_*,\Q)=\Q(-1)^{\oplus2}$ and $H^2(T_*,\Q)=\Q(-2)$, with
no higher cohomology.

The second table follows from the first by Poincar\'e duality.
For a smooth complex algebraic surface this gives an isomorphism
of mixed Hodge structures
\begin{equation}\label{eq:surface-duality}
 H_c^k(X,\Q)\simeq H^{4-k}(X,\Q)^\vee(-2).
\end{equation}
The twist comes from the trace $H_c^4(X,\Q)\to\Q(-2)$. In degree
three for $E^\dagger$ we use the cup-product polarization of the
elliptic curve to identify $H^1(E,\Q)^\vee$ with $H^1(E,\Q)(1)$,
so that the middle entry is
\[
 H^1(E,\Q)^\vee(-2)\simeq H^1(E,\Q)(-1).
\]
The other entries follow directly from \eqref{eq:surface-duality}.
\end{proof}

The segment from $0$ to $(\omega_i,c_i)$ gives a loop in $E^\dagger$
projecting to the $i$-th period of $E$. By
\eqref{eq:extension-biholomorphism} its image under $\Phi$ goes once
round the $i$-th coordinate circle of $T_*$, the other coordinate
remaining at $1$. Thus $\Phi^*$ identifies the dual bases of rational cohomology in
degree one. This isomorphism cannot respect the Hodge structures,
since the source has weight two and the target weight one.

\subsection{Hodge--Deligne polynomials}

For a mixed Hodge structure $H$, write
\[
 h(H;u,v)=\sum_{p,q}
 \dim_{\C}\Gr_F^p\Gr_{p+q}^W H_{\C}\,u^pv^q.
\]
Taking alternating sums in ordinary cohomology and in cohomology
with compact supports gives respectively
\[
 \begin{aligned}
 E_{\mathrm{ord}}(X;u,v)&=\sum_k(-1)^k h(H^k(X,\Q);u,v),\\
 E_c(X;u,v)&=\sum_k(-1)^k h(H_c^k(X,\Q);u,v).
 \end{aligned}
\]
Substituting the entries of Proposition~\ref{prop:elliptic-hodge}
we find
\begin{align}
 E_{\mathrm{ord}}(E^\dagger;u,v)&=1-u-v+uv,
 \label{eq:elliptic-ordinary-polynomial}\\
 E_{\mathrm{ord}}(T_*;u,v)&=(1-uv)^2,
 \label{eq:torus-ordinary-polynomial}\\
 E_c(E^\dagger;u,v)&=uv-u^2v-uv^2+u^2v^2
                   =uv(1-u)(1-v),
 \label{eq:elliptic-compact-polynomial}\\
 E_c(T_*;u,v)&=(uv-1)^2.
 \label{eq:torus-compact-polynomial}
\end{align}
For either surface, duality takes the form
\[
 E_c(X;u,v)=(uv)^2E_{\mathrm{ord}}(X;u^{-1},v^{-1}).
\]

For the compact-support polynomials we can instead cut the two
surfaces into algebraic pieces. Put $\LL=[\mathbb A^1]$ in
$K_0(\operatorname{Var}_{\C})$. Removing the fiber over $0$ from
$E^\dagger$ leaves a trivial affine line bundle over
$E\setminus\{0\}$, and the fiber we removed is itself an affine
line. Each factor of $T_*$ is an affine line less a point. Thus
\begin{equation}\label{eq:elliptic-scissors}
 [E^\dagger]=\LL[E],\qquad [T_*]=(\LL-1)^2.
\end{equation}
Applying the classical compact-support Hodge realization, which
takes $\LL$ to $uv$ and $[E]$ to $1-u-v+uv$, we recover
\eqref{eq:elliptic-compact-polynomial} and
\eqref{eq:torus-compact-polynomial}. Thus $[E^\dagger]\ne[T_*]$
in $K_0(\operatorname{Var}_{\C})$, although both Euler
characteristics vanish.

\subsection{Holomorphic one-forms and the structure at infinity}

\begin{proposition}\label{prop:elliptic-nondefinability}
No biholomorphism $(E^\dagger)^{\mathrm{an}}\to T_*$ is definable for
the standard algebraic definable structures in any o-minimal expansion
$\R\supseteq\mathbb R_{\mathrm{an}}$. The two compactifications above
determine inequivalent structures at infinity on the common analytic
manifold.
\end{proposition}

\begin{proof}
We can prove the assertion without invoking functoriality of the
mixed Hodge structures. We compare holomorphic one-forms on $S$
and $S_0$.

Every holomorphic one-form on $S$ comes from $E$. Its
restriction to each fiber of $p:S\to E$ is zero, for $\PP^1$
has no holomorphic one-forms. Over a trivializing disk with
coordinate $z$ it must therefore be $a\,dz$, with $a$ holomorphic
on the inverse image of the disk. Since the fibers are compact and
connected, $a$ is constant on each of them. The resulting forms
on the base agree on overlaps, giving
\[
 p^*:H^0(E,\Omega_E^1)\xrightarrow{\sim}H^0(S,\Omega_S^1),
 \qquad h^0(S,\Omega_S^1)=1.
\]
On $S_0=\PP^1\times\PP^1$ we can argue in both directions. A
holomorphic one-form restricts to zero on the fibers of either
projection, and their tangent directions span each tangent space, so
\[
 h^0(S_0,\Omega_{S_0}^1)=0.
\]

Now suppose we have a definable biholomorphism. By
Proposition~\ref{prop:graph} the closure $G$ of its graph in
$S\times S_0$ is compact analytic and both projections are
modifications, so that $S$ and $S_0$ are bimeromorphic.

The projection $q:G\to S_0$ is an isomorphism over the complement
of a finite set. Indeed, by properness the locus $F$ of
positive-dimensional fibers is analytic. A curve in $F$ would
have inverse image of dimension at
least two, impossible for a proper analytic subset of the
irreducible surface $G$. Thus $F$ is finite. Over $S_0\setminus F$
the map $q$ is finite and bimeromorphic, hence an isomorphism by
normality.

The other projection gives a holomorphic map $S_0\setminus F\to S$,
biholomorphic on a dense open. The pullback of $p^*(dz)$ is
therefore nonzero, and by Hartogs' theorem its coefficients extend
across the finitely many missing points. This contradicts
$h^0(S_0,\Omega_{S_0}^1)=0$. Thus every biholomorphism of the
complements, including $\Phi$, fails to be definable. By
Proposition~\ref{prop:infinity} the two compactifications give
inequivalent structures at infinity.
\end{proof}

We can now locate the poles of $(\Phi^{-1})^*\pi^*(dz)$ on $S_0$. Write $t_1,t_2$ for the coordinates on $T_*$.
Differentiating \eqref{eq:extension-biholomorphism} and using
\eqref{eq:legendre} gives
\[
 \Phi^*\left(\frac{1}{2\pi i}
    \left(\omega_1\frac{dt_1}{t_1}+\omega_2\frac{dt_2}{t_2}\right)\right)
 =\pi^*(dz).
\]
The form on $T_*$ has logarithmic poles along all four boundary
curves of $S_0$. Its pullback extends holomorphically to $S$.

\section{Logarithmic complexes and changes of compactification}\label{sec:log}

The logarithmic form on $T_*$ corresponding to $\pi^*(dz)$ has
periods $\omega_i$ and $-\omega_i$ about $t_i=0$ and $t_i=\infty$,
respectively, with both circles positively oriented. On the ruled surface $S$ the
period of $p^*(dz)$ round any small circle normal to the boundary
is zero. For a given good compactification the classes of weight
at most one in degree one are precisely those whose periods
vanish on the circles normal to its boundary.

We can also change the compactification while keeping the structure
at infinity fixed. For $\mathbb A^2$, blow up a point on the line
at infinity in $\PP^2$ \cite[Appendix~C.2]{BC}. The exceptional
curve $E$ contributes two new generators to the weight-two row
of the pole spectral sequence, $1\in H^0(E,\Q)(-1)$ and $[E]\in H^2(\widetilde M,\Q)$,
where $\widetilde M$ is the blow-up. With the convention for Gysin
rows in Theorem~\ref{thm:log-mhc}, the differential takes the first
to the second. The first page changes, but the cohomology of each
row is unchanged (Section~\ref{sec:boundary-blowup}).

The spectral sequences of any two good compactifications of
a smooth object of $\A_{\R}^{\cC}$ agree from $E_2$ onwards.
Deligne's d\'ecalage on global cochains makes this second page the
first page of the shifted filtration. To compute the first page of the pole spectral sequence before
d\'ecalage, we take residues. At an $m$-fold crossing the product of
the normal circles is an $m$-torus, and the iterated residue is a
form on the intersection. Fujiki's theorem gives purity on these
compact intersections.

Fix a good compactification
\[
 j:U=M\setminus D\hookrightarrow M,
\]
where $M$ is a smooth compact manifold of class $\cC$ and $D$ is
a reduced simple normal crossings divisor. Proposition~\ref{prop:good}
provides such a pair for every smooth object of $\A_{\R}^{\cC}$.
We work in pure dimension $d$, treating components of different
dimensions separately. We do not assume that the rational Hodge
structures are polarizable.

\subsection{Logarithmic forms and the two filtrations}

To orient the products of normal circles we order the irreducible
components $D_1,\ldots,D_s$ of $D$. Write
\[
 D_I=\bigcap_{i\in I}D_i,\qquad
 D^{[m]}=\coprod_{|I|=m}D_I,\qquad D^{[0]}=M,
 \qquad a_m:D^{[m]}\longrightarrow M.
\]
Here $D_\varnothing=M$, and a summand with $D_I=\varnothing$
contributes zero. The map $a_m$ is a disjoint union of closed
immersions and has exact direct image on sheaves. Each nonempty
$D_I$ is smooth, compact and of class $\cC$. The order of the
normal directions fixes the signs of the residues.

On $L_M=\Omega_M^\bullet(\log D)$ we have the increasing pole
filtration
\begin{equation}\label{eq:log-pole}
 P_mL_M^k=
 \begin{cases}
 0,&m<0,\\
 \Omega_M^{k-m}\wedge\Omega_M^m(\log D),&0\leq m\leq k,\\
 L_M^k,&m>k.
 \end{cases}
\end{equation}
All poles are simple. A section of $P_m$ is locally a sum of
wedges with at most $m$ logarithmic factors. Thus $P$ is the
filtration denoted by $W$ in \cite[\S3.1.5]{DII}. In particular
$P_0L_M=\Omega_M^\bullet$. The Hodge filtration is given by the degree of the form,
\begin{equation}\label{eq:log-hodge}
 F^pL_M^k=
 \begin{cases}
 0,&k<p,\\
 L_M^k,&k\geq p.
 \end{cases}
\end{equation}
Thus $F^p$ contains the whole term in degree $p$, including forms
that are not closed. Both filtrations are by subcomplexes of
sheaves of complex vector spaces.

In a small coordinate polydisk at a crossing of $r$ branches,
the complement of $D$ retracts onto an $r$-torus. Its $m$th
homology has a basis given by products of $m$ distinct normal
circles. On the rational side we therefore put
\begin{equation}\label{eq:rational-log-model}
 A_{M,\Q}=Rj_*\Q_U,
 \qquad P_mA_{M,\Q}=\tau_{\leq m}Rj_*\Q_U.
\end{equation}
Here $\tau$ denotes canonical truncation. On a representative
$A^\bullet$ we keep the terms below degree $m$, put
$\ker(d:A^m\to A^{m+1})$ in degree $m$ and put zero above it.

We truncate on $M$, before taking derived global sections. The case
$D=\varnothing$ shows why. Then $Rj_*\Q_U=\Q_M[0]$, and $P_0$ gives
all of $H^*(M,\Q)$. Truncating $R\Gamma(M,\Q)$ at zero would lose
every positive degree.

\subsection{The local comparison and the residue formula}

Near a crossing of $r$ branches choose a polydisk in which $D$ is
given by $z_1\cdots z_r=0$. The complement of $D$ in the polydisk
retracts onto $(S^1)^r$. Its rational cohomology is the exterior
algebra on the classes dual to the positively oriented coordinate
circles.

To find the generators among logarithmic forms, consider the
differential in one boundary coordinate,
\[
 \mathcal O\longrightarrow\mathcal O\,d\log z,
 \qquad f\longmapsto zf'(z)\,d\log z.
\]
Every term $a_nz^n\,d\log z$ with $n>0$ has primitive $a_nz^n/n$.
The series of primitives converges on every smaller disk, also
with holomorphic parameters. This leaves the constants in degree
zero and $[d\log z]$ in degree one. Applying the contraction in
one boundary coordinate after another, and the holomorphic
Poincar\'e homotopy in the remaining coordinates, gives the
exterior algebra on
$[d\log z_1],\ldots,[d\log z_r]$. Integration over the circles
fixes its identification with rational cohomology after extension
of scalars.

To compare these local generators on different charts we use
residues.

\begin{proposition}[Residues]\label{prop:log-residue}
For $m\geq0$, the chosen order of the components gives residue isomorphisms
\begin{equation}\label{eq:complex-residue}
 \Gr_m^P L_M\simeq a_{m*}\Omega_{D^{[m]}}^\bullet[-m],
 \qquad F^p\longleftrightarrow F^{p-m},
\end{equation}
and, on the rational side,
\begin{equation}\label{eq:rational-residue}
 \Gr_m^P A_{M,\Q}\simeq
 a_{m*}\Q_{D^{[m]}}(-m)[-m].
\end{equation}
The twist records the periods of the rational classes and the shift
of the Hodge filtration.
\end{proposition}

\begin{proof}
For $I=(i_1<\cdots<i_m)$ write $d\log z_I$ for the ordered wedge
and place it before the holomorphic form $\eta$. Set
\[
 \Res_I(d\log z_{i_1}\wedge\cdots\wedge d\log z_{i_m}\wedge\eta)
 =\eta|_{D_I}.
\]
Where just the branches in $I$ meet, use the $d\log z_i$ for
$i\in I$ and ordinary differentials in the other directions as
a basis. We are taking the coefficient of $d\log z_I$ and
restricting it to $D_I$. A term with fewer than $m$ logarithmic
factors contributes zero, since $dz_i=z_i\,d\log z_i$. This
defines the residue on a dense open subset of $D_I$. Across the
other branches, write a section of $P_m$ locally as a sum of
wedges and apply the formula to those with index set $I$, giving
the others residue zero. The extension is holomorphic, hence
independent of the expression by density.

Conversely lift a form on $D_I$ to a holomorphic form $\eta$
on the polydisk and take $d\log z_I\wedge\eta$ modulo $P_{m-1}$.
A change of lift belongs to the ideal generated by $z_i,dz_i$
for $i\in I$. Wedging kills the $dz_i$ terms, and each factor
$z_i$ lowers the pole level by one. Replacing $z_i$ by $u_i z_i$
for a holomorphic unit $u_i$ adds only the regular differential
$d\log u_i$. Thus the lifts glue modulo $P_{m-1}$ and their sum
over $I$ gives the inverse on $\Gr_m^P$. Permutations act by
their signs. Intrinsically the summand on $D_I$ carries the line
$\det(\Q^I)$, trivialized here by our ordering.

Our convention is $C[-m]^k=C^{k-m}$, with differential $(-1)^m d_C$.
The identity
\[
 d(d\log z_I\wedge\eta)=(-1)^m d\log z_I\wedge d\eta
\]
gives the shift in \eqref{eq:complex-residue}. A form of degree $k$ has
residue of degree $k-m$, giving the indicated shift of $F$.

On the rational side we take $(2\pi i)^{-1}d\log z_i$, which has
period one on the positive coordinate circle. At any point the
ordered products of $m$ such classes form a basis of the stalk of
$R^mj_*\Q_U$, one for each $D_I$ through the point. Changing the
equation of a branch adds a locally exact form, since a unit has
a local logarithm. For the same reason the class vanishes locally
off the branch. Consequently $R^mj_*\Q_U$ is the direct sum of
the constant lines on the $D_I$. Under complex comparison each
ordered product has residue $(2\pi i)^{-m}$, so spans the rational
line $\Q(-m)$ of type $(m,m)$ and weight $2m$. This proves
\eqref{eq:rational-residue}, for the $m$th graded piece of
canonical truncation is $(R^mj_*\Q_U)[-m]$ in the derived category.
\end{proof}

There is a filtered comparison
\begin{equation}\label{eq:log-filtered-comparison}
 (A_{M,\Q},P)\otimes_{\Q}\C\simeq(L_M,P)
\end{equation}
in the filtered derived category. On $L_M$ we pass from canonical
truncation to the pole filtration by the identity map
\[
 (L_M,\tau)\longrightarrow(L_M,P),
\]
which is filtered since a form of degree at most $m$ has at most
$m$ logarithmic factors. On either side the $m$th graded piece
has cohomology only in degree $m$, on the left by definition
and on the right by \eqref{eq:complex-residue} and the holomorphic
Poincar\'e lemma. In this degree the products of the logarithmic
generators go to the corresponding basis of residues. Thus the
identity is a filtered quasi-isomorphism.

Restriction $L_M\to Rj_*\Omega_U^\bullet$ is a quasi-isomorphism
by the local calculation above and the analytic de Rham comparison.
The change of scalars $Rj_*\Q_U\otimes\C\to Rj_*\C_U$ is likewise a
quasi-isomorphism, as one sees on the normal tori. Giving these maps
and $Rj_*\C_U\to Rj_*\Omega_U^\bullet$ the canonical filtrations
completes \eqref{eq:log-filtered-comparison}
\cite[\S3.1.5 and Propositions~3.1.8--3.1.9]{DII}.

\subsection{Global complexes and their filtrations}

In Section~\ref{sec:descent} we use the alternating sum of the face
pullbacks as a differential. For its square to vanish on cochains, we
choose functorial resolutions that preserve the simplicial identities
when we take global sections of
\[
 \mathcal K(M,D)=
 \bigl((A_{M,\Q},P),(L_M,P,F),\alpha\bigr),
 \qquad \alpha\text{ given by \eqref{eq:log-filtered-comparison}}.
\]

For a sheaf $\mathcal B$ on a space $X$, let $T_X\mathcal B$
be its sheaf of discontinuous sections, with
$(T_X\mathcal B)(V)=\prod_{x\in V}\mathcal B_x$. Iteration gives
the cosimplicial Godement resolution $G_X^b=T_X^{b+1}$, with
alternating coface differential $\delta_G$. Denote the total
resolution of a bounded-below complex $B$ by $G_X(B)$. On $M$
we form the complex of global sections
\begin{equation}\label{eq:global-godement}
 \begin{aligned}
 \mathbf R_M(B)^n
   &=\bigoplus_{a+b=n}\Gamma(M,G_M^b(B^a)),\\
 d_{\mathrm{tot}}\big|_{G_M^b(B^a)}
   &=d_B+(-1)^a\delta_G.
 \end{aligned}
\end{equation}
The sum is finite in each degree since $B$ is bounded below.
Evaluation at a point contracts the stalk of the augmented
Godement complex there, so the resolution is exact. Its terms
are flasque, and taking products of stalks is exact over a field.
The Godement resolution therefore commutes with passage to the
associated graded. For two filtrations we apply this observation
twice. Thus \eqref{eq:global-godement} computes filtered derived
sections
\cite[\S3.2.3]{DII} \cite[\S7.1.3]{DIII}.

We use the resolution first on $U$ to compute $Rj_*$. Put
\[
 A=j_*G_U(\Q_U),\quad A'=j_*G_U(\C_U),\quad
 B=j_*G_U(\Omega_U^\bullet).
\]
These complexes represent their derived images since the terms
before pushforward are flasque. We represent $\alpha$ by the
filtered diagram
\[
 (A,\tau)\otimes\C\longrightarrow (A',\tau)
 \longrightarrow(B,\tau)\longleftarrow(L_M,\tau)
 \xrightarrow{\ \id\ }(L_M,P).
\]
The first two arrows change coefficients and include the constants.
To map $L_M$ to $B$ we restrict forms to $U$ and apply the
augmentation. The last arrow changes the filtration as above.
Applying $\mathbf R_M$ gives the global comparison with ends
\begin{equation}\label{eq:global-log-models}
 K_{\Q}=\mathbf R_M(A),\qquad K_{\C}=\mathbf R_M(L_M).
\end{equation}
Their filtration subcomplexes are
\begin{equation}\label{eq:global-filtrations}
 \begin{aligned}
 P_mK_{\Q}&=\mathbf R_M(\tau_{\leq m}A),\\
 P_mK_{\C}&=\mathbf R_M(P_mL_M),\qquad
 F^pK_{\C}=\mathbf R_M(F^pL_M).
 \end{aligned}
\end{equation}
In particular,
\[
 F^pK_{\C}^n=
 \bigoplus_{\substack{a+b=n\\a\geq p}}
 \Gamma(M,G_M^b(L_M^a)).
\]
Both the resolution degree $b$ and the form degree $a$ contribute
to $n$, but only $a$ determines the Hodge level.

For the rational complex $A$ consider the natural map
\[
 \mathbf R_M(A)\otimes\C\longrightarrow \mathbf R_M(A\otimes\C).
\]
Extension of scalars need not commute with the infinite products of
stalks in the Godement resolution. On $\Gr_m^P$, however,
\eqref{eq:rational-residue} reduces the question to change of
coefficients in the cohomology of the compact manifolds $D_I$. Each
has a finite triangulation. The map is therefore a filtered
quasi-isomorphism.

Write $K(M,D)$ for the resulting global comparison diagram.
Its two ends compute $R\Gamma(U,\Q)$ and $R\Gamma(M,L_M)$, and
the filtrations are finite in each cochain degree. Taking residues
after the filtered resolution gives
\begin{equation}\label{eq:global-residue}
 \Gr_m^P K(M,D)\simeq R\Gamma(D^{[m]},\Q)(-m)[-m].
\end{equation}
On the complex side we take derived global sections of the
holomorphic de Rham complex of the strata with the shifted Hodge
filtration.
Since $D^{[m]}$ has dimension $d-m$ when nonempty, the graded
cohomology is finite dimensional and vanishes outside
$0\leq m\leq d$ and $m\leq n\leq 2d-m$, where $n$ is the total
degree. The pole spectral sequence is bounded in each total
degree, so $K(M,D)$ itself has bounded finite-dimensional
cohomology.

\subsection{The mixed Hodge complex and cohomological weights}

In total degree $n$ the Tate twist contributes $2m$ to the weight.
The remaining contribution is the weight of $H^{n-m}(D^{[m]},\Q)$.
For a smooth compact manifold $Z$ of class $\cC$, Fujiki
\cite[\S1.1(4)]{F80} gives degeneration of the holomorphic de
Rham spectral sequence at $E_1$ and the Hodge decomposition
\[
 H^r(Z,\C)=\bigoplus_{a+b=r}
 \bigl(F^aH^r(Z,\C)\cap\overline{F^bH^r(Z,\C)}\bigr).
\]
Thus $H^r(Z,\Q)$ is pure of weight $r$. A holomorphic pullback
respects $F$ because it preserves the degree of forms, and
$\overline F$ because it is rational on cohomology. It therefore
respects the decomposition.

In Deligne's indexing a Hodge complex of weight $m$ has differential
strict for $F$ on the complex side and cohomology pure of weight
$n+m$ in degree $n$. A mixed Hodge complex requires this condition
on each $\Gr_m^P$, using the filtered comparison to identify the
rational structure. For a cohomological mixed Hodge complex of
sheaves we test the condition on the derived global sections of
the graded pieces \cite[\S\S8.1.1--8.1.6]{DIII}.

\begin{theorem}[The logarithmic mixed Hodge complex]\label{thm:log-mhc}
The diagram $\mathcal K(M,D)$ is a rational cohomological mixed Hodge
complex, and $K(M,D)$ is a rational mixed Hodge complex.
The resulting mixed Hodge structure on $H^n(U,\Q)$ has filtrations
\begin{align}
 W_wH^n(U,\Q)
 &=\im\bigl(H^n(P_{w-n}K_{\Q})\longrightarrow H^n(K_{\Q})\bigr),
 \label{eq:cohomological-weight}\\
 F^pH^n(U,\C)
 &=\im\bigl(\HH^n(M,F^pL_M)\longrightarrow H^n(U,\C)\bigr).
 \label{eq:cohomological-hodge}
\end{align}
Its pole spectral sequence is
\begin{equation}\label{eq:log-weight-ss}
 E_1^{-m,q}=H^{q-2m}(D^{[m]},\Q)(-m)
 \quad\Longrightarrow\quad H^{q-m}(U,\Q).
\end{equation}
In column $-m$ we use $(-1)^m$ times the ordered residue.
Then $d_1$ is the alternating sum of the Gysin maps, with
sign $(-1)^{k-1}$ for omission of the $k$th branch.
The sequence degenerates at $E_2$, with
\begin{equation}\label{eq:weight-e2}
 \Gr_w^W H^n(U,\Q)\simeq E_2^{n-w,w}.
\end{equation}
The Hodge spectral sequence
\begin{equation}\label{eq:hodge-e1}
 {}_FE_1^{p,q}=H^q(M,\Omega_M^p(\log D))
 \quad\Longrightarrow\quad H^{p+q}(U,\C)
\end{equation}
degenerates at $E_1$.
\end{theorem}

\Needspace{7\baselineskip}
\begin{proof}
By \eqref{eq:global-residue} we have
\[
 H^n(\Gr_m^P K(M,D))
 \simeq H^{n-m}(D^{[m]},\Q)(-m).
\]
The weight on the right is $(n-m)+2m=n+m$, the first summand
coming from the stratum and the second from the Tate twist.
By Proposition~\ref{prop:log-residue} the filtration $F$ on the
graded complex is the degree filtration on the strata shifted
by $m$. Fujiki's degeneration at $E_1$ for this filtration says
precisely that the differential is strict for $F$.

This verifies the Hodge complex condition on each graded piece.
With the filtered comparison and finiteness proved above it gives
the assertion for the sheaves and their global sections.
Deligne's mixed Hodge theorem
\cite[Proposition~8.1.7 and Scholie~8.1.9]{DIII} gives
\eqref{eq:cohomological-weight} and \eqref{eq:cohomological-hodge}
and the degeneration of \eqref{eq:hodge-e1}.

Set $n=q-m$ in the residue calculation at the start of the proof.
Then $E_1^{-m,q}=H^{q-m}(\Gr_m^P K)$ is pure of weight $q$ all
along the row. To compute $d_1$ consider the connecting morphism for
$P_m/P_{m-2}$. Let $|I|=m$ and $|J|=m-1$. Write $\C_{D_I}$ for
the constant sheaf on $D_I$ extended by zero to $M$. By the
shifts in the residue formula the component from $I$ to $J$
belongs, on forgetting the twists, to
\[
 \operatorname{Ext}^2_M(\C_{D_I},\C_{D_J})
   \simeq H^2_{D_I\cap D_J}(D_J,\C).
\]
Indeed, $\Hom_M(\C_{D_I},\mathcal F)=\Gamma_{D_I}(M,\mathcal F)$.
Taking right derived functors and evaluating at $\mathcal F=\C_{D_J}$
gives the displayed identification. The intersection, if nonempty,
has complex codimension
$|I\setminus J|$ in $D_J$. By the Thom isomorphism the group
vanishes unless $J\subset I$, in which case it is $H^0(D_I,\C)$.
Thus $d_1$ removes one branch at a time. At a general point
$x$ of each component of $D_I$ take a small disk $\Delta$
in $D_J$ transverse to $D_I$. The class restricts to
$H^2_{\{x\}}(\Delta,\C)$. The coefficient of the Gysin map is
the integral of its image in $H_c^2(\Delta,\C)$, with the
complex orientation.

First take a single branch. Work in the bifiltered Dolbeault
resolution of the logarithmic complex \cite[\S3.2.3(b)]{DII}.
On a normal disk of radius $R$ let $\chi$ be a smooth radial function equal
to one near the origin and zero near the rim. Lifting the
residue by $\chi\,dz/(2\pi i z)$ gives
\[
 \int_{\lvert z\rvert<R}d\chi\wedge\frac{dz}{2\pi i z}
   =\int_0^R\chi'(r)\,dr=-1.
\]
With $d_1[x]=[d\widetilde x]$ the circle class of period one
therefore goes to the negative of the positive Thom class.

Now write $I=(i_1,\ldots,i_m)$ in increasing order and omit
$i_k$. Moving $i_k$ to the last place contributes $(-1)^{m-k}$.
After taking the other $m-1$ residues the differential has the
sign $(-1)^{m-1}$ of the shift. The disk calculation gives the
remaining factor, so the coefficient is
\[
 (-1)^{m-k}(-1)^{m-1}(-1)=(-1)^k.
\]
To write the Gysin rows we multiply the ordered residue in column
$-m$ by $(-1)^m$. Adjacent columns acquire opposite signs, so the
coefficient becomes $(-1)^{k-1}$. A single branch thus gives the
positive Gysin map.

By Deligne's theorem the differentials respect the Hodge
filtration. Thus $d_1$ is strict and the cohomology of the row
is again pure of weight $q$. For $r\geq2$ the map
\[
 d_r:E_r^{-m,q}\longrightarrow E_r^{-m+r,q-r+1}
\]
preserves $F$ and $\overline F$. At $r=2$ a summand of type
$(a,b)$ in the source must therefore go into
$F^a\cap\overline{F^b}$ in the target. This is zero, since
$a+b=q$ and the target has weight $q-1$. The same argument
applies inductively to each later differential, so $E_2=E_\infty$.
Putting $m=w-n$ identifies its term in bidegree $(n-w,w)$ with
$\Gr_w^W H^n(U,\Q)$.
\end{proof}

Purity on the compact strata is precisely what allows Fujiki to
extend Deligne's construction to class $\cC$
\cite[\S1.4 and Proposition~1.4.1]{F80}.

\subsection{Pullback and boundary multiplicities}

Blow up a point of a smooth boundary curve. A local equation of
the curve pulls back to a product of equations for its strict
transform and the exceptional curve, up to a unit. Thus a single
logarithmic differential can have residues on both curves. More
generally each factor contributes with its multiplicity.

Let $h:(M,D)\to(N,B)$ be a holomorphic map of good pairs with
$h^{-1}(B)\subseteq D$, and let $f:U\to V=N\setminus B$ be its
restriction.

\begin{proposition}\label{prop:log-pullback}
Pullback defines a morphism
\[
 h^*:K(N,B)\longrightarrow K(M,D)
\]
of mixed Hodge comparison diagrams, functorially in $h$.
On cochains $h^*$ preserves $P$ and, over $\C$, $F$. On rational
cohomology it induces the ordinary pullback
$f^*:H^n(V,\Q)\to H^n(U,\Q)$, a morphism of mixed Hodge structures.
\end{proposition}

\begin{proof}
Write $j_U:U\hookrightarrow M$ and $j_V:V\hookrightarrow N$.
The rational sheaf map is
\begin{equation}\label{eq:rational-pullback}
 h^{-1}Rj_{V*}\Q_V\longrightarrow Rj_{U*}\Q_U.
\end{equation}
By adjunction it corresponds to
\[
 j_U^{-1}h^{-1}Rj_{V*}\Q_V
 =f^{-1}j_V^{-1}Rj_{V*}\Q_V\simeq\Q_U.
\]
We need only $h(U)\subseteq V$, even if some points of $D$
also go into $V$. Inverse image of sheaves of vector spaces
is exact and so commutes with canonical truncation. Thus the
map respects $P$.

For forms, take local equations $z_1\cdots z_r=0$ for $D$ at a
point of $M$ and $y_1\cdots y_t=0$ for $B$ at its image. Each
$h^*y_i$ is nonzero on $U$, so its divisor is supported on the
branches of $D$. The regular local ring of the smooth source is
factorial, and consequently
\begin{equation}\label{eq:boundary-exponents}
 h^*y_i=u_i\prod_{j=1}^r z_j^{a_{ij}},
 \qquad a_{ij}\in\Z_{\geq0},\qquad u_i\text{ a holomorphic unit}.
\end{equation}
Taking logarithmic differentials gives
\begin{equation}\label{eq:log-pullback-formula}
 h^*(d\log y_i)=d\log u_i+\sum_{j=1}^r a_{ij}\,d\log z_j.
\end{equation}
The unit contributes a regular form. Pullback therefore preserves
form degree and cannot increase the number of logarithmic factors.
It commutes with the differential, giving
\[
 h^{-1}(L_N,P,F)\longrightarrow(L_M,P,F).
\]
On $U$ this is the usual de Rham pullback. By adjunction we may write the map of sheaf complexes either on $M$
or on $N$.
\begin{equation}\label{eq:sheaf-pair-pullback}
 h^{-1}\mathcal K(N,B)\longrightarrow\mathcal K(M,D),
 \qquad
 \mathcal K(N,B)\longrightarrow Rh_*\mathcal K(M,D).
\end{equation}

It remains to realize \eqref{eq:sheaf-pair-pullback} functorially
on cochains. For a sheaf $\mathcal B$ on $N$ the natural map
\[
 h^{-1}T_N\mathcal B\longrightarrow T_M h^{-1}\mathcal B
\]
takes a local family $(s_y)$ to $(s_{h(x)})_x$, since
$(h^{-1}\mathcal B)_x=\mathcal B_{h(x)}$. This rule commutes
with insertion of germs and evaluation at a point, hence with the
cofaces and codegeneracies of the Godement resolution. Iteration
gives maps in all resolution degrees which compose by substitution
of indices.

On the open parts we must also restrict along
$U\subseteq h^{-1}(V)$. For a sheaf complex $\mathcal E$ on $V$
this gives
\[
 h^{-1}j_{V*}G_V(\mathcal E)
 \longrightarrow j_{U*}f^{-1}G_V(\mathcal E)
 \longrightarrow j_{U*}G_U(f^{-1}\mathcal E).
\]
For $\mathcal E=\Q_V$ this represents \eqref{eq:rational-pullback}.
For $\mathcal E=\Omega_V^\bullet$ we follow it by pullback of
forms. The augmentations, changes of coefficients and canonical
truncations commute with these maps. Repeating the construction
for $h$ on the compact spaces and taking sections gives a
commuting map of the full comparison diagram, with identity
and composition laws on cochains. On rational cohomology we
get $f^*$, a morphism of mixed Hodge structures by
Theorem~\ref{thm:log-mhc} and functoriality of the filtrations.
\end{proof}

The only condition on the boundary was $h^{-1}(B)\subseteq D$.
Neither $h$ nor its restriction to the open part need be surjective.

For one branch the coefficient of a residue is an entry of
$A=(a_{ij})$. For $m$ branches it is a minor. Let $I$ and $J$
index $m$ target and $m$ source branches respectively, both in
increasing order. If $\omega$ is a local section of $P_mL_N$, then
\begin{equation}\label{eq:residue-minors}
 \Res_J(h^*\omega)=
 \sum_{\substack{|I|=m\\\det A_{I,J}\ne0}}
 \det(A_{I,J})\,
 (h|_{D_J})^*\Res_I(\omega).
\end{equation}
For each nonzero minor every selected row has a positive entry
in the selected columns, so $h$ takes $D_J$ into $B_I$ and the
pullback on the right is defined. The determinant is the
coefficient of $d\log z_J$ on expanding the wedge in
\eqref{eq:log-pullback-formula} modulo $P_{m-1}$, where all
terms involving a $d\log u_i$ disappear.

The normal circles also explain the minors. The $j$th circle winds
$a_{ij}$ times round the $i$th target branch. The units contribute
no winding, since each has a logarithm on a sufficiently small
polydisk. Taking exterior powers of the dual map gives the
coefficients in \eqref{eq:residue-minors}.

\Needspace{12\baselineskip}
\subsection{The first weights}

When $D$ is empty only $\Gr_0^P$ contributes, so $H^n(M,\Q)$ has
weight $n$. To see how a boundary can contribute a higher weight,
take one factor $\C^*=\PP^1\setminus\{0,\infty\}$ of $T_*$. The
two points have the same class in $\PP^1$, so the Gysin row
of weight two is
\[
 \Q(-1)^{\oplus2}\xrightarrow{\ (a,b)\mapsto a+b\ }\Q(-1).
\]
The kernel over $\C$ is spanned by $(1,-1)$. These are the
residues of $dz/z$ before the common change of sign. Thus
$H^1(\C^*,\Q)=\Q(-1)$ lies in pole
level $1$ and weight $2$. K\"unneth recovers the torus column
of Proposition~\ref{prop:elliptic-hodge}. Our differential on
$T_*$ gives the two pairs of periods $(\omega_i,-\omega_i)$.

In total degree $n$, the summand $H^{n-m}(D^{[m]},\Q)(-m)$
of the first page vanishes unless $0\leq m\leq n$.
Its weight is $n+m$, so
\begin{equation}\label{eq:smooth-weight-bounds}
 W_{n-1}H^n(U,\Q)=0,\qquad W_{2n}H^n(U,\Q)=H^n(U,\Q).
\end{equation}
A class of type $(a,b)$ on the stratum has $a+b=n-m$ and
$0\leq a,b\leq d-m$. After twisting, its type is $(a+m,b+m)$.
Since the $E_2$ terms are Hodge subquotients of the $E_1$ terms, this gives
\begin{equation}\label{eq:smooth-hodge-bounds}
 \Gr_F^p\Gr_{p+q}^W H^n(U,\C)\ne0
 \quad\Longrightarrow\quad
 \begin{cases}
 0\leq p,q\leq\min(n,d),\\
 n\leq p+q\leq2n.
 \end{cases}
\end{equation}
The classes of lowest possible weight in $H^n(U,\Q)$ are precisely
those which extend to $M$. The complement in a normal polydisk is
connected, so
$j_*\Q_U=\Q_M$ and $P_0A_{M,\Q}\simeq\Q_M[0]$. Putting $w=n$ in
\eqref{eq:cohomological-weight} gives
\begin{equation}\label{eq:compact-image-weight}
 W_nH^n(U,\Q)=
 \im\bigl(H^n(M,\Q)\longrightarrow H^n(U,\Q)\bigr).
\end{equation}
In total degree one the two terms on $E_1$ are $H^1(M,\Q)$
and $H^0(D^{[1]},\Q)(-1)$. No differential enters the latter,
so $H^1(U,\Q)/W_1$ embeds in it. In the original residue basis,
before the change of signs in the Gysin rows, the coordinates
are the periods on the positive normal circles. A class in
$H^1(U,\Q)$ thus belongs to $W_1$ precisely when all its periods
around the boundary components vanish.

A single blow-up can enlarge the kernel of restriction. Why is the
image independent of the compactification once we fix the structure
at infinity?

\subsection{Blowing up a point on the boundary}\label{sec:boundary-blowup}

Return to the line $D$ at infinity in $\PP^2$. Blow up $p\in D$
and write
\[
 q:\widetilde M=\operatorname{Bl}_p\PP^2\longrightarrow\PP^2,
 \qquad \widetilde D=D'\cup E.
\]
The strict transform $D'$ and the exceptional curve $E$ are
projective lines meeting transversely at one point. The map $q$
restricts to the identity on the common complement $\mathbb A^2$.

Put $h=q^*c_1(\mathcal O_{\PP^2}(1))$ and $e=[E]$. Then
\[
 H^2(\widetilde M,\Q)=\Q h\oplus\Q e\simeq\Q(-1)^{\oplus2},
 \qquad [D']=h-e.
\]
By excision removing $p$ from $\PP^2$ leaves $H^2$ unchanged.
Removing $E$ from $\widetilde M$ gives this same punctured
projective plane, and the Gysin sequence contains
\[
 H^0(E,\Q)(-1)\longrightarrow H^2(\widetilde M,\Q)
 \longrightarrow H^2(\PP^2\setminus\{p\},\Q)
 \longrightarrow H^1(E,\Q)(-1)=0.
\]
The first map sends $1$ to $e$, which is nonzero since its
restriction to $E$ is $c_1(\mathcal O_E(-1))$, of degree $-1$.
As $h$ restricts to a generator on the complement, these two
divisor classes form a basis of type $(1,1)$. The relation
$[D']=h-e$ follows on taking classes in $q^*D=D'+E$. The
blow-up is compact and connected, and the same Gysin sequence
gives $H^1=0$. By duality $H^3=0$ and $H^4=\Q(-2)$.

In the pole-zero column, \eqref{eq:global-residue} now gives
\begin{equation}\label{eq:blowup-raw-pole}
 H^2(\Gr_0^P K(\PP^2,D))=\Q(-1),\qquad
 H^2(\Gr_0^P K(\widetilde M,\widetilde D))=\Q(-1)^{\oplus2}.
\end{equation}
The image of pullback is $\Q h$. Thus $q^*$ fails to be a
$P$-filtered quasi-isomorphism already in column zero.

The constants on $E$ occur in column $-1$ and the new intersection
$D'\cap E$ in column $-2$. Here are all the nonzero Gysin rows
on $E_1$, with column zero at the right.
\begin{center}
\renewcommand{\arraystretch}{1.3}
\begin{tabular}{@{}c c c@{}}
\toprule
Weight & $(\PP^2,D)$ & $(\widetilde M,D'\cup E)$\\
\midrule
$0$ & $\Q$ & $\Q$\\
$2$ & $\Q(-1)\longrightarrow\Q(-1)$
    & $\Q(-1)^2\longrightarrow\Q(-1)^2$\\
$4$ & $\Q(-2)\longrightarrow\Q(-2)$
    & $\Q(-2)\longrightarrow\Q(-2)^2\longrightarrow\Q(-2)$\\
\bottomrule
\end{tabular}
\end{center}

In weight two the Gysin map sends $1\in H^0(D)$ to the hyperplane class.
Upstairs, order the curves as $(D',E)$ and use the basis $(h,e)$.
The Gysin map becomes
\begin{equation}\label{eq:blowup-weight-two}
 (a,b)\longmapsto a(h-e)+be,
 \qquad
 A=\begin{pmatrix}1&0\\-1&1\end{pmatrix}.
\end{equation}
Both rows are exact. In particular $1$ on $E$ goes to $e$.
To compare the rows, pull back $1$ on $D$. By
\eqref{eq:residue-minors} this gives $(1,1)$, the multiplicities
in $q^*D=D'+E$. Its Gysin image is $h$, the pullback of the
hyperplane class, for
\[
 A\begin{pmatrix}1\\1\end{pmatrix}=\begin{pmatrix}1\\0\end{pmatrix}.
\]

In weight four the Gysin map downstairs again gives an isomorphism,
now by integration. Upstairs a third term appears, supported at the
crossing. With the branches ordered as $(D',E)$, the generator at the crossing
maps to $(-1,1)$. Choosing the opposite generator in the source gives
the row
\begin{equation}\label{eq:blowup-weight-four}
 0\longrightarrow\Q(-2)
 \xrightarrow{\ c\mapsto(c,-c)\ }\Q(-2)^2
 \xrightarrow{\ (a,b)\mapsto a+b\ }\Q(-2)
 \longrightarrow0.
\end{equation}
Both point classes go to the normalized top class of the
surface. Their difference therefore generates the kernel and
is just the image of the generator at the crossing. This proves
exactness.

Here the point class of $D$ pulls back to $(1,0)$, since
$D'\to D$ is an isomorphism and $E\to D$ is constant. On the
surfaces pullback preserves the normalized top class because
$q$ has degree one. This proves commutativity with the
weight-four differential as well.

Thus the second page in either case consists of $E_2^{0,0}=\Q$,
on which $q^*$ is the identity. The extra class $e$ in
\eqref{eq:blowup-raw-pole} has disappeared because it is the
image under $d_1$ of the generator of $H^0(E)(-1)$.

\subsection{D\'ecalage on global cochains}\label{sec:decalage}

On $E_1$ the generator $1\in H^0(E,\Q)(-1)$ has pole level $1$ and
total degree $1$. Its Gysin image $e$ has pole level $0$ and degree
$2$. In both cases the pole level plus the degree is two. To see the
cancellation in one graded piece we must use this sum in a filtration
compatible with the differential.

Let $(A^\bullet,P)$ be a cochain complex with an increasing
filtration by subcomplexes, finite in each degree. In degree $n$
the weight bound $w$ places $x$ in $P_{w-n}A^n$. In degree $n+1$
it places $dx$ in $P_{w-n-1}A^{n+1}$. Equivalently, the image of
$x$ in $\Gr^P_{w-n}A$ must be a cycle. This gives Deligne's
d\'ecalage.
\begin{equation}\label{eq:decalage-formula}
 (\Dec P)_wA^n
 =P_{w-n}A^n\cap d^{-1}\bigl(P_{w-n-1}A^{n+1}\bigr).
\end{equation}
For $x$ in this subspace, $dx$ has the required pole level in
degree $n+1$ and $d^2x=0$. Hence $\Dec P$ is a filtration by
subcomplexes, functorial in $P$-filtered maps. Its degree-$n$
cycles at level $w$ are exactly $P_{w-n}A^n\cap\ker d$, so
\begin{equation}\label{eq:decalage-on-cohomology}
 (\Dec P)_wH^n(A)
 =\im\bigl(H^n(P_{w-n}A)\longrightarrow H^n(A)\bigr).
\end{equation}
For the logarithmic complex this is the cohomological weight
filtration \eqref{eq:cohomological-weight}.

\begin{lemma}[The page shift]\label{lem:decalage-page}
With the spectral-sequence convention
$E_1^{-m,q}(A,P)=H^{q-m}(\Gr_m^P A)$, there are natural isomorphisms
\begin{equation}\label{eq:decalage-page}
 H^n(\Gr_w^{\Dec P}A)\simeq E_2^{n-w,w}(A,P).
\end{equation}
A $P$-filtered cochain map is a $\Dec P$-filtered quasi-isomorphism
if and only if it induces an isomorphism on $E_2(A,P)$.
\end{lemma}

\begin{proof}
Put $m=w-n$ and write
\[
 Z_r^{m,n}=
 \{x\in P_mA^n:dx\in P_{m-r}A^{n+1}\}.
\]
Then $(\Dec P)_wA^n=Z_1^{m,n}$. For $x$ to represent a cycle
modulo level $w-1$, its differential must drop one level
further, so $x\in Z_2^{m,n}$. Dividing out by level $w-1$ and
by the differentials from degree $n-1$ at level $w$ gives
\[
 H^n(\Gr_w^{\Dec P}A)
 =\frac{Z_2^{m,n}}
 {Z_1^{m-1,n}+dZ_1^{m+1,n-1}}.
\]
Every element of $Z_2^{m,n}$ represents a $d_1$-cycle on $E_1$,
and every $d_1$-cycle arises this way. For if $x$ represents
such a cycle, the image of $dx$ in $\Gr_{m-1}^P$ is exact,
and we need only subtract from $x$ a cochain in $P_{m-1}A^n$
whose differential gives that image.
The representatives in $Z_2^{m,n}$ which belong to $P_{m-1}A^n$
form $Z_1^{m-1,n}$. The $d_1$-boundaries are represented by
$dZ_1^{m+1,n-1}$, which already contains the ordinary graded
boundaries $dP_mA^{n-1}$. Thus the same quotient computes
$E_2^{-m,n+m}(A,P)$. The identification commutes with filtered
cochain maps, proving both assertions.
\end{proof}

We apply Deligne's page shift
\cite[\S1.3.3 and Proposition~1.3.4]{DII} after taking derived
global sections in \eqref{eq:global-log-models}. Thus $n$ in
\eqref{eq:decalage-formula} includes the resolution degree.

In the terminology of \cite[Definition~2.10]{CG}, a map inducing
a quasi-isomorphism of $(E_1,d_1)$ is an
\emph{$E_1$-quasi-isomorphism}. Pullback under the boundary
blow-up is an $E_1$-quasi-isomorphism for $P$, hence a filtered
quasi-isomorphism for $\Dec P$.

\subsection{Comparison of good compactifications}\label{sec:log-comparison}

The row cohomology of $E_1$ gives the graded pieces for the weight
filtration on $H^*(U,\Q)$. We can therefore compare the $E_2$ pages
by strictness on a common good refinement, without factoring the
modifications into blow-ups.

Let $q:(T,B)\to(M,D)$ be a \emph{boundary modification}, a proper
modification satisfying $q^{-1}(U)=T\setminus B$ and restricting
to the identity on the common open part $U$.
Proposition~\ref{prop:log-pullback} gives the comparison
\[
 q^*:K(M,D)\longrightarrow K(T,B).
\]

\begin{proposition}[Boundary comparison]\label{prop:boundary-comparison}
The map $q^*$ is a rational quasi-isomorphism and identifies
the mixed Hodge structures on $H^n(U,\Q)$. On global cochains it
is an $F$-filtered quasi-isomorphism on the complex side and a
$\Dec P$-filtered quasi-isomorphism on both sides. It identifies
the pole spectral sequences from $E_2$ onward.
\end{proposition}

\begin{proof}
On the rational complexes $q^*$ represents the identity of
$R\Gamma(U,\Q)$ and is therefore a quasi-isomorphism. The
identity of $H^n(U,\Q)$ is thus a morphism from the first mixed
Hodge structure to the second by Proposition~\ref{prop:log-pullback}.
By strictness for $W$ and $F$ its inverse too preserves both
filtrations \cite[Theorem~2.3.5 and \S2.3.8]{DII}.

To go back to cochains we use the two degenerations of
Theorem~\ref{thm:log-mhc}. For either compactification we have
natural identifications
\[
 \begin{aligned}
 H^n(\Gr_F^p K_{\C})&\simeq\Gr_F^p H^n(U,\C),\\
 H^n(\Gr_w^{\Dec P}K_{\Q})&\simeq E_2^{n-w,w}(K_{\Q},P)
                   \simeq\Gr_w^W H^n(U,\Q).
 \end{aligned}
\]
The second line uses Lemma~\ref{lem:decalage-page} and holds
also over $\C$. Since $q^*$ identifies the right sides for the
two compactifications, it identifies the left sides as well.
The isomorphism on $E_2$ persists on every later page.
\end{proof}

The only property of $q$ we used, once we had a morphism of
mixed Hodge complexes, was that it gave a quasi-isomorphism of
the underlying rational complexes. The proof therefore applies
to every such morphism. We invert them to pass from
compactifications to open spaces.

Let $\MHC^{+,\mathrm{bc}}$ be the category of bounded-below
rational mixed Hodge comparison diagrams with filtrations finite
in each degree and bounded finite-dimensional cohomology.
We keep a fixed shape for the zigzag of filtered comparison
quasi-isomorphisms, as in the construction of $K(M,D)$, and
take commuting maps of the full diagrams as morphisms. Let
$\mathcal Q$ consist of the morphisms that are quasi-isomorphisms
on the underlying rational complexes. Set
\begin{equation}\label{eq:localized-mhc}
 \DHdg^{+,\mathrm{bc}}
 =\MHC^{+,\mathrm{bc}}[\mathcal Q^{-1}].
\end{equation}
By the comparison arrows, each morphism in $\mathcal Q$ is a
quasi-isomorphism on every underlying complex. These weak
equivalences agree with those of Cirici--Guill\'en
\cite[Lemma~4.6]{CG}. In particular, pullback by every boundary
modification becomes invertible in \eqref{eq:localized-mhc}.

Deligne uses d\'ecalage to compare compactifications
\cite[Remark~8.1.16]{DIII}. Here we apply it to the global
cochains, after using purity on the compact strata.

\subsection{The intrinsic smooth realization}\label{sec:smooth-realization}

A definable holomorphic map of open spaces need not extend to
the chosen compactifications. After a modification of the chosen compactification of the source
along its boundary, the map extends. We then invert the pullback by
this modification in \eqref{eq:localized-mhc}. Write $\A_{\R,\mathrm{sm}}^{\cC}$ for
the full subcategory of smooth objects of $\A_{\R}^{\cC}$.

\begin{theorem}[The smooth logarithmic functor]\label{thm:smooth-log-functor}
Choosing a good compactification for each smooth object gives a
contravariant functor
\begin{equation}\label{eq:smooth-log-functor}
 K_{\mathrm{sm}}:
 (\A_{\R,\mathrm{sm}}^{\cC})^{\mathrm{op}}
 \longrightarrow\DHdg^{+,\mathrm{bc}},
 \qquad U\longmapsto K(M,D).
\end{equation}
Different choices are related by canonical natural isomorphisms
that satisfy the cocycle identity. The rational realization is
naturally $R\Gamma(U,\Q)$ with ordinary pullback. Its cohomology
carries the filtrations
\eqref{eq:cohomological-weight}--\eqref{eq:cohomological-hodge},
and agrees with Fujiki's mixed Hodge structure on the corresponding
meromorphic space.
\end{theorem}

\begin{proof}
Choose two good compactifications $(M_i,D_i)$ of $U$.
By Proposition~\ref{prop:good} a third good pair $(T,B)$ dominates
both by boundary modifications $q_i:(T,B)\to(M_i,D_i)$.
Proposition~\ref{prop:boundary-comparison} allows us to set
\begin{equation}\label{eq:smooth-common-comparison}
 c_{12}=(q_2^*)^{-1}q_1^*:
 K(M_1,D_1)\xrightarrow{\ \sim\ }K(M_2,D_2).
\end{equation}
A refinement of $(T,B)$ multiplies both pullbacks on the left
by the same invertible factor, which cancels. This proves
independence of $(T,B)$, since any two dominations admit a
common good refinement. The two maps from the refinement to
each $M_i$ agree on the dense open set $U$ and hence everywhere,
the source being reduced. Taking a single refinement of three
compactifications gives $c_{23}c_{12}=c_{13}$ by the same
cancellation, and $c_{11}=\id$.

For a definable holomorphic map $f:U\to V$ we use its graph.
Taking the closure in the product of the chosen compactifications
and resolving it without changing $U$ gives, by
Propositions~\ref{prop:graph} and~\ref{prop:good}, a diagram of
good pairs
\begin{equation}\label{eq:smooth-graph-roof}
 (M,D)\xleftarrow{\ q\ }(T,B)\xrightarrow{\ g\ }(N,C),
 \qquad q|_U=\id_U,\quad g|_U=f.
\end{equation}
The left map is a boundary modification and $g^{-1}(C)\subseteq B$,
so both maps induce the pullbacks of
Proposition~\ref{prop:log-pullback}. Set
\begin{equation}\label{eq:smooth-map}
 K_{\mathrm{sm}}(f)=(q^*)^{-1}g^*.
\end{equation}
The same cancellation applies to two resolutions of the graph,
for on a common good refinement the maps to $M$ agree by
density, as do the maps to $N$. It also allows us to change the
compactification of the source by taking a further common
refinement. For target compactifications $N_1,N_2$, choose a
common good refinement $p_i:N'\to N_i$. Resolve the closure of
the graph of $f$ in $M\times N'$, obtaining $q:T\to M$ and
$g:T\to N'$. The two roofs are $(q,p_1g)$ and $(q,p_2g)$.
Thus \eqref{eq:smooth-map} commutes with the comparisons
$c_{12}$.

It remains to see that resolving the graph of a composite has
the same effect as resolving the two graphs separately. Represent
$f:U\to V$ and $k:V\to W$ by
\[
 M\xleftarrow{q}T\xrightarrow{g}N,
 \qquad N\xleftarrow{r}S\xrightarrow{\ell}L.
\]
Over $U\subset T$ the projection $T\times_N S\to T$ is an
isomorphism, since $g(U)\subseteq V$ and $r^{-1}(V)=V$ by
Lemma~\ref{lem:denominator}. We need only the reduced closure
of this copy of $U$ in the fiber product. Resolving it without
changing $U$ gives maps $a:R\to T$ and $b:R\to S$ with $ga=rb$
and $a$ a boundary modification. All the spaces remain in class
$\cC$ by Propositions~\ref{prop:classC} and~\ref{prop:good}.
Consequently $M\xleftarrow{qa}R\xrightarrow{\ell b}L$ represents
$k\circ f$, and $a^*g^*=b^*r^*$ gives
\begin{align*}
 K_{\mathrm{sm}}(f)K_{\mathrm{sm}}(k)
 &=(q^*)^{-1}g^*(r^*)^{-1}\ell^*\\
 &=(q^*)^{-1}(a^*)^{-1}b^*\ell^*\\
 &=((qa)^*)^{-1}(\ell b)^*
 =K_{\mathrm{sm}}(k\circ f).
\end{align*}
The diagonal graph gives the identity. This proves functoriality
and the naturality of the comparisons.

On $R\Gamma(U,\Q)$ the denominator $q^*$ in
\eqref{eq:smooth-map} acts by the identity, so the roof realizes
ordinary pullback. The graph comparison identifies the witnesses
of $U$ as representatives of a single meromorphic compactification
class. On a good representative Fujiki applies Deligne's
construction with exactly the logarithmic complex, residue twists
and compact Hodge structures of Theorem~\ref{thm:log-mhc}
\cite[\S1.4 and Proposition~1.4.1]{F80}. Thus the filtrations
and their pullbacks agree with Fujiki's.
\end{proof}

\Needspace{12\baselineskip}
\subsection{The lowest weight and the compactification}

Blowing up a point on the line at infinity enlarged the kernel of
restriction in degree two. For a fixed structure at infinity the
image in each degree is the same for all good compactifications.
By Theorem~\ref{thm:smooth-log-functor} the identity of
$H^n(U,\Q)$ identifies the weight filtrations for any two good
compactifications, and by \eqref{eq:compact-image-weight} the
image in either case is $W_n$.

Here we may even drop the normal crossings condition. For every
smooth compact class-$\cC$ witness $M$, possibly with singular
boundary,
\[
 W_nH^n(U,\Q)=
 \im\bigl(H^n(M,\Q)\longrightarrow H^n(U,\Q)\bigr).
\]
Take a good modification $q:T\to M$ over the identity of $U$
by Proposition~\ref{prop:good}. A class which extends to $M$
extends by pullback to $T$. To go the other way we use the
degree-preserving pushforward $q_*$ defined by Poincar\'e
duality. If $\alpha\in H^n(T,\Q)$, then
$(q_*\alpha)|_U=\alpha|_U$. To check this, pair both sides with
a compactly supported class of complementary degree on $U$.
Its extension by zero to $M$ pulls back to its extension by
zero to $T$, so the pairings agree. This proves equality of
the images.

Both this description of $W_n$ and the bounds
\eqref{eq:smooth-weight-bounds} and \eqref{eq:smooth-hodge-bounds}
use a compact witness of class $\cC$. The disk of Section~\ref{sec:pairs} shows that definability alone
does not ensure the existence of a compact witness. Serre's example
shows that, when one exists, the underlying complex manifold need not
determine the weights.
The class of the differential in Section~\ref{sec:elliptic}
has weight one for the ruled surface $S$ and weight two for
$S_0$. On $\A_{\R,\mathrm{sm}}^{\cC}$ the graph comparison fixes
the structure at infinity, and
Theorem~\ref{thm:smooth-log-functor} realizes Fujiki's functor
\cite[\S1.2 and Proposition~1.4.1]{F80}.

For smooth $U$ we could confine the modifications to the boundary.
Resolving a singular $U$ changes the open space itself, so we must
also account for the exceptional locus and its image. In
Section~\ref{sec:descent} we compactify the whole diagram.

\section{Singular descent and finite comparisons}\label{sec:descent}

Identify two distinct points $a,b$ of $\PP^1$ to form a curve
$C$ with one node. A path from $b$ to $a$ becomes a loop generating
$H_1(C,\Q)$. The dual class in $H^1(C,\Q)$ pulls back to zero on the normalization
$\nu:\PP^1\to C$. To find it, compare the two projections of
$\PP^1\times_C\PP^1$.

Besides the diagonal, $\PP^1\times_C\PP^1$ has just two points,
$(a,b)$ and $(b,a)$, both isolated. Give them the values $1$ and
$-1$, respectively, and put zero on the diagonal. In the complex of
the normalization and its iterated fiber products this function is a
cocycle. Its class spans $H^1(C,\Q)$ and has weight zero
(Section~\ref{sec:simple-weights}).

Here all the iterated fiber products are smooth. In general even the
fiber product of a resolution with itself may be singular. We resolve
it, then resolve the spaces of compatible faces in higher degrees. In
Sections~\ref{sec:diagram-compactifications}--\ref{sec:open-hypercovers}
we do this simultaneously for all the objects and arrows of
a finite inverse diagram. On the open parts we obtain proper
hypercovers by smooth spaces.

We call the total complex of the logarithmic cochains of a
hypercover its \emph{simple}. To compare the simples of two
hypercovers of $X$ we take a common refinement. Two maps from
this refinement to the same hypercover become simplicially
homotopic on a further refinement. Their pullbacks therefore
agree after localization
(Sections~\ref{sec:log-simple}--\ref{sec:simplicial-filtrations}).

For relative cohomology we take the mapping fibers of restriction
maps. In Sections~\ref{sec:relative-complexes}--\ref{sec:three-realizations}
we use these fibers to compute cohomology with compact supports
and construct the exterior products.

Even for the nodal curve $C$, the iterated fiber products have
isolated points in every positive simplicial degree. To
obtain bounded models we pass to finite cubes and truncate all the
complexes in a diagram at a common bound
(Sections~\ref{sec:finite-cubes}--\ref{sec:bc-finite-descent}).

The following table gives our conventions for the filtrations
and the three categories of complexes.

\begin{center}
\small
\renewcommand{\arraystretch}{1.15}
\begin{tabular}{@{}l@{\hspace{1.3em}}p{.77\linewidth}@{}}
\toprule
$P,\ L$ & The pole filtration $P$ gives the raw filtration $L$
on the simple. In simplicial degree $p$, $L_r=P_{r+p}$.
In a fiber $A^n\oplus B^{n-1}$ the levels are $r$ and $r+1$.\\
$F$ & The decreasing Hodge filtration has no shift in either construction.\\
$\Dec L,\ W$ & On global cochains d\'ecalage takes the $E_2$ page
of $L$ to the $E_1$ page of $\Dec L$, up to reindexing.
On $H^n$, $L_{w-n}$ induces $W_w$.\\
\midrule
$\DHdg^{+,\mathrm{bc}}$ & Mixed Hodge complexes bounded below, with cohomology of
finite total dimension.\\
$\DHdg^b$ & The complexes themselves are bounded in degree.
Individual cochain spaces may be infinite-dimensional.\\
$\DHdg^b(J)$ & Commuting diagrams of bounded complexes, with
$J=I^{\mathrm{op}}$ for a geometric diagram of shape $I$.\\
\bottomrule
\end{tabular}
\end{center}
All three categories are localizations at rational quasi-isomorphisms.
For $\DHdg^b(J)$ we form commuting diagrams first, then invert
the maps that are rational quasi-isomorphisms at every vertex.

We follow Deligne's simplicial construction \cite[\S6.2]{DIII}.
Throughout this section we take fiber products and analytic limits
with their reduced structures and respect the given definable
structures on the open parts.

\subsection{Simultaneous compactifications}\label{sec:diagram-compactifications}

We first compactify a diagram of two maps with a common source.
Choose compact witnesses for both targets and any compact witness for
the source. Take the
closure of the graph of the pair of maps in the product of the
three witnesses. The same procedure, working back from the targets,
applies to a finite chain, a commutative square or a finite cube.
More generally, we call a category a \emph{finite inverse
category} if it has finitely many objects and arrows and is equipped
with a degree in $\mathbb N$ on its objects which decreases strictly
along nonidentity arrows. Parallel arrows and relations between
composites are allowed.

\begin{proposition}[Compactifying a finite diagram]\label{prop:diagram-compactification}
Let $X:I\to\A_{\R}^{\cC}$ be a finite inverse diagram. There is a
diagram of compact class-$\cC$ witnesses
$(\overline X_i,B_i)$ whose open diagram is $X$. Its arrows extend
the given maps and satisfy every relation in $I$.
If the $X_i$ are smooth, the witnesses may all be chosen good.
Given finitely many compact witness diagrams of $X$, we can choose
the new diagram to dominate them all by maps inducing the identity
on every $X_i$.
\end{proposition}

\begin{proof}
Choose compact witnesses $\overline X_i^0$ and take the objects
in order of increasing degree. At $i$ we already have witnesses
$\overline X_j$ at the targets of all outgoing nonidentity arrows.
Let $\overline X_i$ be the reduced closure of the image of the
simultaneous graph map
\begin{equation}\label{eq:simultaneous-graph}
 X_i\longrightarrow
 \overline X_i^0\times
 \prod_{\substack{a:i\to j\\a\ne\id}}\overline X_j,
 \qquad x\longmapsto\bigl(x,(X(a)(x))_a\bigr).
\end{equation}
The closure is compact analytic by Lemma~\ref{lem:closure}.
The graph is already closed over $X_i$ in the first factor, so
the first projection recovers $X_i$ there, as in
Proposition~\ref{prop:graph}. The projection indexed by $a:i\to j$
extends $X(a)$. For a further nonidentity arrow $b:j\to k$ the
map to $\overline X_k$ by way of $\overline X_j$ agrees on $X_i$
with the projection indexed by $ba$, and hence everywhere since
$X_i$ is dense, the closure reduced and $\overline X_k$ separated.
This proves all the relations between parallel composites.

When $X_i$ is smooth we may at this stage resolve the closure and
principalize its boundary. By Proposition~\ref{prop:good} we then
have a good witness, unchanged over $X_i$, and precomposition with
the resolution preserves all the relations.

To dominate several given diagrams we need only use all their
witnesses at $i$ in place of the first factor in
\eqref{eq:simultaneous-graph}, keeping the common witnesses already
constructed at the targets. The projections to the given witnesses
at $i$ are proper and induce the identity on $X_i$. As before they
commute with the given arrows because they do so on $X_i$.

Each closure is a closed analytic subspace of a finite product of
compact class-$\cC$ spaces. The subsequent projective modifications
remain in that class by Section~\ref{sec:pairs} and
\cite[\S1.1(1)--(3)]{F80}. Compact analytic maps are definable in
the fixed structure, and every open identification above is the
prescribed one.
\end{proof}

The face maps of a simplicial space lower degree, as required for
this construction. For the degeneracies, which raise degree, we
shall include in each term copies of summands already constructed.

\subsection{Matching spaces and boundary components}\label{sec:matching-boundary}

Given an augmented simplicial analytic space $T_\bullet\to Y$, the
terms through degree $n-1$ suffice to describe the space of possible
boundaries of an $n$-simplex, called the \emph{matching space}
\begin{equation}\label{eq:geometric-matching}
 \mathrm M_0(T/Y)=Y,\qquad
 \mathrm M_n(T/Y)=
 \bigl(\operatorname{cosk}^{Y}_{n-1}
       \operatorname{sk}_{n-1}T\bigr)_n\quad(n\geq1).
\end{equation}
This is a finite analytic limit over $Y$. Its points specify faces
which agree on their intersections. Thus
\[
 \mathrm M_1(T/Y)=T_0\times_YT_0,
\]
and $\mathrm M_2(T/Y)$ consists of triples $(t_0,t_1,t_2)\in T_1^3$
satisfying $d_i t_j=d_{j-1}t_i$ for $i<j$, with their common
augmentation. A \emph{proper hypercover} is an augmentation for which
every map $T_n\to\mathrm M_n(T/Y)$ is proper and surjective,
including $T_0\to Y$.

A matching space may have whole components over the boundary.
We therefore allow a \emph{generalized good pair} $(M,D)$, where
$M$ is a finite disjoint union of smooth compact class-$\cC$ manifolds.
On each connected component $D$ is a reduced SNC divisor, the empty
set or the entire component. In the last case the open part is empty
and its complex in Section~\ref{sec:log-simple} will be zero. Maps of
pairs satisfy $f^{-1}(D')\subseteq D$.

\begin{lemma}[Resolving a compact pair]\label{lem:resolve-compact-pair}
Let $Y$ be a compact reduced class-$\cC$ space and $A\subseteq Y$
a closed analytic subspace, possibly containing irreducible components.
There is a proper surjection $r:N\to Y$, with $N$ smooth compact
of class $\cC$, such that $(N,(r^{-1}A)_{\mathrm{red}})$ is a
generalized good pair.
\end{lemma}

\begin{proof}
Take projective resolutions of the finitely many irreducible
components of $Y$. Over a component contained in $A$ the whole
resolution is boundary. On each other resolution the inverse-image
ideal of $A$ is nonzero, being the unit ideal over the nonempty
complement. Principalizing it as in Proposition~\ref{prop:good}
makes the irreducible components of the reduced zero set smooth,
with those through any point distinct coordinate hyperplanes in
a common chart. The disjoint union maps properly onto $Y$ and is
of class $\cC$, for this class of compact spaces is closed under
passage to closed analytic subspaces and projective modifications.
\end{proof}

To see why the extra possibility for $D$ is needed, blow up a
point $p$ of $Y=\PP^2$. Take $A=\{p\}$ and write
$q:M_0=\operatorname{Bl}_p\PP^2\to Y$ for the blow-up, with
exceptional curve $E$. The first reduced matching space is
\begin{equation}\label{eq:exceptional-matching}
 (M_0\times_YM_0)_{\mathrm{red}}
 =\Delta_{M_0}\ \cup\ (E\times E),\qquad
 \Delta_{M_0}\cap(E\times E)=\Delta_E.
\end{equation}
Away from $p$ the fiber product is diagonal. Its fiber over $p$ is
the whole of $E\times E$. The closure of the open diagonal gives
only $\Delta_{M_0}$. In any proper cover of the matching space some
irreducible component has image meeting $(E\times
E)\setminus\Delta_E$. By irreducibility its whole image lies in
$E\times E$. Thus this component of the cover has empty open part.

\subsection{The split extension}\label{sec:split-extension}

A resolution of the first matching space gives us the two face
maps to $M_0$. To obtain a degeneracy as well we can simply adjoin
a copy of $M_0$ on which both face maps are the identity. In higher
degrees this procedure gives a \emph{split} augmented simplicial
space. Such a space has specified open-and-closed nondegenerate
summands $N_k\subseteq M_k$ and decompositions
\begin{equation}\label{eq:split-decomposition}
 M_n=\coprod_{\substack{[n]\twoheadrightarrow[k]\\0\leq k\leq n}}N_k,
\end{equation}
where the maps indexing the copies are order-preserving surjections.
The identity surjection indexes $N_n$. Each other surjection specifies
a composite of degeneracies carrying $N_k$ onto its copy. In particular,
\begin{equation}\label{eq:first-split-terms}
 M_0=N_0,\qquad M_1=N_1\amalg N_0,\qquad
 M_2=N_2\amalg N_1\amalg N_1\amalg N_0.
\end{equation}

For example, if in \eqref{eq:exceptional-matching} we take
$N_1=M_0\amalg(E\times E)$, there are two copies of $M_0$ in
$M_1=N_1\amalg s_0M_0$. Both map to the diagonal, and both have
boundary $E$ and open part $Y\setminus\{p\}$, though only the
second is the image of the degeneracy. The summand mapping onto
$E\times E$ lies entirely in the boundary.

\begin{lemma}[Split extension]\label{lem:split-extension}
Suppose a split augmented simplicial space over $Y$ has been
constructed through degree $n-1$, with $n\geq1$. An analytic space
$N_n$ and a map $N_n\to\mathrm M_n(M/Y)$ determine its split
extension through degree $n$, whose new term is
\begin{equation}\label{eq:split-new-term}
 M_n=N_n\amalg
 \coprod_{\substack{[n]\twoheadrightarrow[k]\\k<n}}N_k.
\end{equation}
Suppose we are given a map to $T_\bullet$ over $Y$ through
degree $n-1$. A map $N_n\to T_n$ over $Y$ determines a unique
extension through degree $n$ provided the two induced maps
$N_n\to\mathrm M_n(T/Y)$ agree.
\end{lemma}

\begin{proof}
The map to $\mathrm M_n$ gives the faces of $N_n$ with all the
relations among their iterated faces. A degeneracy on a copy
indexed by $\theta:[m]\twoheadrightarrow[k]$ takes it to the copy
indexed by the composite surjection. It remains to take a face of
a degenerate simplex. Compose the face inclusion
$[n-1]\hookrightarrow[n]$ with the surjection
$\theta:[n]\twoheadrightarrow[k]$ indexing the copy, and factor
the result as a surjection followed by an injection. We first
apply the face operator belonging to the injection (possibly the
identity) in lower degree, then the degeneracy belonging to the
surjection.

Uniqueness of the factorization, the identities in lower degrees
and the matching relations on $N_n$ give the simplicial identities.
A compatible map on $N_n$ extends uniquely since its values on the
other copies are prescribed by degeneracies. This is Conrad's
split-extension theorem \cite[Theorem~4.12]{Conrad}.
\end{proof}

For compact lower terms and compact $N_n$ the matching map is
proper, and surjective if $N_n$ alone covers the matching space.
With the boundary pulled back from $A\subseteq Y$, each copy of
$N_k$ in \eqref{eq:split-new-term} has its original boundary and
all the simplicial operators preserve the open parts.

For a single compact pair $(Y,A)$, resolve $Y$ with its boundary and
then each full compact matching space with its induced boundary.
Lemmas~\ref{lem:resolve-compact-pair} and~\ref{lem:split-extension}
give a split proper hypercover $M_\bullet\to Y$ by generalized good
pairs. For a diagram, besides
the faces of a simplex at $i$, we must be able to prescribe its
images at the targets of the arrows out of $i$.

\subsection{Proper covers and finite limits}\label{sec:finite-limit-covers}

Let $\partial i$ be the category of nonidentity arrows $a:i\to j$
out of $i$ in a finite inverse category $I$. A morphism from $a$
to $a':i\to j'$ is an arrow $b:j\to j'$ with $a'=ba$. For a
diagram $Z:I\to\mathsf{An}$, put
\[
 \mathrm L_i Z=\lim_{(a:i\to j)\in\partial i} Z_j.
\]
For $\partial i=\varnothing$ this is a point. The limit has one
coordinate for each outgoing nonidentity arrow, including parallel
arrows, and imposes the equations given by their factorizations.
For separated analytic spaces it is a closed analytic subspace of
the finite product, hence compact of class $\cC$ when the terms are.

\begin{lemma}[Compatible lifting]\label{lem:compatible-lifting}
Let $u:Z\to V$ be a map of finite inverse diagrams of reduced
analytic spaces. Suppose each relative matching map
\begin{equation}\label{eq:inverse-relative-matching}
 Z_i\longrightarrow V_i\times_{\mathrm L_i V}\mathrm L_i Z
\end{equation}
is proper and surjective. Then
\[
 \lim_I Z\longrightarrow\lim_I V
\]
is proper and surjective. The same holds after restricting the
diagrams along $\partial i\to I$, for every $i$.
\end{lemma}

\begin{proof}
Take $v\in\lim_I V$ and lift its coordinates in order of increasing
degree. At $v_i$ the lifts already chosen at the targets give a
point of $\mathrm L_iZ$ over the image of $v_i$ in $\mathrm L_iV$.
The possible lifts of $v_i$ form precisely the fiber of
\eqref{eq:inverse-relative-matching} over this pair. Adjoining the
new coordinate gives the pullback of \eqref{eq:inverse-relative-matching}
over the preceding space of partial lifts. The map on limits is
therefore a finite composite of proper surjections.

The same proof applies to $\partial i$. At an object $a:i\to j$
the category of outgoing nonidentity factorizations is canonically
$\partial j$, for each factorization is indexed by the arrow out
of $j$, even when two such arrows have the same composite with $a$.
The relative matching map at $a$ is therefore the one at $j$.
\end{proof}

Surjectivity at each object does not suffice. In $Z_j\to
Z_\ell\leftarrow Z_k$ let the outer sets be singletons with distinct
images in $Z_\ell=\{0,1\}$. Each set surjects onto a point, but the limit is empty since the
images in $Z_\ell$ are distinct. The induced map on limits is
$\varnothing\to\{\ast\}$.
Surjectivity in \eqref{eq:inverse-relative-matching} would allow us
to lift either point of $Z_\ell$ to both outer sets.

In lifting a simplex we want the same freedom to prescribe its
faces. Thus for a map $R_\bullet\to T_\bullet$ over $Y$ we form
the relative matching space
\begin{equation}\label{eq:relative-simplicial-matching}
 \mathrm B_n(R/T)=
 T_n\times_{\mathrm M_n(T/Y)}\mathrm M_n(R/Y).
\end{equation}
We call $R_\bullet\to T_\bullet$ a \emph{proper refinement} if
$R_n\to\mathrm B_n(R/T)$ is proper and surjective for every $n$.
In degree zero this map is $R_0\to T_0$.

Proper refinements are stable under base change, as matching spaces
are finite limits and commute with base change. To see that they
are stable under composition, factor the relative matching map of
$R\to S\to T$ through
\[
 S_n\times_{\mathrm M_n(S/Y)}\mathrm M_n(R/Y)
 \longrightarrow
 T_n\times_{\mathrm M_n(T/Y)}\mathrm M_n(R/Y).
\]
The map into the left-hand space is the relative matching map
for $R\to S$, and the displayed arrow is a base change of the
one for $S\to T$. Thus if $T_\bullet\to Y$ is a proper hypercover
and $R_\bullet\to T_\bullet$ a proper refinement, then
$R_\bullet\to Y$ is a proper hypercover.

\subsection{Compatible smooth hypercovers}\label{sec:compatible-hypercovers}

Let $(\overline X_i,B_i)$ be a diagram of compact reduced
class-$\cC$ spaces with closed analytic boundaries, indexed by
a finite inverse category $I$. As in
Proposition~\ref{prop:diagram-compactification} we require
$\overline X(a)^{-1}(B_j)\subseteq B_i$ for every arrow $a:i\to j$.
Here $B_i$ may contain whole components of $\overline X_i$.
Put $X_i=\overline X_i\setminus B_i$.
We refine a given diagram of proper hypercovers to obtain smooth
ones. If no hypercovers are prescribed, we start with the constant
hypercovers of the $\overline X_i$.

\begin{theorem}[Compatible resolution diagrams]\label{thm:compatible-resolution}
Let $T_{i,\bullet}\to\overline X_i$ be a commuting $I$-diagram
of proper hypercovers whose terms are compact reduced class-$\cC$
spaces. There is a commuting diagram of proper refinements
$M_{i,\bullet}\to T_{i,\bullet}$ such that every $M_{i,\bullet}$
is split and every pair
\begin{equation}\label{eq:hypercover-boundary}
 (M_{i,n},D_{i,n}),\qquad
 D_{i,n}=(a_{i,n}^{-1}B_i)_{\mathrm{red}},
 \quad a_{i,n}:M_{i,n}\to\overline X_i,
\end{equation}
is a generalized good pair. All diagram and simplicial identities
hold as equalities of holomorphic maps.

The open spaces $U_{i,n}=M_{i,n}\setminus D_{i,n}$ form a commuting
diagram of proper hypercovers of $X_i$. Every $U_{i,n}$ is smooth
and belongs to $\A_{\R}^{\cC}$.
\end{theorem}

\begin{proof}
Suppose we have constructed the diagram through simplicial degree
$n-1$. An $n$-simplex at $i$ must have the prescribed faces and
compatible images under every arrow out of $i$. We impose the face
condition simultaneously at all vertices. Put
\begin{align}
 A_{i,n}&=\mathrm M_n(M_i/\overline X_i),\nonumber\\
 V_{i,n}&=T_{i,n}\times_{\mathrm M_n(T_i/\overline X_i)}A_{i,n}.
 \label{eq:relative-matching-data}
\end{align}
A point of $A_{i,n}$ specifies the faces in $M_i$. A point of
$V_{i,n}$ specifies also a simplex of $T_i$ whose faces they lift.
In degree zero $A_{i,0}=\overline X_i$ and $V_{i,0}=T_{i,0}$.
The lower-degree maps of $M$ and the given maps of $T$ make these
spaces into diagrams on $I$, and $V_{i,n}\to A_{i,n}$ is a proper
surjection by base change from the matching map of $T_i$.

To make the images of the simplices compatible along the arrows of
$I$, take the objects in order of increasing degree. At $i$ we already have $M_{j,n}$ at every
target $j$ of an outgoing nonidentity arrow, so we can form the
compact analytic space
\begin{equation}\label{eq:combined-relative-matching}
 C_{i,n}=V_{i,n}\times_{\mathrm L_i V_{\cdot,n}}
                         \mathrm L_i M_{\cdot,n}.
\end{equation}
This adds a compatible family of simplices at the targets, with
faces and images in $T$ prescribed by the data at $i$.

By induction $M_{j,n}\to C_{j,n}$ is proper and surjective for
each vertex $j$ already treated. For an object $a:i\to j$ of
$\partial i$ this is the relative matching map at $a$. Hence by
Lemma~\ref{lem:compatible-lifting} the map
\[
 \mathrm L_i M_{\cdot,n}\longrightarrow\mathrm L_i V_{\cdot,n}
\]
is a proper surjection, as is its base change $C_{i,n}\to V_{i,n}$.

Resolving $C_{i,n}$ with the inverse image of $B_i$ as in
Lemma~\ref{lem:resolve-compact-pair} gives a proper surjection
$N_{i,n}\to C_{i,n}$ with the required boundary on every component.
A component lying over $B_i$ belongs entirely to the boundary
and contributes nothing to the open part. The map to $A_{i,n}$
gives the faces. For $n\geq1$ put
\begin{equation}\label{eq:diagram-split-extension}
 M_{i,n}=N_{i,n}\amalg
 \coprod_{\substack{[n]\twoheadrightarrow[k]\\k<n}}N_{i,k}.
\end{equation}
In degree zero we have simply $M_{i,0}=N_{i,0}$. By
Lemma~\ref{lem:split-extension} the simplicial structure, the map to
$T_i$ and the maps to all the $M_j$ in question extend to degree
$n$. On $N_{i,n}$ they commute by \eqref{eq:combined-relative-matching},
and on a degenerate summand they commute because they did so in lower
degree. This gives both the simplicial identities and the relations
in $I$.

The map $M_{i,n}\to C_{i,n}$ is proper by compactness, and its
restriction to $N_{i,n}$ is already surjective. This completes
the induction. Composing with $C_{i,n}\to V_{i,n}$ gives the proper
surjection required for a refinement of $T_i$, and composing once
more with $V_{i,n}\to A_{i,n}$ gives the one required for a proper
hypercover of $\overline X_i$.

All the spaces used in \eqref{eq:relative-matching-data} and
\eqref{eq:combined-relative-matching} are compact of class $\cC$.
The limits are closed analytic subspaces of finite products of
given terms and terms already constructed, and projective resolution
and principalization preserve the class. In any one degree there
are only finitely many irreducible components and degeneracy summands.

By \eqref{eq:hypercover-boundary} we have
$U_{i,n}=M_{i,n}\times_{\overline X_i}X_i$. Matching spaces commute
with this base change, so the open matching maps are proper
surjections. For $a:i\to j$ the inclusion
$\overline X(a)^{-1}(B_j)\subseteq B_i$ gives $U_{i,n}\to U_{j,n}$.
Each $U_{i,n}$ is smooth. Discarding components with empty open
part gives a good compact witness in which $U_{i,n}$ is dense,
so $U_{i,n}\in\A_{\R}^{\cC}$. The compact analytic atlases make
the maps definable.
\end{proof}

For the absolute construction, $T_{i,n}=\overline X_i$ in every
degree, so $V_{i,n}=A_{i,n}$. Formula~\eqref{eq:combined-relative-matching}
then becomes
\begin{equation}\label{eq:absolute-combined-matching}
 C_{i,n}=A_{i,n}\times_{\mathrm L_i A_{\cdot,n}}
                         \mathrm L_i M_{\cdot,n}.
\end{equation}
For a commutative square with arrows $i\to j$, $i\to k$ and
$j\to\ell$, $k\to\ell$, this is
\[
 C_{i,n}=A_{i,n}
 \mathop{\times}_{A_{j,n}\times_{A_{\ell,n}}A_{k,n}}
 (M_{j,n}\times_{M_{\ell,n}}M_{k,n}).
\]
Begin at $\ell$. Given faces at $i$, choose a simplex filling their
images at $\ell$. The relative matching covers allow us to choose the fillers at $j$
and $k$ independently, both mapping to the chosen simplex at $\ell$.
Thus the two composites agree. This is
Lemma~\ref{lem:compatible-lifting} for the square.

\subsection{Common refinements and the open diagram}\label{sec:geometric-refinements}

\begin{corollary}[Common compatible refinements]\label{cor:compatible-refinements}
Finitely many compact hypercover diagrams as in
Theorem~\ref{thm:compatible-resolution}, representing the same
open diagram $X:I\to\A_{\R}^{\cC}$, admit a common smooth split
diagram with maps to each of them. These maps commute with every
arrow and restrict to proper refinements of the open hypercovers.
Different compact witness diagrams of $X$ are allowed.
\end{corollary}

\begin{proof}
To take the product of the hypercovers we need a common base.
First replace each $\overline X_i$ by the reduced closure of
$X_i$ in it and pull back the hypercover. These closures form
a diagram since the arrows carry open parts to open parts.
Each $X_i$ is now dense in its compactification. By
Proposition~\ref{prop:diagram-compactification} we can choose a
diagram of compactifications $\overline Z_i$ dominating the given
base diagrams.
The inverse image of $X_i$ under each map of witnesses is exactly
$X_i$ by Lemma~\ref{lem:denominator}. Pull the hypercovers back
to $\overline Z_i$ and take their termwise product over it.

This is again a commuting diagram of compact proper hypercovers,
since matching maps are preserved by base change and for two
factors we have
\begin{equation}\label{eq:product-matching}
 \mathrm M_n(T\times_Y S\,/Y)
 =\mathrm M_n(T/Y)\times_Y\mathrm M_n(S/Y).
\end{equation}
The matching map of the product is therefore a product over $Y$
of proper surjections, i.e.\ a composite of base changes of them.
The terms may be singular, but they are compact of class $\cC$, so
Theorem~\ref{thm:compatible-resolution} gives a smooth split diagram
properly refining the product.

On restriction to $X_i$ the product projections are themselves
proper refinements. For instance, for $T\times_{X_i}S\to T$ the
relative matching map is the pullback of $S_n\to\mathrm M_n(S/X_i)$
by the projection of $T_n\times_{X_i}\mathrm M_n(S/X_i)$ onto its
second factor. Composing gives the required proper refinements of
the original open hypercovers.
\end{proof}

Given two refinement spans with the same endpoints, apply the
corollary to their middle terms. The common refinement has two maps
to each endpoint. For each endpoint
the two maps become simplicially homotopic after a further
refinement (Section~\ref{sec:geometric-homotopies}).

\subsection{Restriction to the open parts}\label{sec:open-hypercovers}

To compactify $U_{i,n}$ we need only the connected components of
$M_{i,n}$ meeting it. Removing those contained in $D_{i,n}$ leaves
a good pair $(M_{i,n}^{\circ},D_{i,n}^{\circ})$ as in
Section~\ref{sec:log}, with $U_{i,n}$ dense in every component.
All diagram, face and degeneracy maps restrict to these pairs.
The image of a connected component lies in one component, which
meets the target open part if the original component meets the
source open part.

To cover the compact matching spaces we may need the discarded
components as well. In \eqref{eq:exceptional-matching}, for instance,
without $E\times E$ we miss every pair of distinct exceptional points.
The two diagrams have the same open hypercover, for the boundary in
\eqref{eq:hypercover-boundary} is pulled back from the base and
restriction to the open parts preserves the hypercover condition.
There are only finitely many summands in each simplicial degree,
as there will be in each total degree of the logarithmic complex.

\subsection{The logarithmic simple}\label{sec:log-simple}

Choose a compact witness $(\overline X,B)$ for $X\in\A_{\R}^{\cC}$
and a generalized good hypercover $(M_\bullet,D_\bullet)$ of this pair
as in Theorem~\ref{thm:compatible-resolution}. The open terms
$U_p=M_p\setminus D_p$ form a proper hypercover $a:U_\bullet\to X$.
Take logarithmic cochains on the compact terms using the functorial
resolutions of Section~\ref{sec:log}. In simplicial degree $p$ this gives
\[
 A^{p,\bullet}=K(M_p,D_p).
\]
Here a component contained in $D_p$ is assigned the zero complex.
This convention respects pullback, for a component meeting the
source open part maps to one meeting the target open part, and
pullback to any other source component is zero. Thus on each member
of the comparison diagram the pullbacks of
Proposition~\ref{prop:log-pullback} satisfy the simplicial identities.

The two indices of $A^{p,q}$ are the simplicial degree $p$ and the
total degree $q$ of the resolved global complex. Both are nonnegative,
so in forming the simple we have only finitely many summands in
degree $n=p+q$. Writing $d_i:M_{p+1}\to M_p$ for the face maps, put
\begin{equation}\label{eq:simple-differential}
 T^n=\bigoplus_{p+q=n}A^{p,q},\qquad
 \delta|_{A^{p,q}}=\sum_{i=0}^{p+1}(-1)^i d_i^*,\qquad
 D|_{A^{p,q}}=\delta+(-1)^p d.
\end{equation}
We use this unnormalized simple throughout the rational--complex
comparison diagram. The simplicial identities give $\delta^2=0$,
and as each $d_i^*$ commutes with $d$ the two mixed terms in $D^2$
cancel by the sign $(-1)^p$.

The weight of a class in $H^q(\Gr_m^P A^{p,\bullet})$ is $q+m$.
Subtracting its total degree $p+q$ gives the filtration index $m-p$. Thus we put
\begin{equation}\label{eq:simple-filtrations}
 L_rT^n=\bigoplus_{p+q=n}P_{r+p}A^{p,q},\qquad
 F^aT_{\C}^n=\bigoplus_{p+q=n}F^aA_{\C}^{p,q}.
\end{equation}
Here $P$ is the raw pole filtration of \eqref{eq:global-filtrations}
and $L$ its diagonal filtration on the simple. Both differentials
preserve $F$. The vertical differential preserves $L$, while
\[
 \delta(L_rT)\subseteq L_{r-1}T.
\]
A coface preserves $P_{r+p}$ and raises $p$ to $p+1$. The same
pole level thus has index $r-1$, since $(r-1)+(p+1)=r+p$.
Finiteness in each total degree makes the filtrations regular and
dispenses with infinite products.

\begin{theorem}[The mixed Hodge simple]\label{thm:log-simple}
The comparison diagram $(T_{\Q},L;T_{\C},L,F)$ is a rational
mixed Hodge complex. Its rational realization is naturally
quasi-isomorphic to $R\Gamma(X,\Q)$. In particular it is an object
of $\MHC^{+,\mathrm{bc}}$, and it induces a mixed Hodge structure
on $H^n(X,\Q)$ with
\begin{align}
 W_wH^n(X,\Q)
 &=\im\bigl(H^n(L_{w-n}T_{\Q})\longrightarrow H^n(T_{\Q})\bigr),
 \label{eq:singular-cohomological-weight}\\
 F^aH^n(X,\C)
 &=\im\bigl(H^n(F^aT_{\C})\longrightarrow H^n(T_{\C})\bigr).
 \label{eq:singular-cohomological-hodge}
\end{align}
The $L$ spectral sequence degenerates at $E_2$, and the $F$
spectral sequence degenerates at $E_1$.
\end{theorem}

\begin{proof}
As $\delta$ lowers the index of $L$, it disappears on $\Gr_r^L$,
giving an isomorphism of comparison diagrams
\begin{equation}\label{eq:simple-graded}
 \Gr_r^L T
 =\bigoplus_{p\geq0}
       (\Gr_{r+p}^P A^{p,\bullet})[-p].
\end{equation}
On the summand shifted by $[-p]$ the differential is $(-1)^p d$,
as in \eqref{eq:simple-differential}. Its cohomology in degree $n$
is the cohomology in degree $n-p$ of the indicated pole quotient
and so, by Theorem~\ref{thm:log-mhc}, is pure of weight
\[
 (n-p)+(r+p)=n+r.
\]
Only $0\leq p\leq n$ contribute, each with finite-dimensional
cohomology and differential strict for the induced Hodge filtration.
Thus \eqref{eq:simple-graded} is a Hodge complex of weight $r$.
By the same decomposition the levelwise $P$-filtered comparison
quasi-isomorphisms give $L$-filtered comparison quasi-isomorphisms
on the simple. This proves the mixed Hodge complex axioms for
Deligne's diagonal simple \cite[Theorem~8.1.15]{DIII} with our
convention for degrees.

To identify the rational complex we can go back to the open
hypercover. For $j_p:U_p\hookrightarrow M_p$ the augmentation
of the outer Godement resolution gives
\begin{equation}\label{eq:open-rational-comparison}
 \Gamma(U_p,G_{U_p}\Q_{U_p})
 =\Gamma(M_p,j_{p*}G_{U_p}\Q_{U_p})
 \longrightarrow\mathbf R_{M_p}(j_{p*}G_{U_p}\Q_{U_p}).
\end{equation}
As the terms of $j_{p*}G_{U_p}\Q_{U_p}$ are flasque this is a
quasi-isomorphism, natural in the pairs. The rational simple thus
computes $R\Gamma(U_\bullet,\Q)$, with first-quadrant spectral
sequence
\begin{equation}\label{eq:descent-spectral-sequence}
 E_1^{p,q}=H^q(U_p,\Q)
 \quad\Longrightarrow\quad H^{p+q}(T_{\Q}).
\end{equation}
The open matching maps are proper surjections by
Theorem~\ref{thm:compatible-resolution}. Hence topological proper
cohomological descent \cite[Theorems~7.7 and~7.9]{Conrad} gives
$\Q_X\simeq Ra_*\Q_{U_\bullet}$ and therefore
\begin{equation}\label{eq:rational-simple-descent}
 R\Gamma(X,\Q)\xrightarrow{\ \sim\ }T_{\Q}
 \quad\text{in }D^+(\Q).
\end{equation}
On Godement cochains the map is pullback to $U_0$ followed
by \eqref{eq:open-rational-comparison} in simplicial degree zero.
The two cofaces agree on its image. This description makes the
comparison natural on commuting diagrams of augmentations.

The simple may be unbounded above. To bound its rational cohomology,
we triangulate the pair $(\overline X,B)$. Choose finitely many
continuous definable cutoff functions supported in charts of
$\overline X$, with their positive sets covering $\overline X$.
Multiply each cutoff function by the bounded coordinates in its
chart and extend the products by zero outside the chart. Wherever
the function is positive, division recovers the coordinates. The
functions and their products therefore separate points. Compactness
gives a definable embedding in Euclidean space, and compatible
triangulation \cite[Theorem~4.4]{Coste} gives a finite simplicial
pair.

In the barycentric subdivision, drop the coordinates of the
barycenters belonging to the boundary and renormalize the others.
This is possible everywhere on $X$, and the straight-line homotopy
stays in $X$. Thus $X$ retracts onto the finite subcomplex spanned
by the remaining barycenters, of dimension at most $2\dim_{\C}X$.
It follows that $H^n(X,\Q)$ is finite dimensional and vanishes
above this bound. The two cohomological filtrations and the stated
degenerations follow from the mixed Hodge complex theorem
\cite[Scholie~8.1.9]{DIII} with the shift of
\eqref{eq:cohomological-weight}.
\end{proof}

The filtration by simplicial degree
$S^aT=\bigoplus_{p\geq a}A^{p,\bullet}[-p]$ gives
\eqref{eq:descent-spectral-sequence}. Its first page carries the
mixed Hodge structures of the $H^q(U_p)$ and its abutment those of
Theorem~\ref{thm:log-simple}. By Deligne's Theorem~8.1.15(iii)--(v)
all differentials from $E_1$ onward are morphisms of mixed Hodge
structures. The first-quadrant condition gives convergence in each
total degree however far the hypercover extends.

\subsection{Weights of the logarithmic simple}\label{sec:simple-weights}

The preceding spectral sequence came from simplicial degree alone.
We now compute the spectral sequence of $L$, which also takes
account of the poles.

Order the boundary components in each term as in the residue formula
\eqref{eq:global-residue}. Let $D_p^{[m]}$ be the disjoint union of
the $m$-fold intersections on components of $M_p$ that meet $U_p$.
For $m=0$ take the union of those components, and for $m<0$ take the
empty space. Substitution in \eqref{eq:simple-graded} gives
\begin{equation}\label{eq:simple-residue}
 \Gr_r^L T_{\Q}\simeq
 \bigoplus_{\substack{p\geq0\\m=r+p\geq0}}
 R\Gamma(D_p^{[m]},\Q)(-m)[-m-p].
\end{equation}
A class of $H^j(D_p^{[m]},\Q)(-m)$ therefore occurs in degree $n$
with weight $w$ and filtration index $r$ given by
\begin{equation}\label{eq:simple-residue-indices}
 n=j+m+p,\qquad w=j+2m,\qquad r=m-p=w-n.
\end{equation}
Increasing $p$ by one with $j$ and $m$ fixed adds one to the
degree and subtracts one from $r$, leaving the weight $n+r$
unchanged. Thus, writing $E_1^{a,b}(T,L)=H^{a+b}(\Gr_{-a}^L T)$,
we have
\begin{equation}\label{eq:singular-weight-page}
 E_1^{a,b}(T,L)=
 \bigoplus_{\substack{p\geq0\\m=p-a\geq0}}
 H^{b-2m}(D_p^{[m]},\Q)(-m)
 \quad\Longrightarrow\quad H^{a+b}(X,\Q).
\end{equation}
The whole of row $b$ has weight $b$. Both the residue differential
in each term and the alternating sum of cofaces enter the first
differential, with the signs of \eqref{eq:simple-differential}.
In particular the vertical residue differential has sign $(-1)^p$
in simplicial degree $p$. Taking cohomology along the rows gives
\begin{equation}\label{eq:singular-weight-e2}
 E_2^{n-w,w}(T,L)\simeq\Gr_w^W H^n(X,\Q)
 \simeq H^n(\Gr_w^{\Dec L}T_{\Q}).
\end{equation}
For the last isomorphism we have applied
Lemma~\ref{lem:decalage-page} to the global simple.

When $X$ is compact we may take $B$ and all $D_p$ empty. Only
$m=0$ occurs in \eqref{eq:simple-residue-indices}. On the first
page the summand $H^{n-p}(M_p,\Q)$ in total degree $n$ is pure
of weight $n-p$.

In general a residue summand of type $(u+m,v+m)$ has $u+v=j$
and $n=j+m+p$. As the strata are compact and smooth, $u,v\geq0$,
so neither $u+m$ nor $v+m$ can exceed $n$. Thus
\[
 h^{a,b}(H^n(X))\ne0\ \Longrightarrow\ 0\leq a,b\leq n,
 \qquad 0\leq w=a+b\leq2n.
\]
The bounds on the first page pass to its subquotients, including
the sharper bound $0\leq w\leq n$ when $X$ is compact.

Consider again the irreducible rational projective curve $C$ whose
only singularity is an ordinary node. Its normalization
$\nu:\PP^1\to C$ identifies $a$ and $b$. The reduced \v Cech
nerve $M_\bullet$ of $\nu$ is a proper hypercover. Of the two
terms in total degree one, $H^1(M_0,\Q)$ is zero since
$M_0=\PP^1$. The class dual to the loop through the node must
therefore come from $H^0(M_1,\Q)$, in the row of weight zero.

In degree $p$ we have the diagonal $\PP^1$ and the $2^{p+1}-2$
nonconstant tuples in $\{a,b\}^{p+1}$, each a separate component.
All terms are smooth and the boundary is empty. A locally constant
function on $M_p$ is determined by its values on $\{a,b\}^{p+1}$,
subject only to equality on the two constant tuples, which lie on
the diagonal. Thus restriction identifies $H^0(M_p,\Q)$ with the
subspace $A^p$ of $V^p=\Q^{\{a,b\}^{p+1}}$ defined by this condition.
We have a short exact sequence of cosimplicial vector spaces
\[
 0\longrightarrow A^\bullet\longrightarrow V^\bullet
 \xrightarrow{\ f\mapsto f(b,\ldots,b)-f(a,\ldots,a)\ }
 \Q_{\mathrm{const}}^\bullet\longrightarrow0.
\]
The function $f\in V^0$ with $f(a)=0$ and $f(b)=1$ lifts $1$ in
the last term. It cannot extend to a locally constant function on
$\PP^1$. Its coboundary $(x,y)\mapsto f(y)-f(x)$, however, belongs
to $A^1$. It vanishes on the diagonal and takes the values $1,-1$
at $(a,b),(b,a)$ respectively.

To see that its class generates $H^1(A^\bullet)$, consider the
\v Cech complex $V^\bullet$ of the surjection $\{a,b\}\to\{\ast\}$.
Inserting $a$ contracts the augmented complex. Thus $V^\bullet$
and $\Q_{\mathrm{const}}^\bullet$ both have cohomology $\Q$ in
degree zero only. The difference map vanishes on constants, so
the connecting map $\Q\to H^1(A^\bullet)$ is an isomorphism.
With the convention $[x]\mapsto[d\widetilde x]$ for this short
exact sequence, it sends $1$ to the class of our cocycle.
The same sequence gives $H^0(A^\bullet)=\Q$ and vanishing above
degree one.

Only the diagonal contributes to the other nonzero row, in degree
two. It gives the constant row $\Q(-1)$, with cohomology in
simplicial degree zero alone. No higher differential is possible
and we obtain
\[
 H^0(C)=\Q(0),\qquad H^1(C)=\Q(0),\qquad H^2(C)=\Q(-1).
\]

The cocycle supported on $(a,b)$ and $(b,a)$ thus gives the
weight-zero class in $H^1(C)$ at $p=1,j=m=0$ in
\eqref{eq:simple-residue-indices}.

\subsection{Refinements and geometric homotopies}\label{sec:geometric-homotopies}

Pullback by a map of augmented good-pair diagrams preserves $L$
and $F$. If the map lies over the identity of $X$, its pullback is
a rational quasi-isomorphism by \eqref{eq:rational-simple-descent}
and hence invertible in $\DHdg^{+,\mathrm{bc}}$. To prove that
this isomorphism is independent of the map, we first construct a
simplicial homotopy after refining the source. In
Section~\ref{sec:filtered-homotopies} we check how the resulting
cochain homotopy acts on $L$ and $F$.

\Needspace{10\baselineskip}
\begin{lemma}[The prism refinement]\label{lem:prism-refinement}
Let $R_\bullet$ and $T_\bullet$ be proper hypercovers of a compact
class-$\cC$ space $Y$, with compact reduced class-$\cC$ terms and
boundary pulled back from a closed analytic subspace $B\subseteq Y$.
Suppose $a,b:R_\bullet\to T_\bullet$ lie over $Y$ and the terms of
$T_\bullet$ are generalized good pairs. There is a generalized good
proper refinement $c:S_\bullet\to R_\bullet$ on which $ac$ and $bc$
are simplicially homotopic through maps of pairs. The same holds for
two maps over a fixed map of compact class-$\cC$ base pairs.
\end{lemma}

\begin{proof}
For each $n$-simplex $\sigma$ of $R$ over $y\in Y$, consider all
prisms $\Delta[n]\times\Delta[1]\to T_{\bullet,y}$ with ends
$a(\sigma)$ and $b(\sigma)$. To obtain a proper refinement in this
way we must be able to prescribe also the prisms on the faces.

For a finite simplicial set $K$ write $T(K)=\Hom_Y(K,T_\bullet)$
for the space over $Y$ of compatible simplices indexed by $K$.
It is a finite limit, since only the nondegenerate simplices need
be specified, and $T(\varnothing)=Y$. Given an inclusion
$K\subseteq L$ of finite simplicial sets, adjoin the remaining
nondegenerate simplices in order of increasing dimension. At each
step the boundary of the new $n$-simplex is already present, and
restriction is a base change of $T_n\to\mathrm M_n(T/Y)$. Thus
$T(L)\to T(K)$ is a finite composite of proper surjections. Each
space is a closed analytic subspace of a finite product of compact
class-$\cC$ spaces.

In particular we have the simplicial path space
\[
 \mathscr P(T)_n=T(\Delta[n]\times\Delta[1]).
\]
For the map $\mathscr P(T)\to T\times_YT$ given by evaluation at
the ends, the relative matching map in degree $n$ is just restriction
of a prism $\Delta[n]\times\Delta[1]$ to its sides and ends
\[
 (\partial\Delta[n]\times\Delta[1])
 \ \cup\ (\Delta[n]\times\partial\Delta[1]).
\]
This restriction is a proper surjection. Pullback by $(a,b)$
therefore gives a proper refinement
\begin{equation}\label{eq:geometric-path-pullback}
 S^0_\bullet=
 R_\bullet\times_{(a,b),\,T_\bullet\times_YT_\bullet}
 \mathscr P(T)_\bullet\longrightarrow R_\bullet
\end{equation}
whose projection to the path space is the required simplicial
homotopy between the two maps to $T_\bullet$. This is the
finite-prism argument for hypercovers
\cite[Lemmas~25.9.1--25.9.2]{Stacks}.

We have yet to make the terms of $S^0_\bullet$ generalized good
pairs. They are compact of class $\cC$ by the same finite-limit
argument, and $S^0_\bullet\to Y$ is a proper hypercover by
composition. Thus Theorem~\ref{thm:compatible-resolution} gives
a generalized good proper refinement $S_\bullet\to S^0_\bullet$.
The homotopy pulls back to give prism maps $S_{p-1}\to T_p$
over $Y$. As both boundaries come from $Y$, the inverse image
of the target boundary is exactly the source boundary.

For maps over $g:(Y',B')\to(Y,B)$ the two maps can be regarded
as maps over $Y'$ to $T_\bullet\times_Y Y'$. This hypercover may
have singular terms, but they are still compact reduced spaces of
class $\cC$. Thus we can form the same path space and pullback
over $Y'$, resolving the source of \eqref{eq:geometric-path-pullback}
with boundary pulled back from $B'$. The prism maps followed by
projection to $T_\bullet$ preserve the open parts since
$g^{-1}B\subseteq B'$.
\end{proof}

Given two compact witnesses of $X$, take the closure of the graph of
$\id_X$ in the product of the witnesses. Pull both hypercovers back
to this common base, as in
Corollary~\ref{cor:compatible-refinements}. The finite limits in
the prism construction also respect maps of diagrams, a fact we
shall use for the relative complex in Section~\ref{sec:relative-complexes}.

\subsection{The prism homotopy and the two filtrations}\label{sec:filtered-homotopies}

A prism on a $(p-1)$-simplex is made up of $p$ simplices of
dimension $p$. Thus if $a,b:S_\bullet\to T_\bullet$ are the
initial and final maps of a simplicial homotopy of generalized
good pairs, we have $p$ maps $H_i:S_{p-1}\to T_p$,
$0\leq i\leq p-1$. Write $T_S,T_T$ for the two simples. On
global cochains the homotopy is given by
\begin{equation}\label{eq:prism-cochain-homotopy}
 h|_{A_T^{p,q}}=\sum_{i=0}^{p-1}(-1)^iH_i^*:
 A_T^{p,q}\longrightarrow A_S^{p-1,q},
 \qquad h|_{A_T^{0,q}}=0.
\end{equation}
In taking the boundary the common faces of successive simplices
cancel. The two ends and the prisms on the faces give
$\delta h+h\delta=b^*-a^*$. Each $H_i^*$ commutes with $d$, so
the vertical terms in $Dh+hD$ cancel too, having signs $(-1)^{p-1}$
and $(-1)^p$. Each pullback preserves $F$ and the pole level.
But the level $P_{r+p}$ in simplicial degree $p$ is
$P_{(r+1)+(p-1)}$ in degree $p-1$. Thus
\begin{equation}\label{eq:total-homotopy-shift}
 Dh+hD=b^*-a^*,\qquad
 h(L_rT_T^n)\subseteq L_{r+1}T_S^{n-1},\qquad
 h(F^aT_{T,\C}^n)\subseteq F^aT_{S,\C}^{n-1}.
\end{equation}
As \eqref{eq:prism-cochain-homotopy} uses the same prism maps
throughout the comparison diagram, $h$ commutes with all its arrows.

On passing to $\Dec L$ the decrease in cochain degree compensates
for the increase in the index of $L$. For $x\in(\Dec L)_wT_T^n$
we have $x\in L_{w-n}$ and $Dx\in L_{w-n-1}$, whence
\[
 hx\in L_{w-n+1}T_S^{n-1},\qquad
 Dhx=(b^*-a^*)x-hDx\in L_{w-n}T_S^n.
\]
These are precisely the two conditions for $hx$ to belong to
$(\Dec L)_wT_S^{n-1}$. Thus $h$ is a homotopy of degree $-1$
preserving both $\Dec L$ and $F$. In \eqref{eq:localized-mhc},
however, the complexes carry $L$ itself. To prove equality there
we must allow for the extra step in $L$.

\begin{lemma}[A mixed Hodge path complex]\label{lem:mhc-path}
Let $A,B\in\MHC^{+,\mathrm{bc}}$, with raw weight filtrations
denoted by $L$, and let $f,g:A\to B$ be morphisms. Suppose there
is a homotopy $h$ of degree $-1$ on their comparison diagrams satisfying
\[
 d_Bh+hd_A=g-f,\qquad h(L_rA)\subseteq L_{r+1}B,
 \qquad h(F^aA_{\C})\subseteq F^aB_{\C}.
\]
Then $f=g$ in $\DHdg^{+,\mathrm{bc}}$.
\end{lemma}

\begin{proof}
Since $h$ lowers degree by one and may raise the index of $L$ by one,
we shift the middle summand of the path complex for $B$ accordingly.
This makes $(f,h,g)$ a filtered map. On each
member of the comparison diagram of $B$ put
\begin{align}
 \mathscr P(B)^n&=B^n\oplus B^{n-1}\oplus B^n,
 &d_{\mathscr P}(x,y,z)&=(dx,z-x-dy,dz),
 \label{eq:mhc-path-differential}\\
 L_r\mathscr P(B)^n&=L_rB^n\oplus L_{r+1}B^{n-1}\oplus L_rB^n,
 &F^a\mathscr P(B)_{\C}^n
 &=F^aB_{\C}^n\oplus F^aB_{\C}^{n-1}\oplus F^aB_{\C}^n.
 \label{eq:mhc-path-filtrations}
\end{align}
The differential squares to zero and preserves both filtrations.
Because of the shift, for $x,z\in L_rB^n$ the term $z-x$ disappears
in $\Gr_{r+1}^LB^n$, leaving just $-d$ in the middle. Thus
\[
 \Gr_r^L\mathscr P(B)=
 \Gr_r^LB\ \oplus\ (\Gr_{r+1}^LB)[-1]\ \oplus\ \Gr_r^LB.
\]
In degree $n$ the middle summand has cohomology of weight
$(n-1)+(r+1)=n+r$, the same as the two outer ones. Strictness
for $F$ and the graded comparison quasi-isomorphisms follow from
those of $B$, so $\mathscr P(B)$ is a mixed Hodge complex.

Both endpoint projections $p_0,p_1:\mathscr P(B)\to B$ have the
same section $i:B\to\mathscr P(B)$, $x\mapsto(x,0,x)$. All three
maps preserve the filtrations. It suffices to see that $i$ is a
rational quasi-isomorphism. On the underlying complexes the map
$k(x,y,z)=(0,0,y)$ of degree $-1$ satisfies
\[
 d_{\mathscr P}k+kd_{\mathscr P}=\id-i p_0.
\]
Thus $i$ is a rational quasi-isomorphism. In particular
$\mathscr P(B)$ has the same bounded finite-dimensional cohomology
as $B$ and belongs to $\MHC^{+,\mathrm{bc}}$. After localization
$p_0i=p_1i=\id$ gives $p_0=p_1=i^{-1}$. By the hypotheses on
$h$ the map
\[
 A\longrightarrow\mathscr P(B),\qquad x\longmapsto(fx,hx,gx)
\]
is a morphism of mixed Hodge complexes. Its two endpoint projections
are $f$ and $g$, which therefore agree after localization.
\end{proof}

In the terminology of Cirici--Guill\'en \cite[\S4.1]{CG}, $h$ is
a $(1,0)$-homotopy. The middle summand of the path complex allows
for its shift in $L$.

\subsection{Canonical comparisons and pullback}\label{sec:singular-functor}

Let $\mathcal M$ be a proper hypercover of a compact witness of
$X$ by generalized good pairs. Denote its simple by $T_{\mathcal M}$.
For two such hypercovers $\mathcal M,\mathcal N$ choose a common
good refinement $\mathcal R$ with maps $r:\mathcal R\to\mathcal M$
and $s:\mathcal R\to\mathcal N$ as in
Corollary~\ref{cor:compatible-refinements}. On the open parts both
maps are proper refinements, so rational descent makes their
pullbacks invertible. Put
\begin{equation}\label{eq:singular-canonical-comparison}
 c_{\mathcal M,\mathcal N}
 =(s^*)^{-1}r^*:
 T_{\mathcal M}\xrightarrow{\ \sim\ }T_{\mathcal N}
 \quad\text{in }\DHdg^{+,\mathrm{bc}}.
\end{equation}

\begin{proposition}[Independence of the comparison]\label{prop:singular-comparison}
The map \eqref{eq:singular-canonical-comparison} is independent
of the common refinement and of its two projection maps. It
satisfies
\[
 c_{\mathcal N,\mathcal P}c_{\mathcal M,\mathcal N}
 =c_{\mathcal M,\mathcal P},\qquad
 c_{\mathcal M,\mathcal M}=\id.
\]
Its rational realization is the identity of $R\Gamma(X,\Q)$.
Every refinement pullback is an $F$-filtered and a
$\Dec L$-filtered quasi-isomorphism on the global complexes.
\end{proposition}

\begin{proof}
We may always refine the middle term of a comparison span, since
the extra pullback cancels in \eqref{eq:singular-canonical-comparison}.
Suppose first that the compact base is fixed. For two spans take
a common good refinement $\mathcal S$ of their middle terms. There
are two maps from $\mathcal S$ to each endpoint. By
Lemma~\ref{lem:prism-refinement} we can make those to $\mathcal M$
homotopic on a further good refinement, then refine once more for
those to $\mathcal N$, pulling back the first homotopy. By
\eqref{eq:prism-cochain-homotopy}--\eqref{eq:total-homotopy-shift}
and Lemma~\ref{lem:mhc-path} the two pullbacks from either endpoint
agree in $\DHdg^{+,\mathrm{bc}}$, as required.

All we need here is that the two maps to either endpoint lie over
the same base map. For different compact bases take a compact graph
witness dominating the bases of the two middle terms. Its two maps
to either endpoint base agree, for they agree on the dense open
$X$ and the witness is reduced. Pulling back the middle hypercovers
gives compact proper hypercovers, though their terms may be singular.
On the common smooth refinement of
Corollary~\ref{cor:compatible-refinements} the two maps to each
endpoint lie over the same base map. This verifies the remaining
hypothesis of Lemma~\ref{lem:prism-refinement}. Dominating two graph witnesses by
a third proves independence of that choice as well.

For three models we can compute all three comparisons on a single
refinement. The pullbacks from the middle model cancel, giving the
cocycle identity, and a span with identical legs gives the identity.
By naturality of \eqref{eq:rational-simple-descent} each leg induces
the identity on $R\Gamma(X,\Q)$ and hence on its cohomology.

For the last assertion, a refinement pullback is a morphism of
mixed Hodge complexes and a rational quasi-isomorphism, so it
induces an isomorphism of mixed Hodge structures on cohomology.
It suffices to identify the resulting isomorphisms on
$\Gr_F^aH^n$ and $\Gr_w^WH^n$ with the maps on $H^n(\Gr_F^a)$
and $H^n(\Gr_w^{\Dec L})$. For $F$ this follows from degeneration
at $E_1$, and for $\Dec L$ from \eqref{eq:singular-weight-e2}.
\end{proof}

\begin{theorem}[The singular logarithmic functor]\label{thm:singular-log-functor}
Choosing one good-pair hypercover for each object defines a
contravariant functor
\begin{equation}\label{eq:singular-log-functor}
 K_{\log}:(\A_{\R}^{\cC})^{\mathrm{op}}
 \longrightarrow\DHdg^{+,\mathrm{bc}}.
\end{equation}
Its rational realization is naturally $R\Gamma(-,\Q)$.
Different choices are related by the canonical natural
isomorphisms \eqref{eq:singular-canonical-comparison}. On smooth
objects it agrees with $K_{\mathrm{sm}}$. The induced mixed
Hodge structure on $H^n(X,\Q)$ is Fujiki's structure for the
meromorphic space determined by the fixed definable structure.
\end{theorem}

\begin{proof}
For a morphism $f:X\to Y$ in $\A_{\R}^{\cC}$ we are free to choose
models for the arrow. Proposition~\ref{prop:diagram-compactification}
extends $f$ to a map of compact base pairs and
Theorem~\ref{thm:compatible-resolution} realizes it by a simplicial
map $f_\bullet:\mathcal M_X\to\mathcal M_Y$ of generalized good
pairs. To return to the chosen models $\mathcal H_X,\mathcal H_Y$
we put
\begin{equation}\label{eq:singular-pullback}
 K_{\log}(f)=
 c_{\mathcal H_X,\mathcal M_X}^{-1}
 f_\bullet^*
 c_{\mathcal H_Y,\mathcal M_Y}.
\end{equation}

For two maps over $f$ between fixed hypercovers, the last assertion
of Lemma~\ref{lem:prism-refinement} and Lemma~\ref{lem:mhc-path}
give equality of the pullbacks directly. To compare any two
realizations, even with different compact base diagrams, we apply
Corollary~\ref{cor:compatible-refinements} to the diagram $X\to Y$.
On a common compatible refinement the pullback squares commute
before localization. Their vertical maps give the canonical
comparisons of Proposition~\ref{prop:singular-comparison} and
cancel in \eqref{eq:singular-pullback}, proving independence of
the realization.

In particular, for $X\xrightarrow{f}Y\xrightarrow{g}Z$ we can
choose models for the whole three-object chain, including the
composite arrow. Then $(gf)_\bullet=g_\bullet f_\bullet$ and
$(g_\bullet f_\bullet)^*=f_\bullet^*g_\bullet^*$ on the simples.
The two comparisons at $Y$ in \eqref{eq:singular-pullback} cancel,
giving
\[
 K_{\log}(gf)=K_{\log}(f)K_{\log}(g).
\]
The identity of a chosen model represents $\id_X$. The cocycle identity
for $c$ gives naturality under a change of models, and naturality of
\eqref{eq:rational-simple-descent} identifies the rational map in
\eqref{eq:singular-pullback} with ordinary pullback.

When $X$ is smooth we can use the constant augmented simplicial
diagram on a good compactification $(M,D)$. In simplicial degree
zero the coface differential is $\id-\id=0$ and the diagonal
filtration is $P$. Thus the inclusion in that degree gives a
filtered cochain map $K(M,D)\to sK(M,D)$. This augmentation is
a rational quasi-isomorphism, since the constant cosimplicial
complex contracts in positive simplicial degree. It identifies
the simple with $K(M,D)$ in \eqref{eq:localized-mhc}. For a map of
smooth objects we can take constant diagrams on the three pairs
of the graph roof \eqref{eq:smooth-graph-roof}, in which case
\eqref{eq:singular-pullback} reduces to \eqref{eq:smooth-map}.

It remains to identify the structure on cohomology. By
Section~\ref{sec:pairs} the fixed definable structure determines a
meromorphic compactification class in Fujiki's category, and graph
closure compactifies the maps. Fujiki uses Deligne's resolution
construction with pure Hodge structures on compact class-$\cC$
strata \cite[\S1.4 and Proposition~1.4.1]{F80}. We may use the
same proper resolution and logarithmic comparison diagram in both
constructions. As \eqref{eq:simple-filtrations} and
\eqref{eq:singular-cohomological-weight} give Deligne's diagonal
filtration and cohomological shift, the identity on the common
model identifies the two mixed Hodge structures. This identification
is independent of the model by Proposition~\ref{prop:singular-comparison}
and natural by the construction of pullback.
\end{proof}

\subsection{The two filtrations on the simplicial model}\label{sec:simplicial-filtrations}

For rational cohomology we can work equally well on the open
terms or on their compactifications. With
$j_p:U_p\hookrightarrow M_p$ we can write the simple either as
$s\,R\Gamma(U_p,\Q)$ or as $s\,R\Gamma(M_p,Rj_{p*}\Q_{U_p})$.
On $U_p$ a logarithmic form is holomorphic. To define the pole
filtration we return to the pair $(M_p,D_p)$. Over $\C$ we therefore
take
\[
 s\,R\Gamma\bigl(M_p,\Omega_{M_p}^{\bullet}(\log D_p)\bigr),
\]
with the diagonal filtration of \eqref{eq:simple-filtrations},
assigning zero to components contained in the boundary. Acyclic
filtered resolutions give the derived global sections, carrying
the cohomological mixed Hodge complex of sheaves to a mixed Hodge
complex of vector spaces. This is Deligne's construction
\cite[\S8.1.12--8.1.20]{DIII}, extended to class $\cC$ by Fujiki
\cite[\S1.4]{F80}.

In \eqref{eq:simple-residue-indices} a normal circle about a
boundary component and a step in the simplicial direction each
contribute one to the degree. Only the circle contributes a Tate
twist. The pole index counts these circles in a compact term,
and the simplicial degree tells us where that term occurs in the
resolution.

Thus Theorem~\ref{thm:singular-log-functor} lifts Fujiki's functor
\cite[Proposition~1.4.1]{F80} to comparison complexes in
$\DHdg^{+,\mathrm{bc}}$, where refinement maps are invertible.
On global cochains these maps are filtered quasi-isomorphisms
for $F$ and $\Dec L$. For $L$ the spectral sequences agree from
$E_2$ onward, though their first pages can differ, as we saw in
the blow-up of Section~\ref{sec:boundary-blowup}.

For a pair $(X,Z)$ we must also compare the maps representing
restriction $K_{\log}(X)\to K_{\log}(Z)$. The mapping fiber of
such a representative gives the relative complex.

\subsection{Relative complexes and compatible homotopies}\label{sec:relative-complexes}

An object of $\mathsf{Rel}(\A_{\R}^{\cC})$ is a pair $(X,Z)$
with $X\in\A_{\R}^{\cC}$ and $Z\subseteq X$ a definable
analytic-Zariski locally closed subspace such that $Z$, with
its induced structure, belongs to $\A_{\R}^{\cC}$. A morphism
$(X,Z)\to(Y,T)$ is a morphism $f:X\to Y$ in $\A_{\R}^{\cC}$
with $f(Z)\subseteq T$. Properness is required only when stated.

We seek a contravariant functor on these pairs. For this we
must compare the fibers of restriction as the models change.

A relative cocycle of degree $n$ on $(X,Z)$ consists of a cocycle
$a$ on $X$ and a primitive $b$ of its restriction to $Z$. Writing
$\rho:A\to B$ for restriction, we have $d_Aa=0$ and $d_Bb=\rho a$.
Since $b$ has degree $n-1$, the raw indices $r$ on $A$ and $r+1$ on
$B$ give the same weight $n+r$ on graded cohomology. For any
morphism $\rho$ of mixed Hodge comparison complexes we therefore
define the mapping fiber by
\begin{equation}\label{eq:relative-fiber}
 \begin{aligned}
 \operatorname{Fib}(\rho)^n&=A^n\oplus B^{n-1},\qquad
 d(a,b)=(d_Aa,\rho a-d_Bb),\\
 L_r\operatorname{Fib}(\rho)^n
   &=L_rA^n\oplus L_{r+1}B^{n-1},\\
 F^a\operatorname{Fib}(\rho)_{\C}^n
   &=F^aA_{\C}^n\oplus F^aB_{\C}^{n-1}.
 \end{aligned}
\end{equation}
We use these formulas throughout the comparison zigzag, on
objects and arrows. More generally, we translate by the rule
\begin{equation}\label{eq:mhc-translation}
 K[s]^n=K^{n+s},\qquad d_{K[s]}=(-1)^s d_K,\qquad
 L_rK[s]^n=L_{r-s}K^{n+s},\qquad
 F^aK[s]_{\C}^n=F^aK_{\C}^{n+s}.
\end{equation}
With this convention $H^n(\Gr_r^L K[s])$ has weight
$(n+s)+(r-s)=n+r$.

\begin{lemma}[The relative fiber]\label{lem:relative-fiber}
If $A,B\in\MHC^{+,\mathrm{bc}}$, then
$\operatorname{Fib}(\rho)\in\MHC^{+,\mathrm{bc}}$.
A commuting square induces a map of fibers. If its vertical
maps are rational quasi-isomorphisms, so is the induced map.
In the triangulated structure described below the fiber belongs
to the distinguished triangle
\begin{equation}\label{eq:relative-cone-triangle}
 \operatorname{Fib}(\rho)\xrightarrow{\mathrm{pr}_A}A
 \xrightarrow{\rho}B
 \xrightarrow{\ b\mapsto(0,b)\ }\operatorname{Fib}(\rho)[1].
\end{equation}
This formula fixes the sign of the connecting map used here.
\end{lemma}

\begin{proof}
In \eqref{eq:relative-fiber} we have $d^2=0$ since
$d_B\rho=\rho d_A$. The term $\rho a$ disappears in the graded
complex. Indeed, $\rho(L_rA)\subseteq L_rB$, and the second
summand of the fiber at level $r$ carries $L_{r+1}B$. Thus
\[
 \Gr_r^L\operatorname{Fib}(\rho)
 =\Gr_r^LA\oplus(\Gr_{r+1}^LB)[-1].
\]
The second summand contributes weight $(n-1)+(r+1)=n+r$ in
degree $n$, and both have strict Hodge differentials and the
required graded comparison isomorphisms. The long exact
sequence for the subcomplex $B[-1]$ with quotient $A$ gives
bounded finite-dimensional cohomology. A commuting square
acts on the fibers and hence on this sequence, proving the
assertion about quasi-isomorphisms.

To see the sign of the connecting map, write the cone on $\rho$
as $B\oplus A[1]$ with differential
$(b,a)\mapsto(d_Bb+\rho a,-d_Aa)$. Under the filtered isomorphism
$\operatorname{Fib}(\rho)[1]\to\operatorname{Cone}(\rho)$
given by $(a,b)\mapsto(b,-a)$ the cone projection becomes
$(a,b)\mapsto-a$. Rotating the cone triangle back one place
cancels the minus sign and gives \eqref{eq:relative-cone-triangle}.
The shifts agree with the $(1,0)$ convention of
\cite[\S\S2.1 and~4.1]{CG}.
\end{proof}

We formed the fiber on cochains. To use its triangle after
localization we must check that the usual cone triangles give a
triangulated structure, also for diagrams of restrictions.

\begin{auxlemma}[Triangles in the localization]\label{lem:diagram-triangles}
The localization $\DHdg^{+,\mathrm{bc}}$ is triangulated, with
translation \eqref{eq:mhc-translation} and the usual cone triangles.
The same holds for bounded complexes and for finite commuting
diagrams in either category, localized at objectwise rational
quasi-isomorphisms.
\end{auxlemma}

\begin{proof}
The homotopies of Lemma~\ref{lem:mhc-path} have degree $-1$
and may raise $L$ by one. To include them in a complex of maps
let $\mathcal H^j(A,B)$ consist of the degree-$j$ maps $u$ of
graded comparison diagrams preserving $F$ wherever defined
and satisfying
\[
 u(L_r A)\subseteq L_{r-j}B,\qquad
 (Du)(L_r A)\subseteq L_{r-j-1}B,\qquad
 Du=d_Bu-(-1)^j u d_A.
\]
The condition on $Du$ makes $\mathcal H^\bullet(A,B)$ a
subcomplex of the ordinary complex of maps, since $D^2=0$.
By the Leibniz rule both inclusions are preserved under
composition. The degree-zero cycles are the morphisms of mixed
Hodge complexes, and two such cycles differ by a boundary
precisely when they are homotopic in the sense above.

To see that this differential graded category is pretriangulated,
consider maps out of a fixed object $T$. For translations
\eqref{eq:mhc-translation} gives
$\mathcal H^\bullet(T,B[s])=\mathcal H^\bullet(T,B)[s]$.
A degree-$j$ map from $T$ to the cone of $\rho:A\to B$ has
components $(x,y)$ of degrees $j$ and $j+1$ into $B$ and $A$,
and differential
\[
 (Dx+\rho y,-Dy).
\]
Since $\rho y$ already takes $L_rT$ into $L_{r-j-1}B$, the
filtration conditions on $(x,y)$ are just those on the components
separately. Maps into the cone thus form the cone of
$\mathcal H^\bullet(T,A)\to\mathcal H^\bullet(T,B)$, naturally
in $T$. Lemma~\ref{lem:relative-fiber} gives closure under cones.

It follows that the homotopy category is triangulated
\cite[\S4.5]{Kel}. Rational realization preserves translations
and cones, so its kernel is thick. The Verdier quotient by this
kernel inverts precisely the maps with rationally acyclic cone.
Passing first to homotopy classes imposes no extra identifications.
Any functor inverting rational quasi-isomorphisms identifies
the two endpoint projections of the path complex in
Lemma~\ref{lem:mhc-path}, and hence identifies homotopic maps.
This proves the localization property for cochain maps.

For commuting diagrams the maps in $\mathcal H^\bullet$ are
natural families of graded maps. The same proof applies, as
paths, shifts and cones can all be formed objectwise, and all
three operations preserve boundedness.
\end{proof}

A change of resolution of $(X,Z)$ gives two restriction maps to
compare. For the homotopies on $X$ and $Z$ to induce one on the
fiber, they must themselves commute with restriction. Otherwise the
terms involving $\rho$ need not cancel. The prism construction
supplies this compatibility.

Let
$a,b:R\to T$ be two maps of compact hypercover diagrams as
in Lemma~\ref{lem:prism-refinement}, over a finite inverse
diagram of compact bases $\overline X_i$. Put
\begin{equation}\label{eq:diagram-prism}
 S_i^0=R_i\times_{(a_i,b_i),\,T_i\times_{\overline X_i}T_i}
                    \mathscr P(T_i).
\end{equation}
The path spaces and their endpoint evaluations are defined by
finite limits natural in $i$. Consequently the proper refinements
$S_i^0\to R_i$ form a diagram, and the projections to the path
spaces give a simplicial homotopy of diagrams. Resolving by
Theorem~\ref{thm:compatible-resolution} preserves the prism
identities, since we precompose all the prism maps with the
refinement. The cochain homotopies satisfy
\eqref{eq:total-homotopy-shift} and commute with every
restriction map.

If the two maps lie over a fixed map of compact diagrams, we
first pull the target hypercovers back to the source bases and
at the end project the prism maps to the original targets.
For different witnesses of one open diagram we start with a
common graph diagram.

\begin{auxlemma}[Compatible homotopies on fibers]\label{lem:compatible-fiber-homotopies}
Let $f,g$ be commuting squares from $\rho:A\to B$ to
$\rho':A'\to B'$. Suppose homotopies $h_A,h_B$ from the
components of $f$ to those of $g$ satisfy the hypotheses of
Lemma~\ref{lem:mhc-path} and $\rho'h_A=h_B\rho$.
They induce a homotopy of the same kind on the fibers, given by
\begin{equation}\label{eq:relative-homotopy}
 H(a,b)=(h_Aa,-h_Bb).
\end{equation}
The construction is natural in diagrams of such squares.
\end{auxlemma}

\begin{proof}
The minus sign compensates for the differential $-d_B$ on
$B[-1]$. It also makes the cross terms in the second component
of $dH+Hd$ cancel, for their sum is $\rho'h_Aa-h_B\rho a$.
What remains is the difference $g-f$ on the fibers. As the
second summand is shifted in both fibers, $H$ still preserves
$F$ and sends $L_r$ into $L_{r+1}$. The formula commutes with
maps respecting the given homotopies.
\end{proof}

By naturality we can apply
Lemma~\ref{lem:compatible-fiber-homotopies} again to take a
second fiber, and so on any finite number of times.
Lemma~\ref{lem:mhc-path} identifies the two induced maps
after localization. Cancelling common refinement maps as in
Proposition~\ref{prop:singular-comparison} gives canonical
comparisons for all these iterates.

For $(X,Z)\in\mathsf{Rel}(\A_{\R}^{\cC})$ we resolve
$Z\hookrightarrow X$ as a diagram and put
\begin{equation}\label{eq:relative-realization}
 K(X,Z)=\operatorname{Fib}\bigl(K_{\log}(X)\longrightarrow
                                      K_{\log}(Z)\bigr),
\end{equation}
where the arrow is the resulting cochain map. Resolving the commutative square formed by a map of pairs and the two
inclusions gives pullback on the fibers. For two composable maps we
resolve the adjacent squares together, using the canonical
comparisons on their common edge.
This gives a contravariant functor on $\mathsf{Rel}(\A_{\R}^{\cC})$
with rational realization $R\Gamma(X,Z;\Q)$.

On cohomology we take $W_wH^n=L_{w-n}H^n$ and the filtration
induced by $F$. The shift in \eqref{eq:mhc-translation} accounts
for the change of degree at the connecting map in
\eqref{eq:relative-cone-triangle}. Thus this map too preserves
both cohomological filtrations, and we have the whole relative
sequence in rational mixed Hodge structures.

\begin{auxlemma}[The triangle of a triple]\label{lem:relative-triple}
Let $Z\subseteq Y\subseteq X$ be inclusions for which $(X,Y)$,
$(X,Z)$ and $(Y,Z)$ belong to $\mathsf{Rel}(\A_{\R}^{\cC})$.
There is a natural distinguished triangle
\begin{equation}\label{eq:relative-triple}
 K(X,Y)\longrightarrow K(X,Z)\longrightarrow K(Y,Z)
 \longrightarrow K(X,Y)[1].
\end{equation}
\end{auxlemma}

\begin{proof}
Write $A\xrightarrow{u}B\xrightarrow{v}C$ for the restrictions
obtained by resolving the triple. The maps of fibers are
$(a,b)\mapsto(a,vb)$ and $(a,c)\mapsto(ua,c)$. The map
$(a,b)\mapsto(b,0)$ is a null-homotopy of their composite.
It induces the following map from the cone of the first
map of fibers to $\operatorname{Fib}(v)$.
\[
 ((a,c),(a',b'))\longmapsto(ua+b',c).
\]
In the cone differential the last component is $-ua'+db'$,
so the two occurrences of $ua'$ cancel in the first component
of the image. This gives a surjective cochain map preserving
both filtrations, for at level $L_r$ the four indices are
$r,r+1,r-1,r$ and the Hodge index is unchanged.

It remains to examine the kernel. Here $c=0$ and $b'=-ua$,
so we are left with $(a,a')\mapsto(da+a',-da')$, the
differential of the contractible cone of $\id_A$. The comparison
is therefore a rational quasi-isomorphism, and
\eqref{eq:relative-triple} is a cone triangle in the localization
by Lemma~\ref{lem:diagram-triangles}. The construction commutes
throughout with maps of restriction diagrams.
\end{proof}

For a closed definable analytic subspace $Z\subset X$, put
\begin{equation}\label{eq:cohomology-with-support}
 K_Z(X)=K(X,X\setminus Z).
\end{equation}
Here the primitive is given on $X\setminus Z$. The rational
realization is cohomology with support in $Z$, and the triangle
is $K_Z(X)\to K_{\log}(X)\to K_{\log}(X\setminus Z)
\to K_Z(X)[1]$.

\subsection{Compact supports and proper pullback}\label{sec:compact-supports}

Choose a compact witness $X=\overline X\setminus B$ with
$\overline X$ in class $\cC$. A compactly supported class
is represented by a cocycle on $\overline X$
together with a primitive of its restriction to $B$. We resolve
the inclusion $B\hookrightarrow\overline X$, treating both spaces
as compact spaces with empty boundary, and put
\begin{equation}\label{eq:compact-support-realization}
 K_c(X)=K(\overline X,B).
\end{equation}
For the inclusions $j:X\hookrightarrow\overline X$ and
$i:B\hookrightarrow\overline X$, the sheaf sequence
\begin{equation}\label{eq:compact-support-sheaves}
 0\longrightarrow j_!\Q_X\longrightarrow\Q_{\overline X}
 \longrightarrow i_*\Q_B\longrightarrow0
\end{equation}
is exact on stalks. As $\overline X$ is compact, taking derived
sections identifies the rational fiber with $R\Gamma_c(X,\Q)$.

Removing a closed subspace from $X$ may leave an open set which
is no longer dense in $\overline X$. We continue to require
$\overline X$ to be in class $\cC$, but now allow $B$ to contain
whole components. Again write $X=\overline X\setminus B$.
If $M$ is the reduced closure of $X$ in $\overline X$, the
sheaf sequence shows that restriction
$K(\overline X,B)\to K(M,M\cap B)$ induces the identity on
$R\Gamma_c(X,\Q)$, and so is an isomorphism after localization.

A map $\overline f$ of compact witnesses sends $X$ into $Y$
precisely when $\overline f^{-1}(B_Y)\subseteq B_X$. To pull a
primitive back from $B_Y$ to $B_X$ we need the reverse inclusion as
well. On the graph roof, equality expresses properness.

\begin{proposition}[The compact-support functor]\label{prop:compact-support-functor}
The construction \eqref{eq:compact-support-realization} is
independent of the compact witness up to canonical comparisons
and gives a contravariant functor
\begin{equation}\label{eq:compact-support-functor}
 K_c:\bigl((\A_{\R}^{\cC})_{\mathrm{prop}}\bigr)^{\mathrm{op}}
       \longrightarrow\DHdg^{+,\mathrm{bc}}.
\end{equation}
Its rational realization is $R\Gamma_c(-,\Q)$ with proper
pullback. On compact spaces it agrees naturally with $K_{\log}$.
\end{proposition}

\begin{proof}
Take a compact graph dominating two witnesses of $X$. Both
projections are isomorphisms over $X$, and the inverse image
of either boundary is the boundary of the graph. Thus we can
pull back both compact inclusion diagrams to the graph.
By \eqref{eq:compact-support-sheaves} each map of relative
fibers so obtained realizes the identity of $R\Gamma_c(X,\Q)$
and is a rational quasi-isomorphism. If we use two such graphs,
the diagram homotopies on a further common domination induce
homotopies of the maps of fibers by \eqref{eq:relative-homotopy}.
This proves independence of the comparison and the cocycle
identity.

For a proper morphism $f:X\to Y$ in $\A_{\R}^{\cC}$,
Proposition~\ref{prop:proper} gives the compact graph roof
\begin{equation}\label{eq:compact-proper-boundary}
 \overline X\xleftarrow{q}\overline X'
 \xrightarrow{\overline f}\overline Y,\qquad
 q^{-1}(B_X)=B_{X'}=\overline f^{-1}(B_Y).
\end{equation}
Both arrows act on the compact inclusion diagrams, and $q^*$
is invertible by the comparison of witnesses. Thus we put
\[
 K_c(f)=(q^*)^{-1}\overline f^*.
\]
On rational cochains the boundary equalities identify the
pullback of extension by zero with extension by zero of the
pullback. This is the usual proper pullback on $R\Gamma_c$,
for inverse images of compact supports are compact.

Two roofs give the same map by passage to a common graph
refinement. For composable proper maps
Corollary~\ref{cor:proper-category} gives a single diagram
with the same boundary equalities, in which the restrictions
compose. The identity roof gives the identity, and if $X$ is
compact we may take $B=\varnothing$, recovering $K_{\log}(X)$.
\end{proof}

For comparison with Fujiki we use the same inclusion diagrams
and resolutions as in
\cite[Proposition~1.4.1 and the following paragraph, p.~638]{F80}.
Theorem~\ref{thm:singular-log-functor} identifies the ordinary
terms, while \eqref{eq:relative-fiber} gives Deligne's relative
filtrations \cite[\S8.3.8 and Proposition~8.3.9]{DIII}.
The cohomological filtrations therefore agree. Comparing the
diagrams identifies the relative maps as well as the proper
pullbacks.

\subsection{Closed covers and localization}\label{sec:localization}

Removing a closed subspace adds its closure to the boundary of
a compact witness. We must therefore compute the complex of a
union from the two restrictions to the intersection.

\begin{auxlemma}[Descent for a closed cover]\label{lem:closed-cover}
Suppose $V\in\A_{\R}^{\cC}$ is covered by two closed definable
analytic subspaces $A$ and $B$. Put $C=A\cap B$. The two
restrictions identify $K_{\log}(V)$ with the fiber of the
difference map $K_{\log}(A)\oplus K_{\log}(B)\to K_{\log}(C)$
in $\DHdg^{+,\mathrm{bc}}$. The same holds with $K_c$ in place
of $K_{\log}$.
\end{auxlemma}

\begin{proof}
Pushing the constant sheaves of the pieces forward to $V$ gives
an exact sequence
\begin{equation}\label{eq:closed-cover-sheaves}
 0\longrightarrow\Q_V\longrightarrow\Q_A\oplus\Q_B
 \xrightarrow{\mathrm{res}_A-\mathrm{res}_B}\Q_C
 \longrightarrow0.
\end{equation}
At a point of $C$ we have the diagonal followed by the
difference map on copies of $\Q$, and elsewhere the only
nonzero map is the identity.

If we resolve the square as a whole, the two restrictions
from $V$ to $C$ coincide on cochains. We may therefore take
zero for the primitive of their difference, obtaining the
filtered cochain map
\begin{equation}\label{eq:closed-cover-fiber}
 K_{\log}(V)\longrightarrow
 \operatorname{Fib}\bigl(K_{\log}(A)\oplus K_{\log}(B)
                              \longrightarrow K_{\log}(C)\bigr),
 \qquad x\longmapsto(x|_A,x|_B,0).
\end{equation}
With a functorial resolution of the constant sheaves throughout
the square, the rational descent maps compare
\eqref{eq:closed-cover-fiber} with the map to the fiber obtained
by taking derived sections of \eqref{eq:closed-cover-sheaves}.
Exactness makes the latter a quasi-isomorphism, so
\eqref{eq:closed-cover-fiber} becomes invertible after localization.

For compact supports choose a compact witness $\overline V$ and
take the closures of $A,B,C$ in it. For each of the four spaces
$W$ write $j_W:W\hookrightarrow\overline W$ for the open inclusion
and $i_W:B_W\hookrightarrow\overline W$ for its boundary.
By \eqref{eq:compact-support-sheaves} the maps
\[
 j_{W!}\Q_W\longrightarrow
 \operatorname{Fib}\bigl(\Q_{\overline W}\longrightarrow
                          i_{W*}\Q_{B_W}\bigr),\qquad x\longmapsto(x,0),
\]
are quasi-isomorphisms. They commute with restriction because
$B_W=\overline W\cap B_V$ for each of the four spaces $W$.
Apply functorial Godement resolutions and push forward to
$\overline V$.
On the left we obtain the Godement resolution of the exact
sequence \eqref{eq:closed-cover-sheaves} extended by zero to
$\overline V$. On the right the two composites agree on cochains.
Taking sections therefore gives \eqref{eq:closed-cover-fiber} for $K_c$, with
the same zero primitive.
\end{proof}

\begin{theorem}[Compact-support localization]\label{thm:compact-localization}
Let $X\in\A_{\R}^{\cC}$, let $Z\subset X$ be a closed definable
analytic subspace and put $U=X\setminus Z$. There is a natural
distinguished triangle
\begin{equation}\label{eq:compact-localization}
 K_c(U)\xrightarrow{j_!}K_c(X)\xrightarrow{i^*}K_c(Z)
 \longrightarrow K_c(U)[1].
\end{equation}
Its rational realization is the compact-support localization
triangle. The first map is extension by zero, and the second
is proper pullback along the closed inclusion. The resulting
long exact sequence of mixed Hodge structures is natural under
proper pullback along $f:X'\to X$, with $Z'=f^{-1}(Z)$ and
$U'=X'\setminus Z'$.
\end{theorem}

\begin{proof}
Choose $X=\overline X\setminus B$, let $A$ be the analytic
closure of $Z$ in $\overline X$, and put $C=A\cap B$ and
$V=A\cup B$. By the closure theorem and stability of class
$\cC$, these compact spaces belong to $\A_{\R}^{\cC}$ and
\[
 Z=A\setminus C,\qquad U=\overline X\setminus V.
\]
Resolving the diagram gives ordinary complexes $M,A_0,B_0,C_0$
at $\overline X,A,B,C$ respectively, with restrictions
\[
 \alpha:M\to A_0,\quad \beta:M\to B_0,\quad
 u:A_0\to C_0,\quad v:B_0\to C_0,
 \qquad u\alpha=v\beta.
\]
Thus $K_c(X)$ is represented by $\operatorname{Fib}(\beta)$,
$K_c(Z)$ by $\operatorname{Fib}(u)$ and restriction by
$(m,b)\mapsto(\alpha m,vb)$. To identify the fiber of this
map with $K_c(U)$, write it out as
\begin{equation}\label{eq:localization-four-terms}
 \begin{aligned}
 Q^n&=M^n\oplus B_0^{n-1}\oplus A_0^{n-1}\oplus C_0^{n-2},\\
 d(m,b,a,c)&=(dm,\beta m-db,\alpha m-da,vb-ua+dc).
 \end{aligned}
\end{equation}
At raw level $r$ the indices are $r,r+1,r+1,r+2$, with the
same Hodge index throughout. The outer fiber accounts for the
minus sign in $vb-ua=-(ua-vb)$. Interchanging the two middle
summands therefore identifies $Q$ with
\[
 \operatorname{Fib}\bigl(M\xrightarrow{(\alpha,\beta,0)}
           \operatorname{Fib}(A_0\oplus B_0\xrightarrow{u-v}C_0)\bigr).
\]
The inner fiber computes the complex of $V$. Thus
Lemmas~\ref{lem:closed-cover} and~\ref{lem:relative-fiber}
give a rational quasi-isomorphism $K(\overline X,V)\to Q$.
By \eqref{eq:compact-support-sheaves} this pair computes
$K_c(U)$ even if $V$ contains a component of $\overline X$.
Applying \eqref{eq:relative-cone-triangle} now gives
\eqref{eq:compact-localization}.

Under this comparison the projection $(m,b,a,c)\mapsto(m,b)$
restricts the primitive on $V$ to $B$. On sheaves this amounts
to including the sections extended by zero from $U$ among
those extended by zero from $X$. Taking derived sections
gives the stated rational triangle and identifies $j_!$.
For nested opens the boundary inclusions compose, and so do
the maps $j_!$.

If $f:X'\to X$ is proper and $Z'=f^{-1}(Z)$, a graph roof
satisfying \eqref{eq:compact-proper-boundary} takes the closure
of $Z'$ into the closure of $Z$. Resolving the resulting map
of diagrams proves naturality. Common refinements give
independence of the choices.
\end{proof}

Consider also a covering of $X\in\A_{\R}^{\cC}$ by two
definable analytic-Zariski opens $U,V$. For ordinary cohomology
restriction gives the triangle
\begin{equation}\label{eq:ordinary-mayer-vietoris}
 K_{\log}(X)\longrightarrow K_{\log}(U)\oplus K_{\log}(V)
 \xrightarrow{\mathrm{res}_U-\mathrm{res}_V}K_{\log}(U\cap V)
 \longrightarrow K_{\log}(X)[1].
\end{equation}
As in \eqref{eq:closed-cover-fiber}, on resolving the square of
inclusions we can use the two restrictions and zero to map into
the fiber of the difference. Restricting a flasque resolution
on $X$ to the cover identifies this filtered map rationally
with the Mayer--Vietoris comparison. Lemma~\ref{lem:relative-fiber}
then gives the Hodge triangle.

For compact supports, extension by zero replaces restriction. In a
fixed compactification, inclusion of open sets reverses inclusion of
their complements. To obtain the Mayer--Vietoris triangle, write $X=M\setminus B$ and
put
$B_W=B\cup\overline{X\setminus W}^{\,M}$ for $W=U,V,U\cap V$.
Then
\[
 B_U\cap B_V=B,\qquad B_U\cup B_V=B_{U\cap V}.
\]
On resolving these four boundaries together with their inclusions
in $M$, we have a map from the constant square with value
$K_{\log}(M)$ to the square of boundary complexes. Both squares
are homotopy Cartesian, the latter by Lemma~\ref{lem:closed-cover}.
The square of fibers is therefore homotopy Cartesian too, for
its total fiber is the fiber of the map of total fibers, up to
the sign for interchanging fiber directions. As $K(M,B_W)$
computes $K_c(W)$ even when $B_W$ contains whole components,
this gives the triangle
\begin{equation}\label{eq:compact-mayer-vietoris}
 K_c(U\cap V)\longrightarrow K_c(U)\oplus K_c(V)
 \longrightarrow K_c(X)\longrightarrow K_c(U\cap V)[1].
\end{equation}
The first arrow extends by zero from $U\cap V$ to $U$ and
to $V$. The second sends $(a,b)$ to $j_{U!}a-j_{V!}b$, where
$j_U,j_V$ are the inclusions into $X$
(see \eqref{eq:compact-support-sheaves}).

\subsection{The modification triangle}\label{sec:modification-triangle}

Let $\pi:\widetilde X\to X$ be a proper morphism in
$\A_{\R}^{\cC}$ which is an isomorphism off a closed definable
analytic subspace $Z\subseteq X$. In the analogue of the closed-cover sequence for $\widetilde X$ and
$Z$, the inverse image $E=(\pi^{-1}Z)_{\mathrm{red}}$ takes the place
of the intersection. Write $i:Z\hookrightarrow X$,
$e:E\hookrightarrow\widetilde X$ and $p:E\to Z$ for the other
three maps of the square.

\begin{proposition}[Modification descent]\label{prop:modification-triangle}
There are distinguished triangles
\begin{equation}\label{eq:modification-triangle}
 K_{\log}(X)\xrightarrow{(\pi^*,i^*)}
 K_{\log}(\widetilde X)\oplus K_{\log}(Z)
 \xrightarrow{e^*-p^*}K_{\log}(E)
 \longrightarrow K_{\log}(X)[1]
\end{equation}
and
\begin{equation}\label{eq:compact-modification-triangle}
 K_c(X)\xrightarrow{(\pi^*,i^*)}
 K_c(\widetilde X)\oplus K_c(Z)
 \xrightarrow{e^*-p^*}K_c(E)
 \longrightarrow K_c(X)[1].
\end{equation}
Their rational realizations are the corresponding modification
triangles, and their cohomology sequences are sequences of
mixed Hodge structures.
\end{proposition}

\begin{proof}
On resolving the square we have $e^*\pi^*=p^*i^*$ on cochains,
so $(\pi^*,i^*,0)$ maps into the fiber of $e^*-p^*$. To check
the rational comparison locally on $X$, use functorial
resolutions in the square to form
\[
 \Q_X\longrightarrow
 \operatorname{Fib}\bigl(R\pi_*\Q_{\widetilde X}\oplus i_*\Q_Z
             \xrightarrow{e^*-p^*} i_*Rp_*\Q_E\bigr).
\]
Off $Z$ this is the comparison for an isomorphism.
For $z\in Z$ the geometric fibers $p^{-1}(z)$ and $\pi^{-1}(z)$
have the same underlying topological space. Write
$C_z=R\Gamma(\pi^{-1}z,\Q)$ and let
$\eta:\Q\to C_z$ be the unit. By proper base change
\cite[Theorem~20.18.2, tag~09V6]{Stacks} the stalk diagram is
\begin{equation}\label{eq:modification-stalk}
 \Q\longrightarrow C_z\oplus\Q\longrightarrow C_z,
 \qquad v\longmapsto(\eta v,v),\qquad
 (c,v)\longmapsto c-\eta v.
\end{equation}
In the coordinates $(c-\eta v,v)$ the second map is projection
onto $C_z$. Its fiber is the sum of $\Q$, identified by the
first map, and the contractible fiber of $\id_{C_z}$. This
proves that the comparison is a quasi-isomorphism on every
stalk, and taking derived sections gives the ordinary triangle.

For the second triangle take a compactification of the square
as in Proposition~\ref{prop:diagram-compactification}. All four
maps are proper. Each source boundary is therefore the inverse
image of the target boundary by Proposition~\ref{prop:proper}.
The comparison with extension by zero in the proof of
Lemma~\ref{lem:closed-cover} applies to the whole square.

For $W=X,\widetilde X,Z,E$ let $h_W:\overline W\to\overline X$
be the resulting map. Apply the Godement resolution to
$j_{W!}\Q_W$ and push forward by $h_W$. At a point of the boundary
of $\overline X$ all four stalk complexes are acyclic by proper
base change, since each fiber lies in the corresponding boundary.
At a point of $Z$ the restrictions from $X$ to $Z$ and from
$\widetilde X$ to $E$ are quasi-isomorphisms on stalks. Over $X\setminus Z$ the pullbacks by $\pi$ and by $p$ are
quasi-isomorphisms on stalks, the latter between acyclic complexes. Thus the total fiber is acyclic.

The complexes are bounded below with flasque terms, so the total fiber
remains acyclic on taking sections. The comparison with the
relative complexes commutes on cochains and hence gives precisely
$(\pi^*,i^*,0)$. This proves the second triangle. The comparisons
of diagrams give naturality in both cases, with proper pullback
for compact supports.
\end{proof}

For a resolution of singularities the two extra terms come
from the discriminant and the exceptional set. Nothing in
the stalk calculation required the upper vertices to be smooth,
a point we shall use in the cubical construction.

\subsection{Exterior products on the ordinary complexes}\label{sec:ordinary-products}

Each boundary component of a product of good pairs comes
from one of the factors. Exterior multiplication of logarithmic
forms therefore adds the pole indices as well as the holomorphic
degrees. For comparison complexes we take the usual tensor
differential and the convolution filtrations
\begin{equation}\label{eq:mhc-tensor}
 \begin{aligned}
 d(x\otimes y)&=dx\otimes y+(-1)^{|x|}x\otimes dy,\\
 L_r(A\otimes B)&=\sum_{s+t=r}L_sA\otimes L_tB,\\
 F^p(A_{\C}\otimes B_{\C})
   &=\sum_{a+b=p}F^aA_{\C}\otimes F^bB_{\C}.
 \end{aligned}
\end{equation}
To see that \eqref{eq:mhc-tensor} defines a tensor product
of mixed Hodge complexes \cite[\S8.1.24]{DIII}, consider a
K\"unneth summand
$H^i(\Gr_s^LA)\otimes H^j(\Gr_t^LB)$ of $H^n(\Gr_r^L(A\otimes B))$.
As $i+j=n$ and $s+t=r$, its weight is $(i+s)+(j+t)=n+r$.
For strictness with respect to $F$, choose filtered complements
to boundaries and cycles in each of the two graded complexes.
Strictness in each factor gives a splitting into cohomology and
filtered contractible summands. Tensoring these splittings gives
strictness for the product.

K\"unneth over a field also gives the graded comparisons and
preserves bounded finite-dimensional cohomology. The tensor
product preserves rational quasi-isomorphisms in each variable
and descends to the localization with symmetry
$x\otimes y\mapsto(-1)^{|x||y|}y\otimes x$.

For good pairs the geometric product is
\[
 (M,D)\times(N,E)=
 \bigl(M\times N,(D\times N)\cup(M\times E)\bigr).
\]
The compact space belongs to class $\cC$ and the boundary is
SNC. On the rational side we represent $Rj_*$ as in
\eqref{eq:global-log-models} by the cosimplicial Godement
resolution on the open part. The Alexander--Whitney product respects the canonical sheaf
filtrations. Indeed, the inclusions of the truncated complexes induce
the map
\[
 \tau_{\leq s}A\otimes\tau_{\leq t}B
          \longrightarrow\tau_{\leq s+t}(A\otimes B).
\]
In degree $s+t$ both inputs are cycles.

On discontinuous sections two families $(s_x)_x$ and $(t_y)_y$
give the family $(s_x\otimes t_y)_{(x,y)}$. For $h:X'\to X$
and $k:Y'\to Y$, pulling back the product family gives
$(s_{h(x')}\otimes t_{k(y')})_{(x',y')}$, the product of the
pulled-back families. The construction also commutes with
passage to germs. Iterating gives natural products in each
degree of the Godement resolutions, compatible with cofaces
and codegeneracies.

In the de Rham comparison of \eqref{eq:global-log-models},
both constants and logarithmic forms map to the canonically
filtered complex $j_*G_U(\Omega_U^\bullet)$. The inclusion of
constants, restriction of forms and Godement augmentation all
respect products, as do scalar extension and the identity
$(L_M,\tau)\to(L_M,P)$. When we apply the Godement resolution
on the compact space to this whole zigzag, the same naturality
gives a commuting exterior product on the global comparison
diagrams. Here the Alexander--Whitney product has a sign
$(-1)^{bc}$, for in \eqref{eq:global-godement} a resolution
degree $b$ crosses a sheaf degree $c$.

For hypercovers the product of $x\in K(M_p,D_p)^i$ and
$y\in K(N_q,E_q)^j$ lies on $M_p\times N_q$, in degree
$p+q+i+j$ of the bisimplicial simple. The map to this simple
from the tensor product of the two simples is
\begin{equation}\label{eq:product-total-sign}
 x\otimes y\longmapsto(-1)^{iq}\,x\boxtimes y.
\end{equation}
The target differential and raw filtration are
\begin{equation}\label{eq:product-bisimple}
 D=\delta_1+(-1)^p\delta_2+(-1)^{p+q}d,\qquad
 L_r=P_{r+p+q}.
\end{equation}
The order of the degrees changes from $p,i,q,j$ to $p,q,i,j$,
accounting for the sign in \eqref{eq:product-total-sign}.
The terms $\delta_1,\delta_2,d_x,d_y$ have respective exponents
$iq$, $iq+p$, $iq+p+q$, $iq+p+q+i$ on either side of the
cochain identity. For inputs at raw levels $s,t$ the pole
levels add to $(s+p)+(t+q)=(s+t)+(p+q)$, so the map preserves
$L$ as well as $F$.

The diagonal, whose $n$th term is the product of the two
$n$th terms, is a proper hypercover of $X\times Y$. Its
matching maps are the products of the matching maps, since
finite limits commute with products. To pull our cochain
back to degree $p+q$ on the diagonal we use the front and
back faces of a single simplex. Let
$\alpha:[p]\hookrightarrow[p+q]$ have image $\{0,\ldots,p\}$
and $\beta:[q]\hookrightarrow[p+q]$ have image
$\{p,\ldots,p+q\}$. The Alexander--Whitney map is
\begin{equation}\label{eq:product-aw}
 x\otimes y\longmapsto
 (-1)^{iq}\,\alpha^*x\boxtimes\beta^*y
 \quad\text{in }K(M_{p+q}\times N_{p+q},D\cup E)^{i+j}.
\end{equation}
The coface identities give compatibility with the simplicial
differential, and the internal signs are those of
\eqref{eq:product-total-sign}. The simplicial degree is still
$p+q$, so the calculation of the filtrations is unchanged.

\smallskip
\noindent\emph{Interchanging the two blocks.}
To prove symmetry we first construct a homotopy interchanging the
front and back faces in \eqref{eq:product-aw} while keeping $x,y$ in
that order. It lowers simplicial degree by one and may therefore
raise $L$ by one. On simplex chains write
$\Delta[0,\ldots,n]=\sum_{k=0}^n[0,\ldots,k]\otimes[k,\ldots,n]$
and let $\tau$ be the graded flip. In place of a single cut
at $k$ take an interval $[u,v]$ and put
\begin{equation}\label{eq:aw-interchange}
 S[0,\ldots,n]=
 \sum_{0\leq u<v\leq n}(-1)^{u+(v-u)(n-v)}
 [0,\ldots,u,v,\ldots,n]\otimes[u,\ldots,v],
\end{equation}
using the same formula on each ordered face. For instance,
$S[0,1]=[0,1]\otimes[0,1]$. We have
\[
 \partial S+S\partial=\tau\Delta-\Delta.
\]
To verify the formula, we need consider only deletions of the
ends of the interval, for the others cancel against $S\partial$.
If $u>0$, deleting $u$ in the first factor cancels with deleting
$u-1$ in the second factor for $[u-1,v]$. Similarly, if $v<n$,
deleting $v$ in the first factor pairs with deleting $v+1$ in
the second factor for $[u,v+1]$. The unpaired deletions in the
first factor, at $u=0$ and $v=n$, give the cuts of $\tau\Delta$
with $k>0$ and of $-\Delta$ with $k<n$, respectively. There
remain the second-factor boundaries for the intervals $[u,u+1]$.
Their sum telescopes to $[0,\ldots,n]\otimes([0]-[n])$,
supplying just the two missing cuts.

For inputs of bidegrees $(p,i),(q,j)$ we use the terms of
bidegree $(p,q)$ in \eqref{eq:aw-interchange} with $n=p+q-1$.
Each pair of faces gives two injections into $[n]$ along which
we can pull back the inputs before multiplying. The sum of
these products with the indicated coefficients and the common
sign $(-1)^{iq}$ of \eqref{eq:product-aw} is a natural homotopy
$h$. It vanishes if either $p$ or $q$ is zero. As the simplicial
degree of the output has dropped by one, the internal differentials
cancel in $Dh+hD$. The chain identity above therefore interchanges
the blocks with sign $(-1)^{pq}$, leaving the order of the
internal product fixed.

\begin{theorem}[Ordinary K\"unneth]\label{thm:ordinary-kunneth}
The exterior product defines a natural isomorphism
\begin{equation}\label{eq:ordinary-kunneth}
 K_{\log}(X)\otimes K_{\log}(Y)
 \xrightarrow{\ \sim\ }K_{\log}(X\times Y)
 \quad\text{in }\DHdg^{+,\mathrm{bc}}.
\end{equation}
These maps are associative, unital, and symmetric in the
localized category, with the cochain symmetry of
\eqref{eq:mhc-tensor}. They induce the ordinary K\"unneth
isomorphisms of rational mixed Hodge structures.
\end{theorem}

\begin{proof}
We first identify the product on rational cochains. For the
open hypercover $U_\bullet\to X$ with $j_p:U_p\hookrightarrow M_p$
we have natural cochain maps
\[
 \Gamma(X,G_X\Q_X)
 \longrightarrow
 s\,\Gamma(U_\bullet,G_{U_\bullet}\Q_{U_\bullet})
 \longrightarrow
 s\,\mathbf R_{M_\bullet}(j_{\bullet*}G_{U_\bullet}\Q_{U_\bullet}).
\]
Here $s$ denotes the simplicial simple. The first map pulls
back to simplicial degree zero and is a quasi-isomorphism by
descent. The second is the simple of the natural levelwise
quasi-isomorphisms \eqref{eq:open-rational-comparison}.
Both commute with products, for on degree-zero augmentations
\eqref{eq:product-aw} reduces to the original exterior product.
Thus under the cosimplicial Eilenberg--Zilber comparison
\cite[\S\S8.1.25--8.1.26]{DIII} we have the rational cross
product. Each open part has finite homotopy type, as one sees
by triangulating the compact witness compatibly with its
boundary, so rational K\"unneth gives a quasi-isomorphism.

Refining the two factors refines their product, and
\eqref{eq:product-aw} commutes with all three pullbacks.
Common refinements therefore give naturality and independence
of choices. For three factors, both parenthesizations divide the vertices into
the same three blocks. The signs agree because each internal degree
crosses the same later simplicial degrees. The unit is the augmentation
$\Q(0)\to K_{\log}(\mathrm{pt})$ taking $1$ to the constant
cochain.

It remains to prove symmetry. We interchange the blocks one
cosimplicial direction at a time. On the hypercovers the
homotopy preserves $F$ and the pole levels. In the simple
$P_{r+p+q}=P_{(r+1)+(p+q-1)}$, so the raw level rises by one.

At each Godement stage the sheaf degree comes first in
\eqref{eq:global-godement}. For bidegrees $(a,b),(c,d)$ the
sign of the interchange homotopy is $(-1)^{bc+a+c}$. The product
accounts for $bc$, and the operator of degree $-1$ passes the
two sheaf degrees.

Interchange the outer Godement blocks first. The first input now
takes the back $b$-face and the second the front $d$-face, with
sign $(-1)^{bc+bd}$. To apply the inner homotopy keep these faces
and this sign. Indeed, if $R_{b,d}$ denotes the unsigned pair of
face maps followed by the pairing, the outer coface differential
satisfies
\[
 \delta R_{b,d}(x,y)=(-1)^d R_{b+1,d}(\delta x,y)
                             + R_{b,d+1}(x,\delta y).
\]
With the inner homotopy as pairing the output sheaf degree is
$a+c-1$. Thus the outer coface terms in $Dh+hD$ cancel, leaving
the inner homotopy identity with coefficient $(-1)^{bc+bd}$.

The outer homotopy preserves the sheaf filtrations. For the inner
one, inputs in $\tau_{\leq s}$ and $\tau_{\leq t}$ give an output
of degree at most $s+t-1$, hence in $\tau_{\leq s+t}$. The inner
homotopy vanishes on pairs of augmented forms, both of Godement
degree zero. Thus both homotopies respect the comparison arrows.

On the reversed hypercover faces a vertex homotopy has sign
$(-1)^{iq+pq+p+q}$. The last two terms in the exponent come from
\eqref{eq:product-bisimple}. After the two Godement interchanges
we are left with the graded commutative product of forms.
The internal flip thus has sign $(-1)^{ij}$, and
$iq+pq+ij\equiv(p+i)(q+j)+jp\pmod 2$ gives the total graded
flip followed by \eqref{eq:product-aw} in the opposite order.
Lemma~\ref{lem:mhc-path} identifies the two products in the
localization.
\end{proof}

Pullback along the diagonal $X\to X\times X$ in
$\A_{\R}^{\cC}$ gives the ordinary cup product. By the theorem,
this product is graded commutative and compatible with the
mixed Hodge structures.

\subsection{Exterior products with compact supports}\label{sec:compact-products}

Two relative cocycles determine a primitive of the product on each
boundary piece. On the intersection these particular primitives
differ by a coboundary. A cochain with this coboundary supplies the
fourth term, two degrees below the first.

Let $\rho:A\to B$ and $\sigma:C\to D$ be the two boundary
restrictions. Tensoring them gives a square with entries
$C_{00}=A\otimes C$, $C_{10}=B\otimes C$, $C_{01}=A\otimes D$
and $C_{11}=B\otimes D$. Its total fiber is
\begin{equation}\label{eq:product-four-terms}
 \begin{aligned}
 Q^n&=C_{00}^n\oplus C_{10}^{n-1}\oplus C_{01}^{n-1}
                         \oplus C_{11}^{n-2},\\
 d(x,b,c,t)&=\bigl(dx,(\rho\otimes1)x-db,
       (1\otimes\sigma)x-dc,
       (\rho\otimes1)c-(1\otimes\sigma)b+dt\bigr).
 \end{aligned}
\end{equation}
Thus for a cocycle the coboundary of $t$ is the difference
of the restrictions of $b$ and $c$. The raw indices are
$r,r+1,r+1,r+2$, with no further shift of the Hodge filtration.
For $(a,b)\in\operatorname{Fib}(\rho)^u$ and
$(c,d)\in\operatorname{Fib}(\sigma)^v$ the map from the
tensor product of the fibers to $Q$ is
\begin{equation}\label{eq:tensor-fiber-sign}
 (a,b)\otimes(c,d)\longmapsto
 \bigl(a\otimes c,\ b\otimes c,\ (-1)^u a\otimes d,
                         \ (-1)^{u-1}b\otimes d\bigr).
\end{equation}
The signs have the same origin as for the bisimplicial
product. If $\epsilon,\epsilon'\in\{0,1\}$ are the two fiber
degrees, the internal degree $i$ of the first factor crosses
the second fiber degree with sign $(-1)^{i\epsilon'}$.
The degrees $i=u$ of $a$ and $i=u-1$ of $b$ give the two
signs in \eqref{eq:tensor-fiber-sign}. The differential becomes
$\delta_1+(-1)^\epsilon\delta_2+(-1)^{\epsilon+\epsilon'}d$,
which gives the last entry of \eqref{eq:product-four-terms}
with the indicated signs. The raw shifts add to
$\epsilon+\epsilon'$, so \eqref{eq:tensor-fiber-sign} is an
isomorphism of filtered comparison complexes.

For compact witnesses $(\overline X,B_X)$ and
$(\overline Y,B_Y)$ the boundary of the product is $V=V_1\cup V_2$,
where
\[
 V_1=B_X\times\overline Y,\qquad V_2=\overline X\times B_Y,
 \qquad V_1\cap V_2=B_X\times B_Y .
\]
The ordinary exterior products at $\overline X\times\overline Y$,
$V_1$, $V_2$ and $V_1\cap V_2$ commute with restriction on
cochains of the product hypercovers. To compute the boundary
complex, we compare this square with the closed-cover square
for $V_1\cup V_2$ on a common refinement.

With $V_1$ first, the map to the intersection is restriction
from $V_1$ minus restriction from $V_2$. The outer fiber negates
this difference, as in the last entry of \eqref{eq:product-four-terms}.
Thus \eqref{eq:closed-cover-fiber} identifies
$K(\overline X\times\overline Y,V)=K_c(X\times Y)$ with the
total fiber of the square of ordinary complexes. To obtain the exterior product with compact supports, compose
\eqref{eq:tensor-fiber-sign} first with the map of total fibers
induced by the ordinary products, then with the inverse of the
closed-cover comparison.

\begin{theorem}[Compact-support K\"unneth]\label{thm:compact-kunneth}
There is a natural isomorphism
\begin{equation}\label{eq:compact-kunneth}
 K_c(X)\otimes K_c(Y)\xrightarrow{\ \sim\ }K_c(X\times Y).
\end{equation}
It is compatible with proper pullback, is associative,
unital, and symmetric in $\DHdg^{+,\mathrm{bc}}$, and
induces the compact-support K\"unneth isomorphism of rational
mixed Hodge structures.
\end{theorem}

\begin{proof}
The ordinary products are rational quasi-isomorphisms at the
four vertices and remain so on taking fibers twice, by
Lemma~\ref{lem:relative-fiber}. We identify the rational map on
the same square.

Let $j_X,j_Y$ and $j$ be the open inclusions in the two compact
witnesses and their product. Write $i_X:B_X\hookrightarrow\overline X$
for the boundary inclusion and put $J_X=j_{X!}\Q_X$, and similarly
for $Y$. By \eqref{eq:compact-support-sheaves} the complex
$[\Q_{\overline X}\to i_{X*}\Q_{B_X}]$ in degrees zero and one
resolves $J_X$. The exterior tensor product of the two resolutions
is the boundary square. On stalks we have
\[
               J_X\boxtimes J_Y\simeq j_!\Q_{X\times Y}.
\]
The map from the relative complex for $V_1\cup V_2$ to the total
fiber restricts a primitive to each piece and puts zero on the
intersection. On the common extension by zero it is the identity.

Apply the Godement resolution. A cochain $x$ with coefficients
in $J_X$ gives $(\bar x,0)$ in the relative fiber, where $\bar x$
is its image with constant coefficients. Its restriction to $B_X$
vanishes. Similarly $y$ gives $(\bar y,0)$. Their product in
\eqref{eq:tensor-fiber-sign} therefore maps to
\[
                   (\bar x\boxtimes\bar y,0,0,0).
\]
This is also the image of the product with coefficients in
$j_!\Q_{X\times Y}$. The augmentations in the proof of
Theorem~\ref{thm:ordinary-kunneth} commute with products and
restrictions on the whole square. We have thus obtained the usual
exterior product with compact supports.

After common refinement the maps induced on fibers are compared
by the homotopy \eqref{eq:relative-homotopy}. A proper map
acts on the compact inclusion diagram by
\eqref{eq:compact-proper-boundary}, so the product commutes
with proper pullback in either variable.

For associativity we must compare the two ways of forming
the union of three boundary pieces $V_1,V_2,V_3$. Resolve them
together with their partial unions and all intersections.
In either order \eqref{eq:closed-cover-fiber} takes a relative
cochain $(x,b)$ for the full union to $(x,(b|_{V_i})_i,0,0)$
in the same threefold fiber. Thus the two products invert
the same comparison. They have the same sign as each internal
degree crosses the same later fiber directions.

Transposing two factors reverses the order of the boundary
pieces, changing the sign on the intersection. This is just
the sign $(-1)^{\epsilon\epsilon'}$ for interchanging the
fiber directions. Together with ordinary product symmetry and
\eqref{eq:tensor-fiber-sign} it gives graded symmetry on the
fibers. Here we can apply \eqref{eq:relative-homotopy} twice,
since the ordinary homotopies commute with restriction. On the
$(\epsilon,\epsilon')$ summand we get the vertex homotopy
multiplied by $(-1)^{\epsilon+\epsilon'}$, and the bound of
Lemma~\ref{lem:mhc-path} still holds because the raw shifts
on source and target agree. The point with empty boundary
gives the unit.
\end{proof}

We can again pull back along the diagonal, for in a separated
analytic space it is a proper closed immersion. Applied to
\eqref{eq:compact-kunneth} this gives the compact-support cup
product. Enlarging either boundary induces the projections of
\eqref{eq:localization-four-terms}. The exterior product commutes
with these projections, hence with extension by zero.

\subsection{The three realizations}\label{sec:three-realizations}

Resolving a space, a pair in $\mathsf{Rel}(\A_{\R}^{\cC})$
or the inclusion of the boundary in a compact witness gives
the three functors
\begin{equation}\label{eq:three-hodge-functors}
 \begin{aligned}
 K_{\log}&:(\A_{\R}^{\cC})^{\mathrm{op}}
                    \longrightarrow\DHdg^{+,\mathrm{bc}},\\
 K(-,-)&:\mathsf{Rel}(\A_{\R}^{\cC})^{\mathrm{op}}
                    \longrightarrow\DHdg^{+,\mathrm{bc}},\\
 K_c&:\bigl((\A_{\R}^{\cC})_{\mathrm{prop}}\bigr)^{\mathrm{op}}
                    \longrightarrow\DHdg^{+,\mathrm{bc}}.
 \end{aligned}
\end{equation}
Their rational realizations are $R\Gamma(X,\Q)$,
$R\Gamma(X,Z;\Q)$ and $R\Gamma_c(X,\Q)$ respectively. All
three give Fujiki's mixed Hodge structures, and the first and
third have exterior products. By resolving the squares before
taking fibers we have also determined the connecting morphisms
in the relative, localization and modification sequences.

Return to the nodal curve $C$ of Section~\ref{sec:simple-weights}.
The \v Cech nerve of the normalization runs through every degree. A
single square suffices to compute $K_{\log}(C)$ by
Proposition~\ref{prop:modification-triangle}. Its other vertices are
$\PP^1$, the node and the pair $\{a,b\}$ above it.

In general the three complexes have bounded cohomology, but
their cochains can occur in arbitrarily high degrees. Iterating the modification square gives a finite cube. The residue
formula bounds the degrees of the graded cohomology at its vertices,
so we can truncate the cochains there. To compare homotopic maps after truncation, we include the path
object and both its projections in the diagram
(Section~\ref{sec:common-bounds}).

\subsection{Finite hyperresolutions of compact pairs}\label{sec:finite-cubes}

In the normalization square of a nodal curve both the discriminant
and its inverse image are finite. For a diagram of spaces we
cannot expect a drop in dimension at every vertex, since the
discriminant may contain a whole vertex of smaller dimension.
What decreases is the maximum dimension in the diagram. We
therefore resolve the discriminants and their inverse images
together.

Let $X:I\to\A_{\R}^{\cC}$ be a finite inverse diagram, with
compact witnesses $(\overline X_i,B_i)$ chosen as in
Proposition~\ref{prop:diagram-compactification}. We follow
Murayama's cubical induction
\cite[Theorems~4.3.4 and~4.5.4]{Mur}. The index category in
his contravariant convention is $I^{\mathrm{op}}$, which is
finite and orderable. His regular pairs need only have normal
crossings locally \cite[Definition~4.1.2]{Mur}. As the residue
formula requires the individual components of the divisor to
be smooth, we arrange for simple normal crossings in resolving
the diagram, before we form the discriminant squares.
In \cite[Theorem~4.5.4]{Mur} the complement of the boundary is dense,
whereas our induction must also allow entire components in the
boundary.

For a finite ordered set $S$ let $\square_S^+$ be the set
of its subsets ordered by inclusion, and $\square_S$ the
subset of nonempty ones. The geometric cube is contravariant
in this variable, with the space to be resolved at the empty
vertex.

\begin{proposition}[Finite pair models]\label{prop:finite-pair-models}
The compact witness diagram admits a finite cubical pair
hyperresolution. It can be chosen with smooth compact class-$\cC$
terms $M_{i,\alpha}$ at the nonempty indices, with augmentations
$a_{i,\alpha}:M_{i,\alpha}\to\overline X_i$. Put
\begin{equation}\label{eq:finite-cubical-boundary}
 D_{i,\alpha}=(a_{i,\alpha}^{-1}B_i)_{\mathrm{red}},
 \qquad
 U_{i,\alpha}=M_{i,\alpha}\setminus D_{i,\alpha}.
\end{equation}
Each $(M_{i,\alpha},D_{i,\alpha})$ is a generalized good pair.
Its boundary consists of whole components and an SNC divisor
on the remaining components.
The open augmentation $U_{i,\bullet}\to X_i$ is proper in the
cubical directions and gives rational cohomological descent.
The arrows of $I$ commute with the cubical arrows.

Any two choices over the same data admit a comparison by
finitely many further cubical directions. The construction
allows prescribed finite inverse diagrams of maps.
\end{proposition}

\begin{proof}
As the boundary in later rows may contain whole components,
we start with any finite inverse diagram of reduced compact
class-$\cC$ pairs $(V_i,H_i)$ and induct on $d=\max_i\dim V_i$.
If all the spaces are empty we take empty terms, and in
dimension zero the identity square over the empty discriminant.

Suppose $d>0$. The difficulty in lifting a map $V_k\to V_i$
arises when a component of $V_k$ maps into a proper subspace of
a component of $V_i$. We resolve the image itself. At $i$ take
the images of all irreducible components of all $V_k$ under
the arrows $k\to i$, including the identity, and count each
image once. By the proper mapping theorem this gives a finite
list of closed irreducible analytic subspaces. Since composites
were included from the outset, every arrow $f:i\to j$ maps
each member $A$ of the list at $i$ onto a member $f(A)$ of the
list at $j$.

Proceed by increasing degree \cite[proof of Theorem~4.3.4]{Mur}.
Every nonidentity arrow $f:i\to j$ lowers degree, so the smooth
modifications $\widetilde{f(A)}\to f(A)$ are already given when we
resolve $A$. Each map $A\to f(A)$
is dominant and so lifts uniquely over a dense open set of
$A$. As there are only finitely many $f$, we can use the
same open set for all of them. In the reduced fiber product
over $A$ of the spaces
\[
 A\times_{f(A)}\widetilde{f(A)}
\]
the closure of the simultaneous graph of the lifts is the
unique component dominating $A$. If there are no such arrows
we have simply $A$.

We resolve this component projectively and, if
$A\not\subseteq H_i$, principalize the inverse-image ideal
of $H_i$ on the resolution with simple normal crossings
support, as in Lemma~\ref{lem:resolve-compact-pair}
(see \cite[\S\S1.2.3 and 5.4]{AKMW}). If $A\subseteq H_i$,
the whole resolution is the boundary. Denote the resulting
smooth space by $\widetilde A$. The projections give the
required maps $\widetilde A\to\widetilde{f(A)}$. For composable
arrows $f,g$ both maps to $\widetilde{gf(A)}$ lift $gf$, so
they agree over the dense open where its lift is unique,
and hence everywhere by separatedness and reducedness.
Thus the disjoint unions
\[
 r_i:\widetilde V_i=\coprod_{A\text{ at }i}\widetilde A
 \longrightarrow V_i
\]
give a map of diagrams, and the lifts are maps of pairs
since the boundaries are reduced inverse images. All the
spaces are still of class $\cC$, by the closure properties
for finite products, closed analytic subspaces, components
and projective modifications recalled before
Proposition~\ref{prop:classC}. All the compact analytic maps
are definable.

To see where $r_i$ is an isomorphism, observe that the
pieces of dimension $d$ are precisely the components of
dimension $d$, each listed once. In each choose a proper
closed analytic subset off which the modification is an
isomorphism. At $i$ take the union of these subsets, the
pairwise intersections of the components of dimension $d$
and all lower-dimensional pieces. Including the images
of these sets under all arrows gives a closed subdiagram
$Z$ still of dimension less than $d$.

Off $Z_i$ the pieces are disjoint and $r_i$ is an
isomorphism. The inverse image of $Z_i$ also has dimension
less than $d$, for no $d$-dimensional component of
$\widetilde V_i$ maps into $Z_i$. Thus
\begin{equation}\label{eq:diagram-dimension-drop}
 \max_i\dim Z_i<d,
 \qquad
 \max_i\dim(\widetilde V_i\times_{V_i}Z_i)<d.
\end{equation}

The Cartesian square in reduced spaces of
\cite[Definition~4.4.3 and
Proposition~4.4.7]{Mur} has bottom row $Z_i\to V_i$ and top
row $E_i=(\widetilde V_i\times_{V_i}Z_i)_{\mathrm{red}}
\to\widetilde V_i$.
Since the terms of $\widetilde V$ with their boundaries are already
generalized good pairs, it remains to resolve $E\to Z$ with the
boundaries pulled back from $H$. The induction applies to this whole diagram
even if $Z_i=V_i$ at some vertices
\cite[Remarks~4.3.12 and~4.4.5]{Mur}. Reducing the iterated
squares gives the cube of \cite[Definitions~4.5.1--4.5.2]{Mur}.
By transitivity of reduced inverse image its boundary at
every nonempty index is \eqref{eq:finite-cubical-boundary}.

The augmented rational simple of the square for
$\widetilde V\to V$ is acyclic by the stalk calculation
\eqref{eq:modification-stalk}. In forming the cube we replace
the two terms over $Z$ by the simples of their
resolutions. Each of the two row augmentations is a
quasi-isomorphism by induction, so the filtration by the
original square direction shows that the total complex
is still acyclic. This total complex is precisely the
augmented simple of the reduced cube of
\cite[Definition~4.5.1]{Mur}. By \eqref{eq:finite-cubical-boundary}
restriction to $X_i$ is a base change in every cubical
direction. The maps therefore remain proper, and the same
argument proves descent on the open parts.

Murayama proves the comparison theorem for spaces and
discusses its extension to pairs
\cite[Theorem~5.4.1 and Remark~5.1.1]{Mur}. To compare two
augmented cubes $A$ and $B$ of pairs we glue them along
their common base and resolve the resulting finite inverse
diagram in new cubical directions.
We keep all the old vertices, including the components
contained in the boundary. The base is resolved just once,
so the same cube $C$ occurs over it on both sides. Over $A$
we have a joint augmented cube $A'$ with the two faces
\[
 A'_{\alpha,\varnothing}=A_\alpha,\qquad
 A'_{\varnothing,\gamma}=C_\gamma,
\]
where $\alpha$ indexes the old directions and $\gamma$
the new ones. Over $B$ we have a cube $B'$ with faces $B$
and $C$. Thus we can pass from $A$ to $C$ by the two
restrictions $T_A\leftarrow T_{A'}\to T_C$ of logarithmic
simples to be described in Section~\ref{sec:finite-comparisons},
and from $B$ to $C$ in the same way.

Every vertex of $A'$ except the joint empty vertex is a
generalized good pair. Applying \eqref{eq:finite-cubical-boundary}
twice, we see that its boundary is the reduced inverse image
of the original base boundary. Hence all cubical maps at
fixed $i$ are proper on the open parts. Filtering the
augmented rational simple by the old indices leaves at each
old vertex an augmented row in the new directions, acyclic
by descent. This proves acyclicity for $A'$, and likewise
for $B'$. Throughout, the arrows of $I$ are respected.

If the compact witnesses differ, we include in the diagram
to be resolved the common graph diagram of
Proposition~\ref{prop:diagram-compactification} and its two
projections. In the new directions the cube over the graph
then maps to both cubes over the bases, inducing the identity
on the original opens.
\end{proof}

Along an arrow $i\to j$ of $I$ the inclusion
$\overline f^{-1}(B_j)\subseteq B_i$ suffices to give a map
of the open parts. A boundary point, however, may go to an
interior point. For compact supports we resolve the inclusions
$B_i\hookrightarrow\overline X_i$ as a diagram of compact
spaces. For a proper map, \eqref{eq:compact-proper-boundary} gives $\overline
f^{-1}(B_j)=B_i$, so $\overline f$ restricts to a map $B_i\to B_j$.

\subsection{The cubical logarithmic simple}\label{sec:cubical-simple}

Two conventions for the empty vertex will enter the proof of
Theorem~\ref{thm:bounded-singular-realization}. Suppress $i$ and
put $p(\alpha)=|\alpha|-1$ for $\alpha\ne\varnothing$.
When we compare two resolutions we omit just the joint empty
vertex $(\varnothing,\varnothing)$, keeping the two axes.
A mixed vertex then has degree $|\alpha|+|\gamma|-1$.
When we take the product of two nonaugmented cubes we omit
both axes, and the same vertex has degree
$|\alpha|+|\gamma|-2$. This difference of one will give the
degree of the comparison homotopy.

We can now discard the components contained in the boundary,
since their open parts are empty and their logarithmic complexes
zero. The remaining components form the closure of the open part.
Every arrow therefore maps their union into the corresponding
union at its target. Let $A^{p,q}$
be the sum, over the vertices $\alpha$ of degree $p$, of the
degree-$q$ terms of $K(M_\alpha,D_\alpha)$ in
\eqref{eq:global-log-models}. The logarithmic simple is given by
\begin{equation}\label{eq:finite-cubical-simple}
 \begin{aligned}
 T^n&=\bigoplus_{p+q=n}A^{p,q},
 &D\big|_{A^{p,q}}&=\delta+(-1)^p d,\\
 L_rT^n&=\bigoplus_{p+q=n}P_{r+p}A^{p,q},
 &F^aT_{\C}^n&=\bigoplus_{p+q=n}F^aA_{\C}^{p,q}.
 \end{aligned}
\end{equation}
For $\beta=\{j_0<\cdots<j_{p+1}\}$, the component of $\delta$
at $\beta$ is
\[
 (\delta x)_\beta
 =\sum_{t=0}^{p+1}(-1)^t
       (M_\beta\longrightarrow M_{\beta\setminus\{j_t\}})^*
       x_{\beta\setminus\{j_t\}}.
\]
The two orders of deleting a pair of indices give opposite
signs, so $\delta^2=0$. As the face maps commute with $d$,
we have $D^2=0$. In a product of nonaugmented cubes the
incidence differential in each factor has the additional
sign $(-1)^k$, where $k$ is the sum of the preceding cubical
degrees.

\begin{proposition}\label{prop:finite-simple-comparison}
The complex $T$ with these filtrations is a mixed Hodge comparison
complex. There is a natural isomorphism
\begin{equation}\label{eq:finite-to-singular}
 \beta_T:K_{\log}(X)\xrightarrow{\sim}T
 \quad\text{in }\DHdg^{+,\mathrm{bc}},
\end{equation}
whose rational realization is the augmentation descent map.
The comparison is represented on commuting diagrams of
complexes. Taking fibers gives the corresponding comparisons
for $K(X,Z)$ and $K_c(X)$.
\end{proposition}

\begin{proof}
In passing from column $p$ to column $p+1$ the cubical
differential preserves the pole filtration and so lowers
the raw filtration by one. Hence
\begin{equation}\label{eq:cubical-raw-graded}
 \Gr_r^L T
 =\bigoplus_p
       \bigl(\Gr_{r+p}^P A^{p,\bullet}\bigr)[-p].
\end{equation}
In degree $n$ the contribution of column $p$ has weight
$(n-p)+(r+p)=n+r$, independent of $p$, and its Hodge
differential is strict by Theorem~\ref{thm:log-mhc}.
The cube is finite, so the filtrations are regular and
the cohomology is bounded and finite-dimensional. In
particular $W_wH^n(T)=L_{w-n}H^n(T)$.

We compare the two models of $X$ by resolving the cube itself
simplicially. At each vertex, including the augmentation vertex,
take the union of the components meeting the open part. Apply
Theorem~\ref{thm:compatible-resolution} to this diagram of compact
witnesses. If $C_\alpha$ are the resulting simplicial simples, we
have
\[
 C_\varnothing\longrightarrow
       s_{\alpha\ne\varnothing}C_\alpha
       \longleftarrow T .
\]
The first arrow is given by the augmentations to the singleton
vertices. Its composite with the next incidence differential
vanishes because at each doubleton the two restrictions agree.
It is a rational quasi-isomorphism by
Proposition~\ref{prop:finite-pair-models}. For the joint empty
vertex of an iterated cube we filter the full augmented
simple by the old indices. Each augmented row in the new
directions is acyclic by descent, giving the same conclusion.

At each nonempty vertex we already have the logarithmic
complex of a smooth pair. Pulling it back by the simplicial
augmentation in degree zero gives the second arrow, since
the two cofaces agree. Rational descent makes this map a
quasi-isomorphism at each vertex and the finite column
filtration makes it one on the simple. Inverting it gives
\eqref{eq:finite-to-singular}.

We can resolve the whole finite inverse diagram simplicially,
including the maps of augmented cubes. To pass from the
prism homotopies of \eqref{eq:diagram-prism} to a homotopy
on the simple we multiply the one in column $p$ by $(-1)^p$.
The incidence terms then cancel, and the raw filtration
increases by at most one. Lemma~\ref{lem:mhc-path} gives
independence and naturality. For the relative and
compact-support statements it remains to apply
Lemma~\ref{lem:relative-fiber} to the inclusion diagrams.
\end{proof}

Discarding the higher degrees of a simplicial resolution can
introduce spurious cohomology, even for a point. For the cover
$\{0,1\}\to\{*\}$ the first two \v Cech cochain spaces
are $\Q^2$ and $\Q^4$, and the differential is
\[
 \delta_0(c_0,c_1)=(0,c_1-c_0,c_0-c_1,0)
\]
in the order $(00,01,10,11)$. Stopping here would leave a
three-dimensional $H^1$, since $\delta_0$ has rank one.
Yet insertion of the vertex $0$ contracts the full
augmented \v Cech complex. For a finite cubical model the
single smooth vertex $\{*\}$ suffices, giving $\Q(0)$ in
degree zero.

\subsection{Good truncation with filtrations}\label{sec:filtered-truncation}

The cube is finite, but the Godement resolution may have terms
in arbitrarily high degrees. We cut each column off at $N$,
keeping only the cycles in that degree. The question is whether
we get the same result if we first pass to a graded piece. In
degree $N$ this amounts to lifting a graded cycle to a cycle
without changing its leading term.

\begin{lemma}[Filtered good truncation]\label{lem:filtered-truncation}
Let $(K,P)$ be a bounded-below cochain complex with an increasing
filtration by subcomplexes, finite in each degree. Suppose
\begin{equation}\label{eq:graded-truncation-bound}
 H^q(\Gr_m^P K)=0\qquad(m\in\Z,\ q>N).
\end{equation}
Give $\tau_{\leq N}K$ the induced filtration. Then
$\tau_{\leq N}K\to K$ is a $P$-filtered quasi-isomorphism.
If $K$ also has a decreasing filtration $F$, finite in each
degree, and the differential on each $\Gr_m^P K$ is strict
for $F$, the inclusion is a quasi-isomorphism on every
$\Gr_F^a\Gr_m^P$ as well. The truncated complex is bounded
and its induced filtrations are globally finite.
\end{lemma}

\begin{proof}
Below degree $N$ the inclusion is the identity. In degree
$N$ let $x\in P_mK^N$ represent a graded cycle, so that
$dx\in P_{m-1}K^{N+1}$. We are free to alter $x$ by an
element of $P_{m-1}K^N$ without changing its class in
$\Gr_m^P K^N$.
If $dx\ne0$, let $j<m$ be the least index such that
$dx\in P_jK^{N+1}$. The class of $dx$ in $\Gr_j^P K^{N+1}$
is closed and therefore exact by \eqref{eq:graded-truncation-bound}.
Lifting a primitive to $y\in P_jK^N$ and replacing $x$ by
$x-y$ brings the differential down to $P_{j-1}$. Since the
filtration in degree $N+1$ is finite, after finitely many
such corrections we have a closed lift. This proves
surjectivity in
\begin{equation}\label{eq:truncation-cycle-kernel}
 \Gr_m^P\ker(d:K^N\to K^{N+1})
 \xrightarrow{\sim}
 \ker(\Gr_m^P d:\Gr_m^P K^N\to\Gr_m^P K^{N+1}).
\end{equation}
Injectivity follows from the induced filtration on the
kernel. Thus $\Gr_m^P\tau_{\leq N}K=\tau_{\leq N}\Gr_m^P K$,
and \eqref{eq:graded-truncation-bound} gives the first assertion.

Fix $a$. If our cycle in $F^a\Gr_m^P K$ is represented by
$x\in F^aK^N\cap P_mK^N$, we can make all the corrections
within $F^a$, since by strictness
\[
 H^{N+1}(F^a\Gr_j^P K)
 =F^aH^{N+1}(\Gr_j^P K)=0.
\]
Thus the primitive may be chosen in $F^a\Gr_j^P K^N$ and,
by definition of the induced filtration, lifted to
$F^aK^N\cap P_jK^N$. This makes \eqref{eq:truncation-cycle-kernel}
an isomorphism of $F$-filtered spaces. On $\Gr_m^P K$
strictness also identifies the $F$-graded kernel with the
kernel of the $F$-graded differential and gives
\[
 H^q(\Gr_F^a\Gr_m^P K)
 =\Gr_F^aH^q(\Gr_m^P K).
\]
Thus good truncation commutes with taking both graded pieces,
and the right hand side vanishes for $q>N$. Only finitely many degrees remain, so one bound suffices for the
filtration ranges in all of them.
\end{proof}

On the rational side this will be our second truncation.
The canonical truncations of $Rj_*\Q$ in
\eqref{eq:rational-log-model} define the pole filtration
on sheaves. After Godement resolution this filtration has
finite range in each degree, possibly with no uniform bound
on cochains. To apply the lemma to global cochains we need
a uniform bound only on the degrees of the graded cohomology.
It comes from the dimensions of the boundary strata.

\subsection{Common bounds for diagrams and products}\label{sec:common-bounds}

For a good pair of pure dimension $d$, residues give
\begin{equation}\label{eq:finite-residue-bound}
 H^q(\Gr_m^P K(M,D))
 \simeq H^{q-m}(D^{[m]},\Q)(-m)=0
 \quad\text{if }q>2d-m.
\end{equation}
For $0\leq m\leq d$ the nonempty $m$-fold intersections have
real dimension $2(d-m)$, and outside this range of $m$ the
graded cohomology is zero. Applying the formula on each
connected component we get the bound $2d$ for any good pair
of maximum dimension $d$. It holds all along the comparison
zigzag, whose arrows are pole-filtered quasi-isomorphisms,
and the pole-graded Hodge differential is strict for $F$.

Thus for a finite diagram of good pairs we can take
\begin{equation}\label{eq:finite-uniform-bound}
 N=2\max_\alpha\dim M_\alpha.
\end{equation}
If all terms are empty, take $N=0$. The point of the common
bound is that we can apply the same functor $\tau_{\leq N}$
to every complex and every arrow in the comparison, so all
squares still commute. By Lemma~\ref{lem:filtered-truncation},
on each pole-graded piece the result is good truncation with
the induced Hodge filtration. This preserves strictness of the
differential and the Hodge filtration on cohomology. The vertices
are again mixed Hodge complexes, and if $p_{\max}$ is the largest
cubical degree their simple vanishes above $N+p_{\max}$. Its
cochain spaces may still be infinite-dimensional.

To truncate after totalization we need an upper bound on the
cohomology of the raw graded pieces. Put
\[
 b(A)=\sup\{n:H^n(\Gr_r^L A)\ne0\text{ for some }r\},
 \qquad \sup\varnothing=-\infty .
\]
Bounded cohomology alone does not imply $b(A)<\infty$.
Take the unnormalized simple of the constant simplicial point.
Its cohomology is concentrated in degree
zero, yet \eqref{eq:simple-graded} gives a copy of $\Q$ in
$H^p(\Gr_{-p}^L A)$ for every $p\geq0$.
For complexes with finite upper bounds we have
\begin{equation}\label{eq:finite-bound-rules}
 \begin{aligned}
 b\bigl(s(A^{\bullet})\bigr)
     &\leq\max_p\{b(A^p)+p\},\\
 b\bigl(\operatorname{Fib}(A\to B)\bigr)
     &\leq\max\{b(A),b(B)+1\},\\
 b(A\otimes B)&\leq b(A)+b(B).
 \end{aligned}
\end{equation}
The first two inequalities follow by taking the direct sums
on the raw graded pieces, the last by K\"unneth over $\Q$
and $\C$. The same calculations give regular filtrations and
strict Hodge differentials on the raw graded pieces.

Given $f,g:A\to B$ and a homotopy $h$ as in
Lemma~\ref{lem:mhc-path}, we compare $f$ and $g$ in the bounded
localization by truncating the filtered map
$(f,h,g):A\to\mathscr P(B)$ together with the two endpoint
projections. The middle summand of $\mathscr P(B)$ accounts
for the extra degree in the bound below.

\begin{auxlemma}[Truncation of a path diagram]\label{lem:bounded-path}
Let $f,g:A\to B$ and $h$ satisfy the hypotheses of
Lemma~\ref{lem:mhc-path}. For any integer
$N\geq\max\{b(A),b(B)+1\}$, the maps $\tau_{\leq N}f$ and
$\tau_{\leq N}g$ agree in the localization of bounded mixed
Hodge complexes at rational quasi-isomorphisms. The same holds
for natural maps and homotopies of finite diagrams with a
common bound.
\end{auxlemma}

\begin{proof}
We truncate the path complex together with its two endpoints.
In \eqref{eq:mhc-path-filtrations} the raw graded piece of
$\mathscr P(B)$ at $r$ is the sum of two copies of $\Gr_r^LB$
and the shifted summand $(\Gr_{r+1}^LB)[-1]$. The shift accounts
for the extra degree in the bound $b(\mathscr P(B))\leq b(B)+1$.
We may therefore apply Lemma~\ref{lem:filtered-truncation} to
\[
 A\xrightarrow{(f,h,g)}\mathscr P(B)\rightrightarrows B
\]
together with the diagonal $B\to\mathscr P(B)$. The diagonal
remains a rational quasi-isomorphism, and both projections are
still left inverses to it. Once we invert the diagonal the
projections agree. Composing with the first arrow gives the
assertion, without ever having to truncate $h$ separately.
\end{proof}

Let $\mu:A\otimes B\to C$ be a product and let $N$ bound the graded
cohomology of $A,B,C$ and $A\otimes B$ from above. Write
$A_N=\tau_{\leq N}A$, and similarly for the other complexes. The
tensor product $A_N\otimes B_N$ can have terms above degree $N$.
Truncating once more gives the bounded zigzag
\begin{equation}\label{eq:bounded-product-zigzag}
 \begin{aligned}
 A_N\otimes B_N
 &\xleftarrow{\ \sim\ }
       \tau_{\leq N}(A_N\otimes B_N)\\[-2pt]
 &\longrightarrow\tau_{\leq N}(A\otimes B)
   \xrightarrow{\ \tau_{\leq N}\mu\ } C_N.
 \end{aligned}
\end{equation}
The inclusions of the two truncated factors are
quasi-isomorphisms on the raw graded pieces and, over $\C$,
on their Hodge graded pieces. Their tensor product has the
same property by K\"unneth. In particular
$b(A_N\otimes B_N)\leq N$, so Lemma~\ref{lem:filtered-truncation}
applies to both tensor complexes. By naturality of the truncation
inclusions and two-out-of-three the middle arrow too is
a filtered quasi-isomorphism.

For $N'\geq N\geq b(K)$ the inclusions
$\tau_{\leq N}K\to\tau_{\leq N'}K$ are natural filtered
quasi-isomorphisms. To compare the two parenthesizations of a triple product, choose
$N\geq0$ large enough for the complexes, their tensor products and
the path diagrams. For positive integers $a,b$
we can use the map
\[
 \tau_{\leq aN}A\otimes\tau_{\leq bN}B
          \xrightarrow{\ \mu\ }\tau_{\leq(a+b)N}C .
\]
Indeed, in degree $(a+b)N$ both factors are cycles. Restrict
the source to $\tau_{\leq N}(A_N\otimes B_N)$. We get the
forward maps in \eqref{eq:bounded-product-zigzag} followed by
$C_N\hookrightarrow C_{(a+b)N}$. The restriction is along a
quasi-isomorphism by the preceding argument and the natural
inclusions. Thus we may use the bounds $N,2N,3N$ for the
factors, the intermediate products and the final product.
Both orders now lead to the same truncation.

The same argument compares truncation before and after a finite
succession $G$ of simples, fibers and tensor products. Let $D$ be
the input diagram. Choose $N$ bounding $b$ for its entries and
for every intermediate and final complex, and write $t=\tau_{\leq N}$.
The inclusions give
\[
             G(tD)\longleftarrow tG(tD)\longrightarrow tG(D).
\]
Indeed, $G(tD)\to G(D)$ is a quasi-isomorphism on the raw graded
pieces and on their Hodge graded pieces, by the direct sum formulas
and K\"unneth. In particular $b(G(tD))\leq N$. Both displayed
arrows are therefore filtered quasi-isomorphisms by
Lemma~\ref{lem:filtered-truncation}. For successive operations the
comparisons compose, by naturality of the inclusion $tK\to K$.
They commute in particular with the signed identification of a
tensor product of simples with the double simple of tensor products.

\subsection{Finite comparisons in the bounded category}\label{sec:finite-comparisons}

Let $\MHC^b$ be the full subcategory of the comparison
complexes of \eqref{eq:localized-mhc} whose cochain
components are bounded. Put
\begin{equation}\label{eq:bounded-mhc-target}
 \DHdg^b=\MHC^b[\mathcal Q^{-1}],
 \qquad
 \DHdg^b(J)=(\MHC^b)^J[\mathcal Q_J^{-1}],
\end{equation}
where $\mathcal Q_J$ consists of the objectwise rational
quasi-isomorphisms. We take $J=I^{\mathrm{op}}$ for a geometric
diagram on $I$. In writing down the incidence differential we
use the cochain maps themselves, and in squaring it we use the
commutativity of their squares. This is why we form the category
of commuting diagrams before inverting quasi-isomorphisms.

\begin{proposition}[Finite iterated comparison]\label{prop:finite-iterated-comparison}
The bounded cubical models of a fixed finite inverse
diagram have canonical comparisons in $\DHdg^b(J)$.
Each comparison is represented by a finite diagram of iterated
geometric comparisons, with good truncation at a common bound
throughout.
Any two finite zigzags of these geometric comparisons with
the same endpoints induce the same isomorphism. The isomorphisms
satisfy the cocycle identity and are natural in the underlying
diagrams.
\end{proposition}

\begin{proof}
Suppose first that the compact pair diagram is fixed. Let
$T_A$ be the logarithmic simple formed from the nonempty
vertices of an augmented cube $A$. Resolving two such cubes
$A$ and $B$ together as in Proposition~\ref{prop:finite-pair-models}
gives
\[
 T_A\longleftarrow T_{A'}\longrightarrow T_C
    \longleftarrow T_{B'}\longrightarrow T_B .
\]
For example, the left arrow out of $T_{A'}$ is restriction
to the old axis $A'_{\alpha,\varnothing}=A_\alpha$, and the
right arrow is restriction to the new axis
$A'_{\varnothing,\gamma}=C_\gamma$. Dropping either axis
would lose the corresponding map. On the other side we
restrict $T_{B'}$ to $C$ and to $B$.

More generally a geometric arrow may insert zero coordinates
in a cube \cite[Definitions~3.5.3 and~5.3.1]{Mur}. First
suppose the insertion preserves the order. The pullback
restricts cochains to the corresponding face and then pulls
them back at the vertices. All predecessors of an index in
the face belong to the face, and deletion of a coordinate has
the same incidence sign there as in the whole cube. Thus
restriction commutes with $\delta$. If we also permute the
coordinates, we multiply on each subset by the sign of the
induced reordering of that subset. These signs compose.
The joint degree $|\alpha|-1$ is unchanged, so both filtrations
in \eqref{eq:finite-cubical-simple} are preserved.

If the arrow lies over the identity, its pullback commutes
with the two rational augmentations. Both are quasi-isomorphisms
by descent, including at the joint empty vertex by the argument
of Proposition~\ref{prop:finite-simple-comparison}. Thus the
pullback belongs to $\mathcal Q_J$. This applies to all four
arrows above.

To prove independence of the zigzag it suffices to consider
a loop. If we were to identify its endpoints, the diagram
might no longer be inverse. Instead, write the loop as a path
with a separate copy of the initial cube at each end and add
a third copy mapping by the identity to both ends. Identify
all copies of the base diagram, including its arrows, so that
the comparisons between corresponding empty vertices become
identities.

The resulting diagram is finite and inverse. Order first by
the degrees in $I$. Over one object of $I$ the oriented path
has no directed cycle, and the extra copy has only outgoing
comparison arrows. We can thus order the copies in the direction
of decreasing degree, with the common base last. Within each
copy the arrows decrease the size of the subset.

Resolving the diagram in new directions gives for each
cube $A$ in the loop a span
\[
 T_A\longleftarrow T_{A'}\longrightarrow T_C
\]
with the same $C$ throughout. These spans commute with
the arrows of the zigzag. Restriction to the old face
gives the original arrow and restriction to the new one
gives the identity of $T_C$, both on cochains by the
commutativity of the simultaneous resolution. Hence for
an arrow $u:T_A\to T_B$ of the zigzag the isomorphisms
$c_A:T_A\to T_C$ and $c_B:T_B\to T_C$ given by the spans
satisfy $c_Bu=c_A$ in the localization. For the two maps
involving the extra copy, $u$ is the identity. Thus the
comparisons at the two ends agree, and the loop gives the
identity.

Only finitely many simples occur, so we can take a common
graded bound and truncate the whole diagram. This preserves
compositions and keeps the arrows to be inverted in
$\mathcal Q_J$. If the vertices were truncated first, the
map from their simple to the untruncated simple is a
raw-graded quasi-isomorphism by \eqref{eq:cubical-raw-graded}.
Truncating this map at a bound above the last degree of its
bounded source compares the two procedures in $\DHdg^b(J)$.
Natural inclusions compare different bounds. This gives
path independence and the cocycle identity in the bounded
category itself.

A map of compact diagrams gives one more diagram direction.
On restricting a simultaneous resolution to the source and
target we get comparisons which commute with the lifted map,
by the argument just given for the diagram of arrows.
Taking two composable arrows together with their composite
gives the composition law.

An arrow may change both the compact witness and the shape
of the cube. Resolving the two augmented cubes and the
arrow together, we keep the bases distinct. On the old
faces we recover the given arrow. On the new faces we have
a lift of the map of bases between cubes of the same shape.
Since the spans at either end give the canonical comparisons
over fixed bases, the original arrow induces the same map
as we get by resolving the arrow of bases.

For two compact witnesses of the same open diagram the
projections of a common graph diagram induce the identity
on the open parts. Their ordinary pullbacks are therefore
rational quasi-isomorphisms. Any finite collection of these
witnesses is dominated by a further graph. All composites
from it to a given witness agree on the dense open parts
and hence everywhere. The composition law thus identifies
all comparison paths even when the witness varies. Applied
to a diagram of arrows the argument gives naturality.

For relative complexes we resolve the inclusions at the
same time. For compact supports we include each boundary
as a separate compact space. The pullbacks between witnesses
need not be quasi-isomorphisms on the compact spaces or
on their boundaries. On the fibers of the restriction maps
they are quasi-isomorphisms by \eqref{eq:compact-support-sheaves},
since the induced map of open spaces is the identity.
We therefore take fibers before inverting the comparisons.
\end{proof}

The naturality of the augmentation zigzag in
Proposition~\ref{prop:finite-simple-comparison} identifies
the comparison from $T$ to $T'$ in $\DHdg^{+,\mathrm{bc}}$
with $\beta_{T'}\beta_T^{-1}$, the truncation inclusions
being understood. The spectral sequences for $F$ and $\Dec L$ degenerate at $E_1$. Thus
every rational quasi-isomorphism here is a filtered quasi-isomorphism
for each of these filtrations, as in the proof of
Proposition~\ref{prop:singular-comparison}. For a fixed
model even the raw graded cohomology is unchanged by
truncation. It may change when we change the compactification
or the cube.

\Needspace{23\baselineskip}
\subsection{The bounded singular realization}\label{sec:bounded-singular-theorem}

\begin{theorem}\label{thm:bounded-singular-realization}
On the basic category $\A_{\R}^{\cC}$ there are realizations
\begin{equation}\label{eq:bounded-realizations}
 \begin{aligned}
 K_{\log}^{b}&:(\A_{\R}^{\cC})^{\mathrm{op}}
                       \longrightarrow\DHdg^b,\\
 K^{b}&:\mathsf{Rel}(\A_{\R}^{\cC})^{\mathrm{op}}
                       \longrightarrow\DHdg^b,\\
 K_c^{b}&:((\A_{\R}^{\cC})_{\mathrm{prop}})^{\mathrm{op}}
                       \longrightarrow\DHdg^b.
 \end{aligned}
\end{equation}
Their rational realizations are $R\Gamma(X,\Q)$,
$R\Gamma(X,Z;\Q)$ and $R\Gamma_c(X,\Q)$, respectively.
In $\DHdg^{+,\mathrm{bc}}$ they are canonically isomorphic,
naturally in the stated domains, to the functors of
\eqref{eq:three-hodge-functors}. They induce Fujiki's mixed
Hodge structures without a polarizability hypothesis.

Every finite inverse diagram admits bounded representatives
from finite cubical good-pair diagrams, canonical up to the
finite iterated comparisons of
Proposition~\ref{prop:finite-iterated-comparison}. These
representatives realize the relative, compact-support
localization, modification and Mayer--Vietoris triangles,
as well as both K\"unneth isomorphisms. Pullback on compact
supports is defined for proper maps.
\end{theorem}

\begin{proof}
For each finite inverse diagram choose finite pair models by
Proposition~\ref{prop:finite-pair-models} and truncate their
logarithmic simples at a common bound as in
Section~\ref{sec:common-bounds}.
Proposition~\ref{prop:finite-iterated-comparison} gives the three
functors. In $\DHdg^{+,\mathrm{bc}}$,
Proposition~\ref{prop:finite-simple-comparison} identifies them with
the simplicial realizations, so they have the stated rational
realizations and induce Fujiki's mixed Hodge structures.

For the triangles we choose bounded diagrams of the
inclusions and squares of
Sections~\ref{sec:relative-complexes}--\ref{sec:modification-triangle}
before taking fibers. The proofs there use commuting cochain
maps and rational quasi-isomorphisms to the indicated fibers.
Rational descent supplies the same quasi-isomorphisms for the
bounded diagrams. In particular the differential and both filtration
shifts in \eqref{eq:localization-four-terms} are unchanged.

\smallskip
\noindent\emph{Restriction to the axes and descent.}
We have two ways of comparing cubical models of the same space.
In Proposition~\ref{prop:finite-iterated-comparison} we restricted
a joint resolution to its two axes. For the product we shall need
to go the other way, pulling back from each axis to the mixed
vertices. We compare the two composites on cochains, while we
still have all the vertices of the joint resolution at hand.

Resolve an augmented cube $A$ in new directions, writing $C$
for the new cube over its base. Order the old coordinates
first. With $K_{\alpha,\gamma}$ denoting the logarithmic
complex at a vertex other than the joint empty vertex, put
\[
 R=s_{(\alpha,\gamma)\ne(\varnothing,\varnothing)}
           K_{\alpha,\gamma},
 \qquad
 W=s_{\alpha\ne\varnothing}s_{\gamma\ne\varnothing}
           K_{\alpha,\gamma}.
\]
The four maps in question form the square
\[
\begin{array}{ccc}
 R&\xrightarrow{\ r_A\ }&T_A\\
 \big\downarrow\mathrlap{\scriptstyle\,r_C}&&
 \big\downarrow\mathrlap{\scriptstyle\,i_A}\\
 T_C&\xrightarrow{\ i_C\ }&W .
\end{array}
\]
Here $r_A,r_C$ restrict to the axes, and $i_A,i_C$ pull back
to the singletons in the complementary directions. We make
no assumption that this square commutes. Both restrictions are
rational quasi-isomorphisms by
Proposition~\ref{prop:finite-iterated-comparison}. For $i_A$ we
have descent at each old nonempty vertex and hence a rational
quasi-isomorphism by the finite column filtration.

A mixed summand occurs one degree higher in $R$ than in $W$.
In fact, if $p=|\alpha|-1$ and $q=|\gamma|-1$, its cubical
degrees are $p+q+1$ and $p+q$, respectively. Define
$H:R\to W$ to be zero on the axes and $(-1)^p$ times the
identity on this summand. We claim that
\begin{equation}\label{eq:axis-homotopy}
 d_WH+Hd_R=i_Cr_C-i_Ar_A .
\end{equation}
On a mixed summand, adding an old coordinate reverses the sign of
$H$. Adding a new coordinate leaves this sign unchanged, but the
incidence factors in $R$ and $W$ are $(-1)^{p+1}$ and $(-1)^p$. The
internal differentials have opposite signs too. Thus $d_WH+Hd_R$
vanishes on the mixed summands. On the old axis it is $-i_A r_A$,
since the first new coordinate gives $(-1)^{p+1}(-1)^p=-1$.
On the new axis the first old coordinate gives $+1$, hence
$i_C r_C$, as in \eqref{eq:axis-homotopy}.

Since $r_C$, $r_A$ and $i_A$ are rational quasi-isomorphisms,
\eqref{eq:axis-homotopy} proves the same for $i_C$. More is
needed for the filtered comparison. On each mixed summand both
$L_rR$ and $L_{r+1}W$ use $P_{r+p+q+1}$, so $H$ raises the
raw filtration by at most one and preserves $F$. The maps and
the homotopy are natural in the original diagram. We can now
truncate the entire path diagram at a common bound and apply
Lemma~\ref{lem:bounded-path}, obtaining
\begin{equation}\label{eq:axis-comparison}
 r_Cr_A^{-1}=i_C^{-1}i_A\qquad\text{in }\DHdg^b(J).
\end{equation}
In particular the descent $i_C$ from the new model of the
base, composed with the canonical comparison from $T_A$,
is just $i_A$. At a smooth pair we may use the identity
square with empty discriminant. Pullback from the pair to
all singletons of a joint resolution restricts on the axes
to the two individual augmentations. Thus ordinary pullback
to the singletons already represents the canonical comparison
at a smooth pair.

\smallskip
\noindent\emph{Products.}
Let $U_\alpha\to X$ and $V_\beta\to Y$ be the two cubes.
Write $T_U,T_V$ for their logarithmic simples and $T_{X,Y}$
for the simple of the product pairs with \emph{both} indices
nonempty. We restore both augmentations and resolve the whole
diagram of the $U_\alpha\times V_\beta$ at once. We use the
given product pairs on the axes as well as at the other
vertices. A component contained in the boundary contributes
zero. Whenever we need a compact witness we take the union
of the components meeting the open part, as in
Proposition~\ref{prop:finite-simple-comparison}.
Let $A_{\alpha,\beta}$ be the logarithmic simple of the auxiliary
resolution at $(\alpha,\beta)$. Before truncating we form the
diagram of cochains
\[
 A_{\varnothing,\varnothing}
 \longrightarrow
 s_{\alpha\ne\varnothing}s_{\beta\ne\varnothing}A_{\alpha,\beta}
 \longleftarrow T_{X,Y}.
\]
Truncate all three terms and both arrows at one bound $N$ as in
Section~\ref{sec:common-bounds}. In the bounded localization the
middle term is then canonically isomorphic to the double simple
of the $C_{\alpha,\beta}=\tau_{\leq N}A_{\alpha,\beta}$.
We suppress the truncation in the notation for $T_{X,Y}$ and
the individual simples.

For the first arrow we pull back to the singletons in one
direction and then in the other. The order is immaterial, since
the squares commute and the singletons have degree zero. The
spaces on the axes may still be singular. But a modification
square remains a modification square on taking its product
with a fixed space, so descent in the two directions proves
that the first arrow is a rational quasi-isomorphism.
For the second arrow both indices are nonempty. Here the product
pairs are smooth, and pullback along the new augmentations is
a rational quasi-isomorphism at each vertex. The result follows
by filtering the double simple by its finitely many columns.

Inverting the second arrow gives
$\theta_{U,V}:K_{\log}^b(X\times Y)\xrightarrow{\sim}T_{X,Y}$.
Use the same notation $\theta_U,\theta_V$ for the individual
cubes. By \eqref{eq:axis-comparison}, $\theta_U$ is the
canonical comparison from the chosen model of $X$ to $T_U$,
and similarly for $V$. Before truncation, $\kappa$ identifies
the tensor of two simples with the double simple of the
tensors, with sign \eqref{eq:product-total-sign}. We define
$\mu_{X,Y}$ by
\begin{equation}\label{eq:bounded-product-descent}
 \theta_{U,V}\,\mu_{X,Y}
   =s\bigl(\mu^{\mathrm{sm}}_{U_\alpha,V_\beta}\bigr)
           \,\kappa\,(\theta_U\otimes\theta_V),
\end{equation}
where $\mu^{\mathrm{sm}}$ is the exterior product of good
pairs. It gives a rational quasi-isomorphism on the simple
by K\"unneth at each vertex and the finite column filtration.
For the composite $s(\mu^{\mathrm{sm}})\kappa$ we take the
bounded representative \eqref{eq:bounded-product-zigzag}.

To see independence of choices, consider a comparison of cubes
over a finite inverse diagram of pairs of spaces. It restricts
the product diagram to a face and pulls back at the vertices.
Keep both empty indices while making this restriction. On the
smaller augmented diagram,
Proposition~\ref{prop:finite-iterated-comparison} compares the
restricted auxiliary resolution with the one chosen on the face.
We then take the two simples. Restriction carries the sum of
singleton pullbacks to the corresponding sum on the face, where
products commute with pullback. This proves independence and
naturality of \eqref{eq:bounded-product-descent} in the localized
category of diagrams. On two smooth pairs the identity squares
give back $\mu^{\mathrm{sm}}$.

The construction also commutes with a change of index.
For a functor $u:I'\to I$ between finite inverse categories,
precomposition with $u^{\mathrm{op}}$ preserves objectwise rational
quasi-isomorphisms. It commutes with the cubical simples, tensor
products and truncations, all taken at each object of $I$.
The same cubes and comparison diagrams thus serve over $I'$,
even if $u$ takes an arrow to an identity. The original bound
still suffices. Proposition~\ref{prop:finite-iterated-comparison}
identifies these choices with any made over $I'$. In particular
the product for $X\circ u,Y\circ u$ is $u^*\mu_{X,Y}$ under
these comparisons.

To prove associativity, take a third cube $W_\gamma\to Z$ and form
$\theta_{U,V,W}$ by the same successive augmentations. On the augmented diagram
$(U_\alpha\times V_\beta,W_\gamma)$ pull the two models back
along the projections to the first two indices and to the
third, respectively. Where all three indices are nonempty,
Proposition~\ref{prop:finite-iterated-comparison} compares
these models and the model of their product simultaneously
with the identity squares of the smooth pairs. Thus on this
subdiagram the product is $\mu^{\mathrm{sm}}$ in the localized
category of diagrams. Applying naturality on the full diagram,
including the empty indices, and taking the three simples gives
\[
 \theta_{U,V,W}\,\mu_{X\times Y,Z}
   =s\bigl(\mu^{\mathrm{sm}}_{U_\alpha\times V_\beta,W_\gamma}\bigr)
           \,\kappa\,(\theta_{U,V}\otimes\theta_W).
\]
Indeed, on strict diagrams the singleton maps are a natural
transformation from evaluation at the empty indices to the
successive simples. Both functors preserve objectwise rational
quasi-isomorphisms, the latter by the finite column filtration.
Thus this transformation is natural for the entire zigzag
representing the product. Substitute \eqref{eq:bounded-product-descent}
for $\theta_{U,V}\mu_{X,Y}$. Starting instead with the diagram
$(U_\alpha,V_\beta\times W_\gamma)$ gives the same threefold
product at the smooth vertices. If $i,j$ are the first two
internal degrees and $q,r$ the last two cubical degrees, the
two signs agree since $iq+(i+j)r=i(q+r)+jr$. We can now
cancel $\theta_{U,V,W}$. This proves associativity in the
bounded category. Taking the identity square over the point
with empty boundary gives the unit.

For symmetry the interchange of the cubical directions
of degrees $p,q$ contributes $(-1)^{pq}$. In addition to
the tensor sign in \eqref{eq:product-total-sign} we must
multiply the natural symmetry homotopy at each smooth
vertex by $(-1)^{p+q}$ on totalization. This cancels the
two face terms in $Dh+hD$ and compensates for the sign of
the internal differential. The homotopy preserves $F$ and
raises $L$ by at most one. Taking the bound large enough
for the resulting path diagram, we can apply
Lemma~\ref{lem:bounded-path}.

\smallskip
\noindent\emph{Agreement with the simplicial product.}
The product laws are now proved in $\DHdg^b$. To compare with
\eqref{eq:ordinary-kunneth} we pass to $\DHdg^{+,\mathrm{bc}}$,
where we may work before truncation. Resolve both augmented
cubes simplicially, including their empty vertices, as in
Proposition~\ref{prop:finite-simple-comparison}. Over
$U_\alpha\times V_\beta$ take the product in each simplicial degree.
This gives a hypercover at each vertex since matching spaces commute
with products.

For nonempty indices write $L_\alpha,L'_\beta,L^\times_{\alpha,\beta}$
for the logarithmic complexes of the smooth pairs and
$S_\alpha,S'_\beta,S^\times_{\alpha,\beta}$ for the corresponding
simplicial simples. With $a$ denoting pullback by the augmentation
in degree zero, the square
\[
 \begin{array}{ccc}
 L_\alpha\otimes L'_\beta &\xrightarrow{\ \boxtimes\ }&
      L^\times_{\alpha,\beta}\\
 \big\downarrow\mathrlap{\scriptstyle\,a\otimes a'} &&
 \big\downarrow\mathrlap{\scriptstyle\,a^\times}\\
 S_\alpha\otimes S'_\beta &\xrightarrow{\ \mathrm{AW}\ }&
      S^\times_{\alpha,\beta}
 \end{array}
\]
commutes on cochains. Indeed, both simplicial degrees in
\eqref{eq:product-aw} are zero, so both faces are identities.
The squares commute with the cubical restrictions. We can
therefore take the two cubical simples with the sign of
\eqref{eq:product-total-sign}. On the two augmentation axes
naturality of \eqref{eq:product-aw} gives the same compatibility
with the descent maps from the empty vertices.

It remains to compare simplicial descent with the auxiliary cubical
resolution used to define $\theta_{U,V}$. Write
$\gamma$ for its cubical index and $K^\times_{\alpha,\beta,\gamma}$
for its logarithmic complexes at $\gamma\ne\varnothing$. Resolve the
whole diagram simplicially, including $\gamma=\varnothing$, and
denote the resulting simples by $R_{\alpha,\beta,\gamma}$. For
nonempty $\alpha,\beta$ we have the square
\[
 \begin{array}{ccc}
  L^\times_{\alpha,\beta}&\longrightarrow&
   s_{\gamma\ne\varnothing}K^\times_{\alpha,\beta,\gamma}\\
  \big\downarrow && \big\downarrow\\
  R_{\alpha,\beta,\varnothing}&\longrightarrow&
   s_{\gamma\ne\varnothing}R_{\alpha,\beta,\gamma}.
 \end{array}
\]
The square commutes on cochains because both composites pull back to
the singleton cubical vertices in simplicial degree zero. The
lower arrow is defined on the axes as well, including their
common origin. A common refinement as in
Corollary~\ref{cor:compatible-refinements} identifies the
lower left diagram with $S^\times$ compatibly with all these
maps. The bottom and right sides form a zigzag from the lower left
to the upper right. This is the comparison of
Proposition~\ref{prop:finite-simple-comparison} for the auxiliary
cube. The truncation inclusion identifies the upper right term with
$C_{\alpha,\beta}$ in the localization. Taking the two outer simples
identifies the descent in \eqref{eq:bounded-product-descent} with
simplicial descent.
The preceding Alexander--Whitney square therefore gives
\eqref{eq:ordinary-kunneth}.

For compact supports we make the comparison on the square of
boundary restrictions while all four vertices are still present.
Taking its total fiber with the sign of \eqref{eq:tensor-fiber-sign}
and inverting the closed-cover comparison
\eqref{eq:closed-cover-fiber} for $V_1\cup V_2$ gives
\eqref{eq:compact-kunneth}. For three factors the two orders of
multiplication involve different partial unions of the boundary
pieces. Resolve both partial unions together with the pieces
and their intersections as in Theorem~\ref{thm:compact-kunneth}.
At a common bound both orders then invert the same map to the
threefold fiber. Interchanging the two directions in the square
gives symmetry, and pulling it back along proper maps gives
naturality. The point with empty boundary gives the unit.
\end{proof}

\subsection{Finite descent on basic spaces}\label{sec:bc-finite-descent}

We check in turn the four clauses of $(\mathrm{FMHD})$ in
\cite[\S6.3]{BC} for the full subcategory $\A_{\R}^{\cC}$.

\begin{enumerate}[label=(\arabic*)]
\item By Proposition~\ref{prop:finite-pair-models} we have
a finite proper cubical augmentation by smooth basic spaces
giving rational descent.
\item The simultaneous good pairs give commuting pullbacks
in \eqref{eq:finite-cubical-simple}, with zero contribution
from whole components contained in the boundary. Good
truncation with the common bound \eqref{eq:finite-uniform-bound}
preserves these diagrams.
\item The finite zigzags of
Proposition~\ref{prop:finite-iterated-comparison} allow the
shape to change and new cubical directions to be added.
In the bounded localization the comparisons are independent
of the path and satisfy the cocycle identity.
\item For finite inverse diagrams these comparisons are
natural in $\DHdg^b(I^{\mathrm{op}})$.
Theorem~\ref{thm:bounded-singular-realization} covers
compositions, products, decompositions along closed definable
analytic subspaces and Mayer--Vietoris squares, with proper
pullback for compact supports. On a smooth basic stratum
$M\setminus D$ the compact-support model is the relative
complex of $(M,D)$ by \eqref{eq:compact-support-realization}.
\end{enumerate}

The sheaf calculations in Sections~\ref{sec:localization}
and~\ref{sec:modification-triangle} prove descent for definable
analytic-Zariski open covers, closed definable analytic covers
and modification squares. Other squares require a separate
proof.

Thus the hypothesis of \cite[Theorem~6.4]{BC} holds on
$\A_{\R}^{\cC}$. In (3) it matters that the shape of the cube
may change. We need no single dominating cube of prescribed
shape. Passing to alternating classes in
Theorems~\ref{thm:compact-localization}
and~\ref{thm:compact-kunneth} now gives an additive and
multiplicative invariant.

\section{The Hodge Euler class and the localization sequence}\label{sec:virtual-hodge}

Remove $0$ and $\infty$ from $\PP^1$ and put them back as isolated
points. The resulting space $\C^*\sqcup\{0,\infty\}$ has the same
scissors class as $\PP^1$, but its $H_c^1$ has dimension one instead
of zero. On $\PP^1$ a function on the two points extends to a
locally constant function precisely when its values agree. With the
points isolated, any function on them extends by zero.

The connecting homomorphism in degree zero has rank one on
$\PP^1$ and rank zero when the points are isolated.

Throughout this section a \emph{basic space} is an object of
$\A_{\R}^{\cC}$, with a compact witness in class $\cC$.
In the alternating sum the image of each connecting homomorphism
occurs twice, with opposite signs. Thus the Hodge Euler class
$e_c$ is additive under cuts of basic spaces. Given a finite
closed definable analytic filtration of $X$ with basic strata,
we sum $e_c$ over the strata. To compare two such sums we cut
each stratum of either filtration by the other.

To construct a mixed Hodge complex for $X$ from those of the strata,
we must lift each rational connecting morphism to mixed Hodge
complexes. The induced maps on cohomology need not determine this
lift.
As a puncture moves on an elliptic curve, the restriction maps
on cohomology stay fixed while the extension in $H_c^1$ varies.

\subsection{The compact-support Euler class}

Write
\begin{equation}\label{eq:virtual-ring-domain}
 R_{\cC}=K_0^{\mathrm{sc}}(\Fcat_{\R}^{\cC}),
 \qquad K_{\mathrm{Hdg}}=K_0(\mathsf{MHS}_{\Q}),
 \qquad \mathbb T=[\Q(-1)].
\end{equation}
Write
\[
 R_{\cC}^{\mathrm{emb}}=K_0^{\mathrm{sc}}(\Ecat_{\R}^{\cC}),
 \qquad
 R_{\cC}^{\mathrm{bas}}=K_0^{\mathrm{sc}}(\A_{\R}^{\cC}).
\]
In all three scissors rings the relations on definable analytic
isomorphism classes are $[\varnothing]=0$ and
$[X]=[Z]+[X\setminus Z]$ for $Z$ closed definable analytic
in $X$. Multiplication is induced by reduced Cartesian product.
We write $\LL=[\C]$.

In $K_{\mathrm{Hdg}}$ we use short exact sequences of
finite-dimensional rational mixed Hodge structures, with tensor
product as multiplication and $1=[\Q(0)]$. Pure constituents
need not be polarizable.

For $S\in\A_{\R}^{\cC}$, define
\begin{equation}\label{eq:basic-compact-euler}
 e_c(S)=\sum_k(-1)^k[H_c^k(S,\Q)]\in K_{\mathrm{Hdg}}.
\end{equation}
Theorem~\ref{thm:bounded-singular-realization} supplies the mixed
Hodge structures and ensures that the sum is finite.

\begin{lemma}[Cuts and products]\label{lem:basic-euler-identities}
If $Z\subset S$ is a closed definable analytic subspace of a
basic object and $U=S\setminus Z$, then
\begin{equation}\label{eq:basic-euler-scissors}
 e_c(S)=e_c(Z)+e_c(U).
\end{equation}
For basic objects $S,T$,
\begin{equation}\label{eq:basic-euler-product}
 e_c(S\times T)=e_c(S)e_c(T),\qquad
 e_c(\mathrm{pt})=1,\qquad e_c(\varnothing)=0.
\end{equation}
\end{lemma}

\begin{proof}
Both pieces are basic by Section~\ref{sec:pairs}. In the long
exact sequence of Theorem~\ref{thm:compact-localization} the
image of $H_c^k(Z)\to H_c^{k+1}(U)$ occurs as a quotient of the
first group and a subobject of the second, so it cancels in
$e_c(Z)+e_c(U)$. The two remaining images in each degree give
the class of $H_c^k(S)$ by exactness. This proves
\eqref{eq:basic-euler-scissors}.

The compact-support K\"unneth isomorphism of
Theorem~\ref{thm:compact-kunneth} gives
\[
 H_c^n(S\times T,\Q)
 \simeq\bigoplus_{a+b=n}
 H_c^a(S,\Q)\otimes H_c^b(T,\Q)
\]
as mixed Hodge structures. The summand indexed by $(a,b)$
has sign $(-1)^a(-1)^b$ in the alternating sum, which proves
multiplicativity. The point contributes only $\Q(0)$ in degree
zero, and the empty space contributes nothing.
\end{proof}

Thus in cutting the two points out of $\PP^1$ we obtain
$e_c(\C^*)=1+\mathbb T-2=\mathbb T-1$. The alternating sum
for ordinary cohomology would give $1-\mathbb T$.

\subsection{Independence of a closed filtration}\label{sec:euler-refinements}

Let $X\in\Fcat_{\R}^{\cC}$ and choose a finite closed
definable analytic filtration
\begin{equation}\label{eq:euler-filtration}
 \varnothing=X_{-1}\subseteq X_0\subseteq\cdots\subseteq X_m=X,
 \qquad S_i=X_i\setminus X_{i-1}\in\A_{\R}^{\cC}.
\end{equation}
We give each $S_i$ its induced definable structure. We first
prove that $\sum_i[S_i]_{\mathrm{bas}}$ is independent of the
filtration in $R_{\cC}^{\mathrm{bas}}$.

\begin{proposition}[The stratum formula]\label{prop:euler-stratum-extension}
The inclusions induce isomorphisms of rings
\[
 R_{\cC}^{\mathrm{emb}}\xrightarrow{\ \epsilon\ }
 R_{\cC}^{\mathrm{bas}}\xrightarrow{\ \iota\ } R_{\cC}.
\]
For a filtration as in \eqref{eq:euler-filtration} we have
$\iota^{-1}([X])=\sum_i[S_i]_{\mathrm{bas}}$. If the strata
are embeddable, then
$(\iota\epsilon)^{-1}([X])=\sum_i[S_i]_{\mathrm{emb}}$.
Consequently the formula
\begin{equation}\label{eq:virtual-stratum-sum}
 \chi^{\mathrm{vir}}_{\mathrm{Hdg},c}([X])=\sum_i e_c(S_i)
\end{equation}
defines a unital ring homomorphism
$R_{\cC}\to K_{\mathrm{Hdg}}$ extending $e_c$.
\end{proposition}

\begin{proof}
We first consider $\iota$. Suppose $(Y_j)$ is a second
filtration of $X$, with differences
$T_j$. It induces on $S_i$ the closed filtration by the $S_i\cap Y_j$.
In a class-$\cC$ witness for $S_i$, the closures of $S_i\cap Y_j$ are
analytic by Lemma~\ref{lem:closure} and belong to class $\cC$ by
Proposition~\ref{prop:classC}. Thus the $S_i\cap Y_j$ and their
differences $S_i\cap T_j$ are basic. We can equally well
filter $T_j$ by the $T_j\cap X_i$. Thus in $R_{\cC}^{\mathrm{bas}}$
\begin{equation}\label{eq:euler-common-refinement}
 [S_i]_{\mathrm{bas}}=\sum_j[S_i\cap T_j]_{\mathrm{bas}},
 \qquad
 [T_j]_{\mathrm{bas}}=\sum_i[S_i\cap T_j]_{\mathrm{bas}}.
\end{equation}
Summing by rows or by columns gives the same element
$\sigma(X)$. A definable analytic isomorphism transports the
filtration and the induced structures on the strata, and so
preserves $\sigma(X)$.

For $Z\subset X$ closed definable analytic, the filtrations
induced by \eqref{eq:euler-filtration} on $Z$ and $X\setminus Z$
have strata $S_i\cap Z$ and $S_i\setminus Z$, again basic.
Adding the cut relations for the $S_i$ gives
$\sigma(X)=\sigma(Z)+\sigma(X\setminus Z)$. Also
$\sigma(\varnothing)=0$.

Now let $(Y_j)$ be a filtration of $Y$, with strata $T_j$. To filter
$X\times Y$, adjoin the closed rectangles $X_i\times Y_j$ one at a
time, in any linear order extending the coordinate order. Each new
rectangle meets the preceding union in
\[
 (X_{i-1}\times Y_j)\cup(X_i\times Y_{j-1}).
\]
Both faces have already been included, and for each earlier
rectangle $X_k\times Y_l$ either $k<i$ or $l<j$. What remains
of the new rectangle is just $S_i\times T_j$, which is basic
by taking the product of the witnesses. Thus
$\sigma(X\times Y)=\sigma(X)\sigma(Y)$.

On a basic space, in particular on a point, we can use the
one-piece filtration, so $\sigma\iota=\id$. Cutting $X$ along
\eqref{eq:euler-filtration} gives $\iota\sigma=\id$.

For $\epsilon$ we need two observations. First, the category
$\Ecat_{\R}^{\cC}$ is closed under products and cuts. For products
take the product embedding. If $U$ is closed analytic in $M\setminus B$
and $Z$ is closed definable analytic in $U$, then $Z$ too is
closed analytic in $M\setminus B$. By Lemma~\ref{lem:closure}
its closure $\overline Z$ in $M$ is analytic. Hence $U\setminus Z$
is closed analytic in $M\setminus(B\cup\overline Z)$.

Second, every basic space has a finite closed filtration with
smooth basic differences. Indeed, for $S=Y\setminus D$ the
reduced singular locus is $S\cap\operatorname{Sing}(Y)_{\mathrm{red}}$.
The reduced singular locus is again definable and basic, and has
smaller dimension if $S$ is nonempty. The successive reduced singular
loci, in reverse order, give the filtration. Its smooth differences belong to
$\Ecat_{\R}^{\cC}$ by Proposition~\ref{prop:embedding}.

We can now repeat the argument for $\iota$, filtering basic
spaces by embeddable pieces. Their intersections are embeddable,
though they may be singular. This proves the assertion about
$\epsilon$. Compare the smooth presentation in
\cite[Theorem~5.5]{BC}.

Composing $\sigma$ with the ring homomorphism on
$R_{\cC}^{\mathrm{bas}}$ given by
Lemma~\ref{lem:basic-euler-identities} gives
\eqref{eq:virtual-stratum-sum}.
\end{proof}

The proof uses only the cut relations. It neither constructs a
compact witness for a general filtered space nor treats quotients by
additional bundle relations.

For the threefold $X$ of Corollary~\ref{cor:torus-quotient},
let $P$ be the set of its sixty-four singular points. The
disjoint union $(X\setminus P)\sqcup P$ is smooth and basic,
so it embeds in a compact class-$\cC$ manifold by
Proposition~\ref{prop:embedding}. It has the same scissors
class as $X$.

\subsection{Reduction to smooth compact generators}\label{sec:compact-generation}

A smooth basic space $U$ can itself be expressed in the scissors
ring in terms of compact manifolds. Take a good compactification
$U=M\setminus D$ and write $D=D_1\cup\cdots\cup D_r$,
$D_I=\bigcap_{i\in I}D_i$, with $D_\varnothing=M$. We have
\begin{align}
 [U]&=\sum_{I\subseteq\{1,\ldots,r\}}(-1)^{|I|}[D_I]
       &&\text{in }R_{\cC},
 \label{eq:compact-boundary-class}\\
 e_c(U)&=\sum_{I\subseteq\{1,\ldots,r\}}\sum_k
          (-1)^{|I|+k}[H^k(D_I,\Q)]
       &&\text{in }K_{\mathrm{Hdg}}.
 \label{eq:compact-boundary-euler}
\end{align}
Suppose we have already removed $D'=D_1\cup\cdots\cup D_{r-1}$.
We have still to subtract $D_r\setminus(D_r\cap D')$ from
$M\setminus D'$, which accounts for the extra minus sign
whenever $r\in I$. Induction gives the first formula by the cut
relation and the second by Lemma~\ref{lem:basic-euler-identities}.

For $I=\varnothing$ we have $D_I=M$. If $D_I$ is empty its
contribution is zero. Each nonempty $D_I$ is smooth, compact and of
class $\cC$. We are cutting out the intersections themselves, so
their ordinary Hodge structures enter without Tate twists.

\begin{proposition}[Compact generators]\label{prop:smooth-compact-generation}
Smooth compact class-$\cC$ manifolds generate $R_{\cC}$
as an abelian group. Let $X\in\Fcat_{\R}^{\cC}$. Refine a finite
closed definable analytic filtration of $X$ with basic strata
$S_i$ so that the new strata $S_a$ are smooth and basic.
Choose good compactifications $S_a=M_a\setminus D_a$ and write
$D_{a,1},\ldots,D_{a,r_a}$ for the components of $D_a$. Then
\begin{equation}\label{eq:compact-generator-euler-sum}
 \chi^{\mathrm{vir}}_{\mathrm{Hdg},c}([X])
 =\sum_a\sum_{I\subseteq\{1,\ldots,r_a\}}\sum_k
       (-1)^{|I|+k}[H^k(D_{a,I},\Q)].
\end{equation}
This value is independent of the refinement and of the
good compactifications.
\end{proposition}

\begin{proof}
Filter each $S_i$ by its successive reduced singular loci as
in the proof of Proposition~\ref{prop:euler-stratum-extension}.
Such a filtration of $S_i=X_i\setminus X_{i-1}$ fits between
$X_{i-1}$ and $X_i$. For if $C$ is one of its closed members,
$X_{i-1}\cup\overline C^{\,X_i}$ is closed analytic by
Lemma~\ref{lem:closure} and differs from $X_{i-1}$ by just $C$.
The successive differences are therefore unchanged.

By \eqref{eq:compact-boundary-class} each smooth difference
is a sum with signs of the required compact generators.
Formula~\eqref{eq:compact-boundary-euler} gives
\eqref{eq:compact-generator-euler-sum}. Changing the good
compactification leaves each $e_c(S_a)$ unchanged, since
the compact-support structure is intrinsic to $S_a$, and
changing the refinement leaves their sum unchanged by
Proposition~\ref{prop:euler-stratum-extension}.
\end{proof}

\subsection{Normalization on compact manifolds}\label{sec:compact-euler-comparison}

Blowing up a smooth center gives a relation among the compact
generators. Let $\mathcal B_{\cC}$ be the ring generated by
smooth compact class-$\cC$ manifolds, with addition given by
disjoint union, multiplication by Cartesian product and relations
\begin{equation}\label{eq:compact-blowup-relation}
 [\operatorname{Bl}_Z M]-[E]=[M]-[Z]
\end{equation}
for smooth closed centers $Z\subset M$ of positive codimension,
where $E$ is the exceptional divisor. In $R_{\cC}$ both sides of
\eqref{eq:compact-blowup-relation} are the class of the same
open manifold, for the blow-up is an isomorphism off $Z$.
We thus have a natural map
$\beta_{\cC}:\mathcal B_{\cC}\to R_{\cC}$, surjective by
Proposition~\ref{prop:smooth-compact-generation}.

\Needspace{8\baselineskip}
\begin{theorem}[Compact normalization]\label{thm:virtual-compact-comparison}
The homomorphism $\chi^{\mathrm{vir}}_{\mathrm{Hdg},c}$ is the unique unital ring
homomorphism from $R_{\cC}$ to $K_{\mathrm{Hdg}}$ with
the values
\begin{equation}\label{eq:compact-generator-normalization}
 [M]\longmapsto\sum_k(-1)^k[H^k(M,\Q)]
\end{equation}
on smooth compact class-$\cC$ manifolds. On every basic
$X$ it is the alternating class of the compact-support
cohomology constructed in Section~\ref{sec:descent}.
\end{theorem}

\begin{proof}
The one-piece filtration of a basic space gives the last
assertion by Proposition~\ref{prop:euler-stratum-extension}.
On a smooth compact manifold this is
\eqref{eq:compact-generator-normalization}, as all supports are
compact. These values suffice for uniqueness by
Proposition~\ref{prop:smooth-compact-generation}.

Taking the alternating class of the modification triangle in
Proposition~\ref{prop:modification-triangle} gives the blow-up
relation
\begin{equation}\label{eq:euler-blowup-relation}
 e_c(\operatorname{Bl}_Z M)-e_c(E)=e_c(M)-e_c(Z).
\end{equation}
Thus the compact values define a ring homomorphism
$\rho_{\mathrm H}:\mathcal B_{\cC}\to K_{\mathrm{Hdg}}$
and satisfy
\[
 \chi^{\mathrm{vir}}_{\mathrm{Hdg},c}\,\beta_{\cC}
 =\rho_{\mathrm H}.
\]
\end{proof}

An analytic analogue of Bittner's presentation was suggested by
Brasselet, Sch\"urmann and Yokura \cite[Remark~0.3]{BSY}.

\smallskip
\noindent\emph{Comparison with the compact presentation.}
By \BC, Theorem~5.5, $\beta_{\cC}$ is in fact an isomorphism.
For uniqueness we needed only its surjectivity. In particular,
our realization agrees with that of \BC, Theorem~6.5, since
both have the normalization \eqref{eq:compact-generator-normalization}.

In the Grothendieck ring a mixed Hodge structure and the direct sum
of its weight quotients have the same class. More precisely, passage
to the associated graded gives an isomorphism of rings
\begin{equation}\label{eq:weight-graded-grothendieck}
 K_0(\mathsf{MHS}_{\Q})
 \xrightarrow{\ \sim\ }
 K_0(\mathsf{HS}_{\Q}^{\mathrm{gr}}).
\end{equation}
On the right the exact sequences are taken weight by weight.
Strictness gives additivity, and the tensor product formula for
weights gives multiplicativity. To invert the map we simply add
the pure pieces, for the weight filtration itself gives
$[H]=\sum_w[\Gr_w^W H]$ without any choice of splitting
\cite[Theorem~2.3.5 and \S2.3.8]{DII}. Thus for the elliptic
curve of the introduction
\[
 [H_c^1(E\setminus\{O,P\},\Q)]=[\Q(0)]+[H^1(E,\Q)]
\]
whether or not the extension splits. We return to the splitting
in Section~\ref{sec:elliptic-attachment}.

\subsection{The Hodge character and its signs}\label{sec:virtual-hodge-character}

The Hodge character is the ring homomorphism
\begin{equation}\label{eq:full-hodge-character}
 \begin{aligned}
 h:K_{\mathrm{Hdg}}&\longrightarrow\Z[u^{\pm1},v^{\pm1}],\\
 h([H];u,v)&=\sum_{p,q}
 \dim_{\C}\Gr_F^p\Gr_{p+q}^W H_{\C}\,u^pv^q.
 \end{aligned}
\end{equation}
Strictness for both filtrations gives additivity. Tensor
products add Hodge bidegrees, and conjugation interchanges
the two indices. Thus $h$ is multiplicative and symmetric
in $u,v$.

Already in weight one, two nonisogenous elliptic curves have the same
Hodge numbers but distinct rational Hodge structures on $H^1$. An
isomorphism of their rational $H^1$ as Hodge structures would give,
by duality, an isomorphism of rational homology commuting over
$\mathbb R$ with the complex structures. Clearing denominators would
give an isogeny. Each $H^1$ has dimension two, and every nonzero
Hodge substructure has even dimension. Thus both structures are
simple. Their classes are distinct by Jordan--H\"older.

Composing with the virtual realization gives
\begin{equation}\label{eq:virtual-hodge-polynomial}
 E_{\cC,c}=h\circ\chi^{\mathrm{vir}}_{\mathrm{Hdg},c}:
 R_{\cC}\longrightarrow\Z[u,v].
\end{equation}
We can omit negative powers here, for both Hodge indices in
every compact term of \eqref{eq:compact-generator-euler-sum}
are nonnegative. For a basic $X$ we have
\begin{equation}\label{eq:basic-hodge-polynomial}
 E_{\cC,c}(X;u,v)=
 \sum_{k,p,q}(-1)^k
 \dim_{\C}\Gr_F^p\Gr_{p+q}^W H_c^k(X,\C)\,u^pv^q.
\end{equation}
In fact each $H_c^k$ has nonnegative Hodge indices. On the
compact smooth terms of a resolution of $(\overline X,B)$,
$F^0$ is the whole complex. This remains true on forming the
simple and taking the relative fiber, so $F^0H_c^k=H_c^k$.
Conjugation on each pure weight quotient gives the assertion
for the other index.

On a smooth compact manifold of class $\cC$ the sign in
bidegree $(p,q)$ is $(-1)^{p+q}$. To recover the unsigned
Dolbeault numbers we put
\begin{equation}\label{eq:virtual-dolbeault-signs}
 \operatorname{Dol}_{\cC}^{\mathrm{vir}}(\alpha;u,v)
       =E_{\cC,c}(\alpha;-u,-v).
\end{equation}

\begin{proposition}\label{prop:virtual-dolbeault-signs}
The map $\operatorname{Dol}_{\cC}^{\mathrm{vir}}$ is the unique
ring homomorphism $R_{\cC}\to\Z[u,v]$ taking each smooth compact
class-$\cC$ manifold $M$ to
$\sum_{p,q}h_{\bar\partial}^{p,q}(M)u^pv^q$.
The same assertion holds with Bott--Chern or Aeppli dimensions
in place of Dolbeault dimensions.
\end{proposition}

\begin{proof}
Working componentwise, choose a holomorphic surjection
$f:N\to M$ of connected manifolds, with $N$ compact K\"ahler.
To deduce degeneration at $E_1$ on $M$ from that on $N$ it
suffices to prove that pullback is injective on Dolbeault
cohomology. For then the first differential on $M$ vanishes
by naturality, pullback is still injective on the next page,
and so on.

Let $\omega$ be a K\"ahler form on $N$ and $r=\dim N-\dim M$.
The closed current $f_*(\omega^r)$ of degree zero is constant,
and integration over a regular fiber shows that the constant is
positive. Hence the Serre pairing of $f^*\alpha$ with
$f^*\beta\wedge\omega^r$ is that of $\alpha$ with $\beta$
multiplied by this constant. This proves injectivity.

The conjugate spectral sequence degenerates too, and the two
filtrations are opposed by Fujiki's purity theorem. By Stelzig's
criterion \cite[Theorem~3 and Corollary~7]{StDC} the double
complex of forms consists of squares and isolated vertices.
This is the $\partial\bar\partial$ lemma. A square contributes
nothing to Dolbeault, Bott--Chern or Aeppli cohomology, and an
isolated vertex contributes equally to all three.

Finally, purity and degeneration give
\[
 E_{\cC,c}(M;u,v)=
 \sum_{p,q}(-1)^{p+q}h_{\bar\partial}^{p,q}(M)u^pv^q.
\]
The two substitutions cancel the sign, and
Proposition~\ref{prop:smooth-compact-generation} gives uniqueness.
\end{proof}

Write $R_{\mathrm{an}}=K_0^{\mathrm{sc}}(\mathsf{AC}_{\R})$ for
the full analytic scissors ring of \cite[Definition~2.4]{BC}.
Here the strata must have compact witnesses, which may be
outside class~$\cC$. Let $\iota_{\cC}:R_{\cC}\to R_{\mathrm{an}}$
be the map induced by inclusion. By uniqueness, the virtual
Dolbeault polynomial of \cite[Definition~9.2]{BC} pulls back
along $\iota_{\cC}$ to \eqref{eq:virtual-dolbeault-signs}.

On the image of $\iota_{\cC}$ the Dolbeault polynomial determines the
barcode $\mu_{\mathrm{bar}}$ of \cite[Theorem~9.1]{BC}. To see why,
recall that a dot is a one-dimensional double complex concentrated in
a single bidegree.
Write $\upsilon$ and $\rho$ for the dots in bidegrees $(1,0)$
and $(0,1)$. By \cite[Theorem~16.1]{BC} the barcode lies in
$\Z[\upsilon,\rho]$. On this subring the Dolbeault character is
injective, for it sends $\upsilon,\rho$ to the indeterminates
$u,v$. Hence
\[
 \mu_{\mathrm{bar}}\bigl(\iota_{\cC}(\alpha)\bigr)
   =E_{\cC,c}(\alpha;-\upsilon,-\rho)
   \qquad(\alpha\in R_{\cC}).
\]
For algebraic varieties this is the formula of
\cite[Theorem~9.3]{BC}. In particular $E_{\cC,c}$ factors through
the image of $\iota_{\cC}$. Whether $\iota_{\cC}$ itself is
injective is a separate question.

For a smooth compact curve of genus $g$ the Hodge Euler polynomial
is $1-g(u+v)+uv$ and the Dolbeault polynomial is $1+g(u+v)+uv$.
On singular or noncompact objects the Dolbeault polynomial is a
virtual invariant determined by compact generators.

Putting the variables equal collects the terms of each weight.
\begin{equation}\label{eq:virtual-weight-specialization}
 E_{\cC,c}(X;t,t)
   =\sum_{k,w}(-1)^k\dim\Gr_w^W H_c^k(X,\Q)\,t^w
 \qquad(X\in\A_{\R}^{\cC}).
\end{equation}
For smooth compact $X$ we have $w=k$ by purity, and so
$E_{\cC,c}(X;-t,-t)=\sum_k b_k(X)t^k$. The distinction between
weight and degree already matters for $\C^*$. Here the same
substitution gives $t^2-1$, whereas the ordinary Betti polynomial
is $1+t$. At $u=v=1$ we always obtain the topological Euler
characteristic with compact supports.

\Needspace{15\baselineskip}
\subsection{The Tate class and the effective quotient}\label{sec:effective-hodge-quotient}

Removing $\infty$ from $\PP^1$ gives $\LL=[\PP^1]-[\mathrm{pt}]$
in $R_{\cC}$. This leaves just the contribution of
$H^2(\PP^1)=\Q(-1)$, of type $(1,1)$ and weight $2$. Thus
\begin{equation}\label{eq:virtual-tate-values}
 \chi^{\mathrm{vir}}_{\mathrm{Hdg},c}(\LL)=\mathbb T,
 \qquad E_{\cC,c}(\LL)=uv,
 \qquad
 \operatorname{Dol}_{\cC}^{\mathrm{vir}}(\LL)=uv.
\end{equation}
More generally a twist by $(-1)$ multiplies the character by
$uv$, which is unchanged on reversing both signs since the total
shift is even.

The restriction to nonnegative exponents matters if we want to
set $\LL$ equal to zero. In the full Hodge ring $\mathbb T$ is
a unit, for $\mathbb T[\Q(1)]=1$, and so
\begin{equation}\label{eq:full-tate-quotient}
 K_{\mathrm{Hdg}}/(\mathbb T)=0.
\end{equation}
In the polynomial ring neither variable has been inverted.
We can set $uv=0$ and still have a nonzero realization
\begin{equation}\label{eq:effective-euler-quotient}
 R_{\cC}/(\LL)\longrightarrow\Z[u,v]/(uv),
 \qquad \alpha\bmod\LL\longmapsto
            E_{\cC,c}(\alpha;u,v)\bmod uv.
\end{equation}
This is well defined by \eqref{eq:virtual-tate-values}, and
evaluation at $u=v=0$ takes the image of the point to $1$.
The substitution $(u,v)\mapsto(-u,-v)$ preserves $(uv)$, so it
still takes $E_{\cC,c}$ to $\operatorname{Dol}_{\cC}^{\mathrm{vir}}$
on the quotient. Only the exponents are required to be nonnegative,
as $E_{\cC,c}(\C^*)=uv-1$ illustrates.

\subsection{Elliptic extensions and quotients by inversion}\label{sec:euler-calibrations}

In the first four rows of the table the character replaces $\mathbb
T$ by $uv$. In the last row it sends $[H^1(C_g,\Q)]$ to $g(u+v)$, the
same polynomial for every smooth compact curve of genus $g$.
\begin{center}
\small
\begin{tabular}{@{}lll@{}}
\toprule
$X$&$\chi^{\mathrm{vir}}_{\mathrm{Hdg},c}([X])$
 &$E_{\cC,c}(X;u,v)$\\
\midrule
$\mathrm{pt}$&$1$&$1$\\[2pt]
$\C^n$&$\mathbb T^n$&$(uv)^n$\\[2pt]
$\PP^n$&$\sum_{j=0}^n\mathbb T^j$
 &$\sum_{j=0}^n(uv)^j$\\[2pt]
$\C^*$&$\mathbb T-1$&$uv-1$\\[2pt]
$C_g$&$1-[H^1(C_g,\Q)]+\mathbb T$
 &$1-g(u+v)+uv$\\
\bottomrule
\end{tabular}
\end{center}
Products give the value on $\C^n$, and the standard linear
filtration of $\PP^n$ gives one copy of $\C^j$ for each
$0\le j\le n$. For $\C^*$ we remove $0,\infty$ from $\PP^1$.
The last row uses the pure structure on $H^1(C_g,\Q)$,
whose two Hodge numbers are both $g$.

Blowing up a smooth compact class-$\cC$ surface $M$ at $p$
replaces a point by a projective line. The difference is the
contribution of an affine line. By \eqref{eq:euler-blowup-relation}
\[
 e_c(\operatorname{Bl}_pM)=e_c(M)+\mathbb T,
 \qquad
 E_{\cC,c}(\operatorname{Bl}_pM)
       =E_{\cC,c}(M)+uv.
\]
In the blow-up of Section~\ref{sec:boundary-blowup} the boundary
gains the same $\mathbb T$. Subtracting its class leaves the Euler
class of the open surface unchanged.

As the elliptic curve $E$ varies, its Hodge--Deligne polynomial
stays fixed, while its Hodge Euler class determines its isogeny class.
The same distinction persists for the extensions $E^\dagger$.

\Needspace{10\baselineskip}
\begin{corollary}\label{cor:elliptic-independence}
Choose one elliptic curve $E$ in each isogeny class over $\C$.
The classes $[E^\dagger]$ in $R_{\cC}$ are linearly independent
over $\Z[\LL]$. They give $2^{\aleph_0}$ distinct structures at
infinity on the same complex manifold $(\C^*)^2$, all with
Hodge--Deligne polynomial $uv(1-u)(1-v)$.
\end{corollary}

\begin{proof}
The cut used in \eqref{eq:elliptic-scissors} is definable, as
is the trivialization away from the fiber over the origin.
Thus $[E^\dagger]=\LL[E]$ in $R_{\cC}$ as well, and
\[
 e_c(E^\dagger)=\mathbb T-[H^1(E,\Q)(-1)]+\mathbb T^2.
\]
The middle term is the only one of odd weight.

The homomorphism $E_{\cC,c}$ takes $P(\LL)$ to $P(uv)$.
Since $x\mapsto uv$ embeds $\Z[x]$ in $\Z[u,v]$, the coefficient
ring $\Z[\LL]$ is indeed a polynomial ring.

Suppose that $\sum_{E,j}a_{E,j}\LL^j[E^\dagger]=0$, with
$a_{E,j}\in\Z$, $j\geq0$, and only finitely many nonzero
coefficients. Apply $\chi^{\mathrm{vir}}_{\mathrm{Hdg},c}$.
Multiplication by $\mathbb T$ raises the weight by two.
Hence in weight $2j+3$ we find
\[
 \sum_E a_{E,j}[H^1(E,\Q)(-j-1)]=0.
\]
By Section~\ref{sec:virtual-hodge-character} the $H^1(E,\Q)$ are
pairwise nonisomorphic and simple. The common Tate twist
preserves both properties. Taking the multiplicity of each simple
factor gives $a_{E,j}=0$ for every $E$.

As the $j$-invariant runs through $\C$, each isogeny class
occurs only countably often. Indeed, the curves isogenous to
$E$ are the quotients by its finite subgroups, and $E[n]$ is
finite for every $n$. Now use
Proposition~\ref{prop:elliptic-uniformization} to transport the
atlases to $(\C^*)^2$. Equivalent structures at infinity would
give equal scissors classes by Proposition~\ref{prop:infinity}.
Applying $h$ gives the asserted polynomial.
\end{proof}

The virtual barcode of $E^\dagger$ is also independent of $E$.
Indeed, the barcode of $E$ consists of four dots, one in each
bidegree $(p,q)$ with $0\leq p,q\leq 1$. Multiplication by $\LL$ shifts each dot by
$(1,1)$. Writing $\tau=\upsilon\rho$, we obtain from
$[E^\dagger]=\LL[E]$
\[
 \mu_{\mathrm{bar}}\bigl(\iota_{\cC}([E^\dagger])\bigr)
     =\tau(1+\upsilon)(1+\rho).
\]
In $R_{\cC}/(\LL)$ all the $[E^\dagger]$ vanish. The usual algebraic
structure on $(\C^*)^2$ gives $1$ by \eqref{eq:elliptic-scissors}.

For $E^\dagger$ the virtual barcode is constant although the class in
$R_{\cC}$ varies. On the six-sphere the distinction persists even
modulo $\LL$. In the family $X_r$ of
\cite[Theorem~14]{S6}, for odd $r\geq7$, the complex structure
varies and the barcode is constant. The classes $[X_r]$ are
linearly independent over $\Z$ even in $R_{\mathrm{an}}/(\LL)$.

Now fix a complex six-sphere $X=X(u)$ in the period family of
\cite[Theorem~A]{S6}. As $p$ runs along a holomorphic section of
$X\to\PP^1$ over a disc of regular values, the complements
$X\setminus\{p\}$ are pairwise nonbiholomorphic
\cite[Theorem~15]{S6}. In the full analytic scissors ring
$R_{\mathrm{an}}$ they all represent $[X]-1$ and hence have
the same virtual barcode. The barcode of $X$ has eight arrows.
Deleting a point removes one dot and leaves all eight arrows.
Thus $[X]-1$ lies outside the image of $\iota_{\cC}$ by
\cite[Theorem~16.1]{BC}.

The section used here is local. The existence of the map to
$\PP^1$ itself may seem surprising in view of the conclusion of
Campana, Demailly and Peternell \cite[Corollary~2.3]{CDP}.
On the nonnormal fiber a differential induced from the threefold
becomes torsion. Passing to differentials modulo torsion loses
this section, so the vanishing in \cite[(11), p.~692]{CDP} does
not imply the vanishing required just before it. See
\cite[Appendix~B, pp.~57--58]{S6}.

\Needspace{10\baselineskip}
\subsubsection*{Quotients by inversion}\label{proof:inversion}

\begin{proof}[Proof of Corollary~\ref{cor:inversion}]
We return to class $\cC$. For elliptic extensions we used $H^1(E,\Q)$
to distinguish the classes. The quotients by inversion have no odd
rational cohomology, so we turn to $H^2$. Let $T$ be a complex
three-torus and $q:T\to X=T/\{\pm1\}$ the quotient map. Both spaces are compact and in class $\cC$.
The fibers of $q$ are finite, so proper base change gives
$R^i q_*\Q_T=0$ for $i>0$. Each fiber is a single orbit, even
over a singular point. Averaging over the involution therefore
projects $q_*\Q_T$ onto the constant subsheaf $\Q_X$. Taking
cohomology, we see that $q^*$ identifies $H^k(X,\Q)$ with
the invariants in $H^k(T,\Q)$.

By Theorem~\ref{thm:bounded-singular-realization} the pullbacks
by $q$ and by inversion are morphisms of mixed Hodge structures.
Inversion acts by $-1$ on $H^1(T,\Q)$ and the cohomology algebra
of $T$ is the exterior algebra on this group. By strictness
we obtain
\[
 H^{2r+1}(X,\Q)=0,\qquad
 q^*:H^{2r}(X,\Q)\xrightarrow{\ \sim\ }
       \bigwedge\nolimits^{2r} H^1(T,\Q)
\]
as Hodge structures. In particular the cohomology of $X$ is pure
in each degree. Taking the even part of the polynomial for $T$
gives
\[
 E_{\cC,c}(X;u,v)=
 \tfrac12\bigl((1+u)^3(1+v)^3+(1-u)^3(1-v)^3\bigr).
\]

Fix the real torus $A=\mathbb R^6/\Z^6$ and put $V=H^1(A,\Q)$.
A linear complex structure on $A$ induces by transposition a
complex structure $J$ on $V_{\mathbb R}$, and conversely.
Write $T_J$ for the resulting complex torus and $X_J$ for its
quotient. The underlying space of every $X_J$ is $A/\{\pm1\}$.

We claim that for very general $J$ the rational Hodge structure
on $\bigwedge^2 V$ is simple. We give the argument for this
exterior power, following the idea of Zarhin
\cite[proof of Theorem~5.15 and Example~5.17]{Zar}.
Fix one component of the space of complex structures and a
nonzero proper rational subspace $W\subset\bigwedge^2 V$.
The condition that $W$ be a Hodge substructure is that
$W_{\mathbb R}$ be stable under
\[
 D_J(x\wedge y)=Jx\wedge y+x\wedge Jy.
\]
Indeed, the three Hodge summands are the eigenspaces of $D_J$
with eigenvalues $2i,0,-2i$.

This closed real analytic condition cannot hold throughout the
component. Indeed the conjugates of $J$ by
$\mathrm{GL}^+(V_{\mathbb R})$ lie in the same component and
span $\mathfrak{sl}(V_{\mathbb R})$. Their span is a nonzero
ideal in this simple Lie algebra, since $J$ has trace zero and
the span is invariant under conjugation. If $W_{\mathbb R}$
were stable under every $D_J$, it would therefore be stable
under the whole Lie algebra. Its action on
$\bigwedge^2 V_{\mathbb R}$ is irreducible. To see this, choose
a trace-zero diagonal matrix whose diagonal entries have distinct
pairwise sums. Its eigenlines on the exterior square are the
basis wedges. From any one of these the off-diagonal matrix
units give all the others by successive applications.

There are only countably many $W$. By Baire's theorem we can
choose a point outside all these proper analytic subsets. A
small embedded real analytic arc
through it meets each subset in at most countably many points.
We therefore have $2^{\aleph_0}$ choices of $J$ for which
$H^2(T_J,\Q)$ is simple. By duality
$H^4(T_J,\Q)\simeq H^2(T_J,\Q)^\vee(-3)$ is simple as well.
A nonzero rational Hodge class in either group would span a
proper substructure. The integral cohomology
of a torus is torsion-free. The theorem of Becerra and Lupercio
\cite{BL} now gives all the asserted geometric properties of $X_J$.

How often can the same rational Hodge structure occur in degree
two? With the marking by $V$ we know the three-plane
$F=H^{1,0}(T_J)\subset V_{\C}$ as soon as we know
$H^{2,0}(T_J)=\bigwedge^2 F$. Indeed,
\[
 F=\operatorname{span}_{\C}
   \{\,\iota_\lambda\eta:\lambda\in V_{\C}^{\vee},\
                              \eta\in\textstyle\bigwedge^2 F\,\}.
\]
Since $F$ is the $i$-eigenspace of $J$, the marked Hodge
structure in degree two determines $J$.
The group $\mathrm{GL}(\bigwedge^2 V)$ of rational changes of
marking is countable. Choosing one $J$ in each isomorphism class
leaves a continuum of pairwise nonisomorphic simple structures
$H^2(X_J,\Q)$.

Suppose there were a nontrivial finite relation
$\sum_{J,k}a_{J,k}\LL^k[X_J]=0$ with integral coefficients.
Take the least $j$ for which some $a_{J,j}\ne0$. Apply
Theorem~\ref{thm:intro-virtual} and take weight $2j+2$.
Only degrees two and zero can contribute, giving
\[
 \sum_J a_{J,j}[H^2(X_J,\Q)(-j)]
    +\Bigl(\sum_J a_{J,j+1}\Bigr)[\Q(-j-1)]=0.
\]
The simple structures in the first sum are pairwise nonisomorphic
and have dimension fifteen. Taking their Jordan--H\"older
multiplicities gives $a_{J,j}=0$ for every $J$, a contradiction.
\end{proof}

\subsection{The connecting morphism of a cut}
\label{sec:attachments}

Let $X\in\Fcat_{\R}^{\cC}$, let $i:Z\hookrightarrow X$ be a closed
definable analytic inclusion and write $j:U=X\setminus
Z\hookrightarrow X$ for its open complement. In the scissors ring
$[U]$ and $[Z]$ determine $[X]$. What further data do we need to
recover the complex of $X$ from those of $U$ and $Z$?

Write $C_c(T)=R\Gamma_c(T,\Q)$ for the rational complex.
We have a sequence of sheaves exact on stalks
\cite[Lemma~17.7.1, tag~02UT]{Stacks}.
\[
 0\longrightarrow j_!\Q_U\longrightarrow\Q_X
   \longrightarrow i_*\Q_Z\longrightarrow0.
\]
Taking derived sections with compact supports gives a distinguished
triangle
\begin{equation}\label{eq:rational-attachment-triangle}
 C_c(U)\longrightarrow C_c(X)\longrightarrow C_c(Z)
   \xrightarrow{\partial_{X,Z}}C_c(U)[1].
\end{equation}
We call $\partial_{X,Z}$ the \emph{attachment morphism} of the
decomposition. Its fiber gives $C_c(X)$ up to isomorphism.
To assemble a mixed Hodge complex from the strata of a filtration
we must lift this map at each step \cite[Appendix~C.3]{BC}.

For basic $X$ the whole triangle lifts to bounded mixed Hodge
complexes by Theorems~\ref{thm:compact-localization}
and~\ref{thm:bounded-singular-realization}. Suppose we have models
$A,B\in\DHdg^b$ only for $U$ and $Z$. Writing
$\operatorname{rat}:\DHdg^b\to D^b(\Q)$ for rational realization,
we are given identifications
\[
 \operatorname{rat}(A)\simeq C_c(U),\qquad
 \operatorname{rat}(B)\simeq C_c(Z).
\]
An \emph{attachment lift} is a morphism
\begin{equation}\label{eq:hodge-attachment-lift}
 \delta:B\longrightarrow A[1],\qquad
 \operatorname{rat}(\delta)=\partial_{X,Z}
\end{equation}
under these identifications. Completing it to a triangle gives
\begin{equation}\label{eq:hodge-attachment-triangle}
 A\longrightarrow T_\delta\longrightarrow B
   \xrightarrow{\delta}A[1].
\end{equation}
Apply $\operatorname{rat}$ to \eqref{eq:hodge-attachment-triangle}
and rotate the resulting triangle and
\eqref{eq:rational-attachment-triangle} to begin with
$\partial_{X,Z}$. The identity square on this arrow extends to a
map of triangles. The long exact sequences then give an
isomorphism $\operatorname{rat}(T_\delta)\simeq C_c(X)$.

This isomorphism transports the mixed Hodge structures on
$H^*(T_\delta)$ to $H_c^*(X,\Q)$. We have made two choices, the lift
$\delta$ and the comparison of rational triangles. A canonical
construction must account for both. Can we recover $\delta$ from its
action on cohomology?

\subsection{Extension classes and mapping fibers}
\label{sec:attachment-fibers}

In general the action of $\delta$ on cohomology does not determine
it. In \eqref{eq:hodge-attachment-triangle} the maps
\[
 \delta^n:H^n(B)\longrightarrow H^{n+1}(A)
\]
determine the subobject and quotient in
\begin{equation}\label{eq:attachment-cohomology-extension}
 0\longrightarrow\operatorname{coker}(\delta^{n-1})
 \longrightarrow H^n(T_\delta)
 \longrightarrow\ker(\delta^n)\longrightarrow0.
\end{equation}
But the extension class, and even the isomorphism type of the
middle term, can depend on $\delta$ when every $\delta^n$ is zero.

For example, we can vary a single line in a two-dimensional
space (cf.\ Carlson \cite{Car}). For $z\in\C$ give
$V_z=\Q e\oplus\Q f$ the filtrations
\[
 \begin{gathered}
 W_{-3}V_z=0,\qquad W_{-2}V_z=W_{-1}V_z=\Q e,
 \qquad W_0V_z=V_z,\\
 F^1V_{z,\C}=0,\qquad F^0V_{z,\C}=\C(f+ze),
 \qquad F^{-1}V_{z,\C}=V_{z,\C}.
 \end{gathered}
\]
Its two weight-graded pieces have types $(-1,-1)$ and $(0,0)$.
It therefore defines an extension
\begin{equation}\label{eq:attachment-tate-extension}
 0\longrightarrow\Q(1)\xrightarrow{\ 1\mapsto e\ }V_z
 \xrightarrow{\ f\mapsto1\ }\Q(0)\longrightarrow0,
\end{equation}
where we have chosen a rational generator of $\Q(1)$.
The rational sections send $1$ to $f+qe$, with $q\in\Q$. Only one
point of the line $\C(f+ze)$ projects to $1$, namely $f+ze$. Thus a
section respects $F^0$ precisely when $q=z$, and the extension
splits in mixed Hodge structures precisely when $z\in\Q$.

Regard the three terms of \eqref{eq:attachment-tate-extension}
as complexes in degree zero. The inclusion of $\Q(1)$ in the fiber
of $V_z\to\Q(0)$ is a rational quasi-isomorphism, so the relative
triangle gives a connecting morphism $\Q(0)\to\Q(1)[1]$.
Rationally it is zero. If it were zero in $\DHdg^b$ the triangle
would split, and taking $H^0$ would split
\eqref{eq:attachment-tate-extension}. Thus for $z\notin\Q$ this
morphism and the zero morphism are distinct Hodge lifts of the
same rational map.

\smallskip
\noindent\emph{Comparing two lifts.}
To compare the fibers we want $\delta$ represented by a cochain
map. We can arrange this by changing the bounded model of its
source. For a cospan $B\xrightarrow{f}C\xleftarrow{s}D$ with
$s$ a rational quasi-isomorphism, put
$P=\operatorname{Fib}(f-s:B\oplus D\to C)$. The projections
give a roof $B\leftarrow P\to D$.
The projection to $B$ has acyclic rational kernel
$\operatorname{Fib}(-s)$. Projection onto $C^{n-1}$ gives a
homotopy between the two composites to $C$, raising $L$ by one
and preserving $F$. Since the path construction of
Lemma~\ref{lem:mhc-path} stays bounded, the composites agree
in $\DHdg^b$. Repetition reduces any zigzag to a single roof.

Still writing $B$ for the resulting model, take
$T_\delta=\operatorname{Fib}(\delta)$. With the summands in
the order $A,B$ this gives
\begin{equation}\label{eq:attachment-fiber-formula}
 \begin{aligned}
 T_\delta^n&=A^n\oplus B^n,
 &d(a,b)&=(d_Aa+\delta b,d_Bb),\\
 L_rT_\delta^n&=L_rA^n\oplus L_rB^n,
 &F^pT_{\delta,\C}^n&=F^pA_\C^n\oplus F^pB_\C^n.
 \end{aligned}
\end{equation}
On the $A$-summand the two shifts cancel, since
$L_{r+1}A[1]^{n-1}=L_rA^n$. The attachment appears only in
the off-diagonal term $\delta$ of the differential, which sends
$L_rB^n$ into $L_{r-1}A^{n+1}$. It preserves $F$ and satisfies
$d_A\delta+\delta d_B=0$. By Lemma~\ref{lem:relative-fiber},
$T_\delta$ is a mixed Hodge complex. In rotating
\eqref{eq:relative-cone-triangle} to obtain
\eqref{eq:hodge-attachment-triangle} we get $a\mapsto(-a,0)$
for the first arrow and $(a,b)\mapsto b$ for the second, so
that the last arrow is $\delta$ with the sign indicated.

For a second lift $\delta':B'\to A'[1]$ let $\alpha:A\to A'$
and $\beta:B\to B'$ be comparison maps. Their direct sum
compares the fibers if the square commutes strictly. More
generally suppose a degree-zero map $h:B\to A'$ preserves
$L,F$ and satisfies
\begin{equation}\label{eq:attachment-square-homotopy}
 \alpha\delta-\delta'\beta=d_{A'}h-hd_B.
\end{equation}
Then
\begin{equation}\label{eq:attachment-fiber-map}
 T_\delta\longrightarrow T_{\delta'},\qquad
 (a,b)\longmapsto(\alpha a+hb,\beta b)
\end{equation}
is a filtered cochain map, for the condition on its first
component is precisely \eqref{eq:attachment-square-homotopy}.
If $\alpha$ and $\beta$ are rational quasi-isomorphisms, the
long exact sequences of the two triangles show that
\eqref{eq:attachment-fiber-map} is one too. With the convention
of \eqref{eq:mhc-translation}, \eqref{eq:attachment-square-homotopy}
is the shifted homotopy condition for maps into $A'[1]$.
Putting $h=0$ gives the strictly commuting case.

\subsection{Attachment towers and their comparisons}
\label{sec:attachment-filtration}

Consider a closed filtration
\begin{equation}\label{eq:attachment-filtration}
 \varnothing=X_{-1}\subseteq X_0\subseteq\cdots\subseteq X_m=X,
 \qquad S_i=X_i\setminus X_{i-1}\in\A_{\R}^{\cC}.
\end{equation}
Each stratum gives a rational localization triangle
\begin{equation}\label{eq:attachment-rational-tower}
 C_c(S_i)\longrightarrow C_c(X_i)\longrightarrow C_c(X_{i-1})
 \xrightarrow{\partial_i}C_c(S_i)[1].
\end{equation}
Put $A_i=K_c^b(S_i)$ and start with $K_{-1}=0$. Suppose we have
reached a model $K_{i-1}$ with a rational comparison to
$C_c(X_{i-1})$. If $\partial_i$ admits a Hodge lift we can
choose one and form its fiber,
\begin{equation}\label{eq:attachment-hodge-tower}
 \delta_i:K_{i-1}\longrightarrow A_i[1],
 \qquad K_i=\operatorname{Fib}(\delta_i),
\end{equation}
using a cochain representative as above. To continue, we must
identify the rational realization of $K_i$ with $C_c(X_i)$.
We take the middle map of a comparison with
\eqref{eq:attachment-rational-tower} extending the identifications
on $S_i$ and $X_{i-1}$.

\begin{proposition}\label{prop:attachment-gluing}
For a fixed filtration, such lifts and comparisons give a bounded
mixed Hodge model $K_m$ for $C_c(X)$. For two systems on this
filtration, suppose at each step that the cochain map on $A_i$
and the map already constructed on $K_{i-1}$ satisfy
\eqref{eq:attachment-square-homotopy} for a specified homotopy.
Then \eqref{eq:attachment-fiber-map} gives a map $K_i\to K_i'$.
If the maps on the strata are rational quasi-isomorphisms, so
are all the maps $K_i\to K_i'$.
For each such system,
\begin{equation}\label{eq:attachment-euler-identity}
 \sum_n(-1)^n[H^n(K_m)]
   =\sum_i e_c(S_i)
   =\chi^{\mathrm{vir}}_{\mathrm{Hdg},c}([X]).
\end{equation}
\end{proposition}

\begin{proof}
If $K_{i-1}$ is bounded, so is $K_i$, which is a mixed Hodge
complex by Lemma~\ref{lem:relative-fiber}. The comparison of
triangles identifies its rational realization with $C_c(X_i)$.
Similarly, given a comparison at stage $i-1$, we can combine
it with the map on $A_i$ and the specified homotopy by
\eqref{eq:attachment-fiber-map} to obtain the comparison at
stage $i$. By the long exact sequences this is a rational
quasi-isomorphism whenever the two given maps are. This proves
both assertions by induction.

By additivity in the triangle, each step adds $e_c(S_i)$
to the alternating class. As $K_{-1}=0$ this gives the
first equality in \eqref{eq:attachment-euler-identity}, and
Proposition~\ref{prop:euler-stratum-extension} gives the second.
\end{proof}

Proposition~\ref{prop:attachment-gluing} assumes the existence of the
lifts. Functoriality requires comparisons under common refinement and
proper pullback. These comparisons must respect composition. For
exterior products we must also compare the product towers.
For the geometric lifts on basic spaces the finite diagrams of
Section~\ref{sec:descent} give these comparisons under refinement
and Cartesian proper pullback.

On $\Fcat_{\R}^{\cC}$ the stratum formula gives the Euler class
directly. It supplies neither the lifts nor their comparisons.

\Needspace{10\baselineskip}
Suppose a proper definable modification of $X$ has basic source
and is an isomorphism off a basic closed definable analytic
subspace $Z$. This one modification supplies the lifts for
every filtration of $X$ by basic strata.

\begin{modtheorem}[Descent along a proper modification]\label{thm:one-square}
Let $X\in\Fcat_{\R}^{\cC}$ and let $Z\subset X$ be closed
definable analytic. Suppose that a proper definable holomorphic
map $\pi:\widetilde X\to X$ is an isomorphism over
$U=X\setminus Z$ and that $\widetilde X$ and $Z$ are basic.
Then $R\Gamma_c(X,\Q)$ has a bounded mixed Hodge model,
independent of $\pi$ and $Z$ up to canonical comparison.
For basic $X$ it agrees with $K_c^b(X)$.

For every filtration \eqref{eq:attachment-filtration} these
comparisons identify the entire tower of restrictions. The
spectral sequence
\[
 E_1^{p,q}=H_c^{p+q}(S_p,\Q)
          \quad\Longrightarrow\quad H_c^{p+q}(X,\Q)
\]
is a spectral sequence of mixed Hodge structures, with the
structures of Theorem~\ref{thm:bounded-singular-realization}
on its first page.
\end{modtheorem}

\begin{proof}
Put $E=(\pi^{-1}Z)_{\mathrm{red}}$ and write $e:E\hookrightarrow
\widetilde X$ and $p:E\to Z$. Both $E$ and $U$ are basic.
Of the four corners of the square
\[
\begin{matrix}
 E &\xrightarrow{\ e\ }&\widetilde X\\
 {\scriptstyle p}\downarrow &&\downarrow{\scriptstyle\pi}\\
 Z &\xrightarrow{\ i\ }& X
\end{matrix}
\]
only $X$ may lack a compact witness. We therefore apply
Theorem~\ref{thm:bounded-singular-realization} to the diagram of the
other three vertices. On a bounded representative of this diagram
form
\[
 B(X)=\operatorname{Fib}\!\left(
 K_c^b(\widetilde X)\oplus K_c^b(Z)
      \xrightarrow{\ e^*-p^*\ }K_c^b(E)\right).
\]
Here and below we take fibers on commuting diagrams of complexes,
before localization. Lemma~\ref{lem:relative-fiber} shows that
the operation preserves rational quasi-isomorphisms of diagrams.

For a definable analytic-Zariski locally closed $Y\subseteq X$
write $B(Y)$ for the same construction over $Y$, taking reduced
inverse images throughout. Its three terms are again defined.
Indeed, closed cuts and their complements preserve basic spaces.
For a finite chain of closed subspaces we take all the diagrams
together, so the restriction maps commute.

\smallskip\noindent\emph{The rational comparison.}
Take $C_c(W)=\Gamma_c(W,G_W^\bullet\Q_W)$ and form the same
fiber on these cochains. The augmentation from $C_c(X)$ is
\[
                    x\longmapsto(\pi^*x,i^*x,0).
\]
The last component is zero because the two pullbacks to $E$
agree on cochains. To check that this is a quasi-isomorphism,
work first with sheaves on $X$.
Use functorial Godement resolutions on the square and push them
to $X$, as in Proposition~\ref{prop:modification-triangle}.
Off $Z$ we have an isomorphism. At $z\in Z$ put
$D_z=R\Gamma(\pi^{-1}z,\Q)$ and let $\eta:\Q\to D_z$ be the unit.
Proper base change \cite[Theorem~20.18.2]{Stacks} gives on stalks
\[
 \Q\longrightarrow D_z\oplus\Q\longrightarrow D_z,\qquad
 t\longmapsto(\eta t,t),\qquad (a,t)\longmapsto a-\eta t.
\]
The first term maps quasi-isomorphically to the fiber of the
second arrow. All maps to $X$ are proper, so taking derived
sections with compact supports gives the required comparison.
The same proof works after base change. For a chain of closed
subspaces, push the sheaf diagrams on its members to $X$ before
taking sections. This gives a comparison of restriction diagrams.

\Needspace{10\baselineskip}
Choose simultaneous compact witnesses for the basic vertices.
If $j:W\hookrightarrow\overline W$ is one of them, restriction
of the Godement resolution to $W$ gives by adjunction a map
\[
 j_!G_W^\bullet\Q_W\longrightarrow
 G_{\overline W}^\bullet(j_!\Q_W).
\]
Both sides resolve $j_!\Q_W$. The terms on the right are
flasque. Those on the left are $c$-soft, since flasque
sheaves are $c$-soft and extension by zero preserves this
property. Thus the map remains a quasi-isomorphism on taking
sections over $\overline W$. For each
proper arrow the source boundary is the inverse image of the
target boundary. The comparison squares commute by adjunction,
since they commute on the opens. Applying
\eqref{eq:compact-support-sheaves} to the diagram now gives the
rational models of Section~\ref{sec:compact-supports} on the
three basic vertices.

If $X$ itself is basic we can
restore the fourth corner and make the augmentation in mixed
Hodge complexes by Proposition~\ref{prop:modification-triangle}
and Theorem~\ref{thm:bounded-singular-realization}.

\smallskip\noindent\emph{Two choices.}
Write $P$ and $Q$ for two squares over $X$, allowing different
closed subspaces. Let $P_a$ and $Q_b$ run through their three
remaining vertices. Form the nine spaces
\[
                         P_a\times_X Q_b .
\]
They are basic, being closed definable analytic subspaces of
$P_a\times Q_b$ by separatedness of $X$. All projections are
proper. Include the two original diagrams and the projections.
Index the resulting diagram by the product of the two square
categories with $(X,X)$ removed. This indexing category is
finite inverse.

Apply Theorem~\ref{thm:bounded-singular-realization} once to this
diagram. Taking the fiber of the difference in each direction
on the nine spaces gives a complex $B_{P,Q}$. The row and column
augmentations are rational quasi-isomorphisms
\[
             B_P(X)\longrightarrow B_{P,Q}
                    \longleftarrow B_Q(X).
\]
For each $P_a$ the row is the square $Q$ pulled back to $P_a$.
Its augmentation is a rational quasi-isomorphism by the stalk
calculation. Taking the remaining fiber proves the assertion
for the left arrow. The columns give the other arrow.
On rational cochains both composites from $C_c(X)$ have the same
pullbacks in the unshifted summands and zero in every shifted
summand.

By \eqref{eq:relative-fiber} the interchange of two fiber
directions is
\[
                   ((x,y),(a,b))\longmapsto((x,a),(y,-b)).
\]
The minus sign on the doubly shifted term makes this a cochain
map. The raw indices are $r,r+1,r+1,r+2$ and the Hodge index
is unchanged. With this identification the two augmentations
commute on cochains, since both have zero shifted component.
For three squares take all products over $X$ of one, two or
three of their vertices, one from each chosen square. Each
further augmentation is a rational quasi-isomorphism by the
same row calculation. As for two squares, the augmentations
commute on cochains. After the signed interchanges, both composites
pull back along the same projections and have zero components in
the newly shifted summands. Thus the two maps from a single fiber
to the triple fiber agree. The comparisons of
Proposition~\ref{prop:finite-iterated-comparison} allow us to
restrict this calculation to each pair. This proves the cocycle
identity. Taking three labelled copies of one square gives an
invertible idempotent, hence the identity. The same argument
works over a whole chain of closed subspaces. If $X$ is basic
we may include the omitted corner. The comparisons then commute
with the augmentation from $K_c^b(X)$.

\smallskip\noindent\emph{The attaching map.}
Write $\delta_{\widetilde X,E}$ for the boundary in the bounded
localization triangle of $(\widetilde X,E)$. The attachment
morphism $\partial_{X,Z}$ has the lift
\[
 K_c^b(Z)\xrightarrow{\ p^*\ }K_c^b(E)
       \xrightarrow{\ \delta_{\widetilde X,E}\ }K_c^b(U)[1].
\]
Indeed, project the restriction $B(X)\to B(Z)$ onto
$K_c^b(\widetilde X)\to K_c^b(E)$. Over $Z$ use the same
representatives for the repeated vertices $E$ and $Z$. The
augmentation $K_c^b(Z)\to B(Z)$ is then $(p^*,\id,0)$.
By the rational comparison and naturality of localization the
projection on fibers realizes pullback by the isomorphism over
$U$. It is therefore a rational quasi-isomorphism. Under this
projection the last arrow of \eqref{eq:relative-cone-triangle}
takes $z$ to $(0,p^*z)$ in the shifted fiber of $e^*$.
This fixes the sign.

\smallskip\noindent\emph{A filtration.}
Write $B_i=B(X_i)$, with $B_{-1}=0$. For $0\leq a<b\leq m+1$ put
\[
             F_{ab}=\operatorname{Fib}(B_{b-1}\to B_{a-1}).
\]
Interchange the restriction and modification fibers, changing
the sign on the doubly shifted term. At each of the three basic
vertices over $X$ let $W$ and $D$ be the inverse images of
$X_{b-1}$ and $X_{a-1}$ respectively. Compactify the diagram
of the $W$'s by Proposition~\ref{prop:diagram-compactification}.
In each $\overline W$ put
\[
 H=\overline W\setminus W,\qquad A=\overline D,\qquad
 C=A\cap H,\qquad V=A\cup H .
\]
For each arrow $f:W'\to W$ we have $D'=f^{-1}D$ since the
arrow lies over $X$. Properness gives $H'=\overline f^{-1}H$.
Thus $\overline f(A')\subseteq A$ and $\overline f^{-1}V=V'$.

Resolve these compact diagrams together and truncate at a common
bound as in Theorem~\ref{thm:bounded-singular-realization}.
The closed-cover comparison \eqref{eq:closed-cover-fiber} and
\eqref{eq:localization-four-terms} give a rational quasi-isomorphism
of diagrams
\[
 K^b(\overline W,V)\longrightarrow
       \operatorname{Fib}\bigl(K_c^b(W)\to K_c^b(D)\bigr).
\]
The left side computes $K_c^b(W\setminus D)$ even when the open
part is not dense (Section~\ref{sec:compact-supports}). Taking the
modification fiber gives $F_{ab}\simeq B(X_{b-1}\setminus X_{a-1})$.
The same construction applies to the diagrams comparing two squares.
In particular
\[
 F_{a,a+1}\simeq B(S_a)\simeq K_c^b(S_a).
\]
The second isomorphism inverts the augmentation over the basic
space $S_a$. Hence the comparisons induce the identity on the
prescribed stratum complexes.

For $a<b<c$ the cochain calculation of Lemma~\ref{lem:relative-triple}
applied to the three restrictions gives the triangle
\[
          F_{bc}\longrightarrow F_{ac}\longrightarrow F_{ab}
                           \longrightarrow F_{bc}[1].
\]
To identify it rationally let $L_a$ be the constant sheaf on
$X_{a-1}$ pushed forward to $X$, and put $L_{ab}=\ker(L_b\to L_a)$.
Restriction is surjective on stalks, and $L_{ab}$ is the
constant sheaf on $X_{b-1}\setminus X_{a-1}$ extended by zero.
The inclusions of the kernels in the sheaf fibers, with zero
primitive, identify
our triangle with the compactly supported triangle of
\[
            0\longrightarrow L_{bc}\longrightarrow L_{ac}
             \longrightarrow L_{ab}\longrightarrow0.
\]
Indeed the cone map of Lemma~\ref{lem:relative-triple} restricts
to the quotient on $L_{ac}$ and to zero on the shifted $L_{bc}$.
Thus the connecting maps agree as well.

For $a<m$ take $b=a+1$ and $c=m+1$. At $a=m$ put
$F_{m+1,m+1}=0$ and use
\[
  0\longrightarrow F_{m,m+1}\xrightarrow{\ \id\ } F_{m,m+1}
    \longrightarrow 0.
\]
We obtain the exact couple of
Section~\ref{sec:attachment-spectral-sequence}. Its derivation
uses only kernels, images and quotients in mixed Hodge structures.
The filtration is finite and $F_{0,m+1}=B(X)$. The comparisons
above identify the exact couples and the filtrations on the
abutment. This proves the theorem.
\end{proof}

The two spaces in the opening example, $\PP^1$ and
$\C^*\sqcup\{p_0,p_\infty\}$, are both basic. Their localization
triangles have the same end terms and different connecting morphisms.

\subsection{Attaching two points to the punctured line}
\label{sec:p1-attachment}

Return to $X=\PP^1$, $Z=\{0,\infty\}$ and
$U=\PP^1\setminus Z=\C^*$, all basic with their usual
algebraic structures. Since $X$ is compact we have
\[
 H_c^0(X)=\Q(0),\qquad H_c^1(X)=0,
 \qquad H_c^2(X)=\Q(-1).
\]
The only cohomology of $Z$ is $H_c^0(Z)=\Q(0)^2$. As $X$ is
connected, restriction in degree zero is the diagonal
\begin{equation}\label{eq:p1-diagonal-restriction}
 \Q(0)\longrightarrow\Q(0)^2,\qquad c\longmapsto(c,c).
\end{equation}
We thus find in the localization sequence
\begin{equation}\label{eq:p1-attachment-sequence}
 0\longrightarrow\Q(0)\xrightarrow{\ \Delta\ }\Q(0)^2
 \xrightarrow{\ \partial^0\ }H_c^1(U)\longrightarrow0,
\end{equation}
and $H_c^2(U)\xrightarrow{\sim}\Q(-1)$. Also $H_c^0(U)=0$
since $\Delta$ is injective. Ordering the points as $(0,\infty)$
and taking the class of $(0,1)$ as generator, we obtain
\begin{equation}\label{eq:p1-attachment-difference}
 H_c^1(U)=\Q(0)^2/\Delta\Q(0)\simeq\Q(0),
 \qquad \partial^0(a,b)=b-a.
\end{equation}
To check the sign in \eqref{eq:p1-attachment-difference},
consider the relative complex $K(\PP^1,Z)$. By
\eqref{eq:relative-cone-triangle} the closed boundary cochain
$(a,b)$ of degree zero goes to the relative cochain $(0,(a,b))$
of degree one. The differential of a constant $c$ on $\PP^1$
is $(0,(c,c))$. Subtracting the differential of $a$ leaves
$(0,(0,b-a))$. Thus the difference of the two values, which
measures the obstruction to extending the function, accounts
for the whole of $H_c^1(\C^*)$.

\subsection{Leaving the points isolated}
\label{sec:disjoint-attachment}

Suppose we put back the two points separately, forming
\[
 Y=\C^*\sqcup\{p_0,p_\infty\},\qquad
 Z'=\{p_0,p_\infty\},\qquad U'=\C^*.
\]
A function on $Z'$ now extends by zero to a locally constant
function of compact support on $Y$. In fact $Z'$ and $U'$ are
both open and closed, and their inclusions split the localization
triangle, giving
\begin{equation}\label{eq:disjoint-attachment-zero}
 K_c^b(Y)\simeq K_c^b(\C^*)\oplus\Q(0)^2,
 \qquad \partial_{Y,Z'}=0.
\end{equation}
The end terms of the two triangles are the same. The connecting
morphism, which for $\PP^1$ was surjective on cohomology in
degree zero, vanishes for $Y$ even at the level of complexes.
\begin{center}
\begin{tabular}{@{}llll@{}}
\toprule
$T$&$H_c^0(T)$&$H_c^1(T)$&$H_c^2(T)$\\
\midrule
$\C^*$&$0$&$\Q(0)$&$\Q(-1)$\\[3pt]
$\{0,\infty\}$&$\Q(0)^2$&$0$&$0$\\[3pt]
$\PP^1$&$\Q(0)$&$0$&$\Q(-1)$\\[3pt]
$\C^*\sqcup\{p_0,p_\infty\}$&$\Q(0)^2$&$\Q(0)$&$\Q(-1)$\\
\bottomrule
\end{tabular}
\end{center}
All the classes in $H_c^0(Y)$ are supported on the two isolated
points, since a nonzero constant on the component $\C^*$ has
noncompact support. Notice also that $H_c^1(\C^*)$ has weight
zero, whereas the ordinary $H^1$ is $\Q(-1)$.

We can follow the effect of the change in rank by keeping a
variable for the cohomological degree. For a basic space $T$ put
\begin{equation}\label{eq:attachment-hodge-series}
 \mathcal H_c(T;t,u,v)
  =\sum_{n,a,b}
  \dim_\C\Gr_F^a\Gr_{a+b}^W H_c^n(T,\C)\,t^n u^a v^b.
\end{equation}
In passing from $\PP^1$ to $Y$ the kernel of the connecting
map gains one copy of $\Q(0)$ and its cokernel gains another.
The first occurs in degree zero and the second in degree one, so
\begin{equation}\label{eq:attachment-series-difference}
 \mathcal H_c(Y;t,u,v)-\mathcal H_c(\PP^1;t,u,v)=1+t.
\end{equation}
At $t=-1$ the two contributions cancel and both spaces give $1+uv$.
Conversely, additivity for this one cut already forces $t=-1$.

\Needspace{9\baselineskip}
\begin{corollary}\label{cor:forced-euler}
As $X$ ranges over basic spaces and $Z$ over their closed
definable analytic subspaces, the differences
\[
 \mathcal H_c(X\setminus Z;t,u,v)+\mathcal H_c(Z;t,u,v)
       -\mathcal H_c(X;t,u,v)
\]
generate the ideal $(1+t)$ in $\Z[t,u,v]$. Thus for a unital
ring homomorphism $\varphi:\Z[t,u,v]\to A$, the specialization
$\varphi(\mathcal H_c)$ respects every cut if and only if
$\varphi(t)=-1$.
\end{corollary}

\begin{proof}
Put $U=X\setminus Z$ and write $I^n$ for the image of
$H_c^n(Z)\to H_c^{n+1}(U)$. In degree $n$ the localization
sequence of Theorem~\ref{thm:compact-localization} gives
\[
 [H_c^n(U)]+[H_c^n(Z)]-[H_c^n(X)]=[I^{n-1}]+[I^n]
 \qquad\text{in }K_{\mathrm{Hdg}}.
\]
Thus $[I^n]$ occurs twice, in degrees $n$ and $n+1$. By strictness, $I^n$ inherits
the nonnegative Hodge indices of $H_c^n(Z)$. Thus its character
lies in $\Z[u,v]$. Applying $h$ and summing, we obtain
\[
 \mathcal H_c(U)+\mathcal H_c(Z)-\mathcal H_c(X)
     =(1+t)\sum_{n\geq0}t^n h([I^n];u,v).
\]
For $Z=\{0,\infty\}$ in $\PP^1$ only $I^0=\Q(0)$ remains,
by \eqref{eq:p1-attachment-sequence}. This single cut gives
$1+t$ itself. A unital specialization kills all the differences
precisely when it kills this one.
\end{proof}

\subsection{The differential in the filtration spectral sequence}
\label{sec:attachment-spectral-sequence}

For a longer filtration the attachment of adjacent strata
appears in the first differential. Consider the open complements
$V_p=X\setminus X_{p-1}$ in \eqref{eq:attachment-filtration},
with $V_0=X$ and $V_{m+1}=\varnothing$. Since $S_p$ is closed
in $V_p$ with complement $V_{p+1}$, the compact-support complexes
form a decreasing tower with successive triangles
\[
 C_c(V_{p+1})\longrightarrow C_c(V_p)
 \longrightarrow C_c(S_p)\longrightarrow C_c(V_{p+1})[1].
\]
The associated finite spectral sequence is
\begin{equation}\label{eq:attachment-strata-spectral}
 E_1^{p,q}=H_c^{p+q}(S_p,\Q)
 \quad\Longrightarrow\quad H_c^{p+q}(X,\Q),
 \qquad d_r:E_r^{p,q}\longrightarrow E_r^{p+r,q-r+1}.
\end{equation}
For $n=p+q$ the differential $d_1$ is the composite
\[
 H_c^n(S_p,\Q)\longrightarrow H_c^{n+1}(V_{p+1},\Q)
             \longrightarrow H_c^{n+1}(S_{p+1},\Q).
\]
The first arrow is the connecting homomorphism for $V_p$ and
the second is restriction to $S_{p+1}$. For a single cut
$V_1=S_1$, so $d_1$ is the connecting homomorphism itself.
We take the exact couple with the connecting maps of
\eqref{eq:relative-cone-triangle}. To see the sign, let
$\rho:A\to B$ be a surjection of complexes and lift a cocycle
$x$ to $\widetilde x$. Then
$d_{\operatorname{Fib}}(\widetilde x,0)=(d\widetilde x,x)$, so
the class of $(0,x)$ corresponds under the kernel inclusion
to $[-d\widetilde x]$. The pole spectral sequence \eqref{eq:log-weight-ss}
uses the convention $[d\widetilde x]$ for a lifted cocycle.
Here the fiber generator of \eqref{eq:p1-attachment-difference}
gives $b-a$ for the ordered pair of values $(a,b)$.

\smallskip
\noindent\emph{The Hodge structures.}
Under the hypotheses of Theorem~\ref{thm:one-square} the
triangles for $F_{p,p+1}$, $F_{p,m+1}$ and $F_{p+1,m+1}$
give \eqref{eq:attachment-strata-spectral} in mixed Hodge
structures. In the notation of the proof we have
\[
 F_{p,m+1}\simeq B(V_p),\qquad
 F_{p,p+1}\simeq K_c^b(S_p).
\]
In particular the $p$th step on $H_c^n(X,\Q)$ is the mixed
Hodge substructure
\[
 \operatorname{im}\bigl(H_c^n(V_p,\Q)\longrightarrow H_c^n(X,\Q)\bigr).
\]

Taking alternating classes on the first page gives
\[
  \sum_n(-1)^n[H_c^n(X,\Q)]=\chi^{\mathrm{vir}}_{\mathrm{Hdg},c}([X]).
\]

When $X$ is basic we can take $\pi=\id_X$ and $Z=\varnothing$.
We recover the construction with a single compact witness.
Indeed, write $X=M\setminus D$ and put
\[
 A_{-1}=D,\qquad A_i=D\cup\overline{X_i}^{\,M}.
\]
By Lemma~\ref{lem:closure} and Proposition~\ref{prop:classC}
these are compact analytic subspaces in class $\cC$. The
inclusions of the $A_i$ identify $F_{ab}$ with the relative
complex of $(A_{b-1},A_{a-1})$. Indeed, represent $B_i$ by
the fiber of restriction from $A_i$ to $D$. For $i=-1$ this
replaces zero by the contractible fiber of the identity on the
complex of $D$. Interchanging the two fiber directions in
$F_{ab}$, we can omit this same contractible complex.
The triangles for $F_{ab}$ thus become those of
\eqref{eq:relative-triple}. This is Fujiki's construction for the
F\'ary spectral sequence \cite[Lemma~4.4.1 and \S\S4.5--4.6]{F80}
applied to a compact pair.

Consider again the two ways of adjoining points to $\C^*$.
The filtrations $\varnothing\subset Z\subset X$ and
$\varnothing\subset Z'\subset Y$ give the same two columns
$p=0,1$ on the first page, with nonzero entries
\[
 E_1^{0,0}=\Q(0)^2,\qquad
 E_1^{1,0}=\Q(0),\qquad
 E_1^{1,1}=\Q(-1).
\]
The only possible differential is
\begin{equation}\label{eq:attachment-d1}
 d_1:E_1^{0,0}\longrightarrow E_1^{1,0},\qquad
 d_1(a,b)=\begin{cases}
       b-a &\text{on }\PP^1,\\
       0 &\text{on }Y.
     \end{cases}
\end{equation}
For $\PP^1$ only the diagonal $\Q(0)$ survives in the row
$q=0$, since the cokernel is zero. For $Y$ both entries of
the row survive. As there are only two columns there can be
no higher differential.

In the scissors ring we have
\begin{equation}\label{eq:attachment-scissors-equality}
 [\PP^1]=[\C^*]+2[\mathrm{pt}]=[Y]
 \quad\text{in }R_{\cC}.
\end{equation}
Their compact-support mixed Hodge Euler classes are therefore
\[
 e_c(\PP^1)=1+\mathbb T
   =2-1+\mathbb T=e_c(Y).
\]
For $\PP^1$ the passage from $E_1$ to $E_2$ removes the
image of $d_1$ twice, once in each of two consecutive degrees.
For $Y$ it removes nothing. Thus the second pages differ by
two copies of $\Q(0)$ which cancel in the alternating class.

\Needspace{10\baselineskip}
\smallskip
\noindent\emph{The geometric question.}
Suppose that $X$ is irreducible and has just two strata, a
closed definable analytic subspace $Z$ and its smooth complement
$U=X\setminus Z$. Both have compact witnesses in class $\cC$. To apply
Theorem~\ref{thm:one-square} it would suffice to find a proper
definable modification of $X$, unchanged over $U$, whose source
admits such a witness. Theorem~\ref{thm:filtered-modification}, proved in
Section~\ref{sec:filtered-modifications}, gives such a modification.

For the punctured line a change in the rank of the connecting
map was enough to distinguish the two attachments. On an elliptic
curve the extension can vary even when the restriction maps on
cohomology stay the same.

\subsection{Two punctures on an elliptic curve}
\label{sec:elliptic-attachment}\label{sec:attachment-virtual-conclusion}

Let $E=\C/\Lambda$ be the elliptic curve of Section~\ref{sec:elliptic}.
Remove the origin $O$ and a second point $P$, and put
$D_P=\{O,P\}$ and $U_P=E\setminus D_P$.

Restriction of constants to the two points is again the diagonal.
Taking the difference of the values identifies its cokernel with
$\Q(0)$. This time $H^1(E,\Q)$ enters the relative sequence of
$(E,D_P)$, giving
\begin{equation}\label{eq:elliptic-attachment}
 0\longrightarrow\Q(0)\longrightarrow H_c^1(U_P,\Q)
   \longrightarrow H^1(E,\Q)\longrightarrow0.
\end{equation}
The only other nonzero group is $H_c^2(U_P)=\Q(-1)$. As $P$ moves,
the Hodge structures on the weight quotients stay fixed. The
extension can vary.

This is the classical Abel--Jacobi extension. In the description
by relative homology \cite[\S5.1, pp.~11--12]{Hain}, take $O-P$
as generator of the kernel of $H_0(D_P,\Z)\to H_0(E,\Z)$.
Dualizing and passing to rational coefficients gives
\eqref{eq:elliptic-attachment}. We give the calculation to fix the sign and to explain why rational
periods detect torsion.

\begin{proposition}[The two punctures]\label{prop:two-punctures}
The sequence \eqref{eq:elliptic-attachment} splits in rational
mixed Hodge structures if and only if $P$ is a torsion point of $E$.
\end{proposition}

\begin{proof}
Put $V=H^1(E,D_P;\Q)$. A rational linear retraction of
$\Q(0)\hookrightarrow V$ respects the weights, since they are
zero and one. It respects the Hodge filtration if and only if
it vanishes on the line $F^1V_\C$.

Let $\omega$ be the differential on $E$ induced by $dz$. As it
restricts to zero on $D_P$, the pair $(\omega,0)$ represents a
relative class. This class spans the line in question, for
by strictness the line projects isomorphically to $F^1H^1(E,\C)$.

Any piecewise smooth path $\gamma$ from $O$ to $P$ gives us
a rational retraction. With the convention of
\eqref{eq:p1-attachment-difference} its complexification is
\[
 r_\gamma[(\eta,h)]=h(P)-h(O)-\int_\gamma\eta.
\]
Indeed, the expression on the right vanishes on $(df,f|_{D_P})$
by Stokes' theorem and takes the value $1$ on $(0,(0,1))$.
To see that the retraction is rational, recall that integration
compares the two de Rham complexes with smooth singular cochains
and commutes with restriction. In the complex dual to the
mapping fiber we pair with the rational cycle $(-\gamma,[P]-[O])$,
since $-\partial\gamma+[P]-[O]=0$.
Its path component has boundary $[O]-[P]$, while its point
component pairs with $h$ as $h(P)-h(O)$.

We are free to alter $r_\gamma$ by any functional on $H^1(E,\Q)$,
that is, by integration over a rational one-cycle on $E$. This
exhausts the possible retractions. Their values on $(\omega,0)$
therefore fill the coset
\[
 -\int_\gamma\omega+\Lambda_{\Q},
 \qquad \Lambda_{\Q}=\Lambda\otimes_{\Z}\Q\subset\C .
\]
But $\int_\gamma\omega$ represents $P$ modulo $\Lambda$.
Thus we can make the retraction vanish on $(\omega,0)$ if and
only if some positive integral multiple of $P$ is zero.
\end{proof}

Take a nonzero torsion point $P$ and a point $Q$ of infinite
order. We have $[U_P]=[U_Q]=[E]-2[\mathrm{pt}]$. On identifying
the ordered pairs $D_P$ and $D_Q$, the two maps from $H^k(E)$
to their cohomology agree for every $k$. Yet the mixed Hodge
structures on $H_c^1$ cannot be isomorphic. Any isomorphism
would preserve the weight-zero subspace and carry a splitting
of one extension to a splitting of the other.

\Needspace{20\baselineskip}
\subsection{Identifying two points of a complex torus}
\label{sec:pinching}

Identify $O$ and $P$ on $E$, as we did with two points of $\PP^1$ at
the beginning of Section~\ref{sec:descent}. The relative group we
have just computed becomes the ordinary $H^1$ of a compact singular
curve. We can make the same calculation on a complex torus of any
positive dimension.

\begin{theorem}\label{thm:pinched-tori}
Let $T=V/\Lambda$ be a complex torus of positive dimension,
with $\Lambda$ a full lattice in $V$. For $P\in T\setminus\{0\}$
let $X_P$ be obtained from $T$ by identifying
$0$ with $P$, with the reduced analytic structure described below.
The $X_P$ are homeomorphic compact spaces of class $\cC$, and
\[
 [X_P]=[T]-[\mathrm{pt}]\qquad\text{in }R_{\cC}.
\]
In each degree their weight-graded rational Hodge structures are
isomorphic. As $P$ varies, the rational mixed Hodge structures on
$H^1(X_P,\Q)$ have $2^{\aleph_0}$ distinct isomorphism classes.
\end{theorem}

\Needspace{12\baselineskip}
\begin{proof}
Write $x_P$ for the image of the two points in the compact
Hausdorff quotient. To give it an analytic neighborhood, take
disjoint coordinate balls about $0$ and $P$ and identify their
centers. This gives a neighborhood of the origin in
\[
 (V\times\{0\})\cup(\{0\}\times V)\subset V\times V.
\]
Away from the origin we use the original coordinates on
$T\setminus\{0,P\}$. A holomorphic germ at $x_P$ is thus a
pair of germs, one on each branch, having the same constant
term. The inclusion of the local ring in the direct sum of
the two regular local rings has cokernel $\C$, the difference
of the constant terms. Hence $\nu_P:T\to X_P$ is the finite
normalization. In particular $X_P$ belongs to class $\cC$, as
$T$ is K\"ahler. Both spaces have their compact definable
structures, for which $\nu_P$ is definable.

To see that $X_P$ and $X_Q$ are homeomorphic, it suffices to
move $P$ to $Q$ by a diffeomorphism of $T$ fixing $0$. Join the
points by a path in $T\setminus\{0\}$ and subdivide it into arcs
lying in coordinate balls which miss $0$. For each arc we can
move its first endpoint to its last by a diffeomorphism supported
in the ball. The composite descends to the required homeomorphism.

Put $D_P=\{0,P\}$ and $U_P=T\setminus D_P$. The normalization
is an isomorphism over $U_P$. Thus
\[
\begin{matrix}
 D_P&\lhook\joinrel\longrightarrow&T\\
 \downarrow &&\downarrow{\scriptstyle\nu_P}\\
 \{x_P\}&\lhook\joinrel\longrightarrow&X_P
\end{matrix}
\]
is a modification square as in Theorem~\ref{thm:one-square}.
Here all four spaces are basic. Removing $x_P$ from $X_P$
or the two points above it from $T$ gives the same open space.
Hence $[X_P]=[U_P]+[\mathrm{pt}]=[T]-[\mathrm{pt}]$.
As $X_P$ is connected, restriction $H^0(X_P,\Q)\to H^0(x_P,\Q)$
is an isomorphism. The localization and relative sequences
therefore give isomorphisms of mixed Hodge structures
\begin{equation}\label{eq:pinched-relative}
 H^k(X_P,\Q)\simeq H_c^k(U_P,\Q)\simeq H^k(T,D_P;\Q)
 \qquad(k\ge1).
\end{equation}
In degrees $k\ge2$ these groups are simply $H^k(T,\Q)$.
It remains to consider degree one. Writing $H=H^1(T,\Q)$ and
$M_P=H^1(T,D_P;\Q)$, we have
\begin{equation}\label{eq:pinched-extension}
 0\longrightarrow\Q(0)\longrightarrow M_P
       \xrightarrow{\pi_P} H\longrightarrow0.
\end{equation}
We can read off the same extension from the two pullbacks to
$D_P$ in the normalization square
(Proposition~\ref{prop:modification-triangle}). In degree zero
their difference $H^0(T,\Q)\oplus H^0(x_P,\Q)\to H^0(D_P,\Q)$
takes $(a,b)$ to $(a-b,a-b)$. We identify the cokernel with
$\Q(0)$ by subtracting the value at $0$ from the value at $P$.
This agrees with our identification of $W_0M_P$ in
\eqref{eq:pinched-extension}, for the map of the relative
fiber to the fiber of the difference of the restrictions is
$(a,h)\mapsto((a,0),h)$. The quotient $H$ is pure of weight one.

Let us first keep the two ends of the extension fixed. Lift a
piecewise smooth path from $0$ to $P$ to a path in $V$ starting
at $0$, and call its endpoint $\widetilde P$. As in the proof
of Proposition~\ref{prop:two-punctures}, the path gives a
retraction $r$, and hence a rational vector space isomorphism
$(r,\pi_P):M_P\to\Q\oplus H$. By strictness, projection
identifies $F^1M_{P,\C}$ with $F^1H_\C=V^*$.
Now $\omega\in V^*$ gives an invariant holomorphic differential
on $T$, and its integral along the path is just
$\omega(\widetilde P)$. Applying $r$ to the relative lift
$(\omega,0)$, we see that $F^1M_{P,\C}$ is the graph of
\[
 V^*\longrightarrow\C,\qquad
 \omega\longmapsto-\omega(\widetilde P).
\]
Here $F^0$ is the whole space and $F^2=0$.

In these coordinates a rational isomorphism of the two sequences
inducing the identity at both ends has the form
$(a,h)\mapsto(a+\ell(h),h)$, with $\ell\in H^\vee$. It preserves the
weights. On $V^*$ the map $\ell_\C$ is evaluation at a rational
period. As $\ell$ ranges over $H_1(T,\Q)$ we obtain every vector of
$\Lambda_\Q=\Lambda\otimes_\Z\Q$ in this way. Thus
\[
 \begin{aligned}
 \text{the extensions for $P$ and $Q$ are equivalent}
 &\ \Longleftrightarrow\ \widetilde P-\widetilde Q\in\Lambda_\Q\\
 &\ \Longleftrightarrow\ P-Q\text{ is torsion in }T .
 \end{aligned}
\]
As the torsion subgroup is countable, this gives $2^{\aleph_0}$
classes of extensions with fixed ends.

The middle term cannot distinguish $P$ from $-P$. Inversion
gives an isomorphism $X_P\simeq X_{-P}$ acting by $-1$ on $H$.
Yet for $P$ of infinite order the extensions with fixed ends
are inequivalent, since $P-(-P)=2P$ is not torsion.

Any isomorphism of the middle terms preserves $W_0$ and so
induces automorphisms of $\Q(0)$ and $H$. Both
$\operatorname{Aut}(\Q(0))$ and
$\operatorname{Aut}_{\mathsf{MHS}_{\Q}}(H)$ are countable,
being groups of rational matrices of fixed size. Thus at most
countably many of our extension classes can give any one
middle term. There remain $2^{\aleph_0}$ isomorphism classes.
\end{proof}

One may take $T$ nonprojective, for instance one of the tori of
algebraic dimension zero in \cite[Definition~1.2, Theorem~1.3
and \S\S6--8]{BZ}.

When do $P$ and $Q$ give isomorphic middle terms? The same criterion
will decide whether the two restriction arrows are isomorphic in
$\DHdg^b([1])$. Fix a two-point space $D=\{a,b\}$
and let $i_P:D\to T$ take $a$ to $0$ and $b$ to $P$. Put
$d=\dim_{\C}T$. For any map $j:D\to T$ use the logarithmic
complexes of the compact pairs to form the strict diagram
\[
 \tau_{\leq 2d}K(T,\varnothing)
     \xrightarrow{\ j^*\ }\tau_{\leq 2d}K(D,\varnothing).
\]
The bound comes from \eqref{eq:finite-residue-bound}. Denote
the image of this diagram in $\DHdg^b([1])$ by $r(j)$, where
$[1]$ is the category with one nonidentity arrow. In particular
put $r_P=r(i_P)$. All the $r_P$ induce the same maps on
cohomology.

\Needspace{12\baselineskip}
\begin{corollary}\label{cor:pinched-isogenies}
For $P,Q\in T\setminus\{0\}$ the following conditions are
equivalent.
\begin{enumerate}[label=\textup{(\roman*)}]
 \item $H^1(X_P,\Q)$ and $H^1(X_Q,\Q)$ are isomorphic as
       rational mixed Hodge structures.
 \item There are holomorphic group isogenies $\alpha,\beta:T\to T$
       such that $\alpha(P)=\beta(Q)$.
 \item The arrows $r_P$ and $r_Q$ are isomorphic in
       $\DHdg^b([1])$.
\end{enumerate}
In \textup{(ii)} we may take $\alpha$ to be multiplication
by a nonzero integer.
\end{corollary}

\begin{proof}
Keep the coordinates of the proof of Theorem~\ref{thm:pinched-tori}.
An isomorphism $M_P\to M_Q$ preserves $W_0$. As we are now free
to change both ends of \eqref{eq:pinched-extension}, it has the form
\[
 (z,h)\longmapsto(\lambda z+\ell(h),gh),
 \qquad \lambda\in\Q^\times,\quad \ell\in H^\vee,\quad
 g\in\operatorname{Aut}_{\mathsf{HS}_{\Q}}(H).
\]
Let $B:V\to V$ be dual to the restriction of $g_\C$ to
$F^1H_\C=V^*$. Under the period pairing, $B$ on $\Lambda_\Q$
is just the dual of $g$ on rational homology. In particular
$B\Lambda_\Q=\Lambda_\Q$. For the graph over $P$ to go to
the graph over $Q$ we must have
\[
 -\lambda\omega(\widetilde P)+\ell_\C(\omega)
      =-\omega(B\widetilde Q)\qquad(\omega\in V^*).
\]
Hence $\lambda\widetilde P-B\widetilde Q\in\Lambda_\Q$.
Choose a positive integer $N$ clearing the denominators of
this vector, of $\lambda$ and of the matrix of $B$ in a lattice
basis. Then multiplication by $N\lambda$ and the map induced
by $NB$ are isogenies of $T$, and they take $P$ and $Q$ to
the same point.

To pass from \textup{(ii)} to \textup{(iii)}, put $j=\alpha i_P=\beta i_Q$.
If both images are zero, $j$ is constant. Its source is still
the two-point space $D$. Pullback along $\alpha$ and $\beta$
gives two strictly commuting squares
\[
 r_P\longleftarrow r(j)\longrightarrow r_Q .
\]
On $D$ both comparisons are the identity. On $T$ they induce
isomorphisms on rational $H^1$, hence on its exterior algebra
$H^*(T,\Q)$. Both squares are therefore objectwise rational
quasi-isomorphisms. This proves \textup{(iii)}.

Finally, by Lemma~\ref{lem:relative-fiber} the fiber functor
on strict arrows takes objectwise rational quasi-isomorphisms
to rational quasi-isomorphisms. It thus induces a functor
$\DHdg^b([1])\to\DHdg^b$. Taking $H^1$ of the fibers and using
\eqref{eq:pinched-relative} gives \textup{(i)}.
\end{proof}

On any $T$ the nonzero torsion points all give the split
extension. If $P$ has infinite order, compare $P$ with $2P$.
Multiplication by two and the identity suffice in \textup{(ii)}.
The middle terms are isomorphic, although the two extensions
with fixed ends are inequivalent by Theorem~\ref{thm:pinched-tori}.
For an elliptic curve without complex multiplication the
isogeny criterion simply reads $mP=nQ$ for some nonzero
integers $m,n$.

We have therefore obtained a continuum of nonisomorphic
restriction arrows for the one scissors class $[T]-[\mathrm{pt}]$.
We can also leave the two points out altogether. By
\eqref{eq:pinched-relative} the same classification holds for
$H_c^1(T\setminus\{0,P\},\Q)$, now on diffeomorphic smooth open
manifolds of class $[T]-2[\mathrm{pt}]$.

\Needspace{13\baselineskip}
\subsection{Holomorphic conjugacy of ergodic translations}
\label{sec:ergodic-torus}

To form $X_P$ we identified $0$ with its image under the translation
$x\mapsto x+P$. By Corollary~\ref{cor:pinched-isogenies}, the mixed
Hodge structure on $H^1(X_P,\Q)$ determines $P$ only up to the
relation $\alpha(P)=\beta(Q)$ for two isogenies.
For ergodic translations, equality of the eigenvalue groups
will allow us to replace the two isogenies by one holomorphic
automorphism carrying $P$ to $Q$.

Give $T$ its Haar probability measure and put $R_P(x)=x+P$.
The continuous characters of the underlying real torus form
the lattice $\widehat T=\Hom(\Lambda,\Z)$. As functions on $T$
they form an orthonormal basis of $L^2(T)$. Thus the eigenvalues
of $f\mapsto f\circ R_P$ form the subgroup
\[
 \Sigma_P=\{\chi(P):\chi\in\widehat T\}\subset S^1 .
\]
Ergodicity says that only the trivial character takes the value $1$
at $P$, or equivalently that $\Z P$ is dense in $T$. Indeed, a
nonconstant invariant $L^2$ function has a nonzero Fourier
coefficient at a nontrivial such character. Conversely, if the
closure of $\Z P$ is proper, a nontrivial character of the quotient
gives an invariant function.

We compare the groups $\Sigma_P$ inside $S^1$. For ergodic
translations they are all abstractly isomorphic to $\widehat T$.

The Halmos--von Neumann theorem \cite{HvN} classifies ergodic
transformations with discrete spectrum up to measure-theoretic
isomorphism. When can the conjugacy of two ergodic translations
on a complex torus be chosen holomorphic?

\Needspace{14\baselineskip}
\begin{theorem}\label{thm:ergodic-torus}
Let $R_P$ and $R_Q$ be ergodic translations on a fixed complex
torus $T$ of positive dimension. There is a biholomorphism
$f:T\to T$ with $fR_P=R_Qf$ if and only if
\[
 \Sigma_P=\Sigma_Q
 \qquad\text{and}\qquad
 H^1(X_P,\Q)\simeq H^1(X_Q,\Q)
\]
as subgroups of $S^1$ and as rational mixed Hodge structures,
respectively.
\end{theorem}

\begin{proof}
Suppose first that $f$ is a conjugacy. Put $A(x)=f(x)-f(0)$.
Then $A(nP)=nQ$ for every integer $n$. Additivity on the dense
subgroup $\Z P$ extends by continuity to all of $T$, so $A$
is a holomorphic group automorphism. Pullback by $A$ identifies
the characters and gives an isomorphism of the relative
cohomology groups in \eqref{eq:pinched-relative}.

Conversely, the evaluations at $P$ and $Q$ give injective
homomorphisms $\widehat T\to S^1$ with the same image. Hence for
each $\chi$ there is a unique character $A^*\chi$ satisfying
\[
 (A^*\chi)(P)=\chi(Q).
\]
This defines an automorphism of $\widehat T$. Its dual on
$\Lambda$ induces an automorphism $A$ of the real torus.
Since the characters separate points, $A(P)=Q$.

It remains to show that this real torus automorphism is holomorphic. The isomorphism of
mixed Hodge structures gives holomorphic isogenies $\alpha,\beta$
with $\alpha(P)=\beta(Q)$ by Corollary~\ref{cor:pinched-isogenies}.
Thus $\alpha$ and $\beta A$ agree on the dense subgroup $\Z P$,
hence everywhere.
At the origin $dA_0=(d\beta_0)^{-1}d\alpha_0$ is complex linear.
Translation gives the same conclusion at every point.
\end{proof}

Neither invariant suffices by itself. Fix an ergodic $R_P$.
The mixed Hodge structures for $P$ and $2P$ are isomorphic, but
$\Sigma_{2P}$
is the subgroup of squares in $\Sigma_P$. It is proper since
$\Sigma_P\simeq\Z^{2\dim_{\C}T}$. Both translations are ergodic.

\Needspace{10\baselineskip}
To fix the eigenvalues and vary the Hodge structure, take
$T=\C/\Z[i]$. Choose $P=x+iy$, written $(x,y)$ in real coordinates,
with $1,x,y$ linearly independent over $\Q$. The shears
$(x,y)\mapsto(x+ky,y)$, $k\in\Z$, give smoothly conjugate
translations. The only continuous group automorphism taking
$(x+ky,y)$ to $(x+\ell y,y)$ is the shear with parameter
$\ell-k$, by density. It is holomorphic only for $k=\ell$.
Thus the mixed Hodge structures in this one family are pairwise
nonisomorphic, although the scissors class is constant.

Without ergodicity the two invariants together no longer suffice. On
the same curve take $P=\theta$ and $Q=(1+i)\theta$ with $\theta$ real
and irrational. Both eigenvalue groups are generated by
$e^{2\pi i\theta}$. Multiplication by $1+i$ takes $P$ to $Q$,
so the mixed Hodge structures are isomorphic by
Corollary~\ref{cor:pinched-isogenies}. Yet the translations are
not holomorphically conjugate. A biholomorphism of the curve
lifts to an affine map of $\C$, since the derivative of a lift
is doubly periodic. Its linear part is a Gaussian unit, and
none of the four units takes $P$ to $Q$.

By Corollary~\ref{cor:pinched-isogenies} we may replace
$H^1(X_P,\Q)$ in Theorem~\ref{thm:ergodic-torus} by the
restriction arrow $r_P$ in the normalization square, taken up
to isomorphism in $\DHdg^b([1])$. The maps it induces on
cohomology are independent of $P$, as is the scissors class
$[X_P]=[T]-[\mathrm{pt}]$.

\Needspace{19\baselineskip}
\section{Proper modifications of filtered spaces}\label{sec:filtered-modifications}

The normalization $\nu_P:T\to X_P$ of the pinched torus is
an isomorphism off the double point $x_P$. We computed the mixed Hodge structure on $H^1(X_P,\Q)$ from the
diagram $T\leftarrow\{0,P\}\to\{x_P\}$.

More generally, suppose that $\pi:\widetilde X\to X$ is a
proper definable modification which is an isomorphism off a
closed definable analytic subspace $Z$. To construct the mixed
Hodge complex of $X$ with compact supports it suffices to have
compact witnesses in class $\cC$ for $\widetilde X$ and $Z$
(Theorem~\ref{thm:one-square}).

Suppose now that we have compact witnesses only for the strata
of a finite filtration of $X$. Can we arrange for $\widetilde X$
to have one?

If $X$ is irreducible, we may choose $\widetilde X$ smooth with such
a witness. Given a dense smooth basic open $U\subset X$ with closed
definable analytic complement,
Theorem~\ref{thm:filtered-modification} allows us to take $\pi$ to be
an isomorphism over $U$. When the complement is itself basic,
the modification gives the connecting homomorphism in mixed
Hodge theory without assuming that $X$ has a compact witness.
At the end of the section we use this homomorphism to recover
the missing curve. We then give a second proof, which recovers
the ambient surface as well.

Write $\A$ and $\Fcat$ for $\A_{\R}^{\cC}$ and
$\Fcat_{\R}^{\cC}$. As in Section~\ref{sec:virtual-hodge},
we call a space in $\A$ basic. Fix an irreducible $X\in\Fcat$
and a dense smooth basic open $U$ with closed definable
analytic complement. For instance, take the last nonempty
stratum of a filtration and remove its singular locus.

Choose a smooth compact class-$\cC$ witness $Y$ for $U$
by Proposition~\ref{prop:good}. Take the closure of the graph
of $U\hookrightarrow Y$ in $X\times Y$. We shall blow up $Y$
away from $U$ until the strict transform of this graph has
discrete fibers over the new witness.

\subsection{The map to the compact witness}\label{sec:graph-geometry}

We call a finite Boolean combination of closed definable analytic
subsets \emph{constructible}. In a compact analytic space
definability adds no restriction. Products, closed cuts and
their complements preserve both $\A$ and $\Fcat$, as in the proof
of Proposition~\ref{prop:euler-stratum-extension}. On writing
a constructible set as a finite union of locally closed analytic
sets and applying Lemma~\ref{lem:closure} to each, we see that
its closure is analytic and has the same dimension.

A closed definable analytic set has only finitely many irreducible
components. Each is definable, being the closure of a connected
component of the regular locus. Closed definable
analytic sets satisfy the descending chain condition
\cite[Corollary~2.49(2)]{BBT}.

\smallskip
\noindent\emph{Images and closure in a fiber.}
The image of a constructible set under a definable holomorphic
map between spaces in $\Fcat$ is constructible, of dimension at
most that of the set. To see this, fix a filtration by basic
strata on each space and restrict the graph to each product of
strata. In the product of the two compact witnesses the resulting
set is constructible by analytic closure. For a projection from
a compact space it suffices to treat $L\setminus H$, where $L$
is irreducible compact analytic and $H$ is a proper closed
analytic subset of $L$.
Over a dense analytic open in the proper image of $L$ the fibers
of $L$ are pure of the expected dimension and those of $H$ have
smaller dimension. Hence $L_t\setminus H_t$ is dense in $L_t$
there. Over the complement decompose again and argue by induction
on the dimension of the image.

This proves constructibility on each stratum $B=Y_j\setminus
Y_{j-1}$ of the target. For a closed definable analytic
$A\subset B$, Lemma~\ref{lem:closure} gives
$A=\overline A^{\,Y_j}\cap B$, with $\overline A^{\,Y_j}$
closed definable analytic in $Y_j$. Hence each such $A$ is
constructible in the whole target.

Let $P\subset B\times T$ be constructible, with $B$ basic and
$T$ compact. Both loci
\[
 \{t\in T\mid\dim P_t\ge j\}
 \qquad\text{and}\qquad
 \{(x,t)\in B\times T\mid\dim_x\overline{P_t}^{\,B}\ge j\}
\]
are constructible. For the second, apply the preceding argument
to a compactification of each piece. Over the dense open just
found the closure in the fiber is the whole fiber of the compact
closure, restricted back to $B$. On this open set the local
fiber dimension theorem on the compactification therefore gives
the second assertion. On the complement we apply induction,
taking the closure anew at each step, since the closure of a
family need not give the closures of its fibers.

We shall also use the estimate
\begin{equation}\label{eq:dim-exceptional-fibers}
     \dim\{t\in T:\dim P_t\ge j\}\le\dim P-j .
\end{equation}
Indeed, on the dense open in the image of each irreducible
piece the fiber dimension is the difference of the dimensions.
Over the exceptional locus we apply the same argument to what
remains of $P$. For a source with a finite filtration we take
the union over its basic strata.

\smallskip
\noindent\emph{The graph.}
Put $D=Y\setminus U$ and form
\[
 X \xleftarrow{\ p\ } G=\overline{\Gamma_U}^{\,X\times Y}
                          \xrightarrow{\ h\ }Y .
\]
Here $\Gamma_U$ is the graph of the given identification. Its
closure is analytic by Lemma~\ref{lem:closure}. The projection
$p$ is proper by compactness of $Y$, and $G$ is irreducible
and belongs to $\Fcat$. Over $U$ on either side the graph is already
closed. In particular $h^{-1}U=U$. For any succession of smooth
blow-ups $Y'\to Y$ over $D$, take the same closure in $X\times Y'$.
It is the reduced strict transform $G'$, proper over $G$. The
new target is again in class $\cC$.

It is enough to arrange that $G'\to Y'$ have discrete fibers.
Indeed, a germ with isolated fiber is finite on a small
representative. Every branch has dimension $\dim Y'$ and so
dominates the target germ. Over $U$ the degree is one. The
finite algebra is torsion-free since the source is reduced and
all branches dominate. It therefore agrees with the normal
target ring by integrality and generic degree one. Distinct
points over the same point would give disjoint inverse branches
over a neighborhood, contradicting uniqueness over $U$. The map
is an open embedding. The complement of its image is closed
and constructible, hence analytic. The inverse is definable
by its graph. This gives the required modification $G'\to X$.

\subsection{The ideal of a fiber component}\label{sec:transverse-ideal}

In this calculation the fibers carry their full analytic structure,
including nilpotents. We keep the convention of
Section~\ref{sec:pairs} for the graphs and their strict transforms,
which are reduced.

Write $h:G\to Y$ also for the map after any such blow-ups. Suppose its
largest local fiber dimension is $k>0$. Fix an irreducible
$k$-component $C$ of a fiber at $t$. Write $R_t=\OO_{Y,t}$.
For a local Artin quotient $S$ of $R_t$ let $G_S$ denote the
analytic base change, with its nilpotents. Along $C$ put
\[
  \mu_S(C)=\sum_{i\ge0}\rk_C(N^i/N^{i+1}),\qquad m=\mu_\C(C),
\]
where $N$ is the nilradical of $G_S$ and $N^0=\OO_{G_S}$.
These are generic ranks. For each fixed $S$ the exceptional
subset on $C$ may be different.

\begin{lemma}[The transverse ideal]\label{lem:transverse-ideal}
There is a unique ideal $I_C\subset R_t$ such that
\begin{equation}\label{eq:artin-length}
 I_C\subset\ker(R_t\to S)
 \quad\Longleftrightarrow\quad \mu_S(C)=m\dim_\C S .
\end{equation}
It is nonzero and its zero set lies in $D$. It has a coherent
representative whose germ at a nearby point is the unit ideal or
a sum of ideals of $k$-components there.

Let $\sigma:Y'\to Y$ be a modification which is an isomorphism
over $U$ and principalizes $I_C$ over $t$. Let $G'$ be the
strict transform of $G$.
For every $t'\in\sigma^{-1}(t)$
and $x\in C$, the inclusion $G'_{t'}\hookrightarrow G_t$ is
strict as a germ at $x$. The two germs may have the same
reduced support.
\end{lemma}

\begin{proof}
At a general point of $C$ the support of the fiber is smooth,
with just one branch, and its nilradical quotients are locally
free on it. Lift local coordinates $z$ on this support. The map
$(h,z)$ has isolated fiber there. Shrink about the chosen point
so that $(h,z)$ is finite over a product of disks. On this
product the direct image $M=(h,z)_*\OO_G$ has a presentation
\[
               \OO^a\xrightarrow{R(s,z)}\OO^m\to M\to0 .
\]
Indeed $M_t$ is free over the $z$-disk by the nilradical
filtration. Lift a basis and shrink. Take for $I_C$ the ideal
of the coefficients in $z$ of the entries of $R$. Finitely many
generate it. After tensoring with $S$ the free source of the
surjection onto $M_S$ has rank $m\dim_\C S$ over the disk.
Its quotient has rank $\mu_S(C)$, by the same filtration.
The ranks agree just when the relation matrix vanishes, since
a rank-zero submodule of a free module on the disk is zero.
This proves \eqref{eq:artin-length}. To distinguish two different proper ideals, test
modulo $I+\m_t^n$ for all $n$, with $I$ one of the two ideals
which does not contain the other. Krull intersection then
gives uniqueness.

The entries of $R$ belong to the extension of $I_C$ by Krull
intersection in the $z$ variables. Shrink so that this inclusion
and the finitely many generating coefficients persist. At a
nearby zero $s$ the fiber module is free of rank $m$ on the
disk. Since $k>0$, the fiber over $s$ has positive dimension. Thus $s\in
D$, and $I_C\ne0$ since $D$ has empty interior. Over a general smaller disk the reduced
finite map splits into sheets, each on a $k$-component $C_j$.
Count a component once for each sheet it contributes. For
each Artin quotient $S$ at $s$ the ranks satisfy
\[
 \rk_z M_S=\sum_j\mu_S(C_j)
      \le(\dim_\C S)\sum_j\mu_\C(C_j)=m\dim_\C S .
\]
Equality holds precisely when every summand attains its bound.
The identity theorem, applied in a vector space basis of $S$,
tests vanishing of the relation matrix on any smaller open disk.
Together with \eqref{eq:artin-length} this proves that the continued
ideal is $\sum_j I_{C_j}$. The ranks in this calculation are
taken afresh for each $S$.

Now fix $t'\in\sigma^{-1}(t)$ and let $b$ generate the
pulled-back ideal there. Divide the pulled-back matrix by $b$.
At least one Taylor coefficient in $z$ is now a unit at $t'$.
The divided columns are relations on the strict transform,
since $b$ is a non-zero-divisor there by reducedness and
density of $U$.

The inclusion in the full base change gives a closed immersion
$i:G'_{t'}\hookrightarrow G_t$. In the old free fiber module the
column with the unit coefficient gives a nonzero section which
vanishes on the new fiber. Thus the support of
\[
           \ker\bigl(\OO_{G_t}\longrightarrow i_*\OO_{G'_{t'}}\bigr)
\]
contains a nonempty open subset of $C$. By coherence the support
is closed analytic. It therefore contains all of $C$, including
the points where other components meet it.
\end{proof}

\subsection{Following a single ideal}\label{sec:ideal-variation}

To principalize one transverse ideal we shall find a global
coherent ideal having it as a local factor. We need to know both
which jets occur and how the jets of a fixed representative vary.

Put $R_{t,q}=R_t/\m_t^{q+1}$ and $j_t^q A=(A+\m_t^{q+1})/\m_t^{q+1}$.
For $t\in Y$ take the finite list $\mathcal L_t$ of nonempty
sums of the $I_C$ there, including also the unit ideal. We shall
use the following properties of a list.

\begin{enumerate}
\item[(i)] Each germ has a coherent representative whose germs
remain on the lists nearby. For every $q$ the set of listed
$q$-jets in the disjoint union of the Grassmann bundles of
$R_{t,q}$ is a countable Boolean combination of closed analytic
subsets.
\item[(ii)] On each irreducible compact analytic $T\subset Y$,
at a very general point $t$, the $q$-jets of a representative
of \emph{each germ} at $t$ vary holomorphically with constant
dimension along $T$ near $t$. The neighborhood may depend on $q$.
\end{enumerate}
Very general means outside a countable union of proper closed
analytic subsets. Representatives of a given germ agree after
shrinking. In (ii) we fix a coherent representative of a germ
at $t$ and take its jets at nearby points of $T$. Two different
germs may have the same $q$-jet at $t$.

\begin{lemma}[Variation of the transverse ideals]\label{lem:transverse-lists}
The lists of transverse ideals and their sums satisfy
\textup{(i)} and \textup{(ii)}.
\end{lemma}
\begin{proof}
Continuation follows from Lemma~\ref{lem:transverse-ideal}. For these initial
lists the jet sets are even constructible. Fix $q$. The ideals
of $R_{t,q}$ that give nonzero Artin quotients $S$ form a
compact parameter space over $Y$, cut out in Grassmann bundles
by the multiplication conditions. This space is in class
$\cC$ since it is projective over $Y$.

\smallskip
\noindent\emph{Generic length from finite differences.} For a nonzero quotient
$S$ of $R_{t,q}$ and $x\in G_t$, put
\[
 h_j(x,S)=\dim_\C\OO_{G_S,x}/\m_x^{j+1},\qquad h_j=0\quad(j<0).
\]
Each fixed $h_j$ is constructible, even if $G$ is singular.
Let $P_q$ be the parameter space above. In $P_q\times Y$ take
the $q$th infinitesimal neighborhood of the graph of $P_q\to Y$
and quotient its algebra over $P_q$ by the tautological ideal.
Pull the resulting family back by $h$ to get $W\to P_q$, with
fibers $G_S$. The first projection from the $j$th infinitesimal
neighborhood of the diagonal in $W\times_{P_q}W$ to $W$ is
finite. Its direct image of the structure sheaf is definably
coherent \cite[Proposition~2.52]{BBT}. At $(x,S)$ its fiber
is precisely the quotient defining $h_j$. Indeed, fixing the
first point in the diagonal ideal gives the maximal ideal at
$x$ on $G_S$. The loci $h_j\ge b$ for $b\ge1$ are therefore
cut out by the Fitting ideals $\operatorname{Fitt}_{b-1}$
of this direct image. We use the full fiber ring even when we mark $x$ on
a smaller stratum.

At a general point of $C$ split the nilradical filtration over
$\C\{z_1,\ldots,z_k\}$. Let $E_i$ be the free summand lifting
$N^i/N^{i+1}$ and put $a_i=\rk E_i$. In centered coordinates
$\m_x=(z)+N$, whence
\[
 \m_x^{j+1}=\sum_{\ell=0}^{j+1}(z)^{j+1-\ell}N^\ell
          =\bigoplus_i(z)^{\max(j+1-i,0)}E_i .
\]
Thus the $i$th summand contributes the terms of degree at most
$j-i$. With $\Delta h_j=h_j-h_{j-1}$ we obtain
\[
 h_j=\sum_{i=0}^j a_i\binom{k+j-i}{k},\qquad
 \Delta^k h_j=\sum_{i=0}^j a_i .
\]
The nonzero ranks form an initial segment, by nilpotence.
Consequently $\mu_S(C)\ge b$ is detected generically by
$\Delta^k h_{b-1}\ge b$.

There is a uniform bound for $m$. To see this, take $S=\C$
and let $T_b$ consist of the points $t$ for which the test
$\Delta^k h_{b-1}\ge b$ holds on a subset of dimension $k$ in
the fiber. By Section~\ref{sec:graph-geometry} this is a
constructible condition, and by the generic calculation it says
that some $k$-component has length at least $b$. The $T_b$
decrease and have empty intersection, since each fiber has only
finitely many components. Their analytic closures stabilize by
the descending chain condition. If the stable closure had an
irreducible component $L$, each sufficiently late $T_b$ would
contain a dense open subset of $L$ by constructibility. Baire's
theorem would give a point in all of them. This proves the bound.
For fixed $q$, the inequality $\mu_S(C)\le m\dim_\C S$ now
bounds the number of tests for every quotient of $R_{t,q}$.

\smallskip
\noindent\emph{Keeping the component fixed.}
Fix $(t,S)$ and a basic stratum $B\subset G$. For $x\in B_t$
let $\nu_S(x)$ be the largest $b$ within the bound for which
$\Delta^k h_{b-1}(x,S)\ge b$, or zero if there is none.
Define $\nu_\C(x)$ in the same way. To test the equality
in \eqref{eq:artin-length}, put
\[
 P_{t,S}=\{x\in B_t\mid \nu_S(x)\ne(\dim_\C S)\nu_\C(x)\}
\]
and take its closure in $B_t$ for this fixed pair $(t,S)$.
A mark will mean a point $x\in B_t$ at which $\dim_x B_t=k$.
For such a point we have
\[
 \dim_x\overline{P_{t,S}}^{\,B_t}<k
 \quad\Longleftrightarrow\quad
 I_C\subset\ker(R_t\to S)\ \text{for every }C\text{ represented at }x .
\]
Here $C$ runs through the closures in $G_t$ of the
$k$-components of $B_t$ through $x$. These closures are
$k$-components of $G_t$ by analytic closure and maximality of
$k$. On each such component in the stratum the failure set is
dense precisely when the generic test fails there. Otherwise
its intersection with that component has smaller dimension. The left side is
constructible in the marked parameters by Section~\ref{sec:graph-geometry}.

The least admissible kernel in $R_{t,q}$ is therefore the sum
of the jets $j_t^q I_C$ of these components. Such a kernel exists
since all $I_C$ are proper at their base point. Minimality is a
constructible condition by projection and inclusion of subspaces.
Every individual $C$ occurs alone at a general point of the
stratum containing an open part of it. To obtain all sums of
$q$-jets we need only take tuples of length at most
$\dim_\C R_{t,q}$, since we can omit any successive summand
which does not increase the dimension of the sum. This proves
(i). The general point at which we computed the length was
allowed to depend on $S$.

\smallskip
\noindent\emph{Moving the marked points.}
It remains to prove (ii). Knowing the list of jets at every point
does not yet tell us which jet belongs to a given representative.
We shall move the point on the fiber at which we computed its
ideal.

Fix an irreducible compact analytic subset $T\subset Y$, put
$d=\dim T$ and let $H=(h^{-1}T)_{\red}$. Since the fibers have
dimension at most $k$, every component of $H$ has dimension at
most $d+k$. We may discard from $T$ its singular locus and the
closures of the images of the components which do not dominate
$T$. These closures are proper analytic subsets by
Section~\ref{sec:graph-geometry}.

Consider a dominating component of dimension $d+k$. On it take
the smooth locus where the projection is submersive and which
meets no other component. We may restrict further to a dense
open contained in a single basic stratum of $G$, since the
filtration is finite. For the full analytic inverse image
$h^{-1}T$ let $\mathcal N$ be its nilradical. We require also
that the quotients $\mathcal N^i/\mathcal N^{i+1}$ be locally
free on the reduced support near our point. There are only
finitely many of these conditions by \cite[Corollary~2.50]{BBT}.
Each removes a constructible set of smaller dimension, as one
sees from the Fitting ideals on the smooth support.

The points so obtained form a constructible open set in $H$
over the remaining base. Its complement there, including the
components of dimension less than $d+k$, has dimension less
than $d+k$. By \eqref{eq:dim-exceptional-fibers} the locus where
this complement has fiber dimension at least $k$ has closure
of dimension less than $d$. Removing this closure from $T$, we
can choose a mark in the open set on \emph{every} $k$-component
of every remaining fiber. We call these marks admissible.

\smallskip
\noindent\emph{Continuation of the given ideal.}
At an admissible mark on $C$ over $t$, choose $z$ as in
Lemma~\ref{lem:transverse-ideal}. On the reduced inverse image
of a neighborhood $V$ of $t$ in $T$ the finite representative
of $(h,z)$ is locally an isomorphism onto
$V\times\Delta^k$. We choose the representative small enough
that only this branch occurs. For the full inverse image the
direct image of the structure sheaf has a finite filtration
by the images of the powers of $\mathcal N$, with locally free
successive quotients on the product. As a filtration of modules
it therefore splits locally. In particular it remains exact on
each slice $\{s\}\times\Delta^k$. The first ideal on the slice
is nilpotent with reduced quotient $\OO_{\Delta^k}$, so it is
the nilradical of that fiber, and its powers are the images of
the original powers.

It follows that the direct image on the product is locally free
of rank $m=\mu_{\C}(C)$ and that this is the generic length of
the fiber component through any nearby mark in the product.
The surjection from $\OO^m$ in the presentation of
Lemma~\ref{lem:transverse-ideal} is consequently an isomorphism
on restriction to $V\times\Delta^k$.

Keep the presentation over the ambient neighborhood in $Y$.
Let $\mathcal I$ be the coherent ideal generated by the finite
set of Taylor coefficients of $R$ chosen at the original center
in the $z$-disk. As in Lemma~\ref{lem:transverse-ideal}, after
shrinking once, every entry of $R$ belongs to the extension of
$\mathcal I$ on the product. Thus, for $s\in V$ and any local
Artin quotient $S$ of $\OO_{Y,s}$,
\[
 \mathcal I_s\subseteq\ker(\OO_{Y,s}\to S)
 \quad\Longleftrightarrow\quad
 R\bmod S=0\text{ on }\Delta^k .
\]
For the reverse implication read the chosen coefficients at
the original center. By the identity theorem in a vector space
basis of $S$, we may test the right hand side on any smaller disk
about the moved mark. There is just one reduced branch there,
of generic length $m$ in the full fiber. The rank calculation
of Lemma~\ref{lem:transverse-ideal} now identifies the right
hand side with \eqref{eq:artin-length} for that component.
Uniqueness in the lemma gives equality of its transverse ideal
with $\mathcal I_s$. This is equality of germs, for we have
tested all Artin quotients at $s$.

\smallskip
\noindent\emph{Sums of ideals.}
Fix a jet order $q$ and a positive integer $r$. Form the space
of \emph{all} ordered $r$-tuples of admissible marks in a common
fiber over $T$. On this fiber product the dimension of the sum
of their $q$-jets is constructible by the marked test above.
Partition each level set into finitely many smooth locally
closed constructible subsets on which the projection to $T$
has constant rank. Such a partition is obtained by taking
smooth loci and the loci of maximal rank there, using the
minors of the differential, and proceeding by induction on the
dimension of the remainder. The image of each subset of rank
less than $d$ has dimension less than $d$ by the rank theorem.
Its closure is a proper analytic subset of $T$ by
Section~\ref{sec:graph-geometry}.

Exclude all these closures for all $q$ and $r$. Only countably
many exclusions have been made. Now choose $t$ outside them,
a listed sum at $t$ and a tuple representing it. The unit ideal
needs no argument. For each fixed $q$ the projection on the
smooth subset through this tuple is submersive. It therefore
has a local holomorphic section through the tuple. After shrinking,
each mark stays in its chosen product neighborhood, where we have
just proved that it gives the continuation of the original ideal.
Along the section the dimension of the sum of the $q$-jets is
constant. The jets of local generators of the sum and their
monomial multiples are thus the columns of a holomorphic matrix
of constant rank. Its image gives the desired holomorphic family
of subspaces. The point $t$ works for all $q$, though the section
and its domain may depend on $q$.
\end{proof}

\subsection{A global ideal with a prescribed local factor}\label{sec:ideal-factor}

For this step $Y$ can be any compact complex manifold and $D$
any nowhere dense closed analytic subset. We consider lists of
ideal germs as in Section~\ref{sec:ideal-variation}, finite at
each point. Write $\sigma$-constructible for the
countable Boolean combinations in (i).

\smallskip
\noindent\emph{Finite choices.}
We shall need to follow finitely many distinct jets over a
small open set, even though (i) allows countably many analytic
conditions. We give the argument for a fixed jet order.

On a compact analytic space every $\sigma$-constructible set is
a countable union of sets
\[
                 V\setminus\bigcup_{j\ge1}D_j ,
\]
where $V$ is irreducible compact analytic and the $D_j$ are
proper closed analytic subsets of $V$. Indeed, use the countable
family of closed sets occurring in the Boolean expression. For
each point intersect all the members containing it. By the
descending chain condition this is a finite intersection, so
only countably many intersections arise. From each intersection
delete all members of the family which do not contain it.
On the remainder every membership condition is constant.
Decomposing the intersections into irreducible components gives
the assertion, with empty remainders omitted.

Proper holomorphic images between compact analytic spaces
preserve $\sigma$-constructibility. For a set as displayed above
let $T$ be the image of $V$ and put $e=\dim V-\dim T$.
Outside a proper analytic subset of $T$ the fibers of $V$ are
pure of dimension $e$. For each $D_j$ the locus where its fiber
has dimension at least $e$ is also proper analytic, by properness
and $\dim D_j<\dim V$. Outside the union of these exceptional
sets no deleted fiber contains an open part of the fiber of
$V$. Baire's theorem shows that a dense subset of that fiber
remains. The image therefore contains the complement of the
exceptional sets. To determine its intersection with each
exceptional set, restrict the original set to the inverse image
and apply induction on the dimension of the target. The union
in this last step is countable.

Apply this description to a $\sigma$-constructible set in a
finite union of Grassmann bundles over an irreducible compact
$T$, with only finitely many values in each fiber. A $V$ which
dominates $T$ must be generically finite over $T$, since for
$e>0$ the dense set remaining in a general fiber would already
be infinite. For $e=0$ the images of the deletions $D_j$ are
proper analytic. So are the images of the intersections of
distinct dominating $V$'s, since these have the same dimension
as $T$. Were there infinitely many distinct dominating $V$'s,
we could choose a single point of $T$ outside all these images
and obtain infinitely many distinct values there. We conclude
that the list at a very general point consists of the full
fibers of finitely many irreducible compact analytic
correspondences. In making this assertion we also discard the
images of the nondominating sets.

Near a very general smooth point, each of the finitely many
dominating correspondences is a disjoint union of graphs of
holomorphic sections. Indeed, we may avoid the images of the
positive-dimensional fibers, the singular and ramification loci
and the pairwise intersections. We call each such graph a sheet.
There need be no open set avoiding all the countably many
deletions in the original description of the list.

For a germ on the list at this point, take a representative as
in (i). Its $q$-jet varies continuously by (ii) on a sufficiently
small neighborhood in $T$. On a dense subset it lies in the
union of the sheets. That union is closed over the neighborhood,
so the jet lies in it throughout and, after shrinking, stays on
the one sheet through its initial value.

This observation also applies to operations on finitely many
jets. For sums and products the maps from the direct sums or
tensor products of the tautological bundles to the jet algebra
are holomorphic on the compact fiber products of the
correspondences. On each dominating component their ranks are
constant away from a proper analytic subset, by the minors.
Its image is proper since the component is generically finite.
After excluding these images and those of the nondominating
components, the operations have locally constant rank along
the chosen sheets. This proves (ii) for finite products of lists
and for sums with a fixed global coherent ideal. For (i), the
coherent representatives may be multiplied or added directly.
For the jets, impose the membership conditions on the original
tuple and take the graph of the image subspace on each rank
locus. Incidence and rank are analytic conditions and their
Boolean combinations, so projection from the compact Grassmann
bundles gives (i) by the proper image assertion above. For a
global coherent ideal $H$ we apply the same argument to the map
of sheaves of principal parts $J^q(H)\to J^q_Y$ induced by
$H\hookrightarrow\OO_Y$. Its image on the fiber at $t$ is
$j_t^q H$, as we see by taking the jets of local generators and
their monomial multiples. Thus the local rank and incidence
conditions agree on overlaps.

\begin{lemma}[Colon ideals]\label{lem:colon-product}
Let $H$ be a global coherent ideal. Given a list satisfying
\textup{(i)} and \textup{(ii)}, replacing each $A$ by
$A(H:A)$ gives a list with the same properties. Here
$(H:A)=\{f\in\OO_Y\mid fA\subset H\}$ locally.
\end{lemma}
\begin{proof}
For a coherent representative $\mathcal A$ of $A$ the product
$\mathcal A(H:\mathcal A)$ gives a coherent representative of
the new germ. Indeed, the colon ideal is the kernel of
$\OO\to\mathscr{H}\!om(\mathcal A,\OO/H)$ given by multiplication,
so its formation commutes with passage to stalks. It remains to
control the jets, since taking a colon need not commute with
truncation. Fix $t$ and $q$. For $\ell\ge q$ and $a=j_t^\ell A$
compute in the finite algebra $R_{t,\ell}$
\[
 D_\ell(a)=(j_t^\ell H:a),\qquad
 E_{q,\ell}(a)=\operatorname{pr}_q\bigl(aD_\ell(a)\bigr).
\]
The first space is the kernel of multiplication from $R_{t,\ell}$
to $\Hom_{\C}(a,R_{t,\ell}/j_t^\ell H)$.
Both operations take kernels or images of maps between finite jet
spaces. In forming $aD_\ell(a)$ we use the same jet $a$ in both
factors.

Write $A=(g_1,\ldots,g_s)$ in $R=R_t$, put $M=(R/H_t)^s$,
and let $\phi(f)=(fg_i\bmod H_t)_i$. The inverse image of
$D_\ell(a)$ in $R$ is $\phi^{-1}(\m_t^{\ell+1}M)$.
By Artin--Rees \cite[tag~00IN]{Stacks}, for all sufficiently large $\ell$,
\[
 \im\phi\cap\m_t^{\ell+1}M
          \subset \m_t^{q+1}\im\phi .
\]
Thus $\operatorname{pr}_q D_\ell(a)=j_t^q\ker\phi$ and
$E_{q,\ell}(a)=j_t^q(A(H_t:A))$. The bound can depend on
$t$ and $A$. At $t$ there are only finitely many germs. Hence
if $\mathcal E_{q,\ell}$ denotes the set of all pairs of a
point and a value of $E_{q,\ell}$, the new jet set is exactly
$\bigcup_n\bigcap_{\ell\ge\max(n,q)}\mathcal E_{q,\ell}$.
This proves (i).

Choose a very general point $t$ of $T$ where the ranks in
these finite calculations are locally constant on the sheets
for every pair of orders $\ell,q$. This requires only countably
many exclusions. For the germ in question and a fixed $q$, take
one $\ell$ large enough to give equality at $t$. At nearby
points the jet of the continued product is contained in the
approximation, since every genuine colon relation holds modulo
$\m^{\ell+1}$. Its dimension cannot drop near $t$, as the jets
of coherent generators and their monomial multiples still span
a space of at least the original dimension. The approximation
has constant dimension along the chosen sheet, so the two
subspaces agree near $t$. We have proved (ii) without a uniform
Artin--Rees bound.
\end{proof}

\begin{proposition}[A prescribed factor]\label{prop:global-factor}
Suppose the lists satisfy \textup{(i)} and \textup{(ii)}
and consist of nonzero ideals with zero sets in $D$. Given a listed
germ $A$ at $y$, there is a global coherent ideal $K$, the
unit ideal off $D$, such that $K_y=A J$ for some ideal $J$.
\end{proposition}
\begin{proof}
More generally suppose all listed ideals lie in a global
coherent ideal $B$ which is the unit ideal off $D$. Start with
$B=\OO_Y$. For the chosen germ induct on the dimension of
$\Supp(B/A)$ at $y$, using a coherent representative there.
If the quotient is zero, take $K=B$. In dimension zero take
the kernel of $B$ mapping to the skyscraper with stalk $B_y/A$.

\smallskip
\noindent\emph{The closure of a branch.}
Fix a neighborhood $\Omega$ of $y$ on which the chosen
representative of $A$ belongs to the lists and the branches of
$\Supp(B/A)$ at $y$ have irreducible representatives. We keep
these representatives throughout. Let $L$ be one of maximal
dimension and $T$ the smallest closed analytic subset of $Y$
containing its germ. Such a $T$ exists by the descending chain
condition. By minimality $T$ is irreducible and lies in $D$.
No proper closed analytic subset of $T$ contains an open part
of $L$, by analytic continuation and minimality. By Baire's
theorem we may therefore choose on $L$, off the other branches,
a point very general in $T$. Since
$A\subsetneq B$ at this point, for some $q$ the $q$-jet of $A$
has smaller dimension than that of $B$. By (ii) $\dim j_s^q A$
is constant for $s$ nearby in $T$. The dimension of $j_s^q B$
cannot drop, since the jets of local generators of $B$ and their
monomial multiples span it. The strict inequality
therefore persists on a neighborhood in $T$. This neighborhood
lies in $\Supp(B/A)$, which here has only the branch $L$.
Since $T$ contains the germ of $L$, we have $\dim T=\dim L$,
and $L$ is a branch of $T$.

\smallskip
\noindent\emph{Factorization over an open subset of the branch.}
Write $I=\II_T$. On an open patch of $L$ meeting no other branch
and with $T$ smooth, take $N$ such that $I^N B\subset A$ by
the analytic Nullstellensatz. Replace the candidates $A_i$
by $C_i=A_i+I^N B$. They are contained in $B$. The chosen
representative of $A$ is unchanged on this patch.

For each $q$ the finite correspondences give a number $r_q$
of distinct order-$q$ jets of the $C_i$ at very general points
of $T$. Choose a single point $t_0$ of the patch at which these
numbers are attained for all $q$, using Baire's theorem. At
$t_0$ truncation maps each list of jets onto the preceding
one, and all the lists come from the same finite set of germs.
It follows that $r_q$ increases to a finite value $r$ and is
eventually equal to it. We may now fix one order $q$ beyond
stabilization, so large that Artin--Rees gives
\begin{equation}\label{eq:factor-inclusion}
                    B^r\cap I^{q+1}\subset I^{Nr}B^r
\end{equation}
at $t_0$. Coherence extends this one inclusion to a neighborhood
of $t_0$. No simultaneous choice of neighborhoods for all jet
orders is needed.

\Needspace{8\baselineskip}
Where there are exactly $r$ distinct jets, multiply them in
$R_{t,q}$. The graph of this product is $\sigma$-constructible,
since by projection and complement we can require an $r$-tuple
of distinct jets to exhaust the list. Over a very general point
the product graph has exactly one value, since reordering the
factors does not affect the product. In the finite correspondence
description of this graph there is consequently just one
dominating irreducible correspondence $\Gamma$ and its generic
degree is one. Give $\Gamma$ its reduced structure. The proper
map $\Gamma\to T$ is an isomorphism over a dense analytic open
in $T_{\mathrm{reg}}$, by finiteness there after shrinking and
normality of the smooth locus. We use this closed correspondence
to construct a global ideal.

Write $a:\Gamma\to Y$ for the projection
and $W$ for the tautological subbundle in $a^*J^q_Y$, where
$J^q_Y$ is the jet algebra bundle. It is an ideal since the
multiplication condition is closed.

Let $Z_q$ be the $q$th infinitesimal neighborhood of the graph
of $a$ in $\Gamma\times Y$, with projections $p_1$ and $p_2$.
The first is finite. In coordinates $z$ on $Y$ the differences
$z_i-a_i(\gamma)$ give
\[
  (p_1)_*\OO_{Z_q}=a^*J^q_Y
\]
even at singular points of $\Gamma$. The quotient by $W$ thus
defines a coherent $\OO_{Z_q}$-module $\mathcal M$. Put
$Q=(p_2)_*\mathcal M$, coherent by properness, and define
\[
            H_L=\ker(B^r\longrightarrow Q)
\]
using the map from $\OO_Y$ induced by $p_2$. Off $T$ we have
$H_L=B^r$.

Inside the patch of $L$ where $I^N B\subset A$, take a nonempty
open subset in the neighborhood of $t_0$ where
\eqref{eq:factor-inclusion} holds and $\Gamma\to T$ is an
isomorphism. Such a subset exists by density of the isomorphism
locus. There a function $f$ on $Y$ gives a family of classes
$j_t^q f$ modulo $W_t$. These classes vanish identically if they vanish
at every point of the patch, since $(p_1)_*\mathcal M$ is
locally free on the reduced graph.

At a very general point of this patch choose one listed germ
$C_i$ for each of the $r$ distinct jets, taking $A$ for its
own jet. Let $P$ be the product of coherent representatives
of these germs. By (ii) their jets vary holomorphically and
stay distinct after shrinking. At very general points $s$ nearby
the $r$ distinct jets $j_s^q C_i$ exhaust the listed $q$-jets.
Hence $j_s^q P=W_s$ at these points. The jets of generators
of $P$ and their monomial multiples thus lie in $W$ everywhere
by continuity. They span $W$ at the chosen point, hence on a
smaller patch.

In local coordinates $(u,v)$ with $T=(v=0)$ the module
$\OO/(P+I^{q+1})$ is finite over the $u$-disk. Shrink to a
nonempty open patch where it is locally free. For a section $f$
of $H_L$, the jet $j^q_{(u,0)}f$ lies in $W_{(u,0)}=j^q_{(u,0)}P$.
Restricting to the transverse $v$-disk
shows that the class of $f$ vanishes in every fiber of this locally
free module. Hence $f\in P+I^{q+1}$.
Conversely, $P\subset B^r$ and $j_t^q P=W_t$ throughout this
open set, so $P\subset H_L$. Since every factor of $P$ contains
$I^N B$, we have $I^{Nr}B^r\subset P$. By
\eqref{eq:factor-inclusion},
\[
 P\subset H_L\subset B^r\cap(P+I^{q+1})
   =P+(B^r\cap I^{q+1})=P.
\]
Thus $H_L$ has $A$ as an ideal factor here.

\smallskip
\noindent\emph{The dimension drop.}
For the finitely many top branches set
\[
             H=B\prod_L H_L,\qquad A'=A(H:A)\subset H .
\]
Where $H=AJ_0$, the inclusion $J_0\subset(H:A)$ gives $A'=H$.
This holds off $\Supp(B/A)$ because of the factor $B$. It holds
also on a nonempty open patch of each top branch because of
$H_L$. If the closed analytic support of $H/A'$ contained the
germ of one of these branches at $y$, it would contain its
entire representative in $\Omega$, contrary to the equality
on this open subset.
Thus $\dim_y\Supp(H/A')<\dim_y\Supp(B/A)$.
Lemma~\ref{lem:colon-product} gives the lists for the next step of
the induction. Their ideals lie in $H$ and contain the respective
products $A_iH$. They remain nonzero and are units off $D$.
Induction gives a global ideal
having $A'$ as a factor at $y$, hence having $A$ as a factor.
\end{proof}

Now principalize $K$ on the compact manifold $Y$ by smooth
blow-ups over $D$ \cite[Theorem~1.10]{BM}. The pulled-back
product is invertible. In a local domain each nonzero factor of
an invertible product is invertible, since the other factor
divided by a generator gives a fractional inverse. Thus the
chosen germ is principalized over $y$.

\subsection{Termination}\label{sec:geometric-termination}

\begin{proof}[Proof of Theorem~\ref{thm:filtered-modification}]
Among the target modifications choose one minimizing the maximum
local fiber dimension $k$. Rename it $Y$ and suppose $k>0$.
Every new fiber embeds as a closed analytic subspace of its old
fiber, so the maximum stays $k$ under further modification.
For each such $b:Y_b\to Y$, let $L_b\subset G_b$ be the locus
of local fiber dimension $k$. It is closed analytic by the fiber
dimension theorem and definable by local dimension. Its image
in $G$ is nonempty closed definable analytic by properness.

If $b'$ dominates $b$, the strict graph $G_{b'}$ is closed
in the full analytic base change $G_b\times_{Y_b}Y_{b'}$.
In particular its fiber at any point of $Y_{b'}$ embeds in
the corresponding fiber over $Y_b$, with their nilpotents.
Thus $L_{b'}$ maps into $L_b$ and the images in $G$ decrease
under domination. Any finite set of modifications has a common
smooth domination. Indeed, principalize the pullbacks of the
successive center ideals one at a time and use the universal
property of the blow-up. All centers lie over $D$.

Choose a minimal image $M$ by the descending chain condition.
For any other image $M'$, a common domination gives an image
contained in $M\cap M'$. By minimality this image is $M$.
Choose $x\in M$. The lifts of $x$ in each $L_b$ form a nonempty
compact space. In their product the closed compatibility
conditions have the finite intersection property, again by
domination. Choose compatible lifts $x_b$ and denote their
images in $Y_b$ by $t_b$.

All local rings of the analytic fibers at these lifts are
quotients of the same Noetherian ring $\OO_{G_{h(x)},x}$.
Their kernels increase under domination. Choose a maximal
kernel. At this stage the fiber germ is unchanged by every
further domination along the chosen lifts.

Take a $k$-component through the lift at this stage. By
Lemma~\ref{lem:transverse-lists} and Proposition~\ref{prop:global-factor} its transverse
ideal can be principalized over the target point. The last
assertion of Lemma~\ref{lem:transverse-ideal} contradicts the equality of
fiber germs at the next lift. This proves $k=0$, as required
in Section~\ref{sec:graph-geometry}.
\end{proof}

\subsection{Examples}\label{sec:fiber-examples}

\smallskip
\noindent\emph{Length at a point and along a component.}
For $(a,b)=(u,uz)$ put $a=\varepsilon$, $b=\lambda\varepsilon$,
$\varepsilon^2=0$. Along the line over the origin the local
equation is $(z-\lambda)\varepsilon=0$. At $z=\lambda$ the
numbers $h_0,h_1$ are $1,3$, so $\Delta h_1=2$. The generic
length is nevertheless one. Away from $z=\lambda$ the equation forces $\varepsilon=0$. Thus the
maximal length test fails on a dense open subset of the fixed fiber,
although it passes at $z=\lambda$.

For $(a,b)=(u,u^2z)$ the same substitution gives
$\lambda\varepsilon=0$. Every $\lambda\ne0$ fails the maximal
length test, whereas $\lambda=0$ passes everywhere. Closing
the failures in the total family would incorrectly discard
$\lambda=0$.

\smallskip
\noindent\emph{A change of multiplicity.}
Let $(a,b)=(u^dz,u^{d+1}z)$, $d\ge2$. This map is an
isomorphism on the two-dimensional torus. The fiber over the
origin has generic length $d$ along the line $C=(u=0)$, as one
sees where $z\ne0$. In the basis $e_i=u^i$, $0\le i<d$, the
relations are
\[
 b e_i-a e_{i+1}\quad(i<d-1),\qquad
 b e_{d-1}-(a^2/z)e_0 .
\]
Indeed first impose $u^d=a/z$ and then $b=au$. Thus
$I_C=(a,b)$. Blow up this ideal. In the chart $b=ac$ the
strict transform satisfies $c=u$ and $a=u^dz$. In the fiber
over $a=c=0$ the entire line survives, but its generic length
has fallen from $d$ to one. Passing to the reduction would hide
this change.

\Needspace{10\baselineskip}
\smallskip
\noindent\emph{Surfaces.}
In dimension two we can pass directly from
Lemma~\ref{lem:transverse-ideal} to the modification. At each stage $h^{-1}D$ has dimension at most one and finitely
many irreducible components. Every fiber curve is one of them.
The images of the fiber curves thus form a finite set.

Let $C$ be a fiber curve over $t$. Every nearby zero of $I_C$
is again the image of a fiber curve, so $I_C$ has finite colength.
It extends to the kernel of the map from $\OO_Y$ to the skyscraper
sheaf with stalk $R_t/I_C$ at $t$. Principalize the product of
these kernels for all the fiber curves by blow-ups over their
images. Each factor becomes invertible.

Every new fiber embeds in the old fiber over its image. A curve
in the new fiber must therefore coincide, as a reduced curve,
with an old component $C$. The quotient of the old fiber sheaf
onto the new one has nonzero kernel generically along $C$, by
Lemma~\ref{lem:transverse-ideal}. The new fiber thus has smaller generic length along $C$.
Let $m(h)$ be the largest of the generic lengths of the fiber
curves, or zero if there are none. Each repetition of the
construction strictly decreases $m(h)$ until the fibers are
discrete. Section~\ref{sec:graph-geometry} now gives the
modification.

\smallskip
\noindent\emph{An irrational foliation.}
The next example shows why condition (ii) concerns the jets of a
fixed representative. Take $E=\C/(\mathbb Z+i\mathbb Z)$ and
$Y=E^2\times\mathbb P^1$, with $D=E^2\times\{0\}$. In addition
to the unit ideal everywhere, at each point of $D$ list the
local leaf ideal
\[
                   (s,w_2-\sqrt2\,w_1)
\]
in centered translation coordinates on $E^2$ and a parameter $s$
at zero. The leaf jets form a holomorphic section on $D$ at
every order. A representative remains on the lists nearby,
since it is the unit ideal off its leaf. Yet no finite sequence of
blow-ups with smooth centers over $D$ can principalize the
leaf germ.

Indeed such a sequence is an isomorphism outside a proper
analytic subset of $D$, since a smooth center of codimension one
gives an isomorphism and the other centers have images of
dimension at most one. A segment of the leaf lies in no proper
closed analytic subset of $D$. Pull back along the entire
parametrization $w\mapsto(w,\sqrt2\,w)$ translated to the chosen
point, and use analytic continuation and density. Density follows
from the irrational slope separately on the real and imaginary
two-tori. Thus arbitrarily near the chosen point the codimension-two
ideal remains nonprincipal. By properness every neighborhood of
the compact fiber contains the full inverse image of a smaller
neighborhood downstairs. So the germ cannot be principalized
even just over the chosen point.

Condition (ii) of Section~\ref{sec:ideal-variation} fails.
The zero-jet of a fixed representative has dimension zero on
the leaf and one immediately off it in $D$. In
Lemma~\ref{lem:transverse-lists} we chose a local section through
the tuple of marked points along which the dimension of the sum
of the jets was constant. Here even the dimension of one
zero-jet jumps.

\Needspace{20\baselineskip}
\subsection{Descent for two strata and the missing curve}\label{sec:geometric-closed-part}

For two strata the modification theorem supplies the square required
in Section~\ref{sec:attachment-spectral-sequence}. Only the strata
need compact witnesses in class $\cC$.

\begin{corollary}[Two strata]\label{cor:two-strata}
Let $X$ be an irreducible definable analytic space and
$Z\subsetneq X$ a closed definable analytic subspace. Suppose
that $Z$ and $U=X\setminus Z$ are basic and that $U$ is smooth.
Then $R\Gamma_c(X,\Q)$ admits a bounded mixed Hodge model,
canonical up to the comparisons of Theorem~\ref{thm:one-square}.
For the filtration $\varnothing\subseteq Z\subset X$
the spectral sequence \eqref{eq:attachment-strata-spectral}
is a spectral sequence of mixed Hodge structures.
\end{corollary}

\begin{proof}
The filtration puts $X$ in $\Fcat$. Since $X$ is irreducible,
$U$ is dense. By Theorem~\ref{thm:filtered-modification} there
is a proper definable modification $\pi:\widetilde X\to X$
with $\widetilde X$ smooth and basic, inducing an isomorphism
over $U$. Form the square
\[
\begin{matrix}
 E &\xrightarrow{\ e\ }&\widetilde X\\
 {\scriptstyle p}\downarrow &&\downarrow{\scriptstyle\pi}\\
 Z &\longrightarrow& X
\end{matrix}
\qquad E=(\widetilde X\times_X Z)_{\mathrm{red}}.
\]
The space $E$ is basic, being closed definable analytic in
$\widetilde X$. Thus Theorem~\ref{thm:one-square} applies.
For any fixed filtration of $X$ by basic strata its comparisons
identify the towers of restrictions obtained from different
choices of $\pi$. In particular they identify the spectral
sequences for the given cut.

For this cut the only possible differential is
\[
 d_1^{0,q}\colon
 H_c^q(Z,\Q)\xrightarrow{\ p^*\ }H_c^q(E,\Q)
          \xrightarrow{\ \delta_{\widetilde X,E}\ }H_c^{q+1}(U,\Q).
\]
Indeed, $p$ is proper and the map of pairs $(\widetilde X,E)\to(X,Z)$ induces
the identity on the common open part. Naturality of the
localization boundary gives the displayed composite, with
the sign of \eqref{eq:relative-cone-triangle}.
\end{proof}

The scissors relation gives
\[
                  [X]=[\widetilde X]-[E]+[Z].
\]
This identity suffices to compute the Hodge Euler class.
To recover the mixed Hodge complex we used the arrows
\[
 K_c^b(\widetilde X)\xrightarrow{\ e^*\ }K_c^b(E)
                    \xleftarrow{\ p^*\ }K_c^b(Z).
\]
We took the fiber of their difference on a common diagram of
cochains, before localization.

For the pinched torus $X_P$ the closed stratum is a point and
$E=\{0,P\}$. Here $d_1$ vanishes. Indeed, a constant on the
point pulls back to a constant on the pair, and this extends
to $T$. The two arrows induce the same maps on cohomology
for every $P$. Yet the mixed Hodge structures on $H^1(X_P,\Q)$
fall into a continuum of isomorphism classes
(Theorem~\ref{thm:pinched-tori}). By \eqref{eq:pinched-relative}
the variation is already present in $H_c^1(T\setminus\{0,P\},\Q)$.

For a longer filtration of an irreducible $X$, choose $U$ as
in Theorem~\ref{thm:filtered-modification}. The top row of the
square is again basic. The closed part $Z=X\setminus U$ may
itself be given only by a filtration. Since $\dim Z<\dim X$,
we can repeat the construction on $Z$. For a reducible space
take the disjoint union of the modifications of its irreducible
components. Include their pairwise intersections in the union
of the closed sets over which they are modified. This enlarged
closed set still has smaller dimension.

At each step we can pull the diagram over $Z$ back to $E$.
Every basic term $T\to Z$ gives a basic term $E\times_Z T$,
a closed definable analytic subspace of $E\times T$.
After finitely many steps we obtain a diagram of basic spaces.

The scissors class is independent of all these choices.
To extend Theorem~\ref{thm:bounded-singular-realization} to
all of $\Fcat$ we are left with a question about cochains.
Can we compare the complexes arising from different such
diagrams compatibly with maps and exterior products?

\Needspace{13\baselineskip}
\smallskip
\noindent\emph{The missing curve.}
Return to the elliptic curve $E$ of
Section~\ref{sec:elliptic-attachment}. For $Q\ne O$ put
\[
      U_Q=E\setminus\{O,Q\},\qquad V_Q=U_Q\times\C^* .
\]
Fix $P\ne O$. When we remove the zero section from $U_P\times\C$,
we are left with $V_P$. The scissors identity allows us to
replace the zero section by any $U_Q$. We ask which curves we
can put back, even if we allow the ambient surface to change.

\Needspace{14\baselineskip}
\begin{theorem}[The missing curve]\label{thm:missing-curve}
Let $P\ne O$ on $E$ and let $Z$ be a smooth connected closed
definable analytic curve of positive genus in a connected smooth
definable Stein surface $X$. Suppose that $Z$ admits a compact
witness and that we are given a definable biholomorphism
\[
       (f,g):X\setminus Z\xrightarrow{\ \sim\ }U_P\times\C^* .
\]
Then $Z$ is definably biholomorphic to $U_P$. In fact, for
some $\varepsilon\in\{1,-1\}$ the map $(f,g^\varepsilon)$ extends
to a definable biholomorphism of pairs
\[
       (X,Z)\xrightarrow{\ \sim\ }(U_P\times\C,U_P\times\{0\}).
\]
\end{theorem}

We give two proofs that $Z\simeq U_P$. The first recovers the
two points of the compactification from periods. The second
extends the given coordinates and proves the assertion about
the pair. We begin with two observations common to the proofs.

\smallskip
\noindent\emph{The boundary of the cut.}
Write $Z=B\setminus D$, with $B$ a compact Riemann surface
and $D$ finite, by Proposition~\ref{prop:good}. Since holomorphic
functions on $X$ separate points, $D$ is nonempty. We use
$(f,g)$ to identify the complement with $V_P$.

Consider the integral localization sequence
\[
 H_c^1(X,\Z)\longrightarrow H_c^1(Z,\Z)
 \xrightarrow{\ \partial\ } H_c^2(U_P\times\C^*,\Z)
 \longrightarrow H_c^2(X,\Z).
\]
By the theorem of Andreotti and Frankel \cite{AF}, $X$ has the
homotopy type of a CW complex of real dimension at most two.
Indeed, the index of a critical point of a strictly plurisubharmonic
Morse exhaustion is at most two. It follows that $H_3(X,\Z)=0$
and that $H_2(X,\Z)$ is free, being a subgroup of the group of
cellular $2$-chains. By Poincar\'e duality the first term vanishes
and the last is free. In particular $\partial$ is injective and
its cokernel is torsion-free.

In the sequence of $(\PP^1,\{0,\infty\})$ the difference of the
values at the two points identifies $H_c^1(\C^*,\Z)$ with $\Z$.
Exterior product with the corresponding generator gives the
K\"unneth isomorphism
\[
 M_{P,\Z}=H_c^1(U_P,\Z)\ \xrightarrow{\ \sim\ }\
              H_c^2(U_P\times\C^*,\Z).
\]
Both factors have free compactly supported cohomology and the
groups in degree zero vanish. We shall use this identification
throughout, writing $\partial$ also for the map to $M_{P,\Z}$.

Let $\rho:H_c^1(U_P,\Q)\to H^1(E,\Q)$ be extension by zero.
Its kernel has dimension one, whereas $H_c^1(Z,\Q)$ has
dimension $2g(B)+|D|-1\ge2$. In particular
\begin{equation}\label{eq:cut-nonzero}
                       \rho\,\partial_{\Q}\ne0 .
\end{equation}
We record the following consequence of locality. Let $A$ be a
finite union of disjoint open disks in $E$. There can be no open
neighborhood $N$ of $Z$ in $X$ with
\begin{equation}\label{eq:cut-disks}
          N\setminus Z\ \subset\ (A\cap U_P)\times\C^* .
\end{equation}
Indeed, extension by zero for $N\hookrightarrow X$ identifies
the boundary for $X$ with the composite
\[
 H_c^1(Z,\Q)\longrightarrow H_c^2(N\setminus Z,\Q)
                          \longrightarrow H_c^2(V_P,\Q).
\]
This follows by applying extension by zero to the localization
sequence for $Z\subset N$, since the map on $Z$ is the identity.
Under \eqref{eq:cut-disks} the second arrow factors through
$H_c^2((A\cap U_P)\times\C^*,\Q)$. By naturality of the
K\"unneth isomorphism the composite with $\rho$ would then
factor through $H_c^1(A,\Q)=0$, contrary to
\eqref{eq:cut-nonzero}.

\smallskip
\noindent\emph{Functions on the complement.}
A definable holomorphic map from $V_P$ to a compact Riemann
surface extends meromorphically to $X$. Indeed, its graph has
analytic closure by Lemma~\ref{lem:closure}, and the projection
to $X$ is proper and is an isomorphism over $V_P$.
In particular, if $v$ is a definable holomorphic function on
$V_P$ without zeros, apply this to the map into $\PP^1$.
The divisor of the resulting meromorphic function is $mZ$
for an integer $m$, since $Z$ is smooth and connected. Replacing
$v$ by its inverse if necessary, we may take $m\ge0$. The function
then extends holomorphically to $X$, since on a smooth space a
meromorphic function without a polar divisor is holomorphic.
The extension is definable by its graph. Its restriction to $Z$
is identically zero if $m>0$ and nowhere zero if $m=0$.

\begin{proof}[First proof for the curve, by mixed Hodge theory]
The generator of $H_c^1(\C^*,\Z)$ used above has type $(0,0)$,
so the K\"unneth identification respects the rational mixed Hodge
structures by Theorem~\ref{thm:compact-kunneth}. To see that
$\partial_{\Q}$ does too, we need just one modification. By the
surface argument of Section~\ref{sec:fiber-examples}, choose a
proper definable modification $\pi:\widetilde X\to X$ with
smooth basic source, unchanged over $V_P$. Both $V_P$ and $Z$
are basic, with witnesses $E\times\PP^1$ and $B$, respectively.
Put $F=(\pi^{-1}Z)_{\red}$ and write $p:F\to Z$ for the restriction
of $\pi$. The space $F$ is basic as a closed definable analytic
subspace of $\widetilde X$. Naturality of localization for
proper maps gives
\[
 H_c^1(Z,\Q)\xrightarrow{\ p^*\ } H_c^1(F,\Q)
       \xrightarrow{\ \delta_{\widetilde X,F}\ } H_c^2(V_P,\Q),
 \qquad \partial_{\Q}=\delta_{\widetilde X,F}\,p^* .
\]
Both arrows are morphisms of mixed Hodge structures by
Proposition~\ref{prop:compact-support-functor} and
Theorem~\ref{thm:compact-localization}. Their composite is
$d_1^{0,1}$ of Corollary~\ref{cor:two-strata}. Thus $\partial$
is a map of lattices into $M_{P,\Z}$ whose rationalization
respects both filtrations. No compactification of $X$ was used.

For $Z$ the sequence of the pair $(B,D)$ gives
\[
 0\longrightarrow\Z^D/\Z\longrightarrow H_c^1(Z,\Z)
       \longrightarrow H^1(B,\Z)\longrightarrow0,
\]
where $\Z$ is embedded diagonally. Over $\Q$ the weight-zero
part has dimension $|D|-1$ and the weight-one quotient has
dimension $2g(B)$.
For $U_P$ the corresponding rational sequence is
\eqref{eq:elliptic-attachment}.

Let $I$ be the image of $\partial_{\Q}$. By strictness the
projection $\rho(I)$ has dimension $2g(B)$. Since $g(B)>0$
and the target has dimension two, $B$ has genus one and
$\rho(I)=H^1(E,\Q)$.

Suppose that $I$ misses the weight-zero line, in the sense that
$I\cap\ker\rho=0$. We can read this supposition in two ways.
On $B$ it says that $D$ consists of a single point. On $E$ the
inverse of $\rho|_I$ splits \eqref{eq:elliptic-attachment}, so
$P$ is torsion by Proposition~\ref{prop:two-punctures}.

These conclusions are incompatible. Indeed, if $n$ is the
order of $P$, the identification $E\simeq\operatorname{Pic}^0(E)$
gives an elliptic function $h$ with divisor $n[P]-n[O]$.
The function $h\circ f$ is a unit on $V_P$. Replacing $h$
by $1/h$ if necessary, we obtain a holomorphic extension
$v:X\to\C$ as above. It is constant on $Z$. To see this,
we need only consider the case in which $v|_Z$ is a unit.
Its definable graph gives a meromorphic extension to $B$.
The divisor of this extension has degree zero and is supported
at a single point, so it vanishes. The extension is therefore
constant.

Write $c$ for this constant value on $Z$ and choose disjoint
open disks about the points of $h^{-1}(c)$ in $E$. Their union
$A$ contains $h^{-1}(\Delta)$ for a sufficiently small disk
$\Delta$ about $c$, by compactness of $E$. Now $N=v^{-1}(\Delta)$
satisfies \eqref{eq:cut-disks}, a contradiction.

The image $I$ therefore contains the weight-zero line as well.
It is all of $H_c^1(U_P,\Q)$, and $|D|=2$. Since the integral
cokernel is torsion-free, $\partial$ is an isomorphism of
lattices.

It remains to locate the punctures. Choose one point of $D$ as
the origin of $B$ and call the other $Q$. Write $E=V/\Lambda$
and $B=V'/\Lambda'$. Choose a path $\gamma$ from $O$ to $P$.
Its lift from $0$ ends at a point $\widetilde P$ of $V$.
The retraction $r_\gamma$ of Proposition~\ref{prop:two-punctures}
takes integral values on integral classes, for it is evaluation
on the cycle $(-\gamma,[P]-[O])$. Together with the projection
to $H^1(E,\Z)$ it identifies $M_{P,\Z}$ with
$\Z\oplus H^1(E,\Z)$. In these coordinates $F^1$ is the graph of
\[
              V^*\longrightarrow\C,\qquad
              \omega\longmapsto-\omega(\widetilde P).
\]
A path to $Q$ gives the analogous description for $B$, with
lifted endpoint $\widetilde Q\in V'$.

\Needspace{20\baselineskip}
On either side the weight-zero line meets the integral lattice
in the first summand, since the quotient is free. On the
weight-one quotients the isomorphism is the pullback by a
complex linear map $A:V\to V'$ carrying $\Lambda$ onto $\Lambda'$.
Indeed, dualizing gives an isomorphism $\Lambda\to\Lambda'$.
Its real linear extension is complex linear because pullback
preserves holomorphic forms.
Thus in the chosen coordinates $\partial$ has the form
\[
       (a,h)\longmapsto
       \bigl(\varepsilon a+h(\lambda'),A^*h\bigr),
       \qquad \varepsilon=\pm1,\quad \lambda'\in\Lambda'.
\]
For $\omega'\in(V')^*$ preservation of $F^1$ says that
\[
 -\varepsilon\omega'(\widetilde Q)+\omega'(\lambda')
                        =-\omega'(A\widetilde P).
\]
Thus $A\widetilde P=\varepsilon\widetilde Q-\lambda'$.
The sign allows for the order of the punctures. Composing with
inversion if necessary, we obtain the isomorphism $E\to B$
induced by $\varepsilon A$, which takes $O$ to the chosen origin
and $P$ to $Q$. The curves are compact, so this isomorphism
and its restriction to $U_P$ are definable.
\end{proof}

\begin{proof}[Second proof, by extension of the coordinates]
Regard $f$ as a map to $E$. The meromorphic extension given
by the closure of its graph is holomorphic outside a discrete
set. In fact, the part of the graph closure over $Z$ has
dimension at most one, so the locus of positive-dimensional
fibers of the proper projection to $X$ is discrete. Elsewhere
the projection is finite and bimeromorphic, hence an isomorphism
by normality. On a punctured coordinate ball about an exceptional
point we can lift the map to the universal cover $\C$ of $E$,
since the ball has complex dimension two. Hartogs' theorem extends
the lift across the center. We have obtained a holomorphic map
$f:X\to E$, definable since its graph is the original closure.

If $f$ were constant on $Z$, the inverse image of a disk about
its value would give the forbidden neighborhood
\eqref{eq:cut-disks}. Hence $f|_Z$ is nonconstant. Neither $O$
nor $P$ can be attained on $X$, for a nonempty fiber over
either point would be a divisor contained in the irreducible
curve $Z$ and would have to contain it. We may therefore regard
$f$ as a map to $U_P$.

Choose $\varepsilon=\pm1$ so that $g^\varepsilon$ extends to
a holomorphic function $w$ on $X$. It must vanish along $Z$.
Otherwise, for $z\in Z$ the point $(f(z),w(z))$ would belong to
$U_P\times\C^*$. The inverse of $(f,g^\varepsilon)$ on this
product, applied to the images of points of $X\setminus Z$
tending to $z$, would give a limit in $X\setminus Z$.

Consider the map
\[
               F=(f,w):X\longrightarrow U_P\times\C .
\]
Over $U_P\times\C^*$ it is an isomorphism. Its remaining fibers
are discrete because $f|_Z$ is nonconstant. At each point of
$Z$ we can thus take a finite representative of the map germ.
Its image contains a neighborhood of the target point by the
dimension theorem for finite maps. Its degree is one, as we see
off the zero section, so normality of the target makes it a
local isomorphism. If two distinct points had the same image,
disjoint neighborhoods would give two inverse branches over a
common open set meeting $U_P\times\C^*$. It follows that $F$ is
an open embedding, with image
\[
          \Omega=(U_P\times\C^*)\cup(W\times\{0\}),
          \qquad W=f(Z)\subset U_P
\]
for a nonempty open set $W$.

Every holomorphic function on $\Omega$ extends to $U_P\times\C$.
Indeed, its Laurent coefficients in the second variable are
holomorphic on $U_P$. Those of negative degree vanish on $W$,
hence everywhere, and Cauchy's formula gives the extension.
If $a\in U_P\setminus W$, the holomorphic hull in $\Omega$ of
the compact circle $\{a\}\times\{|w|=1\}$ would consequently
contain $\{a\}\times\{0<|w|\le1\}$ by the maximum principle.
This contradicts holomorphic convexity, since a sequence in this
punctured disk tending to $(a,0)$ has no limit point in $\Omega$.
We conclude that $W=U_P$. The inverse of $F$ is definable by its
graph, which proves the assertion about the pair.
\end{proof}

The two proofs give the same identification on cohomology up
to sign. For the zero section in $U_P\times\C$ the boundary
takes a class to its exterior product, up to the sign of the
connecting map, with a generator of $H_c^1(\C^*,\Z)$. This
follows by taking the product with the sequence of
$\{0\}\subset\C$. Inversion interchanges the two ends of
$\C^*$ and negates this generator. Naturality for the isomorphism
of pairs $F$ therefore gives
\[
     \partial\circ(f|_Z)^*=\pm\mathrm{id}_{H_c^1(U_P,\Z)}
\]
under the K\"unneth identification. The periods of the boundary
lattice locate the punctures. The first coordinate of $F$
identifies the resulting curve with $Z$.

\Needspace{8\baselineskip}
\smallskip
\noindent\emph{The genus hypothesis.}
The same open surface is obtained by removing a curve of genus
zero. Indeed, take
\[
 X'=(E\setminus\{P\})\times\C^*,\qquad Z'=\{O\}\times\C^* .
\]
Both factors of $X'$ are smooth affine curves, so $X'$ is a
connected smooth definable Stein surface. The closed curve $Z'$
has compact witness $\PP^1$, and $X'\setminus Z'=V_P$.
Here $H_c^1(Z',\Q)=\Q(0)$. The boundary map is still injective
and respects the weights. Its image is therefore precisely the
weight-zero line in $H_c^2(V_P,\Q)$.

\Needspace{14\baselineskip}
\begin{corollary}[Scissors identities and geometric cuts]\label{cor:geometric-cuts}
Fix $P\ne O$ on $E$. For every $Q\ne O$ we have
in $R_{\cC}$
\[
                 [U_P\times\C]=[V_P]+[U_Q].
\]
There is a closed definable holomorphic embedding of $U_Q$ in
a connected smooth definable Stein surface with complement
definably biholomorphic to $V_P$ if and only if
\[
                       Q\in\operatorname{Aut}(E,O)\cdot P.
\]
The curves $U_Q$ fall into $2^{\aleph_0}$ isomorphism classes.
Exactly one occurs in such a cut.
\end{corollary}

\begin{proof}
For $Q\ne P$ remove $Q$ from $U_P$ and $P$ from $U_Q$. In
both cases we are left with $E\setminus\{O,P,Q\}$. Thus the
curves are piecewise definably isomorphic. Cutting along the
zero section gives the identity.

By Theorem~\ref{thm:missing-curve} any such embedding gives a
definable isomorphism $U_P\simeq U_Q$. It extends to an
automorphism of $E$. Indeed, by Proposition~\ref{prop:graph}
the two projections from the normalization of the graph closure
have degree one, hence are isomorphisms of compact Riemann surfaces.
The automorphism carries $\{O,P\}$ onto $\{O,Q\}$. If it takes
$O$ to $Q$, compose it with $x\mapsto Q-x$. We obtain an
automorphism fixing $O$ and taking $P$ to $Q$.

Conversely, such an automorphism identifies $U_P$ with $U_Q$,
so the zero section of the Stein surface $U_P\times\C$ gives
the required embedding. The graph argument applies to any two
curves in the family. Their isomorphism classes thus correspond
to the orbits of $\operatorname{Aut}(E,O)$. This group is finite.
Its elements act on the period lattice by rotations, each determined
by the image of a shortest nonzero period. Hence there are
$2^{\aleph_0}$ orbits.
\end{proof}

Now take $P$ of infinite order. We may replace $U_P$ by
$U_{2P}$ in the scissors sum. Even
$H_c^1(U_P,\Q)$ and $H_c^1(U_{2P},\Q)$ are isomorphic as rational
mixed Hodge structures by \eqref{eq:pinched-relative} and
Corollary~\ref{cor:pinched-isogenies}.
In the coordinates of the first proof of Theorem~\ref{thm:missing-curve},
choose lifts $\widetilde P$ and $2\widetilde P$. Then
\[
 H_c^1(U_P,\Z)\longrightarrow H_c^1(U_{2P},\Z),
             \qquad (a,h)\longmapsto(2a,h)
\]
respects both filtrations over $\Q$. Its image has index two.
An isomorphism of lattices respecting the filtrations would
give an automorphism $u$ fixing $O$ with $u(P)=2P$. If $u$ has
order $m$, then $P=u^m(P)=2^mP$, contrary to the choice of $P$.

The integral groups are isomorphic, and so are the rational
mixed Hodge structures. A cut with missing curve $U_{2P}$
would require a single isomorphism with both properties.

\Needspace{20\baselineskip}
\section*{Acknowledgments}
E.~Lupercio's work was supported by the Simons Foundation under
grant SFI-MPS-T-Institutes-00007697 and by the Ministry of
Education and Science of the Republic of Bulgaria under grant
DO1-239/10.12.2024. He thanks Cinvestav for sabbatical leave,
during which most of this work was performed, and the Institute
for the Mathematical Sciences of the Americas (IMSA) at the
University of Miami for hospitality and support during the
preparation of this work.

L.~Katzarkov is supported by Simons Foundation grant
SFI-MPS-T-Institutes-00007697 and the Simons Investigators
Award no.~003136. He also acknowledges support from the
Ministry of Education and Science of the Republic of Bulgaria
under grant DO1-239/10.12.2024 and from the National Science
Foundation under FRG grants DMS-2245099 and DMS-2255039.

The mathematical ideas of this paper are the authors own. The authors used OpenAI's Codex in the exploratory phase to revise the exposition and to check references and signs. The authors used Anthropic's Claude for critical readings of earlier drafts and for the suggestion that extension of the first projection would give a direct proof for the missing curve.

\phantomsection
\label{sec:biblio}

\Needspace{245pt}
\bigskip
\pdfbookmark[1]{Author addresses}{authoraddresses}
\begingroup
\small\raggedright
\setlength{\parindent}{0pt}
\setlength{\parskip}{0pt}
\newcommand{\authormail}[1]{\href{mailto:#1}{\texttt{#1}}}
\textsc{Ludmil Katzarkov}\par
Simons Center for Geometry and Physics, Stony Brook University,
Stony Brook, NY 11794-3636, USA\par
International Center for Mathematical Sciences (ICMS), Sofia, Bulgaria\par
Institute of Mathematics and Informatics (IMI),\\
Bulgarian Academy of Sciences
(BAS), Sofia, Bulgaria\par
\authormail{ludmil.katzarkov@scgp.stonybrook.edu}\quad
\authormail{lkatzarkov@gmail.com}\par

\medskip
\textsc{Kyoung-Seog Lee}\par
Department of Mathematics, Pohang University of Science and Technology
(POSTECH),\\
77 Cheongam-Ro, Nam-Gu, Pohang, Gyeongbuk 37673, Republic of Korea\par
\authormail{kyoungseog@postech.ac.kr}\par

\medskip
\textsc{Ernesto Lupercio}\par
Departamento de Matem\'aticas, Centro de Investigaci\'on y de Estudios
Avanzados\\
del Instituto Polit\'ecnico Nacional (CINVESTAV--IPN),
Av.~Instituto Polit\'ecnico Nacional 2508,\\
San Pedro Zacatenco,
Ciudad de M\'exico 07360, Mexico\par
\authormail{lupercio@math.cinvestav.mx}\par

\medskip
\textsc{Laurent Meersseman}\par
LAREMA, UMR CNRS 6093, Universit\'e d'Angers,\\
2 boulevard Lavoisier,
49045 Angers Cedex 01, France\par
\authormail{laurent.meersseman@univ-angers.fr}\par
\endgroup
\end{document}